\documentclass[10pt]{article}
\fussy 
\usepackage[margin=1in]{geometry} 
\usepackage{authblk}
\usepackage{titletoc}

\usepackage{amsthm,amsmath,amssymb}
\usepackage{graphicx}
\usepackage{enumerate}
\usepackage[numbers]{natbib}
\usepackage{hyperref}
\hypersetup{
    colorlinks,%
    citecolor=black,%
    filecolor=black,%
    linkcolor=black,%
    urlcolor=black
}
\usepackage{hypernat}
\usepackage{mathabx}

\usepackage{tikz}
\usetikzlibrary{shapes.geometric, positioning}
\usepackage{soul}

\usepackage{multirow}
\usepackage{float}
\usepackage{enumitem}

\newtheorem{theorem}{Theorem}%
\newtheorem{proposition}{Proposition}%
\newtheorem{lemma}{Lemma}%
\newtheorem{example}{Example}%

\newcommand{\E}{{\mathbb E}}
\newcommand{\R}{{\mathbb R}}
\newcommand{\N}{{\mathbb N}}
\newcommand{\Prob}{{\mathbb P}}
\newcommand{\Leb}{\mathcal{L}}

\newcommand{\calA}{\mathcal{A}}
\newcommand{\calB}{\mathcal{B}}
\newcommand{\calC}{\mathcal{C}}
\newcommand{\calF}{\mathcal{F}}
\newcommand{\calG}{\mathcal{G}}
\newcommand{\calH}{\mathcal{H}}
\newcommand{\calI}{\mathcal{I}}
\newcommand{\calJ}{\mathcal{J}}
\newcommand{\calK}{\mathcal{K}}
\newcommand{\calL}{\mathcal{L}}
\newcommand{\calM}{\mathcal{M}}
\newcommand{\calP}{\mathcal{P}}
\newcommand{\calX}{\mathcal{X}}

\newcommand{\Ibf}{\mathbf{I}}
\newcommand{\wbf}{{\mathbf{w}}}
\newcommand{\vbf}{{\mathbf{v}}}
\newcommand{\xbf}{{\mathbf{x}}}
\newcommand{\Xbf}{{\mathbf{X}}}
\newcommand{\ybf}{{\mathbf{y}}}
\newcommand{\thetabf}{{\boldsymbol{\theta}}}
\newcommand{\pibf}{{\boldsymbol{\pi}}}
\newcommand{\mubf}{{\boldsymbol{\mu}}}

\newcommand{\bdry}{\text{bdry}}
\newcommand{\bdd}{\text{bdd}}
\newcommand{\Fnlc}{\calF_{\text{NLC}}}
\newcommand{\lcmle}{\hat{f}_{\text{LC}}}
\newcommand{\nlcmle}{\hat{f}_{V}}
\newcommand{\tildeFnlc}{\widetilde{\calF}_{\text{NLC}}}

\def\argmin{\mathop{\rm argmin}}
\def\argmax{\mathop{\rm argmax}}

\DeclareMathOperator{\ac}{AC}
\DeclareMathOperator{\betadist}{Beta}
\DeclareMathOperator{\binomial}{Binomial}
\DeclareMathOperator{\ch}{ch}
\DeclareMathOperator{\compl}{V}
\DeclareMathOperator{\cov}{Cov}
\DeclareMathOperator*{\esssup}{ess\,sup}
\DeclareMathOperator{\essV}{essV}

\DeclareMathOperator{\ind}{\mathbf{1}}
\DeclareMathOperator{\interior}{int}
\DeclareMathOperator{\kl}{KL}
\DeclareMathOperator{\Lip}{Lip}
\DeclareMathOperator{\supp}{supp}
\DeclareMathOperator{\unif}{Uniform}
\DeclareMathOperator{\var}{Var}

\begin{document}

\title{Nearly Log-Concave Density Estimation}
\author[1]{Dohyeong Ki\thanks{\texttt{d.ki@columbia.edu}}}
\author[2]{Arlene K. H. Kim\thanks{\texttt{arlenent@korea.ac.kr}}}
\author[3]{Adityanand Guntuboyina\thanks{\texttt{aditya@stat.berkeley.edu}}}

\affil[1]{Department of Statistics, Columbia University}
\affil[2]{Department of Statistics, Korea University}
\affil[3]{Department of Statistics, University of California, Berkeley}

\date{}

\maketitle
\vspace{-1.5em}


\begin{abstract}
Log-concave maximum likelihood estimation is a central method in 
shape-constrained density estimation. Its applicability is limited, 
however, because log-concave densities are necessarily unimodal, whereas 
many densities in practice are multimodal. We propose a relaxation of 
log-concavity that accommodates multimodality while preserving the 
convexity of the maximum likelihood problem. Specifically, we replace 
the requirement that $(\log f)'$ be nonincreasing with an upper bound 
$V \ge 0$ on its positive variation, where $V$ is a tuning parameter. 
Taking $V = 0$ recovers log-concavity, while allowing $V > 0$ 
accommodates a broad class of multimodal densities. We refer to maximum 
likelihood estimation under this constraint as \emph{nearly log-concave 
density estimation}. We show that the estimator exists, is unique, and 
is characterized by a finite-dimensional convex optimization problem. 
When the true density satisfies the constraint and has a finite moment 
of order greater than two, the estimator attains the rate $n^{-4/5}$, up 
to a logarithmic factor, under both squared Hellinger and 
Kullback--Leibler losses. A minimax lower bound establishes 
near-optimality of this rate and shows that, unlike in the log-concave 
case, additional restrictions are necessary for uniform consistency when 
$V > 0$. Simulations and an application to exoplanet radii demonstrate 
the competitive performance of the proposed estimator.
\vspace{0.5em} 
\end{abstract}

\section{Introduction}
Univariate density estimation is a fundamental statistical problem: 
given i.i.d. observations $X_1, \dots, X_n$ from an unknown density 
$f^*$ on the real line, the goal is to estimate $f^*$. Within
shape-constrained density estimation, log-concave density estimation
has emerged as an especially attractive nonparametric methodology.
The class of log-concave densities is broad and includes many standard
parametric families, such as Gaussian, Laplace, uniform, exponential, 
gamma densities with shape parameter at least one, beta densities with 
both shape parameters at least one, and Weibull densities with shape 
parameter at least one (see, e.g., \citet{pal2007estimating, 
dumbgen2007active, dumbgen2009maximum, walther2009inference, 
cule2010maximum, dumbgen2011approximation}, and the survey 
\citet{samworth2018recent}). The main estimator here is the maximum
likelihood estimator (MLE) over the class of all log-concave densities:
\begin{equation}\label{lcmle}
    \lcmle = \argmax_{f: \text{ log-concave}} 
    \frac{1}{n} \sum_{i = 1}^n \log f(X_i).
\end{equation}
The log-concave MLE $\lcmle$ enjoys a number of attractive properties:
(a) it exists uniquely whenever the sample contains at least two 
distinct observations  \citep{dumbgen2009maximum}; (b) it is fully 
automatic with no tuning parameters; (c) it is characterized as the 
solution of a finite-dimensional convex optimization problem and can be 
computed efficiently \citep{dumbgen2007active, rufibach2007computing, 
dumbgen2011logcondens}; and (d) it admits strong theoretical guarantees 
for large $n$, including consistency \citep{dumbgen2009maximum} and 
(near-)minimax optimal rates of convergence under correct specification 
\citep{kim2016global, doss2016global}.

Despite these advantages, log-concave density estimation is not 
appropriate when the target density is genuinely multimodal, since 
log-concave densities are necessarily unimodal, up to possible flat 
modal regions. This restriction excludes a wide class of practically 
important distributions and narrows the scope of log-concave density 
estimation. A natural workaround is to model $f^*$ as a finite mixture 
of log-concave components (see, e.g., \cite{chang2007clustering}, 
\cite{cule2010maximum}, Section~6, \cite{hu2016maximum} and 
\cite{balabdaoui2018inference}). However, the class of mixtures of 
log-concave densities with a fixed number of components is non-convex, 
and the resulting MLE problem departs significantly from the convex 
program in \eqref{lcmle}, inheriting all the usual concerns about local 
optima.

In this paper, we propose a different extension of $\lcmle$ that 
preserves optimization convexity while accommodating multimodality. 
Setting aside, momentarily, the question of whether $(\log f)''$ exists 
in the classical sense, log-concavity is the requirement that the 
support of $f$ is an interval with endpoints $a < b$ (where 
$a = -\infty$ and/or $b = \infty$ are allowed), together with the
condition:
\begin{equation*}
    (\log f)'' \le 0 
    \quad \text{everywhere on } (a, b).
\end{equation*}
To allow multimodality, $(\log f)''$ must be permitted to be positive 
on some regions. Leaving it entirely unconstrained, however, 
yields a class so large that the likelihood can be driven to $\infty$, 
and the MLE fails to exist. Our remedy is to bound only the 
\emph{positive part} in $L_1$: 
\begin{equation}\label{ourcon_V}  
    \int_a^b \max \! \big((\log f)''(x),\, 0\big) \, dx \le V,
\end{equation}
where $V \ge 0$ is a fixed constant and $a, b$ are the endpoints of the 
support interval of $f$ (again, $a = -\infty$ and/or $b = \infty$ are 
allowed). It is easy to see that every log-concave density satisfies 
\eqref{ourcon_V} because, for a log-concave density, the positive part 
of $(\log f)''$ is zero. Thus the resulting class contains the 
log-concave class, and for $V > 0$, it is a genuine enlargement of that 
class.

The display \eqref{ourcon_V} is intended only as an informal description 
of the main idea, since many log-concave densities (including the 
log-concave MLE itself, whose log-density is piecewise affine) and many 
natural extensions of them do not possess a classical second derivative 
everywhere. In Section~\ref{class}, we give rigorous formulations of 
\eqref{ourcon_V} involving only the first derivative $(\log f)'$, 
expressed as a one-sided (positive) \textit{variation constraint} on 
$(\log f)'$ over $(a, b)$. These formulations agree with \eqref{ourcon_V} 
whenever $\log f$ is sufficiently smooth and make sure that piecewise 
log-affine densities are included in the class.

We work with the $L_1$ norm in \eqref{ourcon_V} for the following 
reasons. As just noted, the $L_1$ formulation is compatible with 
piecewise log-affine densities (those that are not log-concave would be 
excluded from the class if the $L_1$ norm were replaced by the $L_2$ or 
$L_{\infty}$ norm). The constraint is also flexible: as we show in 
Section~\ref{examples}, many non-log-concave multimodal densities, 
including Gaussian mixtures with any finite number of components, 
satisfy \eqref{ourcon_V} for some finite $V$. The $L_1$ constraint 
controls the \emph{total amount} of positive curvature of $\log f$ 
rather than its pointwise magnitude; it therefore permits localized, and 
even sharp, departures from log-concavity, with $V$ serving as a single, 
interpretable budget for their cumulative amount. Further, the 
constraint is convex in $\log f$, so that maximum likelihood estimation 
subject to \eqref{ourcon_V} remains a convex optimization problem, just 
as in the log-concave case.

The goal of this paper is to systematically study the maximum likelihood 
estimator $\nlcmle$ over densities satisfying \eqref{ourcon_V}. To the 
best of our knowledge, this estimator is new. The closest related 
existing work is \citet{koenker2006density}; see also the recent paper
\citet{hou2026halmle}. These works consider a stronger total-variation 
type regularization on $(\log f)'$, which corresponds, at least 
formally, to replacing $\max((\log f)'',0)$ in \eqref{ourcon_V} by 
$|(\log f)''|$. This is a much stronger requirement than the one-sided 
constraint \eqref{ourcon_V} considered here. For example, if $f$ is a 
Gaussian density on the real line, then $(\log f)''$ is a negative 
nonzero constant and the support endpoints are $a = -\infty$ and 
$b = \infty$. Hence,
\begin{equation*}
    \int_a^b |(\log f)''(x)| \, dx = \infty 
    \quad \text{whereas} \quad
    \int_a^b \max \! \big((\log f)''(x), 0\big) \, dx = 0. 
\end{equation*}
Thus, Gaussian densities and, more generally, log-concave densities with
nonvanishing negative curvature on unbounded supports are excluded by a 
global total-variation bound on $(\log f)'$ but are included in our 
class with $V = 0$. One way to avoid this difficulty is to impose the 
total variation constraint on $(\log f)'$ only on a fixed compact
interval. However, this introduces additional choices, such as the 
interval endpoints, and makes the estimator depend on an externally 
selected domain interval. Another possibility is to restrict attention 
to densities supported on a compact interval, as in 
\citet{hou2026halmle}, who study densities on $[0, 1]$. While this might 
be natural for some applications, it does not give a direct extension of 
log-concave density estimation on the real line. By contrast, our 
one-sided constraint \eqref{ourcon_V} is meaningful on unbounded 
supports and contains the log-concave class at $V = 0$. Even on compact 
supports, our one-sided regularization is less restrictive than the 
$L_1$ penalty on~$(\log f)''$. 

We also note the connection with the classical penalized-likelihood 
literature on density estimation. Beginning with 
\citet{good1971nonparametric, good1980density}, and continuing through
\citet{silverman1982estimation}, \citet{osullivan1988fast},
\citet{gu1993smoothing, gu2013smoothing}, and the logspline estimators
of \citet{kooperberg1991study, kooperberg1992logspline}, many authors
have estimated densities by penalizing the roughness of $f$, $\sqrt f$,
or $\log f$. More recently, \citet{bassett2019fused} studied fused
density estimation, based on total-variation regularization of the
log-density. These methods are related to ours through their use of
roughness or variation penalties, but our constraint is not a generic
smoothness penalty on $\log f$. It is a one-sided shape constraint that 
penalizes only the positive curvature of $\log f$, thereby controlling 
departures from log-concavity while leaving the negative curvature 
characteristic of log-concave densities unrestricted. The idea of 
relaxing a shape constraint by controlling only the extent to which it 
is violated has a precedent in the work of \citet{tibshirani2011nearly} 
on nearly isotonic regression (see also \citet{minami2020estimating, 
matsuda2025piecewise}). To the best of our knowledge, this idea has not 
previously been explored in shape-constrained density estimation. We 
mention also two further relaxations of log-concavity in the 
literature---the quasi-concave and $s$-concave density estimators of
\citet{koenker2010quasi} (see also \citet{doss2016global})---both of
which also extend the log-concave class but continue to enforce 
unimodality.

In Section \ref{estimator}, we discuss fundamental aspects of $\nlcmle$,
including existence, uniqueness, and computation. We show that $\nlcmle$ 
exists and is unique for every $V \ge 0$. It is supported on the 
interval between the smallest and largest observations and has a 
piecewise affine log-density, so that $(\log \nlcmle)'$ is piecewise 
constant. The slope of $\log \nlcmle$ can decrease only at the 
observations, and it can increase at most once between each pair of 
consecutive observations, at a location that is not known in advance. We 
also show that $\nlcmle$ is characterized by a convex optimization 
problem with $3n - 2$ variables and linear constraints (see 
\eqref{eq:exact-convex-problem}). In practice, we solve this problem 
after approximating the integral in its objective by the trapezoidal 
rule, which preserves convexity of the optimization problem. These 
properties closely parallel those of the log-concave MLE $\lcmle$, with 
which $\nlcmle$ coincides when $V = 0$: $\lcmle$ is also unique, 
piecewise log-affine, supported on the range of the data, and 
characterized by a finite-dimensional convex optimization problem. The 
differences are that $\lcmle$ requires no tuning parameters and the 
slope of $\log \lcmle$ can change (decrease) only at the observations. 
In contrast, $\nlcmle$ has the tuning parameter $V$, and the slope of 
$\log \nlcmle$ can increase at specific locations (found by the 
optimization algorithm) between observations, and these increases lead 
to multimodality of $\nlcmle$. In practice, the tuning parameter $V$ is 
selected by cross-validation (see Section~\ref{numerics}).

In Section~\ref{rates}, we establish rates of convergence of $\nlcmle$
to the true density $f^*$. Specifically, we prove that $\nlcmle$ attains 
the rate $n^{-4/5}$, up to a logarithmic factor, in both squared 
Hellinger distance and Kullback–Leibler divergence, when $f^*$ satisfies 
\eqref{ourcon_V} and has either compact support or a finite moment of 
order greater than two. We also prove, via a minimax lower bound, that 
this rate is optimal and that the restrictions on the support or the 
moments of $f^*$ cannot be dropped entirely. As an application, we show 
that $\nlcmle$ achieves the rate $n^{-4/5} \log n$ for certain Gaussian 
location mixtures with heavy-tailed mixing distributions; for these 
densities, this is faster than the rate available for the 
Kiefer–Wolfowitz nonparametric MLE \citep{zhang2009generalized}.

The remainder of the paper is organized as follows. Various 
characterizations of the density class corresponding to \eqref{ourcon_V} 
are presented in Section~\ref{class}. Section~\ref{examples} shows that 
this class contains many familiar multimodal mixture densities. The 
formal definition of $\nlcmle$, together with its existence and 
uniqueness, is given in Section~\ref{estimator}. Computational aspects 
are also addressed in Section~\ref{estimator}. In Section~\ref{rates}, 
we establish rates of convergence of $\nlcmle$. Section~\ref{numerics}
reports simulation results and an application to real data. Finally,
Section~\ref{multivariate} briefly describes a possible multivariate
extension of our estimator, whose systematic study is left for future
work.

\section{Density Class: Definitions and Characterizations}\label{class}
The goal of this section is to provide a rigorous formulation of 
condition \eqref{ourcon_V}. As discussed in the Introduction, requiring 
$(\log f)''$ to exist in the classical sense excludes densities whose 
logarithms are piecewise affine, which is undesirable for our purposes. 
Instead, we require only that $(\log f)'$ exist in an appropriate sense 
and have finite positive variation on the interior of the support of 
$f$. We begin by defining this notion of positive variation precisely 
through a modification of the standard definition of essential variation 
(see, e.g., \cite{evans2015measure}). 

Let $(a, b)$ denote an open interval in $\R$, possibly unbounded 
($a = -\infty$ or $b = \infty$). The essential variation of a (Lebesgue 
measurable) real-valued function $\psi$ on $(a, b)$ is defined as
\begin{equation*}
    \essV(\psi; (a, b)) = \sup \! \bigg\{\sum_{k = 1}^{m} 
    |\psi(t_{k + 1}) - \psi(t_{k})|\bigg\},
\end{equation*}
where the supremum is taken over all partitions
$a < t_1 < \cdots < t_{m + 1} < b$ such that each $t_k$ is a point of 
approximate continuity of $\psi$ (see, e.g., 
\citet[Definition 5.11]{evans2015measure}). Here, $x \in (a, b)$ is said 
to be a point of approximate continuity of $\psi$ if, for every 
$\epsilon > 0$, 
\begin{equation*}
    \lim_{r \downarrow 0} \frac{1}{2r} \cdot
    \Leb\big(\{ y \in (a, b): |y - x| < r \text{ and } 
    |\psi(y) - \psi(x)| \ge \epsilon \}\big) = 0,
\end{equation*}
where $\Leb$ denotes Lebesgue measure on $\R$. Essential variation 
differs from the usual notion of variation in that the partition points 
$t_k$ are restricted to points of approximate continuity. Because of 
this additional restriction, unlike the usual variation, which is 
sensitive to changes in the function value even at a single point, 
essential variation is invariant under modification on sets of Lebesgue 
measure zero. In particular, if $\psi_1 = \psi_2$ almost everywhere on 
$(a, b)$, then  
\begin{equation*}
    \essV(\psi_1; (a, b)) = \essV(\psi_2; (a, b))
\end{equation*}
(see, e.g., \citet[Section 5.10.1]{evans2015measure}). This invariance 
also means that essential variation is well-defined for functions that 
are defined only almost everywhere on $(a, b)$. For such functions, 
$t_k$ being a point of approximate continuity of $\psi$ inherently 
assumes that $\psi$ is well-defined at $t_k$.

Following the same idea, we define a variant that only measures
one-sided variation of $\psi$:
\begin{equation*}
    \essV^+(\psi; (a, b)) = \sup \! \bigg\{\sum_{k = 1}^{m} 
    (\psi(t_{k + 1}) - \psi(t_{k}))_+ \bigg\},
\end{equation*}
where $(x)_+ := \max(x, 0)$ denotes the positive part of $x$. As before, 
the supremum is taken over all partitions 
$a < t_1 < \cdots < t_{m + 1} < b$ such that each $t_k$ is a point of 
approximate continuity of $\psi$. We refer to this quantity as the 
essential positive variation of $\psi$ on $(a, b)$. Like $\essV$, 
$\essV^+$ is invariant under modification on sets of Lebesgue measure 
zero and is therefore well-defined for functions that are defined only 
almost everywhere on $(a, b)$.

Our rigorous formulation of \eqref{ourcon_V} is obtained by replacing
its left-hand side with the essential positive variation of $(\log f)'$
on the interior of the support. To make this precise, we first introduce
a minimal-regularity class, denoted by $\Fnlc$, in which $(\log f)'$ is 
defined almost everywhere on the interior of the support and has finite 
essential positive variation. 

The class $\Fnlc$ consists of all densities $f: \R \to \R_{\ge 0}$ 
satisfying the following conditions:
\begin{enumerate}
    \item[(i)] $\supp(f) = I(a, b)$ for some $a \in \R \cup \{-\infty\}$ 
    and $b \in \R \cup \{\infty\}$ with $a < b$.
    \item[(ii)] $\log f$ is absolutely continuous on every compact 
    subinterval $[c, d] \subset (a, b)$.
    \item[(iii)] $f$ is continuous on $I(a, b)$.
    \item[(iv)] $\essV^+((\log f)'; (a, b)) < \infty$.
\end{enumerate}
Here, $\supp(f) := \overline{\{x \in \R: f(x) > 0\}}$. Also, for 
$a \in \R \cup \{-\infty\}$ and $b \in \R \cup \{\infty\}$ with $a < b$, 
we write $I(a, b)$ for the closed interval with endpoints $a$ and $b$; 
that is, $I(a, b) = [a, b]$ when $a, b \in \R$, 
$I(-\infty, b) = (-\infty, b]$ when $b \in \R$, 
$I(a, \infty) = [a, \infty)$ when $a \in \R$, and 
$I(-\infty, \infty) = \R$.

Note that absolute continuity implies the existence of $(\log f)'$ 
almost everywhere with respect to the Lebesgue measure on $(a, b)$. This 
is naturally compatible with our use of $\essV^+$, since $\essV^+$ is 
well-defined for functions that are specified only almost everywhere.

For every density $f$ satisfying conditions~(i)–(iii) above, we define 
the complexity $V(f)$ of $f$ as 
\begin{equation}\label{Vf_defn}
    \compl(f) := \essV^+ \! \big((\log f)';(a,b)\big).
\end{equation}
Thus, $f \in \Fnlc$ if and only if $f$ satisfies conditions~(i)–(iii) 
and $V(f) < \infty$. This definition agrees with the informal 
formulation \eqref{ourcon_V} when the log-density is sufficiently 
smooth. Specifically, if $\log f$ is twice continuously differentiable 
on $(a, b)$, then
\begin{equation}\label{eq:complexity-smooth}
    \compl(f) = \int_a^b ((\log f)''(x))_+ \, dx.
\end{equation}
A proof of this identity is given in 
Appendix~\ref{pf:complexity-smooth}.

The following result gives an alternative characterization of $\Fnlc$,
which makes its connection to the class of log-concave densities more
transparent.

\begin{proposition}\label{prop:alternative-charac-fnlc}
    The function class $\Fnlc$ consists precisely of all densities 
    $f: \R \to \R_{\ge 0}$ satisfying 
    \begin{enumerate}
        \item[(i)] $\supp(f) = I(a, b)$ for some 
        $a \in \R \cup \{-\infty\}$ and $b \in \R \cup \{\infty\}$ with 
        $a < b$.
        \item[(ii)] $f$ satisfies
        \begin{equation}\label{eq:decomposition-fnlc}
            f(x) \ \propto \ g(x) h(x), \quad x \in I(a, b)
        \end{equation} 
        for some continuous log-concave function 
        $g: I(a, b) \to \R_{\ge 0}$ and some continuous log-convex 
        function $h: I(a, b) \to \R_{> 0}$ satisfying 
        $\essV((\log h)'; (a, b)) < \infty$. 
    \end{enumerate}
    Moreover,
    \begin{equation}\label{vf_alt}
        \compl(f) = \inf \! \big\{\essV((\log h)'; (a, b))\big\},
    \end{equation}
    where the infimum is over all representations of $f$ of the form 
    \eqref{eq:decomposition-fnlc}. This infimum is attained. 
\end{proposition}

Proposition~\ref{prop:alternative-charac-fnlc} shows that $\Fnlc$ 
contains all log-concave densities that are continuous on their 
supports, since they satisfy \eqref{eq:decomposition-fnlc} with 
$h \equiv 1$. Continuity on the support is a minor requirement for 
log-concave densities, as it simply fixes a version of the density at 
the endpoints $a$ and $b$ when they are finite. Note also that the 
convexity of $\log h$ on $(a, b)$ ensures that it is differentiable 
almost everywhere on $(a, b)$, so that $\essV((\log h)'; (a, b))$ is 
well-defined.

The acronym NLC in $\Fnlc$ stands for ``nearly log-concave.'' This 
terminology is motivated by the role of $\compl(f)$, which provides a 
scalar measure of the extent to which $f$ departs from log-concavity. 
Note, in particular, that $\compl(f) = 0$ if and only if $f$ is 
log-concave. Apart from the mild support and regularity conditions in 
its definition, the substantive content of membership in $\Fnlc$ is the 
finiteness of $\compl(f)$. By imposing the constraint 
$\compl(f) \le V$ for $V \ge 0$, we obtain a one-parameter family of 
relaxations of the class of log-concave densities. 

For the purpose of maximum likelihood estimation, it is convenient to 
introduce a subclass of $\Fnlc$ whose elements admit a useful 
representation in terms of finite signed Borel measures. Let 
$\tildeFnlc$ denote the subclass of $\Fnlc$ consisting of all 
$f: \R \to \R_{\ge 0}$ such that $\supp(f) = [a, b]$ is compact and 
there exist a continuous log-concave function $g: [a, b] \to \R_{> 0}$ 
and a continuous log-convex function $h: [a, b] \to \R_{> 0}$ with
\begin{equation*}
    \essV((\log g)'; (a, b)) < \infty 
    \quad \text{and} \quad
    \essV((\log h)'; (a, b)) < \infty
\end{equation*}
such that
\begin{equation*}
    f(x) \ \propto \ g(x) h(x), \quad x \in [a, b].
\end{equation*}
Compared to the conditions for $f \in \Fnlc$, here we additionally 
require that the support of $f$ be compact, that $g$ be positive on 
$[a, b]$, and that the essential variation of $(\log g)'$ be finite. 
Although $\tildeFnlc$ is a smaller class than $\Fnlc$, the following 
proposition shows that for maximum likelihood estimation, nothing is 
lost by restricting attention from $\Fnlc$ to $\tildeFnlc$. 

\begin{proposition}\label{prop:reduction-to-tildeFnlc}
    Suppose $n \ge 2$ and $x_1 < \dots < x_n$ are distinct real numbers. 
    For every $f \in \Fnlc$ with $f(x_1) > 0$ and $f(x_n) > 0$, there 
    exists a density $\widetilde{f} \in \tildeFnlc$ such that 
    \begin{equation*}
        \supp(\widetilde{f}) = [x_1, x_n], \quad
        \compl(\widetilde{f}) \le \compl(f), 
        \quad \text{and} \quad
        \widetilde{f}(x_i) \ge f(x_i), 
        \quad i = 1, \dots, n.
    \end{equation*}
    If $f \notin \tildeFnlc$ or $\supp(f) \neq [x_1, x_n]$, the latter
    inequalities can be made strict for all $i$.
\end{proposition}

Densities in $\tildeFnlc$ have the following representation in terms
of finite signed Borel measures.

\begin{proposition}\label{prop:representation-gnlc}
    Suppose $f \in \tildeFnlc$ and $\supp(f) = [a, b]$. Then, there 
    exists a unique finite signed Borel measure $\nu$ on $[a, b]$ with
    \begin{equation}\label{eq:nu-boundary-conditions}
        \nu(\{a\}), \nu(\{b\}) \ge 0 
        \quad \text{and} \quad 
        \nu(\{a\}) \nu(\{b\}) = 0
    \end{equation}
    such that 
    \begin{equation}\label{eq:representation-tildeFnlc}
        f(x) \ \propto \ \exp \! \Big( \! - \int |x - s| \, d\nu(s)
        \Big), \quad x \in [a, b].
    \end{equation}
    Moreover, 
    \begin{equation}\label{eq:complexity-in-terms-of-nu}
        \compl(f) = 2 \nu^-((a, b)),
    \end{equation}
    where $\nu^{-}$ denotes the negative part of $\nu$ in its Jordan 
    decomposition $\nu = \nu^+ - \nu^-$. Conversely, every finite 
    signed Borel measure $\nu$ on $[a, b]$ defines, through 
    \eqref{eq:representation-tildeFnlc} and normalization, a density 
    $f \in \tildeFnlc$ with support $[a, b]$ and complexity given by 
    \eqref{eq:complexity-in-terms-of-nu}.
\end{proposition}

The boundary condition \eqref{eq:nu-boundary-conditions} ensures the 
uniqueness of the representing measure. Since the functions 
$|\cdot - a|$ and $|\cdot - b|$ are affine on $[a, b]$, their 
contributions to the log-density are determined, up to an additive 
constant, by the difference $\nu(\{a\}) - \nu(\{b\})$. Condition 
\eqref{eq:nu-boundary-conditions} selects a unique representation 
without restricting the class of densities represented by 
\eqref{eq:representation-tildeFnlc}.

The representation \eqref{eq:representation-tildeFnlc} also helps 
explain the modeling flexibility of $\tildeFnlc$ (and hence of 
$\Fnlc$). A natural point of comparison is kernel density estimation 
with the Laplace kernel (see, e.g., \cite{koenker2012kernel}), which 
represents the density as a mixture of Laplace-shaped bumps centered 
at the observations. The use of a common bandwidth can be restrictive 
when the density has features at different spatial scales, suggesting 
the use of location-dependent bandwidths. More generally, we may also 
allow the centers of bumps to be freely chosen, leading to mixtures of 
the form
\begin{equation}\label{gen_mix}
    \hat{f}(x) \ \propto \
    \int \exp \! \Big( \! -\frac{|x - s|}{h}\Big) \, d\mu(s, h),
\end{equation}
where $\mu$ is a (nonnegative) mixing measure over the centers $s$ and 
the bandwidths $h > 0$. Without additional regularization, however, the 
likelihood of such a model can be made arbitrarily large by centering 
components with vanishing bandwidths at the observations, and the 
choice of an appropriate regularization for $\mu$ is not immediate 
(see, e.g., \cite{ciuperca2003penalized, hathaway1985constrained, 
tanaka2009strong}).

Our representation introduces local flexibility in a different way: it 
mixes the absolute-value kernels $|\cdot - s|$ \textit{inside the 
exponent}. Moving the integral in \eqref{gen_mix} inside the 
exponent~gives
\begin{equation*}
    \exp \! \Big( \! -\int \frac{|x - s|}{h} \, d\mu(s, h) \Big)
    = \exp \! \Big( \! -\int |x - s| \, d\nu(s) \Big),
\end{equation*}
with $\nu(A) := \int_{A \times (0, \infty)} h^{-1} \, d\mu(s, h)$, so 
that the bandwidths are absorbed into a single measure $\nu$ on the 
centers. For nonnegative $\nu$, the resulting densities are log-concave 
and hence unimodal. However, because $\nu$ appears inside the 
exponent rather than outside it as in a conventional mixture model, we 
can allow it to be a signed measure. A positive point mass at $s$ 
induces a downward change in the slope of $\log f$ at $s$, potentially 
creating a local peak, whereas a negative mass induces an upward 
change, potentially creating a local valley. Positive and negative 
masses at different locations thus produce multimodal densities with 
features at varying spatial scales, as sought in adaptive-bandwidth 
kernel density estimation, but without explicit bandwidth parameters. 
The regularization functional $\compl(f)$ can also be interpreted, by
Proposition~\ref{prop:representation-gnlc}, as twice the total
negative mass of $\nu$ on the interior of the~support.

\section{Examples}\label{examples}
In this section, we show that $\Fnlc$ contains many multimodal 
densities. We focus on mixture densities as they are standard examples 
of multimodal densities. We begin with Gaussian mixtures, then consider 
more general mixtures of log-concave densities, and finally, mixtures 
whose components need not be log-concave. Throughout this section, we 
use $G$ to denote a mixing distribution.

For Gaussian mixtures, let $\varphi$ denote the standard normal 
density and, for $\mu \in \R$ and $\sigma > 0$, write
$\varphi_{\sigma}(x - \mu) := \sigma^{-1} \varphi((x - \mu)/\sigma)$
for the normal density with mean $\mu$ and variance $\sigma^2$. The
following example identifies several classes of Gaussian mixtures
that belong to $\Fnlc$.  

\begin{example}[Gaussian Mixtures]\label{ex:gaussian-mixtures}
    \begin{enumerate}
        \item[(i)] \textbf{Location mixtures with common scale}: Let 
        $\sigma > 0$ be fixed, and suppose that $G$ is supported on 
        $[a, A]$ for some $-\infty < a \le A < \infty$. Then, the 
        density
        \begin{equation}\label{eq:gaussian-location-mixture}
            f_G(x) = \int \varphi_{\sigma}(x - \mu) \, dG(\mu),
            \quad x \in \R,
        \end{equation}
        belongs to $\Fnlc$, with $ \compl(f_G) \le (A - a)/\sigma^2$. 
        
        \item[(ii)] \textbf{Finite location-scale mixtures}: For every integer 
        $m \ge 1$ and every choice of $\mu_j \in \R$, $\sigma_j > 0$, 
        and $p_j > 0$, $j = 1, \dots, m$, satisfying 
        $\sum_{j = 1}^m p_j = 1$, the density
        \begin{equation*}
            f_G(x) = \sum_{j = 1}^m p_j \varphi_{\sigma_j}(x - \mu_j),
            \quad x \in \R,
        \end{equation*}
        belongs to $\Fnlc$.

        \item[(iii)] \textbf{Location-scale mixtures with a uniform mixing 
        distribution}: Suppose that $G$ is the uniform distribution on 
        $[a, A] \times [\sigma_-, \sigma_+]$, where 
        $-\infty < a < A < \infty$ and 
        $0 < \sigma_- < \sigma_+ < \infty$. Then, the density 
        \begin{equation*}
            f_G(x) = \int \varphi_{\sigma}(x - \mu) \, dG(\mu, \sigma),
            \quad x \in \R,
        \end{equation*}
        belongs to $\Fnlc$.
    \end{enumerate}
\end{example}
In (iii), we assumed that $G$ is uniformly distributed on a compact set. 
If the uniformity is removed, then the result is no longer true. In other 
words, compactness of the support of the mixing distribution alone does 
not guarantee membership in $\Fnlc$ for Gaussian scale mixtures (and 
hence for Gaussian location-scale mixtures). A counterexample is given 
below. 

\begin{example}[A Gaussian Scale Mixture Outside $\Fnlc$]
\label{ex:gaussian-mixture-counterexample}
    For every $0 < \sigma_- < \sigma_+ < \infty$, there exists a 
    discrete probability distribution $G$ supported on 
    $[\sigma_-, \sigma_+]$ with infinitely many atoms such that the 
    scale mixture density 
    \begin{equation*}
        f_G(x) = \int \varphi_{\sigma}(x) \, dG(\sigma),
        \quad x \in \R,
    \end{equation*}
    satisfies $\compl(f_G) = \infty$. Consequently, $f_G \notin \Fnlc$.
\end{example}
We next consider mixtures of log-concave densities beyond the Gaussian 
family. We first give sufficient conditions under which location 
mixtures of a log-concave density belong to $\Fnlc$, extending the 
result in Example~\ref{ex:gaussian-mixtures}~(i). For a strictly 
positive log-concave density $f$ on $\R$, let $\phi$ denote the right 
derivative of $\log f$. By the concavity of $\log f$, the function 
$\phi$ is nonincreasing and agrees with $(\log f)'$ almost everywhere 
on $\R$.

\begin{proposition}[Location Mixtures of Log-Concave Densities] 
\label{prop:log-concave-location-mixtures}
    Let $f$ be a strictly positive log-concave density on $\R$, let 
    $\sigma > 0$, and suppose that $G$ is supported on $[a, A]$, where 
    $-\infty < a \le A < \infty$. Consider the location mixture density
    \begin{equation*}
        f_G(x) = \int \frac{1}{\sigma} f\Big(\frac{x - \mu}{\sigma}\Big) 
        \, dG(\mu), 
        \quad x \in \R.
    \end{equation*}
    Either of the following conditions ensures that $f_G$ belongs to 
    $\Fnlc$.
    
    \begin{enumerate}
        \item[(i)] If $\log f$ is differentiable on $\R$ and its 
        derivative $\phi = (\log f)'$ is $L$-Lipschitz, then 
        $\compl(f_G) \le L(A - a)/\sigma^2$. 
        \item[(ii)] If the right derivative $\phi$ of $\log f$ satisfies 
        $R := \lim_{x \to -\infty} \phi(x) 
        - \lim_{x \to \infty} \phi(x) < \infty$, then 
        $\compl(f_G) \le R^2 (A - a)/(4 \sigma^2)$. 
    \end{enumerate}
\end{proposition}
For the standard normal density, condition~(i) holds with $L = 1$, 
recovering Example~\ref{ex:gaussian-mixtures}~(i). Another example 
satisfying condition (i) is the skew-normal density 
$f_{\alpha}(x) = 2 \varphi(x) \Phi(\alpha x)$, where $\alpha \in \R$ and 
$\Phi$ denotes the standard normal cumulative distribution function. 
Since $-(1 + \alpha^2) \le (\log f_{\alpha})''(x) \le -1$ for all 
$x \in \R$, condition~(i) holds with $L = 1 + \alpha^2$. For the 
standard Laplace density, condition~(ii) holds with $R = 2$. 

Additional restrictions on the base log-concave density $f$, such 
as those imposed in Proposition~\ref{prop:log-concave-location-mixtures}, 
are needed in general to ensure that its location mixtures belong to 
$\Fnlc$. Indeed, in Appendix~\ref{pf:log-concave-mixture-counterexample}, 
we construct a strictly positive, infinitely differentiable log-concave 
density $f$ on $\R$ for which the two-component location mixture
\begin{equation}\label{eq:log-concave-mixture-counterexample}
    f_G(x) = \frac{1}{2} f(x) + \frac{1}{2} f(x - 1),
    \quad x \in \R,
\end{equation}
satisfies $\compl(f_G) = \infty$. This example demonstrates that even a 
finite location mixture of smooth log-concave densities need not belong 
to $\Fnlc$.

For Laplace densities, the conclusion of 
Proposition~\ref{prop:log-concave-location-mixtures}~(ii) extends to 
location-scale mixtures. In contrast to Gaussian location-scale 
mixtures, Laplace location-scale mixtures belong to $\Fnlc$ whenever 
their locations are bounded and their scales are bounded away from zero.

\begin{example}[Laplace Location-Scale Mixtures] 
\label{ex:laplace-location-scale-mixtures}
    Suppose that $G$ is supported on $[a, A] \times [\sigma_-, \infty)$, 
    where $-\infty < a \le A < \infty$ and $\sigma_- > 0$. Consider the 
    Laplace location-scale mixture density 
    \begin{equation*}
        f_G(x) = \int \frac{1}{2\sigma} 
        \exp \! \Big( \! -\frac{|x - \mu|}{\sigma} \Big) 
        \, dG(\mu, \sigma),
        \quad x \in \R.
    \end{equation*}
    Let $\sigma_+ = \esssup_G \sigma$, allowing $\sigma_+ = \infty$. 
    Then, $f_G \in \Fnlc$ and
    \begin{equation*}
        \compl(f_G) \le \frac{A - a}{\sigma_-^2} 
        + 2\Big(\frac{1}{\sigma_-} - \frac{1}{\sigma_+}\Big),
    \end{equation*}
    with the convention $1/\infty = 0$.
\end{example}

Individual components of a mixture need not be log-concave for the resulting 
density to belong to $\Fnlc$. We illustrate this with the following two 
classes of mixture densities. 

\begin{example}[Student's $t$ Location-Scale Mixtures]
\label{ex:t-mixtures}
    For $v > 0$, let $t_v$ denote the Student's $t$ density with 
    $v$ degrees of freedom. Then, $t_v \in \Fnlc$ and 
    $\compl(t_v) = (v + 1)/\sqrt{v}$. More generally, suppose that $G$ 
    is supported on $[a, A] \times [\sigma_-, \infty)$, where 
    $-\infty < a \le A < \infty$ and $\sigma_- > 0$. Then, the 
    location-scale mixture density 
    \begin{equation*}
        f_G(x) = \int \frac{1}{\sigma} 
        t_v\Big(\frac{x - \mu}{\sigma}\Big) 
        \, dG(\mu, \sigma),
        \quad x \in \R,
    \end{equation*}
    belongs to $\Fnlc$, with 
    \begin{equation*}
        \compl(f_G) \le (v + 1)\Big(\frac{A - a}{v \sigma_-^2}
        + \frac{\pi}{\sqrt{v} \sigma_-}\Big).
    \end{equation*}
\end{example}

The inclusion of the Student's $t$ density in $\Fnlc$ for every $v > 0$ 
illustrates that densities in $\Fnlc$ need not have exponentially 
decaying tails or even finite first moments. Moreover, although the 
Student's $t$ density is not log-concave for any $v > 0$, its 
location-scale mixtures belong to $\Fnlc$ under the stated restrictions 
on the mixing distribution. As in 
Example~\ref{ex:laplace-location-scale-mixtures}, no upper bound on the 
scale parameters is required.

Our final example concerns finite mixtures of shifted log-normal 
densities. We use a density in this class in our simulation study in 
Section~\ref{numerics}. 

\begin{example}[Finite Shifted Log-Normal Mixtures]
    \label{ex:shifted-log-normal-mixtures}
        For $\mu \in \R$ and $\sigma > 0$, define the log-normal density 
        \begin{equation*}
            \ell_{\mu, \sigma}(x) = \frac{1}{\sigma x}
            \varphi\Big(\frac{\log x - \mu}{\sigma}\Big) 
            \cdot \ind(x > 0),
            \quad x \in \R.
        \end{equation*}
        Recall that $\varphi$ denotes the standard normal density. Then, 
        $\ell_{\mu, \sigma} \in \Fnlc$, with 
        $\compl(\ell_{\mu, \sigma}) = \exp(\sigma^2 - \mu - 1)/\sigma^2$.
        Moreover, for every integer $m \ge 1$ and every choice of 
        $\mu_j, \gamma_j \in \R$, $\sigma_j > 0$, and $p_j > 0$, 
        $j = 1, \dots, m$, satisfying $\sum_{j = 1}^m p_j = 1$, the density
        \begin{equation*}
            f_G(x) 
            = \sum_{j = 1}^m p_j \ell_{\mu_j, \sigma_j}(x - \gamma_j),
            \quad x \in \R,
        \end{equation*}
        belongs to $\Fnlc$.
    \end{example}

Taken together, the examples in this section demonstrate that $\Fnlc$ is 
a genuine enlargement of the class of log-concave densities, as it 
includes a broad range of mixture densities. At the same time, the 
counterexamples show that there exist mixture densities (even with 
smooth log-concave components) that are still outside the class $\Fnlc$.

\section{Estimator: Existence, Uniqueness, and Computation}
\label{estimator}
Given real-valued observations $X_1, \dots, X_n$, our estimator is given 
by: 
\begin{equation}\label{nlcmle}
    \nlcmle = \argmax_{f \in \Fnlc} \bigg\{\frac{1}{n} 
    \sum_{i = 1}^n \log f(X_i): \compl(f) \le V \bigg\},
\end{equation}
where $V \ge 0$ is a fixed tuning parameter. When $V = 0$, the function 
class over which the estimator is optimized reduces to the class of 
log-concave densities that are continuous on their supports, and 
$\nlcmle$ coincides with the log-concave density estimator $\lcmle$. 

We assume, without loss of generality, that all the observations $X_i$
are distinct. We will also assume for simplicity that 
$X_1 < \dots < X_n$. The following result asserts existence and
uniqueness of $\nlcmle$. 

\begin{proposition}\label{prop:existence-uniqueness}
    For every $V \ge 0$ and $n \ge 2$, the estimator $\nlcmle$ exists 
    and is unique.
\end{proposition}

Next, we present alternative formulations of \eqref{nlcmle} which will 
lead to a finite-dimensional convex optimization formulation for 
computing $\nlcmle$. 

Recall the subclass $\tildeFnlc$ of $\Fnlc$ introduced in 
Section~\ref{class}. By Proposition~\ref{prop:reduction-to-tildeFnlc}, 
for every $f \in \Fnlc$ satisfying $f(X_1) > 0$ and $f(X_n) > 0$, there 
exists a density $\widetilde{f} \in \tildeFnlc$ such that 
\begin{equation*}
    \supp(\widetilde{f}) = [X_1, X_n],
    \quad
    \compl(\widetilde{f}) \le \compl(f),
    \quad \text{and} \quad
    \widetilde{f}(X_i) \ge f(X_i),
    \quad i = 1, \dots, n.
\end{equation*}
Moreover, if $f \notin \tildeFnlc$ or $\supp(f) \neq [X_1, X_n]$, the 
inequalities $\widetilde{f}(X_i) \ge f(X_i)$ can be made strict for all 
$i = 1, \dots, n$. Consequently, $\nlcmle$ belongs to $\tildeFnlc$ and 
has support $[X_1, X_n]$, and it can equivalently be characterized as 
the MLE over the class of densities $f \in \tildeFnlc$ with 
$\supp(f) = [X_1, X_n]$ and $\compl(f) \le V$. 

Proposition~\ref{prop:representation-gnlc} implies that such functions 
admit representations of the form  
\eqref{eq:representation-tildeFnlc} for some finite signed Borel measure 
$\nu$ on $[X_1, X_n]$ satisfying the boundary condition
\eqref{eq:nu-boundary-conditions} (with $a = X_1$ and $b = X_n$). Since 
such functions are uniquely determined by $\nu$, we denote them by 
$f_{\nu}$. Instead of solving the maximum likelihood estimation problem 
\eqref{nlcmle}, we can equivalently search for the signed measure $\nu$ 
on $[X_1, X_n]$ solving
\begin{equation}\label{nlcmle-nu}
    \hat{\nu} = \argmax_{\nu \in \calM_{\bdry}} \bigg\{ 
    \frac{1}{n} \sum_{i = 1}^n \log f_{\nu}(X_i): 
    \nu^-((X_1, X_n)) \le \frac{V}{2} \bigg\},
\end{equation}
where $\calM_{\bdry}$ denotes the set of all finite signed Borel 
measures on $[X_1, X_n]$ satisfying \eqref{eq:nu-boundary-conditions}.

For $c > 0$ and a finite signed Borel measure $\nu \in \calM_{\bdry}$, 
define
\begin{equation}\label{eq:definition-of-f-nu-c}
    f_{\nu, c}(x) = c \exp \! \Big(\! -\int |x - s| \, d\nu(s)\Big) 
    \cdot \ind(X_1 \le x \le X_n), 
    \quad x \in \R.
\end{equation}
In contrast to \eqref{eq:representation-tildeFnlc}, the function 
$f_{\nu, c}$ need not integrate to one and hence may not be a density. 
The function $f_{\nu}$ in \eqref{eq:representation-tildeFnlc} is 
obtained as a special case of $f_{\nu, c}$ by choosing 
\begin{equation}\label{eq:normalizing-constant}
    c = \bigg(\int_{X_1}^{X_n} 
    \exp \! \Big(\! - \int |x - s| \, d\nu(s)\Big) \, dx \bigg)^{-1},
\end{equation}
which normalizes $f_{\nu, c}$ into a density. Whenever we write 
$f_{\nu}$ or $f_{\nu, c}$, it is implicitly assumed that 
$\nu \in \calM_{\bdry}$.

Using a standard argument due to \citet{silverman1982estimation}, 
\eqref{nlcmle-nu} can be reformulated as
\begin{equation}\label{eq:silverman-reformulation}
    (\hat{\nu}, \hat{c}) 
    = \argmin_{\nu \in \calM_{\bdry}, c > 0} 
    \bigg\{\! -\frac{1}{n} \sum_{i = 1}^n \log f_{\nu, c}(X_i) 
    + \int f_{\nu, c}(x) \, dx: 
    \nu^-((X_1, X_n)) \le \frac{V}{2} \bigg\}.
\end{equation}
The problem \eqref{eq:silverman-reformulation} is equivalent to 
\eqref{nlcmle-nu} in the following sense. If $\nu$ solves 
\eqref{nlcmle-nu}, then the pair $(\nu, c)$, where $c$ is given by 
\eqref{eq:normalizing-constant}, solves 
\eqref{eq:silverman-reformulation}. Conversely, if $(\nu, c)$ solves 
\eqref{eq:silverman-reformulation}, then $\nu$ solves \eqref{nlcmle-nu} 
and necessarily $c$ is given by \eqref{eq:normalizing-constant}. The 
main advantage of this formulation is that it removes the density 
constraint in \eqref{nlcmle-nu}, inherent in the notation $f_{\nu}$, 
which is typically difficult to handle in optimization problems.

Now, let $\calP$ denote the set of all pairs $(\nu_1, \nu_2)$ of finite 
(nonnegative) Borel measures on $[X_1, X_n]$ satisfying
\begin{equation}\label{eq:nu1-boundary-condition}
    \nu_1(\{X_1\}) \nu_1(\{X_n\}) = 0 
\end{equation}
and
\begin{equation}\label{eq:nu2-boundary-condition}
    \nu_2(\{X_1\}) = \nu_2(\{X_n\}) = 0.
\end{equation}
Note that if $\nu \in \calM_{\bdry}$, then $(\nu^+, \nu^-) \in \calP$. 
For $c > 0$ and $(\nu_1, \nu_2) \in \calP$, define
\begin{equation}\label{eq:definition-of-T}
    T(\nu_1, \nu_2, c) 
    = -\frac{1}{n} \sum_{i=1}^n \log f_{\nu_1 - \nu_2, c}(X_i) 
    + \int f_{\nu_1 - \nu_2, c}(x) \, dx. 
\end{equation}
The problem \eqref{eq:silverman-reformulation} can then be viewed as 
minimizing $T(\nu^+, \nu^-, c)$ over $\nu \in \calM_{\bdry}$ and $c > 0$ 
subject to the constraint that $\nu^-((X_1, X_n)) \le V/2$. One 
difficulty with this formulation is that the first and second arguments 
of $T$ are constrained to be the positive and negative parts of a single 
signed measure. The following lemma shows that this constraint can be 
removed. 

\begin{lemma}\label{lem:measure-separation}
    Suppose 
    \begin{equation}\label{eq:measure-separated-problem}
        (\nu_1, \nu_2, c) \in \argmin_{(\nu_1, \nu_2) \in \calP, c > 0} 
        \big\{T(\nu_1, \nu_2, c): \nu_2((X_1, X_n)) \le V/2 \big\}.
    \end{equation}
    Then, $(\nu_1 - \nu_2, c)$ solves \eqref{eq:silverman-reformulation}. 
    Conversely, if $(\nu, c)$ solves \eqref{eq:silverman-reformulation}, 
    then $(\nu^+, \nu^-, c)$ solves \eqref{eq:measure-separated-problem}.
\end{lemma}

By Lemma~\ref{lem:measure-separation}, the first and second arguments of 
$T$ can be treated as independent optimization variables. Although these 
variables are still infinite-dimensional, the following lemmas show that 
they can be reduced to finite-dimensional objects.
Lemma~\ref{lem:reduction-to-discrete-measure-positive-part} shows that 
the first argument $\nu_1$ can be restricted to discrete measures 
supported on $X_1, \dots, X_n$. Similarly, 
Lemma~\ref{lem:reduction-to-discrete-measure-negative-part} shows that 
the second argument $\nu_2$ can also be restricted to discrete measures. 
Unlike $\nu_1$, however, the support of $\nu_2$ cannot in general be 
specified explicitly.

\begin{lemma}\label{lem:reduction-to-discrete-measure-positive-part}
    Suppose $\nu_1$ satisfies \eqref{eq:nu1-boundary-condition} and 
    $c > 0$. Then, there exist a finite Borel measure 
    $\widetilde{\nu}_1$, supported on $\{X_1, \dots, X_n\}$ and 
    satisfying \eqref{eq:nu1-boundary-condition}, and a constant 
    $\widetilde{c} > 0$ such that 
    \begin{equation*}
        T(\widetilde{\nu}_1, \nu_2, \widetilde{c}) 
        \le T(\nu_1, \nu_2, c)
    \end{equation*}
    for all finite Borel measures $\nu_2$ on $[X_1, X_n]$ satisfying 
    \eqref{eq:nu2-boundary-condition}.
\end{lemma}

\begin{lemma}\label{lem:reduction-to-discrete-measure-negative-part}
    Suppose $\nu_1$, $\nu_2$ satisfy \eqref{eq:nu1-boundary-condition}
    and \eqref{eq:nu2-boundary-condition}, respectively, and $c > 0$. 
    Then, there exists a finite Borel measure $\widetilde{\nu}_2$ 
    supported on a finite set $\{Z_1, \dots, Z_m\}$ with $m \le n - 1$ 
    and $X_1 < Z_1 < \dots < Z_m < X_n$, such that
    \begingroup
    \allowdisplaybreaks
    \begin{align*}
        &(i) \ Z_j \notin \{X_1, \dots, X_n\}, 
        \quad
        (ii) \text{ each } (X_i, X_{i + 1}) 
        \text{ contains at most one } Z_j, \\
        &(iii) \ \widetilde{\nu}_2((X_1, X_n)) = \nu_2((X_1, X_n)), 
        \quad
        (iv) \ T(\nu_1, \widetilde{\nu}_2, c) \le T(\nu_1, \nu_2, c).
    \end{align*}
    \endgroup
\end{lemma}

By Lemmas~\ref{lem:reduction-to-discrete-measure-positive-part} and 
\ref{lem:reduction-to-discrete-measure-negative-part}, we can restrict
attention to discrete measures of the form
\begin{equation*}
    \nu_1 = \sum_{j = 1}^n v_j \delta_{X_j}
    \quad \text{and} \quad 
    \nu_2 = \sum_{j = 1}^{n - 1} w_j \delta_{z_j},
\end{equation*}
where $v_j \ge 0$, $w_j \ge 0$, $v_1 v_n = 0$, and 
$z_j \in (X_j, X_{j + 1})$. For such measures, the function
$\log f_{\nu_1 - \nu_2, c}$ appearing in \eqref{eq:definition-of-T} can 
be expressed, for $x \in [X_1, X_n]$, as
\begin{equation*}
    \log f_{\nu_1 - \nu_2, c}(x)
    = \log c - \sum_{j = 1}^n v_j |x - X_j| 
    + \sum_{j = 1}^{n - 1} w_j |x - z_j| 
    = \alpha + \beta x 
    - \sum_{j = 2}^{n - 1} v_j |x - X_j| 
    + \sum_{j = 1}^{n - 1} |w_j x - y_j|,
\end{equation*}
where 
\begin{equation*}
    \alpha := \log c + v_1 X_1 - v_n X_n, \quad
    \beta := v_n - v_1, \quad
    \text{and} \quad
    y_j := w_j z_j, \quad j = 1, \dots, n - 1.
\end{equation*} 
We therefore introduce the parameter vector
\begin{equation*}
    \thetabf = (\alpha, \beta, \vbf, \wbf, \ybf) \in \R^{3n - 2},
\end{equation*}
where $\vbf = (v_2, \dots, v_{n - 1})$, 
$\wbf = (w_1, \dots, w_{n - 1})$, and 
$\ybf = (y_1, \dots, y_{n - 1})$. For each $\thetabf$, define
\begin{equation*}
    \phi_{\thetabf}(x) = \alpha + \beta x 
    - \sum_{j = 2}^{n - 1} v_j|x - X_j| 
    + \sum_{j = 1}^{n-1} |w_j x - y_j|,
    \quad x \in [X_1, X_n].
\end{equation*}
Then, the objective function $T(\nu_1, \nu_2, c)$ in
\eqref{eq:measure-separated-problem} can be written as
\begin{equation}\label{eq:exact-objective-0}
    -\frac{1}{n} \sum_{i = 1}^n \phi_{\thetabf}(X_i) 
    + \int_{X_1}^{X_n} \exp(\phi_{\thetabf}(x)) \, dx. 
\end{equation}

We next characterize the constraints on the parameter vector $\thetabf$. 
First, we observe that the restriction $z_j \in (X_j, X_{j + 1})$ can be 
relaxed to $z_j \in [X_j, X_{j + 1}]$ without changing the optimal 
value. Indeed, allowing $z_j \in \{X_j, X_{j + 1}\}$ permits $\nu_2$ to 
have atoms at the observations. Such atoms at the interior observations 
$X_2, \dots, X_{n - 1}$ are already admissible in 
\eqref{eq:measure-separated-problem}. Moreover, atoms at $X_1$ and $X_n$ 
contribute only affine terms to $\phi_{\thetabf}$ on $[X_1, X_n]$. Thus, 
their contributions can be absorbed into $\alpha$ and $\beta$, and the 
corresponding atoms can be removed without changing $\phi_{\thetabf}$ or 
increasing the total mass of $\nu_2$.

With this relaxation, we can express the constraints in terms of 
$\thetabf$ as follows. By construction, $v_j \ge 0$ and $w_j \ge 0$. 
Since $z_j \in [X_j, X_{j + 1}]$ and $y_j = w_j z_j$, we have 
\begin{equation*}
    X_j w_j \le y_j \le X_{j + 1} w_j, 
    \quad j = 1, \dots, n - 1.
\end{equation*}
Moreover, since atoms of $\nu_2$ at $X_1$ and $X_n$ can be removed 
without changing the objective function, we can replace the constraint 
$\nu_2((X_1, X_n)) \le V/2$ in \eqref{eq:measure-separated-problem} by 
$\nu_2([X_1, X_n]) \le V/2$, without changing the optimal value. The 
latter constraint becomes $\sum_{j = 1}^{n - 1} w_j \le V/2$. On the 
other hand, the condition $v_1 v_n = 0$ imposes no additional 
restriction on $(\alpha, \beta)$. Indeed, for any 
$\alpha, \beta \in \R$, we can take 
\begin{equation*}
    v_1 = \max(-\beta, 0), \quad 
    v_n = \max(\beta, 0),
    \quad \text{and} \quad
    c = \exp(\alpha - v_1 X_1 + v_n X_n),
\end{equation*}
which satisfy $v_1, v_n \ge 0$, $v_1 v_n = 0$, and the defining 
relations for $\alpha$ and $\beta$. We are therefore led to the 
parameter space
\begin{equation*}
    \calA_V := \bigg\{(\alpha, \beta, \vbf, \wbf, \ybf) \in \R^{3n-2}: 
    v_j \ge 0, \ w_j \ge 0, \ X_j w_j \le y_j \le X_{j + 1} w_j, \
    \sum_{j = 1}^{n - 1} w_j \le V/2\bigg\}.
\end{equation*}

Using the constraints $X_j w_j \le y_j \le X_{j + 1} w_j$, we can 
simplify each $\phi_{\thetabf}(X_i)$ in \eqref{eq:exact-objective-0}.
For each $i = 1, \dots, n$, 
\begin{equation*}
    X_i w_j \le X_j w_j \le y_j,
    \quad j \ge i 
    \quad \text{and} \quad
    X_i w_j \ge X_{j + 1} w_j \ge y_j,
    \quad j < i,
\end{equation*}
and thus,
\begin{equation*}
    \phi_{\thetabf}(X_i) = \alpha + \beta X_i 
    - \sum_{j = 2}^{n - 1} v_j |X_i - X_j| 
    + \sum_{j = 1}^{i - 1} (w_j X_i - y_j) 
    + \sum_{j = i}^{n - 1} (y_j - w_j X_i), 
\end{equation*}
where an empty sum is interpreted as zero. Substituting this expression 
into \eqref{eq:exact-objective-0} and rearranging the sums, we obtain 
the following finite-dimensional optimization problem:
\begin{equation}\label{eq:exact-convex-problem}
    \hat{\thetabf} \in \argmin_{\thetabf \in \calA_V} \calL(\thetabf),
\end{equation}
where  
\begingroup
\allowdisplaybreaks
\begin{align*}
    \calL(\thetabf) &:= -\alpha 
    - \Big(\frac{1}{n} \sum_{i = 1}^n X_i\Big) \beta
    + \frac{1}{n} \sum_{j = 2}^{n - 1} 
    \Big(\sum_{i = 1}^n |X_i - X_j|\Big) v_j \\ 
    &\qquad - \frac{1}{n}\sum_{j = 1}^{n-1}
    \Big[\Big(\sum_{i = j + 1}^n X_i - \sum_{i = 1}^j X_i\Big) w_j
    + (2j - n)y_j \Big]
    + \int_{X_1}^{X_n} \exp(\phi_{\thetabf}(x)) \, dx.
\end{align*}
\endgroup
This optimization problem is convex. First, $\calA_V$ is convex, since 
it is defined by linear inequalities. Moreover, all terms in 
$\calL(\thetabf)$, except for the integral, are affine in $\thetabf$. To 
see the convexity of the integral term, observe that, for each fixed
$x \in [X_1, X_n]$, the function $\thetabf \mapsto \phi_{\thetabf}(x)$ 
is convex. Since the exponential function is convex and increasing, the 
function $\thetabf \mapsto \exp(\phi_{\thetabf}(x))$ is also convex. 
Integration preserves convexity, so $\calL$ is convex. 

In our implementation, we approximate the integral term in the objective 
function $\calL$ using the trapezoidal rule. Specifically, for an 
integer $Q \ge 1$, we partition each interval $[X_i, X_{i + 1}]$ into 
$Q$ subintervals of equal length. Let $t_0 < \cdots < t_M$ denote the 
resulting grid points in increasing order, where $M = (n - 1)Q$. We then 
approximate the integral by 
\begin{equation*}
    \calI_Q(\thetabf):=
    \sum_{m = 0}^{M - 1}\frac{t_{m + 1} - t_m}{2}
    \big(\exp(\phi_{\thetabf}(t_m)) 
    + \exp(\phi_{\thetabf}(t_{m + 1}))\big).
\end{equation*}
Let $\calL_Q(\thetabf)$ denote the approximation to $\calL(\thetabf)$ 
obtained by replacing the integral term with $\calI_Q(\thetabf)$. We 
then solve the approximate optimization problem
\begin{equation}\label{eq:free-knot-trapezoidal-problem}
    \hat{\thetabf}_Q \in
    \argmin_{\thetabf \in \calA_V} \calL_Q(\thetabf).
\end{equation}
This problem remains convex, since $\calI_Q(\thetabf)$ is a positive 
weighted sum of the convex functions 
$\thetabf \mapsto \exp(\phi_{\thetabf}(t_m))$. 

After computing $\hat{\thetabf}_Q$, we normalize the fitted function 
using its exact integral, since the approximation by the trapezoidal 
rule does not necessarily yield a density that integrates to one. 
Specifically, for any $\thetabf \in \calA_V$, let $W_1 < \cdots < W_K$ 
denote the distinct points in
\begin{equation*}
    \{X_1, \dots, X_n\} \cup \{y_j/w_j: 1 \le j \le n - 1, \ w_j > 0\}.
\end{equation*}
Since $\phi_{\thetabf}$ is affine on each interval $[W_k, W_{k + 1}]$,
we have
\begin{equation*}
    \calI(\thetabf) := 
    \int_{X_1}^{X_n} \exp(\phi_{\thetabf}(x)) \, dx
    = \sum_{k = 1}^{K - 1}(W_{k + 1} - W_k) \cdot 
    J(\phi_{\thetabf}(W_k), \phi_{\thetabf}(W_{k + 1})),
\end{equation*}
where
\begin{equation*}
    J(r, s) := \int_0^1 \exp((1 - t)r + ts) \, dt = 
    \begin{cases} 
        (e^s - e^r)/(s - r), & \text{if } r \neq s, \\
        e^r, & \text{if } r = s.
    \end{cases}
\end{equation*}
Using this exact integral, we compute the resulting density estimator by
\begin{equation*}
    \hat{f}_{V, Q}(x)
    = \frac{1}{\calI(\hat{\thetabf}_Q)} 
    \exp(\phi_{\hat{\thetabf}_Q}(x)),
    \quad x \in [X_1, X_n],
\end{equation*}
and set $\hat{f}_{V, Q}(x) = 0$ outside $[X_1, X_n]$.

\section{Rates of Convergence}\label{rates}
In this section, we study the statistical accuracy of the nearly 
log-concave density estimator $\nlcmle$ by establishing upper bounds on 
its risk and a minimax lower bound for estimation over the class of 
nearly log-concave densities. Throughout this section, we consider the 
well-specified setting in which the true density $f^*$ belongs to 
$\Fnlc$ and satisfies $\compl(f^*) \le V$. Following work on log-concave 
density estimation (e.g., \citet{kim2018adaptation}), we establish risk 
bounds for $\nlcmle$ in terms of the following loss function:  
\begin{equation*}
    d_X^2(f, f^*) = \int \log \frac{f}{f^*} \, d\Prob_n
    = \frac{1}{n} \sum_{i = 1}^n \log \frac{f(X_i)}{f^*(X_i)},
\end{equation*}
where $\Prob_n$ denotes the empirical measure of $X_1, \dots, X_n$. We 
refer to $d_X^2(f, f^*)$, which measures the difference in average 
log-likelihood between $f$ and $f^*$, as the 
\textit{empirical divergence}. Since $\nlcmle$ maximizes the likelihood 
over all densities $f \in \Fnlc$ with $\compl(f) \le V$, 
\begin{equation*}
    d_X^2(\nlcmle, f^*) 
    = \sup_{f \in \Fnlc, \compl(f) \le V} 
    \int \log \frac{f}{f^*} \, d\Prob_n.
\end{equation*}
In particular, under the well-specified setting, we have 
$d_X^2(\nlcmle, f^*) \ge 0$, since $f^*$ itself belongs to the class 
over which the supremum is taken. Moreover, the empirical divergence of 
$\nlcmle$ satisfies
\begin{equation}\label{eq:relationship-between-divergences}
    2h^2(\nlcmle, f^*) \le \kl(\nlcmle \| f^*) \le d_X^2(\nlcmle, f^*),
\end{equation}
where 
\begin{equation*}
    h^2(f, f^*) = \frac{1}{2} \int (\sqrt{f} - \sqrt{f^*})^2 \, dx
    \quad \text{and} \quad
    \kl(f \| f^*) = \int \log\!\Big(\frac{f}{f^*}\Big) f \, dx
\end{equation*}
denote the squared Hellinger distance and Kullback–Leibler (KL) 
divergence, respectively. The first inequality follows from the standard
inequality $2h^2(f, g) \le \kl(f \| g)$, which holds for any two 
densities $f$ and $g$, while the second (proved in 
Appendix~\ref{pf:relationship-between-divergences}) is analogous to the 
corresponding inequality for the log-concave density estimator (see, 
e.g., \citet[p. 2281]{kim2018adaptation}). Consequently, an upper bound 
on the $d_X^2$-risk of $\nlcmle$ immediately yields upper bounds of the 
same order on both its KL risk and its squared Hellinger risk.

The constraint $\compl(f^*) \le V$ can be interpreted as a (one-sided)
second-order smoothness constraint on the log-density $\log f^*$ (see
\eqref{eq:complexity-smooth}). Since second-order smoothness is
typically associated with the rate $n^{-4/5}$ in univariate density
estimation, it is natural to expect the same rate for $\nlcmle$. Our 
results establish this rate, up to logarithmic factors, under suitable 
assumptions on the true density $f^*$. Additional restrictions are 
necessary because, when $V > 0$, the class 
$\{f^* \in \Fnlc : \compl(f^*) \le V\}$ includes heavy-tailed densities, 
and the $n^{-4/5}$ rate cannot be guaranteed uniformly over this class, 
as we discuss below.

We first establish a minimax lower bound under squared Hellinger loss. 
By \eqref{eq:relationship-between-divergences}, this also yields a 
minimax lower bound under $\kl$ loss. For this result, we restrict 
attention to nearly log-concave densities with a fixed compact support. 
Specifically, for $V \ge 0$ and $-\infty < a < b < \infty$, we consider 
\begin{equation*}
    \Fnlc(V; a, b) := 
    \big\{f \in \Fnlc: \compl(f) \le V 
    \text{ and } \supp(f) = [a, b]\big\}.
\end{equation*}
The following theorem gives a minimax lower bound of order $n^{-4/5}$ 
for fixed $a, b$, and $V$. The dependence of the lower bound on the 
support length is particularly important. For any $V > 0$, allowing the 
support length to be arbitrarily large yields a minimax risk bounded 
away from zero uniformly in $n$, ruling out uniform consistency over the 
entire class $\{f \in \Fnlc: \compl(f) \le V\}$. This contrasts with 
log-concave density estimation, where the minimax squared Hellinger risk 
is of order $n^{-4/5}$ without any restriction on the support 
\citep{kim2016global, doss2016global}.

\begin{theorem}\label{thm:minimax-lower-bound}
    There exists a universal constant $c > 0$ such that, for all 
    $V \ge 0$, $-\infty < a < b < \infty$, and $n \ge 2$,
    \begin{equation*}
        \inf_{\hat{f}_n} \sup_{f^* \in \Fnlc(V; a, b)} 
        \E_{f^*} h^2(\hat{f}_n, f^*) 
        \ge c \Big(n^{-4/5} + 
        \min \! \big((V(b - a))^{2/5} n^{-4/5}, 1\big)\Big).
    \end{equation*}
\end{theorem}

The first term in the lower bound reflects the difficulty of estimation 
over the log-concave subclass $\Fnlc(0; a, b)$. It follows from an 
affine rescaling of the fixed-support construction in the proof of
\citet[Theorem 1]{kim2016global}. By the affine invariance of the 
Hellinger distance, the same bound holds uniformly over all compact 
intervals $[a, b]$. The second term captures the additional difficulty 
introduced by allowing departures from log-concavity and depends on the 
quantity $V(b - a)$, which combines the support length $b - a$ and the 
allowed degree of departure from log-concavity $V$.

We now turn to upper bounds on the $d_X^2$-risk of $\nlcmle$. 
Theorem~\ref{thm:minimax-lower-bound} shows that, for any fixed $V > 0$, 
no uniformly vanishing risk bound is possible without additional 
restrictions on the true density $f^*$. We therefore first consider the 
setting in which $f^*$ belongs to $\Fnlc(V; a, b)$ for some fixed 
compact interval $[a, b]$, as in Theorem~\ref{thm:minimax-lower-bound}. 
The following theorem establishes a uniform risk upper bound of order 
$n^{-4/5}$, up to logarithmic factors, for fixed $a, b$, and $V$.

\begin{theorem}\label{thm:risk-upper-bound}
    There exists a universal constant $C > 0$ such that, for all 
    $V \ge 0$, $-\infty < a < b < \infty$, $n \ge 2$,
    \begin{equation*}
        \sup_{f^* \in \Fnlc(V; a, b)} \E_{f^*} d_X^2(\nlcmle, f^*) 
        \le C n^{-4/5} \log^{3/5}(en) 
        \big(V(b - a) + \log(en)\big)^{2/5}
        \log^{4/5}\!\big(e + V (b - a)\big).
    \end{equation*}
\end{theorem}

By \eqref{eq:relationship-between-divergences}, the same upper bound 
holds for both the KL risk and the squared Hellinger risk. Together with 
Theorem~\ref{thm:minimax-lower-bound}, this establishes the minimax 
optimality of $\nlcmle$ under squared Hellinger and KL losses for fixed 
$a, b$, and $V$, up to logarithmic factors. The logarithmic factors may 
be artifacts of our proof; whether they can be reduced or removed for 
$V > 0$ remains open.

Our proof of Theorem~\ref{thm:risk-upper-bound} differs in spirit from
existing risk analyses of the log-concave density estimator (see, e.g., 
\citet{kim2016global}). Those analyses typically rely on general 
convergence theorems for MLEs, such as 
\citet[Theorem 7.4]{van2000applications}, which require bounds on the 
bracketing entropy of classes of densities in Hellinger neighborhoods of 
$f^*$. Rather than invoking such a general theorem, we directly analyze 
the empirical divergence $d_X^2(\nlcmle, f^*)$ using localized empirical 
process arguments with suitably truncated log-likelihood ratios. As we 
explain below, this approach allows us to work with bracketing entropy 
bounds for log-densities rather than for the densities themselves. In 
particular, it enables us to obtain a risk upper bound with polynomial 
dependence on $V$, up to logarithmic factors, while avoiding exponential 
factors that can arise when converting bracketing entropy bounds for 
log-densities into those for densities required by general convergence 
theorems. This approach of using empirical process methods on
log-densities rather than the original densities was also used in
\citet{kur2025adaptive} in the context of log-concave 
density~estimation.  

We briefly outline the proof of Theorem~\ref{thm:risk-upper-bound}. We 
first apply a standard scaling argument to reduce the support $[a, b]$ 
of $f^*$ to $[0, 1]$, replacing $V$ by $V(b - a)$. The main argument
begins by constructing a high-probability event $A$ on which 
$\|\nlcmle\|_\infty \le (en)^{168} \|f^*\|_{\infty}$ and all 
observations $X_i$ lie in
\begin{equation*}
    \calX = \{x \in [0,1]: f^*(x) \ge (en)^{-32} \|f^*\|_{\infty}\}. 
\end{equation*}
We then consider the uniformly bounded functions
\begin{equation*}
    g_f(x) 
    = \max\!\Big(\log\frac{f(x)}{f^*(x)}, -2\Big) \ind(x \in \calX),
    \quad x \in [0, 1],
\end{equation*}
where $f$ ranges over all densities in $\Fnlc$ satisfying 
$\compl(f) \le V$, $\supp(f) \subseteq [0, 1]$, and 
$\|f\|_{\infty} \le (en)^{168} \|f^*\|_{\infty}$. On the event $A$, 
we have
\begin{equation*}
    d_X^2(\nlcmle, f^*) \le \Prob_n g_{\nlcmle} 
    = (\Prob_n - \Prob) g_{\nlcmle} + \Prob g_{\nlcmle}
\end{equation*}
where $\Prob$ denotes the probability measure with density $f^*$. 
Together with the inequalities
\begin{equation*}
    \Prob g_f \le -2h^2(f, f^*) + 2\Prob(\calX^c)
    \quad \text{and} \quad
    \Prob g_f^2 \le C h^2(f, f^*)
\end{equation*}
for a constant $C > 0$, and the fact that $\Prob(\calX^c)$ is small, 
this reduces the problem of bounding the risk contribution on $A$ to 
controlling the supremum of $|(\Prob_n - \Prob)g_f|$ over Hellinger 
neighborhoods of $f^*$.

To control these suprema, we derive $L_2(\Prob)$-bracketing entropy 
bounds for the functions $g_f$. The key observation is that we can write 
$\log f = p + q$, where $p$ is concave and $q$ is convex, with 
$-V/4 \le q \le 0$ after an appropriate affine adjustment. This 
decomposition, together with truncation of log-densities, allows us to 
exploit bracketing entropy bounds for bounded convex/concave functions. 
Specifically, starting from existing covering number bounds for 
uniformly bounded and uniformly Lipschitz convex functions under the 
supremum norm \cite{bronshtein1976epsilon, guntuboyina2013covering}, we 
establish an $L_r$-bracketing entropy bound for bounded convex functions 
with explicit linear dependence on $r$. By partitioning $[0, 1]$ into 
suitable subintervals and optimizing over $r$ when relating the $L_r$ 
norm on each subinterval to the $L_2$ norm under the corresponding 
conditional distribution of $\Prob$, we obtain the desired 
$L_2(\Prob)$-bracketing entropy bounds.

Theorem~\ref{thm:risk-upper-bound} treats densities 
$f^* \in \Fnlc(V; a, b)$ supported on a fixed compact interval $[a, b]$. 
We now consider densities whose support need not be compact. Recall 
that, for any $V > 0$, the minimax lower bound in 
Theorem~\ref{thm:minimax-lower-bound} rules out uniform consistency over 
the entire class $\{f \in \Fnlc: \compl(f) \le V\}$. The following 
counterexample shows that the $d_X^2$-risk of $\nlcmle$ can even be 
infinite for every $n \ge 2$ at a fixed density $f^* \in \Fnlc$ with 
unbounded support. 

\begin{proposition}\label{prop:infinite-empirical-divergence}
    Define 
    \begin{equation*}
        f^*(x) = \frac{1}{x (\log x)^2} \cdot \ind(x \ge e).
    \end{equation*}
    Then, $f^* \in \Fnlc$ with $\compl(f^*) = 3/e$. Moreover, for every
    $V \ge 3/e$ and every $n \ge 2$, we have
    \begin{equation*}
        \E_{f^*} d_{X}^2(\nlcmle, f^*) = \infty. 
    \end{equation*}
\end{proposition}

The next result shows that if $f^*$ has a finite $p^{\text{th}}$ moment 
for some $p > 2$, then we recover the $n^{-4/5}$ rate, again up to
logarithmic factors, without requiring compact support. This moment 
condition excludes the counterexample in
Proposition~\ref{prop:infinite-empirical-divergence}, for which no 
moment of positive order is finite.

\begin{theorem}\label{thm:risk-upper-bound-moment}
    Suppose $f^* \in \Fnlc$ satisfies $\compl(f^*) \le V$ and
    \begin{equation*}
        \inf_{a \in \R} \E_{f^*} |X - a|^p \le s^p
    \end{equation*}
    for some $p > 2$ and $s > 0$, where $X$ is a random variable with 
    density $f^*$. Then, there exists a constant $C_{p, sV} > 0$, 
    depending only on $p$ and $sV$, such that, for all $n \ge 2$,
    \begin{equation*}
        \E_{f^*} d_X^2(\nlcmle, f^*) \le C_{p, sV} n^{-4/5} \log(en).
    \end{equation*}
\end{theorem}

Theorem~\ref{thm:risk-upper-bound-moment} yields the $n^{-4/5}$ rate, up 
to logarithmic factors, for many nearly log-concave densities with 
unbounded support. When $V=0$, it also recovers, up to a factor of 
$\log(en)$, the known $n^{-4/5}$ bound on the $d_X^2$-risk of the 
log-concave MLE, uniformly over all log-concave densities without any 
restriction on their support (see \citet[p.~2304]{kim2018adaptation}). 
Indeed, every log-concave density has finite absolute moments of all 
orders (see \citet[Lemma~2.2]{samworth2018recent}), so we may take 
$p = 3$. Although $s$ may depend on $f^*$, the constant 
$C_{3, sV} = C_{3,0}$ is universal when $V = 0$.

The moment condition in Theorem~\ref{thm:risk-upper-bound-moment}
also holds for finite Gaussian mixtures and for Gaussian location-scale
mixtures with bounded locations and scales, as considered in
Section~\ref{examples}. Consequently, for each such density $f^*$
and any fixed $V \ge \compl(f^*)$, we have
$\E_{f^*}d_X^2(\nlcmle, f^*) = O(n^{-4/5}\log n)$. For Gaussian mixture
densities, the $n^{-4/5}$ rate may at first appear unimpressive. 
Gaussian location mixtures with a fixed scale are real analytic, and 
their smoothness might suggest that nearly parametric rates should be 
attainable. Under squared Hellinger loss, however, smoothness alone does 
not guarantee such rates: the minimax rate can be substantially slower 
than $n^{-1}$ when the mixing distribution is allowed to have heavy 
tails \citep{zhang2009generalized, kim2022minimax}. Consider the 
classical Kiefer–Wolfowitz nonparametric MLE (NPMLE), obtained by 
maximizing the likelihood over all mixing distributions 
\citep{kiefer1956consistency}. When the mixing distribution $G$ 
satisfies a bounded weak $p^{\text{th}}$ moment condition,
\begin{equation}\label{weak_moment}
    \sup_{t > 0} t^{p} G(\{x: |x| > t\}) \le K^{p}
\end{equation}
for fixed $p > 0$ and $K > 0$, \citet[Theorem~1]{zhang2009generalized} 
gives a squared Hellinger risk bound of order $n^{-p/(p + 1)}$, up to 
logarithmic factors. Moreover, \citet[Theorem~2.3]{kim2022minimax} 
establishes a matching minimax lower bound, up to logarithmic factors, 
showing that no estimator can uniformly achieve a faster polynomial rate 
than $n^{-p/(p + 1)}$ under the weak moment condition.

The following result shows that, for certain (though by no means all) 
Gaussian location mixtures, our estimator can achieve a sharper risk 
guarantee than that provided by \citet{zhang2009generalized} for the 
Kiefer–Wolfowitz NPMLE, even though our estimator makes no use of the 
Gaussian mixture structure. Specifically, for each $p \in (2, 4)$, we 
construct a Gaussian location mixture whose mixing distribution 
satisfies the weak moment condition \eqref{weak_moment} of order $p$, 
but not of any higher order. The mixture density nevertheless has finite 
complexity, and our estimator achieves the $n^{-4/5}$ rate, up to 
logarithmic factors, under the stronger empirical divergence. In 
contrast, for these densities, the squared Hellinger risk bound of 
\citet{zhang2009generalized} for the NPMLE gives the slower rate 
$n^{-p/(p + 1)}$. The sharper risk guarantee for our estimator is made 
possible by the additional structure encoded by the constraint 
$\compl(f) \le V$. 

\begin{proposition}\label{prop:nlc-polynomial-gaussian-mixtures}
    For each $p \in (2, 4)$, let $f_{p} := f_G$ be the Gaussian location 
    mixture density \eqref{eq:gaussian-location-mixture} with unit scale
    ($\sigma = 1$) whose mixing distribution $G$ has density
    \begin{equation*}
        g_p(x) := \frac{\Gamma((p + 1)/2)}{\sqrt{\pi} \Gamma(p/2)}
        (1 + x^2)^{-(p + 1)/2},
        \quad x \in \R.
    \end{equation*}
    The mixing distribution $G$ satisfies the weak moment condition 
    \eqref{weak_moment} of order $p$, but not of any higher order. 
    Nevertheless, $f_{p} \in \Fnlc$ with 
    $V_{p} := \compl(f_{p}) < \infty$. Moreover, for every 
    $V \ge V_{p}$, there exists a constant $C_{p, V} > 0$ depending only 
    on $p$ and $V$ such that, for every $n \ge 2$, the estimator 
    $\nlcmle$ based on $n$ i.i.d. observations from $f_{p}$ satisfies
    \begin{equation*}
        \E_{f_{p}} d_X^2(\nlcmle, f_{p}) \le C_{p, V} n^{-4/5} \log(en).
    \end{equation*}
\end{proposition}

\section{Numerical Results}\label{numerics}

In this section, we compare nearly log-concave density estimation (NLC) 
with four other density estimation methods using both simulated and real
datasets. The competing methods include two closely related approaches,
log-concave density estimation (LC) and the total variation regularized 
density estimation method (TV) of \citet{koenker2006density} (see also 
\cite{hou2026halmle}), as well as two widely used general-purpose 
methods, Gaussian mixture models (GM) and kernel density estimation 
(KDE).

For NLC, we solve the convex optimization problem 
\eqref{eq:free-knot-trapezoidal-problem} introduced in 
Section~\ref{estimator}. When observations are repeated, as in the real 
dataset considered below, we extend this formulation by working with
distinct observation values and using their relative frequencies as 
weights in the log-likelihood. We set $Q = 2$, so that each interval 
$[X_i, X_{i + 1}]$ is partitioned into two subintervals of equal length 
when approximating the integral term by the trapezoidal rule. The 
optimization is carried out using the convex optimization solver 
\textsf{MOSEK} within the \textsf{CVXPY} framework. After solving the 
optimization problem, we normalize the fitted function using its exact 
integral, as described in Section~\ref{estimator}, to obtain an 
approximation to the NLC estimator $\nlcmle$. Although larger values of 
$Q$ may improve the accuracy of the approximation, we found in our 
experiments that they offered little practical benefit relative to the 
additional computational~cost.

For LC, although the standard \textsf{R} package \textsf{logcondens}
\cite{dumbgen2011logcondens} is available, we use our own 
implementation to maintain a unified experimental framework in 
\textsf{Python}. As with NLC, we solve the corresponding 
convex optimization problem using \textsf{MOSEK}. Recall that LC is a 
special case of NLC corresponding to $V = 0$.

As discussed in the Introduction, TV replaces the positive part 
$((\log f)'')_+$ of $(\log f)''$ in the constraint \eqref{ourcon_V} with 
$|(\log f)''|$. As with NLC, the implementation of TV requires a grid 
for approximating the integral term in its objective function. In 
addition, TV restricts the log-density to be piecewise affine with 
possible kinks only at points on another prespecified grid. This 
contrasts with NLC, which optimizes the locations of additional kinks 
between consecutive observations. For consistency with NLC, we 
approximate the integral term using the grid corresponding to $Q = 2$. 
We also restrict the possible kink locations in TV to this~grid.

These three methods (NLC, LC, and TV) are implemented in our 
\textsf{Python} package \textsf{nlcden}, which is publicly available on 
PyPI and GitHub (\url{https://github.com/DohyeongKi/nlcden}). For GM and 
KDE, we use the standard implementations \textsf{GaussianMixture} and 
\textsf{KernelDensity}, provided by the \textsf{scikit-learn} package.

Except for LC, all methods require the selection of tuning parameters. 
We use 10-fold cross-validation based on the average validation 
log-likelihood, performing a grid search over the parameter space. NLC 
and TV each have a single tuning parameter $V$, which controls the 
positive variation and the total variation of the log-density 
derivative, respectively. For KDE, we select the kernel type from among 
the Gaussian, Epanechnikov, and Laplace kernels (the latter is referred 
to as the exponential kernel in the \textsf{scikit-learn} package) and 
tune the kernel bandwidth. For GM, we tune the number of mixture 
components while allowing each component to have its own variance, which 
is the default setting in the \textsf{scikit-learn} package. Since the 
likelihood maximization problem for GM is non-convex, the EM algorithm 
used to fit the model may converge to a local optimum. To mitigate this 
issue, we use 10 random initializations and retain the solution with the 
highest likelihood.

The support of the NLC estimator is the interval between the smallest 
and largest observations, and the estimator is identically zero outside 
this interval. Consequently, during cross-validation, validation 
observations that fall outside the range of the corresponding training 
sample have zero likelihood under the fitted density. This issue is 
shared by the LC and TV estimators, whose supports are determined in the 
same way. To address this issue, we exclude validation observations 
outside this interval when computing the cross-validation 
score. When the sample size is sufficiently large, only a small 
proportion of validation observations is excluded. For example, 
for the simulated dataset below, the average proportions of validation 
observations retained are $98.92\%$, $99.55\%$, $99.79\%$, and 
$99.89\%$ for sample sizes 200, 500, 1000, and 2000, respectively, 
averaged over 10 folds and 50 repetitions.

%

The code used for all numerical experiments in this section is publicly 
available in the GitHub repository at 
\url{https://github.com/DohyeongKi/nlcden-paper}.

\subsection{Shifted Log-Normal Mixture Distribution}

In our simulation study, we consider a mixture of three shifted 
log-normal distributions, previously used by \citet{koenker2006density}.
Using the notation introduced in 
Example~\ref{ex:shifted-log-normal-mixtures}, we write the true density 
as 
\begin{equation*}
    f^*(x) 
    = \sum_{j = 1}^3 p_j \ell_{\mu_j, \sigma_j}(x - \gamma_j),
    \quad x \in \R,
\end{equation*}
where 
\begingroup
\allowdisplaybreaks
\begin{align*}
    &(p_1, p_2, p_3) = (1/3, 1/3, 1/3), \quad
    (\gamma_1, \gamma_2, \gamma_3) = (0.4, 1.2, 2.4), \\
    &(\mu_1, \mu_2, \mu_3) = (0.5, 1.1, 2.6), \quad
    (\sigma_1, \sigma_2, \sigma_3) = (0.2, 0.3, 0.2).
\end{align*}
\endgroup

We generate samples of four different sizes: 200, 500, 1000, and 2000. 
We use the squared Hellinger distance to the true density as the
performance metric and approximate it by a Riemann sum based on 
10,000 equally spaced points over the interval $[0, 30]$, which contains 
more than $99.99\%$ of the probability mass of the true density. For 
each sample size, we repeat the experiment 50 times.

\begin{figure}[ht!]
    \begin{center}
    \includegraphics{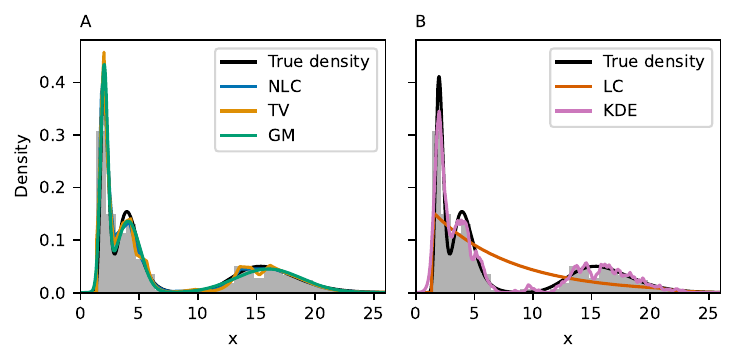}
    \end{center}
    \caption{Histogram of a sample of size 500 drawn from the shifted
    log-normal mixture distribution, together with the true density and 
    the density estimates from the five methods. The NLC and TV 
    estimates nearly coincide for this sample.}
    \label{fig:lognormal-mixture-density-plot}
\end{figure}

Figure~\ref{fig:lognormal-mixture-density-plot} shows the true density 
together with the histogram of a sample of size 500 and the densities 
fitted by the five methods. The underlying density is multimodal, 
exhibiting three distinct modes of substantially different widths. For 
readability, we display the fitted densities in two panels, with NLC, 
TV, and GM in Panel~A and LC and KDE in Panel~B.

As expected, LC is unable to capture the multimodal structure of the 
true density. KDE captures the overall shape of the density, but it 
exhibits noticeable spurious fluctuations. This illustrates a limitation 
of using a single bandwidth: a bandwidth small enough to capture the 
sharp features on the left side of the domain may lead to undersmoothing 
on the right side, where the true density varies more gradually. In 
contrast, NLC, TV, and GM all provide good approximations to the true 
density by adapting to features at different spatial scales.

\begin{figure}[ht!]
    \begin{center}
    \includegraphics{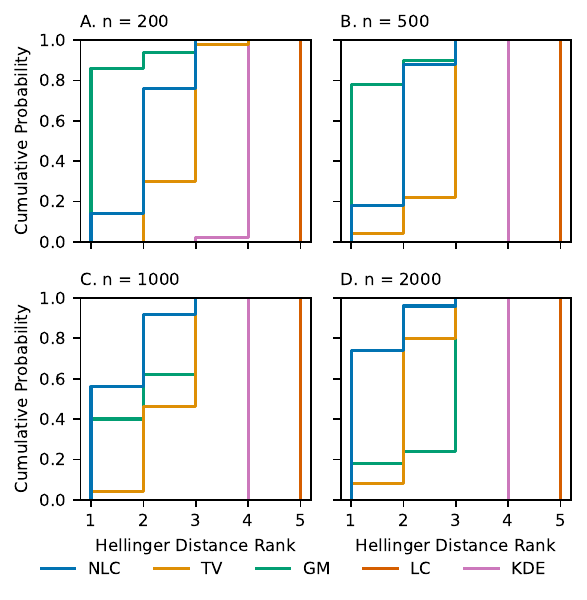}
    \end{center}
    \caption{Empirical cumulative distributions of the ranks of the five 
    methods based on their squared Hellinger distances to the true 
    density over 50 repetitions for each sample size in the log-normal 
    mixture experiment.}
    \label{fig:lognormal-mixture-SHD-rank-plot}
\end{figure}

Figure~\ref{fig:lognormal-mixture-SHD-rank-plot} shows the empirical 
cumulative distributions of the ranks based on the (squared) Hellinger 
distances over the 50 repetitions for each sample size. In each 
repetition, the five methods are ranked according to their Hellinger 
distance to the true density, with rank 1 assigned to the smallest 
distance and rank 5 to the largest. We summarize the results using ranks 
to emphasize the relative performance of the methods, irrespective of 
variations in the magnitude of the Hellinger distances across 
repetitions. In a cumulative rank distribution plot, the cumulative 
probability at rank $r$ represents the proportion of repetitions in 
which a method ranks among the top $r$ methods. Thus, curves lying 
closer to the upper-left corner of the figure generally indicate better 
relative performance.

Two methods that stand out in 
Figure~\ref{fig:lognormal-mixture-SHD-rank-plot} are NLC and GM. For the 
smaller sample sizes ($n = 200, 500$), GM most frequently achieves 
rank 1. As the sample size increases, however, NLC becomes increasingly 
competitive and emerges as the best-performing method for $n = 1000$ and 
$n = 2000$. In particular, for $n = 2000$, NLC achieves rank 1 in $74\%$
of the repetitions and ranks among the top two in $96\%$. One possible 
explanation for this pattern is that, as the sample size increases, the 
approximation error associated with using a limited number of Gaussian 
components becomes relatively more important, whereas NLC benefits from 
its nonparametric flexibility and can better exploit the additional 
information available in the data. This example illustrates the ability 
of NLC to accommodate multimodality and adapt to features at different 
spatial scales without imposing a parametric mixture structure.

\subsection{Exoplanet Radii Data}
\begin{figure}[ht!]
    \begin{center}
    \includegraphics{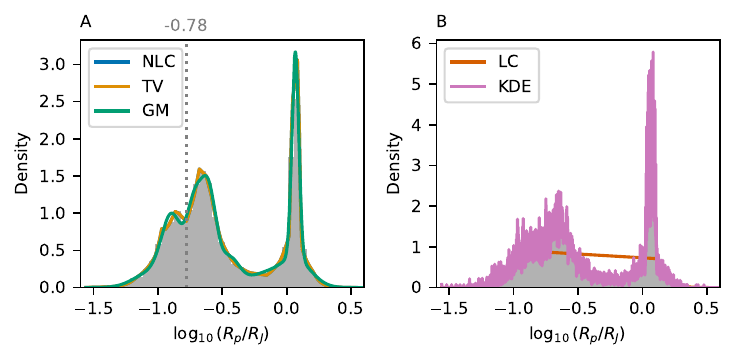}
    \end{center}
    \caption{Histogram of the base-10 logarithms of exoplanet radii 
    (expressed in units of Jupiter's radius) and the density estimates 
    from the five methods. The NLC and TV estimates are visually 
    indistinguishable. The vertical dotted gray line in Panel~A 
    indicates a local minimum of the NLC estimate.}
    \label{fig:exoplanet-density-plot}
\end{figure}

Next, we consider the exoplanet dataset, which is publicly available 
from the NASA Exoplanet Archive 
(\url{https://exoplanetarchive.ipac.caltech.edu}). Specifically, we 
analyze the radii of 6,427 exoplanets, expressed in units of Jupiter's 
radius. We apply the five density estimation methods to the base-10 
logarithms of these radii. Figure~\ref{fig:exoplanet-density-plot} shows 
the histogram of the transformed data together with the densities fitted 
to the full dataset. As in 
Figure~\ref{fig:lognormal-mixture-density-plot}, the fitted densities 
are displayed in two panels. 

As shown in Panel~B, the LC estimator is unable to capture the multimodal 
structure of the data. The KDE estimator, on the other hand, exhibits 
numerous local fluctuations, suggesting substantial overfitting. The 
tuning parameters selected by 10-fold cross-validation are the Laplace 
kernel and the smallest bandwidth among those considered. This behavior 
appears to be driven by the large number of repeated observations in the 
dataset: among the 6,427 observations, there are only 2,685 distinct 
values. Since repeated values may occur in both the training and 
validation samples, cross-validation may favor a fit that assigns high 
density to these values. Unlike the other two kernels, the Laplace kernel 
has a sharp cusp at its mode, which, together with a small bandwidth, can 
give rise to pronounced local peaks at repeated observation values, 
resulting in seemingly spurious fluctuations in the fitted density.

The other three methods, shown in Panel~A, provide a reasonable summary 
of the data. In particular, all three capture the valley between the 
two leftmost modes. This feature is consistent with the Fulton gap (also 
known as the small-planet radius gap), which has been reported in the 
astronomy literature to occur between $1.5$ and $2.0$ Earth radii (see, 
e.g., \cite{fulton2017california, owen2013kepler}). This range 
corresponds to approximately $-0.87$ to $-0.75$ on the base-10 log scale 
when expressed in units of Jupiter's radius. The fitted NLC density has 
a local minimum at $-0.78$, which lies within the reported interval, as 
indicated by the vertical line in Panel~A.

However, since the true density is unknown, it is not possible to assess 
the relative accuracy of the three fitted densities in Panel~A by visual 
inspection alone. To compare the performance of all five methods, we set 
aside 20\% of the observations as a test set and fit each density 
estimator using the remaining 80\%. We use the average log-likelihood on 
the test set as the performance metric and rank the five methods 
accordingly, assigning rank 1 to the method with the highest average 
log-likelihood. As before, the tuning parameters are selected using 
10-fold cross-validation on the training set. In view of the pronounced 
local fluctuations observed in the KDE fit with the Laplace kernel, we 
exclude this kernel from consideration in this experiment. As in the 
simulation study, we repeat the experiment 50 times.

As discussed at the beginning of this section, the supports of the NLC, 
LC, and TV estimators are determined by the range of the training 
sample. Consequently, test observations outside this range have zero 
likelihood under these estimators. As in the cross-validation step, we 
therefore exclude such observations when computing the average test 
log-likelihood. For the exoplanet dataset, the average proportion of 
excluded test observations over the 50 repetitions is only 0.05\%, with 
no test observations excluded in 29 repetitions.

\begin{figure}[ht!]
    \begin{center}
    \includegraphics{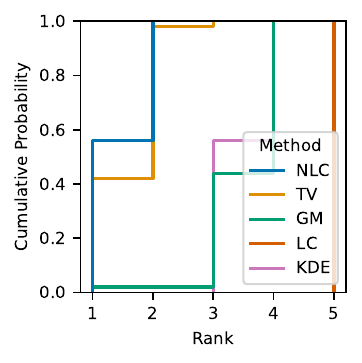}
    \end{center}
    \caption{Empirical cumulative distributions of the ranks of the five 
    methods based on their average test log-likelihoods over 50 
    repetitions of the experiment for the exoplanet dataset.}
    \label{fig:exoplanet-likelihood-rank-plot}
\end{figure}

Figure~\ref{fig:exoplanet-likelihood-rank-plot} displays the resulting 
empirical cumulative distributions of the ranks based on the average 
test log-likelihoods. With the Laplace kernel excluded from 
consideration, KDE performs comparably to GM. The two best-performing 
methods are NLC and TV, with NLC performing slightly better than TV. 
In particular, NLC achieves rank 1 in 56\% of the repetitions and ranks 
among the top two in all 50 repetitions. Both NLC and TV outperform GM 
and KDE in nearly all repetitions, while LC ranks last in every 
repetition. Taken together, the simulation study and this real-data 
example suggest that NLC can provide a competitive alternative to widely 
used density estimation methods such as GM and KDE.

\section{A Possible Multivariate Extension}\label{multivariate}

Throughout this paper, we have focused on univariate density estimation. 
Given the already considerable length of the paper, a full investigation 
of multivariate nearly log-concave density estimation is beyond its 
scope. In this section, we nevertheless briefly describe one natural 
multivariate extension of our estimator, motivated by the 
characterization of $\Fnlc$ in 
Proposition~\ref{prop:alternative-charac-fnlc}.

We first observe that, in the univariate case, the characterization
\eqref{vf_alt} can equivalently be written as
\begin{equation}\label{eq:complexity-lipschitz}
    \compl(f) = 2 \inf \{\Lip(\log h)\},
\end{equation}
where the infimum is over all representations of $f$ of the form
\eqref{eq:decomposition-fnlc}, and $\Lip(\log h)$ denotes the Lipschitz 
constant of $\log h$ on $I(a, b)$. To see this, for any such 
representation, let $m$ and $M$ denote the essential infimum and 
supremum, respectively, of $(\log h)'$ on $(a, b)$. Since $\log h$ is 
convex and continuous on $I(a, b)$, its derivative is nondecreasing 
whenever it exists, and $\Lip(\log h) = \max(|m|, |M|)$. Consequently,
\begin{equation*}
    \essV((\log h)';(a,b)) = M - m \le 2\Lip(\log h).
\end{equation*}
On the other hand, replacing $g(x)$ and $h(x)$ by $g(x)e^{cx}$ and 
$h(x)e^{-cx}$, respectively, with $c = (M + m)/2$, preserves both the 
representation \eqref{eq:decomposition-fnlc} and the log-concavity and 
log-convexity of the respective functions, while the Lipschitz constant 
of $x \mapsto \log h(x) - cx$ is precisely $(M - m)/2$. This proves
\eqref{eq:complexity-lipschitz}. Moreover, by
Proposition~\ref{prop:alternative-charac-fnlc}, the infimum in
\eqref{eq:complexity-lipschitz} is attained.

The advantage of \eqref{eq:complexity-lipschitz} is that it admits an 
immediate multivariate generalization. Specifically, for $d \ge 1$, let 
$\Fnlc^{d}$ denote the class of all densities $f$ on $\R^d$ whose 
support $K$ is convex and which admit the representation
\begin{equation}\label{eq:multivariate-decomposition}
    f(\xbf) \ \propto \ g(\xbf)h(\xbf), 
    \quad \xbf \in K,
\end{equation}
for some continuous log-concave function $g: K \to \R_{\ge 0}$ and some 
log-convex function $h: K \to \R_{>0}$ satisfying
\begin{equation*}
    \Lip(\log h) 
    := \sup_{\substack{\xbf, \ybf \in K \\ \xbf \ne \ybf}}
    \frac{|\log h(\xbf) - \log h(\ybf)|}{\|\xbf - \ybf\|_2} 
    < \infty. 
\end{equation*}
As in the univariate case, the class $\Fnlc^{d}$ contains many 
multimodal densities. For example, it can be shown to contain all 
location mixtures of $N_{d}(\mubf, \sigma^2 \Ibf_d)$ densities for a 
fixed $\sigma > 0$, provided the mixing distribution $G$ is supported on 
a ball of finite radius. 
  
For $f \in \Fnlc^{d}$, we define $\compl(f)$ as in 
\eqref{eq:complexity-lipschitz}, where now the infimum is over all
representations of the form \eqref{eq:multivariate-decomposition}. Given
observations $\Xbf_1, \dots, \Xbf_n \in \R^d$, a natural multivariate 
analogue of \eqref{nlcmle} is the MLE over 
$\{f \in \Fnlc^{d}: \compl(f) \le V\}$ for a tuning parameter 
$V \ge 0$:
\begin{align*}
    \nlcmle^d \in \argmax_{f \in \Fnlc^{d}} \bigg\{\frac{1}{n}
    \sum_{i = 1}^n \log f(\Xbf_i): \compl(f) \le V \bigg\}. 
\end{align*}
When $V = 0$, this maximization problem reduces to that of multivariate 
log-concave maximum likelihood estimation (see, e.g., 
\citet{cule2010maximum}). A systematic study of the existence, 
uniqueness, computation, and rates of convergence of $\nlcmle^{d}$ would 
be an interesting direction for future research.

\section*{Funding}

Dohyeong Ki and Adityanand Guntuboyina were supported by NSF Grant 
DMS-2515470. Arlene K. H. Kim was supported by National Research 
Foundation of Korea (NRF) grants funded by the Korean government (MSIT) 
(Nos. RS-2023-NR076465 and RS-2023-00219212).

\section*{Statement on AI Use}
Throughout this project, we worked extensively with OpenAI's ChatGPT
and occasionally with Anthropic's Claude. We highlight three instances
in which these LLMs played a crucial role.

\begin{itemize}
\item A major difficulty in proving 
Theorem~\ref{thm:risk-upper-bound} was to obtain the correct dependence 
of the risk bound on $V(b-a)$. When we applied standard techniques for 
analyzing MLEs, we obtained bounds with multiplicative factors growing 
exponentially in $V(b-a)$. After many attempts, ChatGPT found a proof 
that matched, up to logarithmic factors, the $(V(b-a))^{2/5}$ dependence 
in the minimax lower bound of Theorem~\ref{thm:minimax-lower-bound}. We 
subsequently simplified this proof considerably and substantially 
reduced the logarithmic factors.
    
\item ChatGPT constructed the counterexamples concerning mixture
densities in Section~\ref{examples} and the counterexample in 
Proposition~\ref{prop:infinite-empirical-divergence} showing that the 
$d_X^2$-risk of our estimator can be infinite for every $n \ge 2$.
    
\item In developing the algorithm in Section~\ref{estimator}, we 
initially thought that the unknown locations of the atoms of $\nu_2$ 
might preclude a finite-dimensional convex formulation. Claude showed
how to obtain such a formulation by using the mass $w_j$ and the 
product $y_j = w_j z_j$ as the two optimization variables for each
atom $w_j \delta_{z_j}$.
\end{itemize}

\noindent We have checked all AI-generated arguments, and we take full
responsibility for the contents of this paper.

\bibliographystyle{chicago}
\bibliography{main}

\newpage
\appendix

\section*{Contents of the Appendix}

\startcontents[appendix]
\printcontents[appendix]{}{1}[3]{}

\section{Proofs}
\subsection{Proofs of Results in Section \ref{class}}
\label{pf:class}

\subsubsection{Proof of \eqref{eq:complexity-smooth}}
\label{pf:complexity-smooth}
\begin{proof}[Proof of \eqref{eq:complexity-smooth}]
Suppose $f$ is a density satisfying conditions~(i)–(iii) in the 
definition of $\Fnlc$, with support $I(a, b)$, and that $\log f$ is 
twice continuously differentiable on $(a, b)$. Since $(\log f)'$ is 
continuous on $(a, b)$, every point in $(a, b)$ is a point of 
approximate continuity of $(\log f)'$.

Fix a compact subinterval $[c, d] \subset (a, b)$, and consider a 
partition $c = t_1 < \dots < t_{m + 1} = d$. Using the identity 
$x_+ = (|x| + x)/2$, we obtain
\begingroup
\allowdisplaybreaks
\begin{align*}
    \sum_{k = 1}^m \big((\log f)'(t_{k + 1}) - (\log f)'(t_k)\big)_+ 
    &= \frac{1}{2} \sum_{k = 1}^m \big|(\log f)'(t_{k + 1}) 
    - (\log f)'(t_k)\big| 
    + \frac{1}{2}\big((\log f)'(d) - (\log f)'(c)\big) \\
    &= \frac{1}{2} \sum_{k = 1}^m \big|(\log f)'(t_{k + 1}) 
    - (\log f)'(t_k)\big| 
    + \frac{1}{2} \int_c^d (\log f)''(x) \, dx,
\end{align*}
\endgroup
where the last equality follows from the fundamental theorem of 
calculus. 

Since $(\log f)'$ is continuously differentiable on $[c, d]$, its total 
variation on $[c, d]$ is given by 
\begin{equation*}
    \sup_{c = t_1 < \dots < t_{m + 1} = d} 
    \sum_{k = 1}^m \big|(\log f)'(t_{k + 1}) - (\log f)'(t_k)\big|
    = \int_c^d |(\log f)''(x)| \, dx.
\end{equation*}
Combining the preceding two identities yields
\begingroup
\allowdisplaybreaks
\begin{align*}
    \sup_{c = t_1 < \dots < t_{m + 1} = d} 
    \sum_{k = 1}^m \big((\log f)'(t_{k + 1}) - (\log f)'(t_k)\big)_+ 
    &= \frac{1}{2} \int_c^d \big(|(\log f)''(x)| 
    + (\log f)''(x) \big) \, dx \\
    &= \int_c^d ((\log f)''(x))_+ \, dx.
\end{align*}
\endgroup
Taking the supremum over all compact subintervals 
$[c, d] \subset (a, b)$, we obtain
\begin{equation*}
    \compl(f) = \essV^+\!\big((\log f)'; (a, b)\big)
    = \sup_{a < c < d < b} \int_c^d ((\log f)''(x))_+ \, dx
    = \int_a^b ((\log f)''(x))_+ \, dx,
\end{equation*}
where the last equality follows from the monotone convergence theorem.    
\end{proof}

\subsubsection{Proof of Proposition \ref{prop:alternative-charac-fnlc}}
\begin{proof}[Proof of Proposition \ref{prop:alternative-charac-fnlc}]
\textbf{Step 1:} Every function $f: \R \to \R_{\ge 0}$ satisfying the 
conditions in the proposition belongs to $\Fnlc$. 
    
Let $\supp(f) = I(a, b)$, and let $g: I(a, b) \to \R_{\ge 0}$ and 
$h: I(a, b) \to \R_{> 0}$ be continuous log-concave and log-convex 
functions with 
\begin{equation*}
    \essV((\log h)'; (a, b)) < \infty
\end{equation*}
such that \eqref{eq:decomposition-fnlc} holds. The continuity of $f$ on 
$I(a, b)$ follows directly from the continuity of $g$ and $h$. 

Fix a compact subinterval $[c, d] \subset (a, b)$. Since $\log g$ is 
concave, we have
\begin{equation*}
    \Big| \frac{\log g(y) - \log g(x)}{y - x} \Big| 
    \le \max\!\big(|(\log g)'(c+)|, |(\log g)'(d-)|\big) 
    < \infty,
\end{equation*}
where $(\log g)'(c+)$ and $(\log g)'(d-)$ denote the right derivative at 
$c$ and the left derivative at $d$, respectively. This implies that 
$\log g$ is absolutely continuous on $[c, d]$. By a similar argument, it 
can be shown that $\log h$ is absolutely continuous on $[c, d]$ as well. 
Combining these results, we can conclude that $\log f$ is absolutely 
continuous on $[c, d]$.

Since $\log g$ is concave, for $s < t$ at which $(\log g)'$ and 
$(\log h)'$ are well-defined, we have 
\begin{equation*}
    (\log f)'(t) - (\log f)'(s) 
    = (\log g)'(t) - (\log g)'(s) 
    + (\log h)'(t) - (\log h)'(s)  
    \le \big|(\log h)'(t) - (\log h)'(s)\big|, 
\end{equation*}
which implies that 
\begin{equation*}
    \big((\log f)'(t) - (\log f)'(s)\big)_+
    \le \big|(\log h)'(t) - (\log h)'(s)\big|.
\end{equation*}
Hence, it follows that
\begingroup
\allowdisplaybreaks
\begin{align*}
    &\essV^+((\log f)'; (a, b)) 
    = \sup_{\substack{a < t_1 < \cdots < t_{m + 1} < b \\
    t_k \in \ac((\log f)')}} \bigg\{
    \sum_{k = 1}^{m} \big((\log f)'(t_{k + 1}) 
    - (\log f)'(t_{k})\big)_+ \bigg\} \\
    &\qquad 
    \le \sup_{\substack{a < t_1 < \cdots < t_{m + 1} < b \\
    t_k \in \ac((\log f)') \cap \ac((\log h)')}}
    \bigg\{\sum_{k = 1}^{m} \big((\log f)'(t_{k + 1}) 
    - (\log f)'(t_{k})\big)_+ \bigg\} \\
    &\qquad 
    \le \sup_{\substack{a < t_1 < \cdots < t_{m + 1} < b \\
    t_k \in \ac((\log h)')}} \bigg\{
    \sum_{k = 1}^{m} \big|(\log h)'(t_{k + 1}) 
    - (\log h)'(t_{k})\big| \bigg\}
    = \essV((\log h)'; (a, b)) < \infty.
\end{align*}
\endgroup
Here, $\ac((\log f)')$ denotes the set of points in $(a, b)$ at 
which $(\log f)'$ is defined and approximately continuous. The set 
$\ac((\log h)')$ is defined similarly. The first inequality 
follows from the fact that both $(\log f)'$ and $(\log h)'$ are defined 
and approximately continuous almost everywhere with respect to the 
Lebesgue measure on $(a, b)$. Every Lebesgue measurable function is 
approximately continuous almost everywhere (see, e.g., 
\cite[Theorem 1.37]{evans2015measure}).

\textbf{Step 2:} Every function $f \in \Fnlc$ satisfies the conditions 
in the proposition. 

Let $\supp(f) = I(a, b)$. Since $\log f$ is absolutely continuous 
on every compact subinterval $[c, d] \subset (a, b)$, $(\log f)'$ is 
defined almost everywhere (with respect to the Lebesgue measure) on 
$(a, b)$, and 
\begin{equation}\label{eq:absolute-continuity-log-f}
    \log f(y) - \log f(x) = \int_{x}^{y} (\log f)'(t) \, dt,
    \quad a < x < y < b.
\end{equation}
    
Choose $x_0 \in (a, b)$ such that $(\log f)'(x_0)$ exists, and define 
\begin{equation*}
    \Phi(x) = 
    \begin{cases}
        \essV^+((\log f)'; (x_0, x)) & \text{if } x > x_0, \\
        0 & \text{if } x = x_0, \\
        -\essV^+((\log f)'; (x, x_0)) & \text{if } x < x_0
    \end{cases}
\end{equation*} 
for $x \in (a, b)$. By definition, $\Phi$ is monotonically increasing on 
$(a, b)$. Moreover, $\Phi$ is uniformly bounded:
\begin{equation*}
    |\Phi(x)| \le \essV^+((\log f)'; (a, b)) < \infty,
    \quad x \in (a, b).
\end{equation*}
Therefore, the right limit $\Phi(x+)$ and the left limit $\Phi(x-)$ 
exist for every $x \in (a, b)$, and $\Phi(x+) = \Phi(x) = \Phi(x-)$ 
almost everywhere on $(a, b)$.

Now, define $g: I(a, b) \to \R_{\ge 0}$ and $h: I(a, b) \to \R_{> 0}$ by
\begin{equation*}
    \log g(x) = \log f(x) - (\log f)'(x_0) \cdot(x - x_0) 
    - \int_{x_0}^{x} \Phi(t) \, dt
    \ \text{ and } \
    \log h(x) = (\log f)'(x_0) \cdot (x - x_0) 
    + \int_{x_0}^{x} \Phi(t) \, dt
\end{equation*}
for $x \in I(a, b)$. By construction, we have
\begin{equation*}
    f(x) = g(x) h(x), \quad x \in I(a, b).
\end{equation*}
Since $f$ is continuous on $I(a, b)$, it follows that $g$ and $h$ are 
continuous on $I(a, b)$ as well.

We now show that $g$ is log-concave and $h$ is log-convex. The 
log-convexity of $h$ follows directly from the fact that $\Phi$ is 
monotonically increasing. By \eqref{eq:absolute-continuity-log-f}, we 
have 
\begin{equation*}
    \log g(x) = \log f(x_0) - (\log f)'(x_0) \cdot (x - x_0) 
    + \int_{x_0}^{x} \big((\log f)'(t) - \Phi(t)\big) \, dt,
    \quad x \in (a, b).
\end{equation*}
Let $\ac((\log f)')$ denote the set of points in $(a, b)$ at which 
$(\log f)'$ is defined and approximately continuous. By the definition 
of essential positive variation, for $s, t \in \ac((\log f)')$ 
with $x_0 < s < t < b$, we have
\begin{equation*}
    \Phi(t+) \ge \Phi(s) 
    + \big((\log f)'(t) - (\log f)'(s)\big)_+
    \ge \Phi(s) + \big((\log f)'(t) - (\log f)'(s)\big),
\end{equation*}
which implies that 
\begin{equation*}
    (\log f)'(t) - \Phi(t+) 
    \le (\log f)'(s) - \Phi(s).
\end{equation*}
Hence, for $x_0 < x < y < z < b$, we have
\begingroup
\allowdisplaybreaks
\begin{align*}
    &\frac{\log g(z) - \log g(y)}{z - y}
    = -(\log f)'(x_0) + \frac{1}{z - y} \int_{y}^{z} 
    \big((\log f)'(t) - \Phi(t+)\big) \, dt \\
    &\qquad \le -(\log f)'(x_0) 
    + \inf \! \big\{ (\log f)'(s) - \Phi(s): 
    s \in \ac((\log f)') \text{ and } x < s < y \big\} \\
    &\qquad \le -(\log f)'(x_0) 
    + \frac{1}{y - x} \int_{x}^{y} 
    \big((\log f)'(t) - \Phi(t)\big) \, dt
    = \frac{\log g(y) - \log g(x)}{y - x}.
\end{align*}
\endgroup
This proves that $\log g$ is concave on $(x_0, b)$. Furthermore, since
\begin{equation*}
    \lim_{x \downarrow x_0} \frac{\log g(x) - \log g(x_0)}{x - x_0} 
    = - \lim_{x \downarrow x_0} \frac{1}{x - x_0} 
    \int_{x_0}^{x} \Phi(t) \, dt
    = -\Phi(x_0+) \le 0,
\end{equation*}
$\log g$ is monotonically decreasing on $(x_0, b)$. A similar argument 
shows that $\log g$ is concave and monotonically increasing on $(a, x_0)$.

Since $\log g$ is concave on $(a, x_0)$ and $(x_0, b)$, monotonically 
increasing on $(a, x_0)$, monotonically decreasing on $(x_0, b)$, and 
continuous at $x_0$, the following lemma implies that $g$ is log-concave 
on $(a, b)$. The proof of this lemma is given after the present proof.

\begin{lemma}\label{lemma:concave-concatenation}
    Suppose $\phi:(a, b) \to \R$ and $x_0 \in (a, b)$. Assume that 
    $\phi$ is concave on $(a, x_0)$ and on $(x_0, b)$. Assume further 
    that $\phi$ is monotonically increasing on $(a, x_0)$, monotonically 
    decreasing on $(x_0, b)$, and continuous at $x_0$. Then, $\phi$ is 
    concave on $(a, b)$.
\end{lemma}

Since $g$ is continuous on $I(a, b)$, it follows that $g$ is log-concave 
on the entire support $I(a, b)$.

It only remains to show that the essential variation of $(\log h)'$ is 
finite on $(a, b)$. By definition, $(\log h)' = (\log f)'(x_0) + \Phi$ 
almost everywhere on $(a, b)$. Hence, 
\begingroup
\allowdisplaybreaks
\begin{align*}
    &\essV((\log h)'; (a, b)) = \essV(\Phi; (a, b)) 
    = \sup_{\substack{a < t_1 < \cdots < t_{m + 1} < b \\
    t_k \in \ac(\Phi)}} 
    \big\{\Phi(t_{m + 1}) - \Phi(t_1)\big\} \\
    &\qquad = \lim_{t_{m + 1} \uparrow b} \Phi(t_{m + 1}) 
    - \lim_{t_1 \downarrow a} \Phi(t_1)
    = \essV^+((\log f)'; (a, x_0)) 
    + \essV^+((\log f)'; (x_0, b)) \\
    &\qquad \le \essV^+((\log f)'; (a, b)) < \infty,
\end{align*}
\endgroup
where $\ac(\Phi)$ denotes the set of points in $(a, b)$ at which 
$\Phi$ is approximately continuous. Here, the third equality follows 
from the fact that $\Phi$ is monotonically increasing and approximately 
continuous almost everywhere on $(a, b)$. 

\textbf{Step 3:} We now prove \eqref{vf_alt}. In Step 1, we showed that
\begin{equation*}
    \essV((\log h)'; (a, b)) \ge \essV^+((\log f)'; (a, b))
\end{equation*}
for every representation of $f$ as in \eqref{eq:decomposition-fnlc}.
In Step 2, we constructed a representation for which 
\begin{equation*}
    \essV((\log h)'; (a, b)) \le \essV^+((\log f)'; (a, b)).
\end{equation*}
Combining these two observations immediately yields \eqref{vf_alt}.
\end{proof}

\begin{proof}[Proof of Lemma \ref{lemma:concave-concatenation}]
By the continuity of $\phi$ at $x_0$, the concavity of $\phi$ on 
$(a, x_0)$ and on $(x_0, b)$ extends to the concavity of $\phi$ on 
$(a, x_0]$ and on $[x_0, b)$. Moreover, since $\phi$ is monotonically 
increasing on $(a, x_0)$ and monotonically decreasing on $(x_0, b)$, we 
have that $\phi(x_0) \ge \phi(x)$ for all $x \in (a, b)$.

Now, suppose $x < x_0 < y$ and $z = (1 - \lambda)y + \lambda x$ for some 
$\lambda \in (0, 1)$. By symmetry, we may assume without loss of 
generality that $z > x_0$. Since $\phi$ is concave on $[x_0, b)$, we 
have
\begin{equation*}
    \phi(z) \ge (1 - \eta) \phi(y) 
    + \eta \phi(x_0),
\end{equation*}
where $\eta = (y - z)/(y - x_0)$. Because $x_0 \ge x$, we have 
$\eta \ge (y - z)/(y - x) = \lambda$. Using 
$\phi(x_0) \ge \max(\phi(x), \phi(y))$, we thus obtain
\begin{equation*}
    \phi(z) \ge \phi(y) + \eta (\phi(x_0) - \phi(y)) 
    \ge \phi(y) + \lambda (\phi(x_0) - \phi(y)) 
    \ge (1 - \lambda) \phi(y) + \lambda \phi(x).
\end{equation*}
This proves that $\phi$ is concave on $(a, b)$.
\end{proof}

\subsubsection{Proof of Proposition \ref{prop:reduction-to-tildeFnlc}}
\begin{proof}[Proof of Proposition \ref{prop:reduction-to-tildeFnlc}]
    Suppose $f \in \Fnlc$, and assume that $f(x_1) > 0$ and $f(x_n) > 0$. 
    
    We first show that if $\supp(f) \neq [x_1, x_n]$, then 
    there exists $\widetilde{f} \in \Fnlc$ with 
    $\supp(\widetilde{f}) = [x_1, x_n]$ such that 
    $\compl(\widetilde{f}) \le \compl(f)$ and 
    $\widetilde{f}(x_i) > f(x_i)$, $i = 1, \dots, n$. Assume 
    that $\supp(f) \neq [x_1, x_n]$, and define 
    $\widetilde{f}: \R \to \R_{\ge 0}$ by 
    \begin{equation*}
        \widetilde{f}(x) = 
        \begin{cases}
            f(x) / \int_{x_1}^{x_n} f(t) \, dt 
            & \text{if } x \in [x_1, x_n], \\
            0 & \text{otherwise.}
        \end{cases}
    \end{equation*}
    Then, $\widetilde{f} \in \Fnlc$, and $\widetilde{f}(x_i) > f(x_i)$ 
    for each $i = 1, \dots, n$, since 
    \begin{equation*}
        \int_{x_1}^{x_n} f(t) \, dt 
        < \int_{\supp(f)} f(t) \, dt = 1.
    \end{equation*} 
    Moreover, 
    \begin{equation*}
        \compl(\widetilde{f}) = \essV^+((\log \widetilde{f})'; (x_1, x_n))
        = \essV^+((\log f)'; (x_1, x_n)) \le \compl(f).
    \end{equation*}

    By the preceding argument, it suffices to consider the case where 
    $\supp(f) = [x_1, x_n]$. If $f \in \tildeFnlc$, we can simply take 
    $\widetilde{f} = f$. We therefore assume that $f \notin \tildeFnlc$. 
    By Proposition~\ref{prop:alternative-charac-fnlc}, there exist 
    continuous log-concave and log-convex functions 
    $g, h: [x_1, x_n] \to \R_{> 0}$, respectively, with 
    \begin{equation*}
        \essV((\log h)'; (x_1, x_n)) = \compl(f) < \infty
    \end{equation*}
    such that \eqref{eq:decomposition-fnlc} holds. Since 
    $f \notin \tildeFnlc$, we necessarily have
    \begin{equation*}
        \essV((\log g)'; (x_1, x_n)) = \infty.
    \end{equation*}
        
    Define $\widetilde{g}: [x_1, x_n] \to \R_{> 0}$ so that 
    $\log \widetilde{g}$ is the piecewise linear function interpolating 
    the points $(x_i, \log g(x_i))$, $i = 1, \dots, n$. Since $g$ is 
    log-concave, the graph of $\log \widetilde{g}$ lies below that of 
    $\log g$, and hence, $\widetilde{g}(x) \le g(x)$ for all 
    $x \in [x_1, x_n]$. Moreover, since $\log \widetilde{g}$ is 
    piecewise linear and concave, we have
    \begin{equation*}
        \essV((\log \widetilde{g})'; (x_1, x_n)) 
        = \frac{\log g(x_2) - \log g(x_1)}{x_2 - x_1} 
        - \frac{\log g(x_n) - \log g(x_{n - 1})}{x_n - x_{n - 1}} 
        < \infty.
    \end{equation*} 
    Since $(\log g)'$ has infinite essential variation whereas 
    $(\log \widetilde{g})'$ has finite essential variation, we must have 
    $\widetilde{g} \neq g$. Consequently,
    \begin{equation*}
        \int_{x_1}^{x_n} \widetilde{g}(t) h(t) \, dt 
        < \int_{x_1}^{x_n} g(t) h(t) \, dt.
    \end{equation*}

    Now, define $\widetilde{f}: \R \to \R_{\ge 0}$ by 
    \begin{equation*}
        \widetilde{f}(x) = 
        \begin{cases}
            \widetilde{g}(x) h(x) 
            / \int_{x_1}^{x_n} \widetilde{g}(t) h(t) \, dt 
            & \text{if } x \in [x_1, x_n], \\
            0 & \text{otherwise.}
        \end{cases}
    \end{equation*}
    Then, $\widetilde{f} \in \tildeFnlc$ by construction, and for each 
    $i = 1, \dots, n$,
    \begin{equation*}
        \widetilde{f}(x_i) 
        = \frac{\widetilde{g}(x_i) h(x_i)}{\int_{x_1}^{x_n} 
        \widetilde{g}(t) h(t) \, dt} 
        > \frac{g(x_i) h(x_i)}{\int_{x_1}^{x_n} 
        g(t) h(t) \, dt} = f(x_i).
    \end{equation*}
    Moreover, since
    \begin{equation*}
        \widetilde{f}(x) \ \propto \ \widetilde{g}(x) h(x), 
        \quad x \in [x_1, x_n],
    \end{equation*}
    we have 
    \begin{equation*}
        \compl(\widetilde{f}) \le \essV((\log h)'; (x_1, x_n)) 
        = \compl(f).
    \end{equation*}

    Combining these two cases completes the proof.
\end{proof}

\subsubsection{Proof of Proposition \ref{prop:representation-gnlc}}
We use the following two results to prove 
Proposition~\ref{prop:representation-gnlc}. 
Lemma~\ref{lem:convex-to-measure} shows that every log-concave function 
on a compact interval satisfying suitable boundary conditions can be 
represented as in \eqref{eq:representation-tildeFnlc} with some finite 
(nonnegative) Borel measure on the same interval. 
Lemma~\ref{lem:equivalence-of-measures} characterizes when two finite 
signed Borel measures induce the same function of the form 
\eqref{eq:representation-tildeFnlc} up to a constant factor.

\begin{lemma}\label{lem:convex-to-measure}
    Suppose $f$ is a log-concave function on $[a, b]$ satisfying
    \begin{equation*}
        \lim_{t \downarrow a} \frac{\log f(t) - \log f(a)}{t - a} < \infty
        \quad \text{ and } \quad
        \lim_{t \uparrow b} \frac{\log f(b) - \log f(t)}{b - t} > -\infty.
    \end{equation*}
    Then, there exists a finite Borel measure $\nu$ on $[a, b]$ such that
    \begin{equation*}
        f(x) \ \propto \ 
        \exp \! \Big(\! - \int |x - s| \, d\nu(s)\Big),
        \quad x \in [a, b].
    \end{equation*}
\end{lemma}

\begin{lemma}\label{lem:equivalence-of-measures}
    Suppose $\nu$ and $\mu$ are finite signed Borel measures on $[a, b]$. 
    Then, 
    \begin{equation*}
        \exp \! \Big(\! -\int |x - s| \, d\nu(s)\Big) 
        \ \propto \ 
        \exp \! \Big(\! -\int |x - s| \, d\mu(s)\Big),
        \quad x \in [a, b]
    \end{equation*}
    if and only if 
    \begin{equation}\label{eq:equivalence-of-measures}
        \nu|_{(a, b)} = \mu|_{(a, b)} 
        \quad \text{and} \quad
        \nu(\{a\}) - \nu(\{b\}) = \mu(\{a\}) - \mu(\{b\}).
    \end{equation}
\end{lemma}

\begin{proof}[Proof of Proposition \ref{prop:representation-gnlc}]
\textbf{Step 1:} There exists a finite signed Borel measure $\mu$ on 
$[a, b]$ such that \eqref{eq:representation-tildeFnlc} holds.

Suppose $f \in \tildeFnlc$ and $\supp(f) = [a, b]$. Let 
$g: [a, b] \to \R_{> 0}$ and $h: [a, b] \to \R_{> 0}$ be 
continuous log-concave and log-convex functions with 
\begin{equation*}
    \essV((\log g)'; (a, b)) < \infty 
    \quad \text{ and } \quad
    \essV((\log h)'; (a, b)) < \infty
\end{equation*}
such that 
\begin{equation*}
    f(x) \ \propto \ g(x) h(x), \quad x \in [a, b].
\end{equation*}

Fix $t \in (a, b)$. Since $\log g$ is concave and $(\log g)'$ has 
finite essential variation on $(a, b)$, for every $s \in (a, t)$, 
\begin{equation*}
    \frac{\log g(t) - \log g(s)}{t - s} 
    \le \sup \! \big\{(\log g)'(x) : x \in (a, b), 
    (\log g)'(x) \text{ exists}\big\} < \infty.
\end{equation*}
Since $\log g$ is continuous at $a$, letting $s \downarrow a$ yields
\begin{equation*}
    \frac{\log g(t) - \log g(a)}{t - a} 
    \le \sup \! \big\{(\log g)'(x) : x \in (a, b), 
    (\log g)'(x) \text{ exists}\big\} < \infty.
\end{equation*}
Hence, we have
\begin{equation*}
    \lim_{t \downarrow a} \frac{\log g(t) - \log g(a)}{t - a} < \infty.
\end{equation*}
A similar argument shows that
\begin{equation*}
    \lim_{t \uparrow b} \frac{\log g(b) - \log g(t)}{b - t} > -\infty.
\end{equation*}

It follows from Lemma~\ref{lem:convex-to-measure} that there exists a 
finite Borel measure $\mu_1$ on $[a, b]$ such that 
\begin{equation*}
    g(x) \ \propto \ \exp \! \Big(\! - \int |x - s| \, d\mu_1(s)\Big), 
    \quad x \in [a, b].
\end{equation*}
By a similar argument, it can be shown that there exists a 
finite Borel measure $\mu_2$ on $[a, b]$ such that 
\begin{equation*}
    h(x) \ \propto \ \exp \! \Big( \int |x - s| \, d\mu_2(s)\Big), 
    \quad x \in [a, b].
\end{equation*}
Define a finite signed Borel measure $\mu$ on $[a, b]$ by 
$\mu = \mu_1 - \mu_2$. Then, 
\begin{equation*}
    f(x) \ \propto \ \exp \! \Big(\! -\int |x - s| \, d\mu(s)\Big), 
    \quad x \in [a, b],
\end{equation*}
which establishes \eqref{eq:representation-tildeFnlc}.

\textbf{Step 2:} There exists a unique finite signed Borel measure $\nu$ 
on $[a, b]$ satisfying \eqref{eq:nu-boundary-conditions} such that 
\eqref{eq:representation-tildeFnlc} holds.

Let $\mu$ be a finite signed Borel measure on $[a, b]$ such that 
\eqref{eq:representation-tildeFnlc} holds. Define a finite signed Borel 
measure $\nu$ on $[a, b]$ by
\begin{equation}\label{eq:unique-nu-construction}
    \nu|_{(a, b)} = \mu|_{(a, b)}, \
    \nu(\{a\}) = \max(\mu(\{a\}) - \mu(\{b\}), 0), \ \text{and} \
    \nu(\{b\}) = \max(\mu(\{b\}) - \mu(\{a\}), 0).
\end{equation}
Clearly, $\nu$ satisfies \eqref{eq:nu-boundary-conditions}. Moreover, 
\begin{equation*}
    \nu(\{a\}) - \nu(\{b\}) = \mu(\{a\}) - \mu(\{b\}),
\end{equation*}
and thus, Lemma~\ref{lem:equivalence-of-measures} implies that 
\eqref{eq:representation-tildeFnlc} also holds with $\nu$ in place of 
$\mu$.

To prove uniqueness, suppose $\nu$ satisfies 
\eqref{eq:nu-boundary-conditions} and 
\eqref{eq:representation-tildeFnlc}. Then, by 
Lemma~\ref{lem:equivalence-of-measures} again, 
\eqref{eq:unique-nu-construction} must hold. Hence, $\nu$ is uniquely 
determined.

\textbf{Step 3:} We now prove the converse statement and 
\eqref{eq:complexity-in-terms-of-nu}.

Let $\nu$ be a finite signed Borel measure on $[a, b]$, and define 
\begin{equation*}
    f(x) = \frac{\exp(- \int |x - s| \, d\nu(s))}{
    \int_a^b \exp(- \int |t - s| \, d\nu(s)) \, dt}, 
    \quad x \in [a, b],
\end{equation*}
and set $f(x) = 0$ outside $[a, b]$. Since $\nu$ is finite and $[a, b]$ 
is compact, the normalizing constant is finite and strictly positive. 
Thus, $f$ is a well-defined density with support $[a, b]$.

Let $\nu = \nu^+ - \nu^-$ be the Jordan decomposition of $\nu$, and define
$g, h: [a, b] \to \R_{> 0}$ by 
\begin{equation*}
    g(x) = \exp \! \Big( \! -\int |x - s| \, d\nu^+(s)\Big), 
    \quad x \in [a, b],
\end{equation*}
and
\begin{equation*}
    h(x) = \exp \! \Big( \int |x - s| \, d\nu^-(s)\Big), 
    \quad x \in [a, b].
\end{equation*}
Then, $g$ and $h$ are continuous log-concave and log-convex 
functions, respectively, and 
\begin{equation*}
    f(x) \ \propto \ g(x) h(x), \quad x \in [a, b].
\end{equation*}

Now, observe that, for $x \in [a, b]$,
\begingroup
\allowdisplaybreaks
\begin{align*}
    \log h(x) &= \int |x - s| \, d\nu^-(s)
    = \int_{[a, x]} (x - s) \, d\nu^-(s)
    + \int_{(x, b]} (s - x) \, d\nu^-(s) \\
    &= \int_{[a, x]} \int_{[s, x]} 1 \, dt \, d\nu^-(s)
    + \int_{(x, b]} \int_{[x, s)} 1 \, dt \, d\nu^-(s) \\
    &= \int_{[a, x]} \int_{[a, t]} 1 \, d\nu^-(s) \, dt 
    + \int_{[x, b)} \int_{(t, b]} 1 \, d\nu^-(s) \, dt
    = \int_{[a, x]} \nu^-([a, t]) \, dt 
    + \int_{[x, b)} \nu^-((t, b]) \, dt,
\end{align*}
\endgroup
where the second-to-last equality follows from Fubini's theorem.
Thus, by the Lebesgue differentiation theorem (see, e.g., 
\cite[Theorem 7.11]{Rudin:87book}), 
\begin{equation*}
    (\log h)'(x) = \nu^-([a, x]) - \nu^-((x, b]) 
    = -\nu^-([a, b]) + 2 \nu^-([a, x]),
\end{equation*}
almost everywhere on $(a, b)$. Consequently, by the invariance of 
essential variation under modification on sets of Lebesgue measure zero, 
\begin{equation*}
    \essV((\log h)'; (a, b)) 
    = 2 \essV(\nu^-([a, \cdot]); (a, b))
    = 2 \nu^-((a, b)),
\end{equation*}
where the last equality follows from the fact that the function 
$x \mapsto \nu^-([a, x])$ is monotonically increasing and approximately 
continuous almost everywhere on $(a, b)$.

A similar argument with $g$ in place of $h$ shows that
\begin{equation*}
    \essV((\log g)'; (a, b)) 
    = 2 \nu^+((a, b)).
\end{equation*}
Since $\nu$ is a finite signed Borel measure, both quantities are 
finite. Hence, by Proposition~\ref{prop:alternative-charac-fnlc} and the 
definition of $\tildeFnlc$, we have $f \in \tildeFnlc$. Moreover, by 
Proposition~\ref{prop:alternative-charac-fnlc},
\begin{equation}\label{eq:compl-f-le-2-nu-minus}
    \compl(f) \le \essV((\log h)'; (a, b)) = 2 \nu^-((a, b)).
\end{equation}
We also have
\begin{equation*}
    \essV((\log f)'; (a, b)) 
    \le \essV((\log g)'; (a, b)) + \essV((\log h)'; (a, b)) < \infty.
\end{equation*}

Next, let $\widetilde{g}: [a, b] \to \R_{\ge 0}$ and 
$\widetilde{h}: [a, b] \to \R_{> 0}$ be continuous 
log-concave and log-convex functions, respectively, satisfying
\begin{equation*}
    \essV((\log \widetilde{h})'; (a, b)) < \infty,
\end{equation*}
and suppose that they yield another representation of $f$ as in 
\eqref{eq:decomposition-fnlc}. Since $f$ is strictly positive on 
$[a, b]$, so is $\widetilde{g}$. Moreover, since $(\log f)'$ has finite 
essential variation, we have
\begin{equation*}
    \essV((\log \widetilde{g})'; (a, b))  
    \le \essV((\log f)'; (a, b)) + \essV((\log \widetilde{h})'; (a, b)) 
    < \infty.
\end{equation*}
Hence, by the same argument as in Step~1, there exist finite Borel 
measures $\mu_1, \mu_2$ on $[a, b]$ such that
\begin{equation*}
    \widetilde{g}(x) \ \propto \ 
    \exp \! \Big( \! -\int |x - s| \, d\mu_1(s)\Big), 
    \quad x \in [a, b],
\end{equation*}
and
\begin{equation*}
    \widetilde{h}(x) \ \propto \ 
    \exp \! \Big( \! \int |x - s| \, d\mu_2(s)\Big), 
    \quad x \in [a, b].
\end{equation*}
Let $\mu = \mu_1 - \mu_2$. Then, 
\begin{equation*}
    f(x) \ \propto \ 
    \exp \! \Big( \! -\int |x - s| \, d\mu(s)\Big), 
    \quad x \in [a, b],
\end{equation*}
so $\mu$ provides another representation of $f$ of the form
\eqref{eq:representation-tildeFnlc}. 
    
By Lemma~\ref{lem:equivalence-of-measures}, $\nu$ and $\mu$ must 
agree on $(a, b)$; namely,
\begin{equation*}
    \nu|_{(a, b)} = \mu|_{(a, b)}.
\end{equation*}
Moreover, a similar argument to that used above gives
\begin{equation*}
    \essV((\log \widetilde{h})'; (a, b)) 
    = 2 \mu_2((a, b)).
\end{equation*}
Since $\mu = \mu_1 - \mu_2$, we have $\mu^- \le \mu_2$, where 
$\mu^-$ denotes the negative part of $\mu$ in its Jordan decomposition. 
It follows that
\begin{equation*}
    \essV((\log \widetilde{h})'; (a, b)) 
    = 2 \mu_2((a, b)) \ge 2 \mu^-((a, b)) 
    = 2 \nu^-((a, b)).
\end{equation*}
Because this inequality holds for every representation of $f$ as in 
\eqref{eq:decomposition-fnlc}, taking the infimum over all such 
representations and applying 
Proposition~\ref{prop:alternative-charac-fnlc} yields
\begin{equation*}
    \compl(f) \ge 2 \nu^-((a, b)).
\end{equation*}
Combining this with \eqref{eq:compl-f-le-2-nu-minus}, we conclude that
\begin{equation*}
    \compl(f) = 2 \nu^-((a, b)).
\end{equation*}
\end{proof}

\subsection{Proofs of Results in Appendix \ref{pf:class}}

\subsubsection{Proof of Lemma \ref{lem:convex-to-measure}}
To prove Lemma~\ref{lem:convex-to-measure}, we use the following 
standard result from \citet{aistleitner2015functions} relating 
monotonically increasing right-continuous functions on a compact 
interval to finite Borel measures on the same interval.

\begin{theorem}[Theorem 3 of \citet{aistleitner2015functions}]
\label{thm:aistleitner}
    Suppose $\phi: [a, b] \to \R$ is monotonically increasing and 
    right-continuous. Then, there exists a finite Borel measure $\mu$ 
    on $(a, b]$ such that
    \begin{equation*}
        \phi(x) - \phi(a) = \mu((a, x]),
        \quad x \in [a, b].
    \end{equation*}
\end{theorem}

\begin{proof}[Proof of Lemma \ref{lem:convex-to-measure}]
By the log-concavity of $f$ and the boundary conditions of the lemma,
\begin{equation*}
    -\infty <
    \lim_{t \uparrow b} \frac{\log f(b) - \log f(t)}{b - t} 
    \le \frac{\log f(y) - \log f(x)}{y - x} 
    \le \lim_{t \downarrow a} \frac{\log f(t) - \log f(a)}{t - a}
    < \infty
\end{equation*}
for every $a \le x < y \le b$. Hence, $\log f$ is absolutely continuous 
on $[a, b]$. By the fundamental theorem of calculus, $(\log f)'$ exists 
almost everywhere (with respect to the Lebesgue measure) on $(a, b)$, 
and 
\begin{equation}\label{eq:logf-fundamental-calculus}
    \log f(x) - \log f(a) = \int_{a}^{x} (\log f)'(t) \, dt,
    \quad x \in [a, b].
\end{equation}

The log-concavity of $f$ also implies that
\begingroup
\allowdisplaybreaks
\begin{align*}
    &\inf \! \big\{(\log f)'(t) : a < t < x, 
    (\log f)'(t) \text{ exists}\big\} 
    \ge \sup \! \big\{(\log f)'(t) : x < t < b, 
    (\log f)'(t) \text{ exists}\big\} \\
    &\quad
    \ge \inf \! \big\{(\log f)'(t) : a < t < y, 
    (\log f)'(t) \text{ exists}\big\} 
    \ge \sup \! \big\{(\log f)'(t) : y < t < b, 
    (\log f)'(t) \text{ exists}\big\}
\end{align*}
\endgroup
for every $a < x < y < b$. It follows that
\begin{equation*}
    \inf \! \big\{(\log f)'(t) : a < t < x, 
    (\log f)'(t) \text{ exists}\big\} 
    = \sup \! \big\{(\log f)'(t) : x < t < b, 
    (\log f)'(t) \text{ exists}\big\}
\end{equation*}
for every $x \in (a, b)$ except at most countably many points.
Moreover, for every $x \in (a, b)$,
\begingroup
\allowdisplaybreaks
\begin{align*}
    &\inf \!\big\{(\log f)'(t) : a < t < x, 
    (\log f)'(t) \text{ exists}\big\} 
    \ge \lim_{h \downarrow 0} 
    \frac{1}{h} \big(\log f(x) - \log f(x - h)\big) \\
    &\quad \ge \lim_{h \downarrow 0} 
    \frac{1}{h} \big(\log f(x + h) - \log f(x)\big)
    \ge \sup \! \big\{(\log f)'(t) : x < t < b, 
    (\log f)'(t) \text{ exists}\big\}.
\end{align*}
\endgroup
Hence,
\begin{equation*}
    (\log f)'(x) = \sup \! \big\{(\log f)'(t) : x < t < b, 
    (\log f)'(t) \text{ exists}\big\}
\end{equation*}
for every $x \in (a, b)$ except at most countably many points.
Define $\phi: [a, b] \to \R$ by
\begin{equation*}
    \phi(x) = \sup \! \big\{(\log f)'(t) : x < t < b, 
    (\log f)'(t) \text{ exists}\big\}, 
    \quad x \in [a, b),
\end{equation*}
and 
\begin{equation*}
    \phi(b) = \lim_{t \uparrow b} \frac{\log f(b) - \log f(t)}{b - t}.
\end{equation*}
By construction, $\phi$ is monotonically decreasing, right-continuous, 
and 
\begin{equation}\label{eq:logf-derivative-and-phi}
    \phi(x) = (\log f)'(x)
\end{equation}
for $x \in (a, b)$ almost everywhere.

Since $\phi$ is monotonically decreasing and right-continuous, by 
Theorem~\ref{thm:aistleitner}, there exists a finite Borel measure $\mu$ 
on $(a, b]$ such that
\begin{equation*}
    \phi(x) - \phi(a) = -\mu((a, x]),
    \quad x \in [a, b].
\end{equation*}
Define a finite Borel measure $\nu$ on $[a, b]$ by
\begin{equation*}
    \nu|_{(a, b)} = \frac{1}{2} \mu|_{(a, b)}, \
    \nu(\{a\}) = \max\!\big( \! -\phi(a) + \mu((a, b))/2, 0\big), \
    \text{and} \
    \nu(\{b\}) = \max\!\big(\phi(a) - \mu((a, b))/2, 0\big).
\end{equation*}
Then, for every $x \in (a, b)$, we have
\begingroup
\allowdisplaybreaks
\begin{align*}
    \phi(x) &= \phi(a) - \mu((a, x]) 
    = \nu(\{b\}) - \nu(\{a\}) + \frac{1}{2} \mu((a, b)) - \mu((a, x]) \\
    &= \nu(\{b\}) - \nu(\{a\}) + \nu((a, b)) - 2\nu((a, x]) 
    = -\nu([a, x]) + \nu((x, b]).
\end{align*}
\endgroup
Combining this with \eqref{eq:logf-fundamental-calculus} and 
\eqref{eq:logf-derivative-and-phi}, we obtain
\begingroup
\allowdisplaybreaks
\begin{align*}
    &\log f(x) - \log f(a) = \int_{a}^{x} (\log f)'(t) \, dt 
    = \int_{a}^{x} \phi(t) \, dt 
    = -\int_{a}^{x} \nu([a, t]) \, dt 
    + \int_{a}^{x} \nu((t, b]) \, dt \\
    &\qquad= -\int_{[a, x]} \int_{[a, t]} 1 \, d\nu(s) \, dt 
    - \int_{[x, b)} \int_{(t, b]} 1 \, d\nu(s) \, dt 
    + \int_{a}^{b} \nu((t, b]) \, dt \\
    &\qquad= -\int_{[a, x]} (x - s) \, d\nu(s) 
    - \int_{(x, b]} (s - x) \, d\nu(s) 
    + \int_{a}^{b} \nu((t, b]) \, dt 
    = -\int |x - s| \, d\nu(s) + \int_{a}^{b} \nu((t, b]) \, dt
\end{align*}
\endgroup
for every $x \in [a, b]$. Here, the second-to-last equality is a 
consequence of Fubini's theorem. Exponentiating both sides, we conclude 
that
\begin{equation*}
    f(x) \ \propto \ 
    \exp \! \Big( \! -\int |x - s| \, d\nu(s)\Big),
    \quad x \in [a, b].
\end{equation*}
\end{proof}

\subsubsection{Proof of Lemma \ref{lem:equivalence-of-measures}}
\begin{proof}[Proof of Lemma \ref{lem:equivalence-of-measures}]
Suppose $\nu$ and $\mu$ are finite signed Borel measures on $[a, b]$ 
for which the two exponentials are proportional on $[a, b]$. Then, for 
$a \le x < y \le b$, 
\begin{equation*}
    \int \big(|y - s| - |x - s|\big) \, d\nu(s)
    = \int \big(|y - s| - |x - s|\big) \, d\mu(s).
\end{equation*}
Since
\begin{equation*}
    |y - s| - |x - s| = 
    \begin{cases}
        y - x & \text{if } s \le x, \\
        x + y - 2s & \text{if } x < s < y, \\
        x - y & \text{if } s \ge y,
    \end{cases}
\end{equation*}
we have
\begin{equation*}
    \lim_{y \downarrow x} \frac{1}{y - x} 
    \int \big(|y - s| - |x - s|\big) \, d\nu(s) 
    = \nu([a, x]) - \nu((x, b]) 
    + 2 \lim_{y \downarrow x} \frac{1}{y - x} 
    \int_{(x, y)} (y - s) \, d\nu(s).
\end{equation*}
Because
\begin{equation*}
    \bigg|\frac{1}{y - x} \int_{(x, y)} (y - s) \, d\nu(s)\bigg|
    \le \frac{1}{y - x} \int_{(x, y)} (y - s) \, d|\nu|(s) 
    \le |\nu|((x, y)),
\end{equation*}
it follows that
\begin{equation*}
    \lim_{y \downarrow x} \frac{1}{y - x} 
    \int \big(|y - s| - |x - s|\big) \, d\nu(s)
    = \nu([a, x]) - \nu((x, b]). 
\end{equation*}
Applying the same argument to $\mu$, we obtain
\begin{equation}\label{eq:nu-mu-equal-on-intervals-1}
    \nu([a, x]) - \nu((x, b])
    = \mu([a, x]) - \mu((x, b])
\end{equation}
for every $x \in [a, b)$. Subtracting 
\eqref{eq:nu-mu-equal-on-intervals-1} at $x$ from the same identity 
at $y$, where $a \le x < y < b$, gives
\begin{equation}\label{eq:nu-mu-equal-on-intervals-2}
    \nu((x, y]) = \mu((x, y]).
\end{equation}

Equation~\eqref{eq:nu-mu-equal-on-intervals-2} implies that $\nu$ and 
$\mu$ agree on all intervals of the form $(x, y)$, $(x, y]$, $[x, y)$, 
and $[x, y]$ with $a < x \le y < b$. Since these intervals form a 
$\pi$-system generating the Borel $\sigma$-algebra on $(a, b)$, 
Dynkin's $\pi-\lambda$ theorem yields 
\begin{equation*}
    \nu|_{(a, b)} = \mu|_{(a, b)}.
\end{equation*}
Combining this with \eqref{eq:nu-mu-equal-on-intervals-1}, we obtain
\begin{equation*}
    \nu(\{a\}) - \nu(\{b\}) = \mu(\{a\}) - \mu(\{b\}).
\end{equation*}

Conversely, suppose $\nu$ and $\mu$ are two finite signed Borel measures 
on $[a, b]$ satisfying \eqref{eq:equivalence-of-measures}. Then, for 
every $x \in [a, b]$,
\begin{equation*}
    -\int |x - s| \, d\nu(s) 
    = -\int_{(a, b)} |x - s| \, d\nu(s) 
    + (\nu(\{b\}) - \nu(\{a\})) x - b \nu(\{b\}) + a \nu(\{a\}).
\end{equation*}
Since $\nu|_{(a, b)} = \mu|_{(a, b)}$ and 
$\nu(\{b\}) - \nu(\{a\}) = \mu(\{b\}) - \mu(\{a\})$, it follows that
\begin{equation*}
    -\int |x - s| \, d\nu(s) + \int |x - s| \, d\mu(s)
    = - b \nu(\{b\}) + a \nu(\{a\}) + b \mu(\{b\}) - a \mu(\{a\}),
\end{equation*}
which is constant in $x \in [a, b]$. Hence, the two exponentials are 
proportional on $[a, b]$.
\end{proof}

\subsection{Proofs of Results in Section \ref{examples}}\label{pf:examples}

We begin with two auxiliary lemmas that will be used repeatedly in the 
proofs below. The first provides differentiation identities for mixtures 
with smooth components, while the second establishes an upper bound on 
the essential positive variation of the log-density derivative of 
location-scale mixtures of log-concave densities, without requiring 
differentiability of the component log-densities. Their proofs are given 
in Appendices~\ref{pf:mixture-derivative-expressions} and 
\ref{pf:variation-bound-log-concave-mixtures}, respectively.

\begin{lemma}\label{lem:mixture-derivative-expressions}
    Let $I$ be an open interval in $\R$, and let $G$ be a probability 
    distribution on a measurable space $\Theta$. Suppose that, for every 
    $x \in I$, the function $\theta \mapsto k_{\theta}(x)$ is measurable 
    and that, for $G$-almost every $\theta \in \Theta$, the function 
    $k_{\theta}: I \to (0, \infty)$ is continuously differentiable. 
    Assume that, for every compact subinterval $K \subset I$, there 
    exists a $G$-integrable function $D_K$ such that
    \begin{equation}\label{eq:first-derivative-bound-k-theta}
        \sup_{x \in K} (k_{\theta}(x) + |k_{\theta}'(x)|) 
        \le D_K(\theta)
    \end{equation}
    for $G$-almost every $\theta$. Define
    \begin{equation*}
        f_G(x) = \int k_{\theta}(x) \, dG(\theta)
        \quad \text{and} \quad
        S_{\theta}(x) = (\log k_{\theta})'(x),
        \quad x \in I.
    \end{equation*}
    Then, $f_G$ is strictly positive and continuously differentiable on 
    $I$. For each $x \in I$, let $G_x$ denote the probability 
    distribution on $\Theta$ given by 
    \begin{equation*}
        dG_x(\theta) = \frac{k_{\theta}(x)}{f_G(x)} dG(\theta),
    \end{equation*}
    and let $\E_x$, $\var_x$, and $\cov_x$ denote the expectation, 
    variance, and covariance with respect to $G_x$, respectively. Then,
    \begin{equation*}
        (\log f_G)'(x) = \E_x[S_{\theta}(x)],
        \quad x \in I.
    \end{equation*}
    Moreover, for every bounded measurable function 
    $B: \Theta \to \R$, the function $x \mapsto \E_x[B(\theta)]$ is 
    continuously differentiable on $I$, with
    \begin{equation*}
        \frac{d}{dx} \E_x[B(\theta)] 
        = \cov_x(B(\theta), S_{\theta}(x)),
        \quad x \in I.
    \end{equation*}
    If, in addition, $k_{\theta}$ is twice continuously differentiable 
    on $I$ for $G$-almost every $\theta$ and, for every compact 
    subinterval $K \subset I$, there exists a $G$-integrable function 
    $\widetilde{D}_K$ such that 
    \begin{equation}\label{eq:second-derivative-bound-k-theta}
        \sup_{x \in K} \! \Big(|k_{\theta}''(x)| 
        + \frac{(k_{\theta}'(x))^2}{k_{\theta}(x)}\Big)
        \le \widetilde{D}_K(\theta)
    \end{equation}
    for $G$-almost every $\theta$, then $f_G$ is twice continuously 
    differentiable on $I$, and
    \begin{equation*}
        (\log f_G)''(x) = \E_x[S_{\theta}'(x)] + \var_x(S_{\theta}(x)),
        \quad x \in I.
    \end{equation*}
\end{lemma}

In several applications of 
Lemma~\ref{lem:mixture-derivative-expressions}, we consider 
location-scale mixtures of the form 
\begin{equation}\label{eq:f-G-k-mu-sigma}
    f_G(x) = \int k_{\mu, \sigma}(x) \, dG(\mu, \sigma),
    \quad x \in \R,
\end{equation}
where, for a strictly positive density $f$ on $\R$, 
\begin{equation}\label{eq:k-mu-sigma}
    k_{\mu, \sigma}(x) 
    := \frac{1}{\sigma} f\Big(\frac{x - \mu}{\sigma}\Big),
    \quad x \in \R,
\end{equation}
and $G$ is supported on $[a, A] \times [\sigma_-, \infty)$ for some 
$-\infty < a \le A < \infty$ and $\sigma_- > 0$. 

In this setting, condition \eqref{eq:first-derivative-bound-k-theta} is 
automatically satisfied if $f$ is continuously differentiable on $\R$, 
and \eqref{eq:second-derivative-bound-k-theta} is also satisfied 
if $f$ is twice continuously differentiable on $\R$. Indeed, for every 
$M > 0$, every $x \in [-M, M]$, and every 
$(\mu, \sigma) \in [a, A] \times [\sigma_-, \infty)$, we have
\begin{equation*}
    \Big|\frac{x - \mu}{\sigma}\Big| 
    \le \frac{M + \max(|a|, |A|)}{\sigma_-} =: M_0.
\end{equation*}
Consequently, for $j = 0, 1, 2$, whenever $f^{(j)}$ exists and is 
continuous on $\R$, we have
\begin{equation*}
    |k_{\mu, \sigma}^{(j)}(x)| 
    = \frac{1}{\sigma^{j + 1}} 
    \Big|f^{(j)}\Big(\frac{x - \mu}{\sigma}\Big)\Big| 
    \le \frac{1}{\sigma_-^{j + 1}} 
    \sup_{|u| \le M_0} |f^{(j)}(u)| 
    < \infty,
    \quad x \in [-M, M],
\end{equation*}
where $f^{(0)} := f$. Moreover, if $f$ is continuously differentiable 
on $\R$, then 
\begin{equation*}
    \frac{(k_{\mu, \sigma}'(x))^2}{k_{\mu, \sigma}(x)} 
    = \frac{1}{\sigma^3} 
    \frac{(f'((x - \mu)/\sigma))^2}{f((x - \mu)/\sigma)} 
    \le \frac{1}{\sigma_-^3} 
    \frac{\sup_{|u| \le M_0} |f'(u)|^2}{\inf_{|u| \le M_0} f(u)}
    < \infty,
    \quad x \in [-M, M],
\end{equation*}
where the last inequality follows from the strict positivity and 
continuity of $f$ on $[-M_0, M_0]$. These bounds hold uniformly over 
$x \in [-M, M]$ and the mixing parameters $(\mu, \sigma)$. Since $G$ is 
a probability distribution, the corresponding conditions in 
Lemma~\ref{lem:mixture-derivative-expressions} are satisfied. 

Consequently, if $f$ is twice continuously differentiable on $\R$, then 
Lemma~\ref{lem:mixture-derivative-expressions} and Fubini's theorem 
imply that $f_G$ is a strictly positive, twice continuously 
differentiable density on $\R$. In particular, $f_G$ satisfies 
conditions~(i)–(iii) of the definition of $\Fnlc$.

If, in addition, $f$ is log-concave, then the log-concavity of the 
component densities $k_{\mu, \sigma}$ and the second-order derivative 
identity in Lemma~\ref{lem:mixture-derivative-expressions} yield
\begin{equation*}
    (\log f_G)''(x) \le \var_x(S_{\mu, \sigma}(x)),
    \quad x \in \R,
\end{equation*}
where $S_{\mu, \sigma} = (\log k_{\mu, \sigma})'$. Therefore, by the 
smooth characterization of $\compl$,
\begin{equation*}
    \compl(f_G) = \int_{\R} ((\log f_G)''(x))_+ \, dx
    \le \int_{\R} \var_x(S_{\mu, \sigma}(x)) \, dx.
\end{equation*}
The next lemma shows that this bound continues to hold without requiring 
differentiability of the component log-densities.

\begin{lemma}\label{lem:variation-bound-log-concave-mixtures}
    Let $f$ be a strictly positive log-concave density on $\R$, and let 
    $\phi$ denote the right derivative of $\log f$. Suppose that $G$ is 
    a probability distribution supported on 
    $[a, A] \times [\sigma_-, \infty)$, where 
    $-\infty < a \le A < \infty$ and $\sigma_- > 0$. Define 
    $k_{\mu, \sigma}$, $f_G$ as in \eqref{eq:k-mu-sigma} and 
    \eqref{eq:f-G-k-mu-sigma}, and let $S_{\mu, \sigma}$ denote the 
    right derivative of $\log k_{\mu, \sigma}$, i.e.,
    \begin{equation*}
        S_{\mu, \sigma}(x) 
        := \frac{1}{\sigma} \phi\Big(\frac{x - \mu}{\sigma}\Big),
        \quad x \in \R.
    \end{equation*}
    Then, $f_G$ is a strictly positive density on $\R$ and satisfies 
    conditions~(i)–(iii) of the definition of $\Fnlc$. For each 
    $x \in \R$, let $G_x$ denote the probability distribution given by 
    \begin{equation*}
        dG_x(\mu, \sigma) 
        = \frac{k_{\mu, \sigma}(x)}{f_G(x)} dG(\mu, \sigma),
    \end{equation*}
    and let $\var_x$ denote the variance with respect to $G_x$. Then,
    \begin{equation*}
        \compl(f_G) = \essV^+((\log f_G)'; \R) 
        \le \int_{\R} \var_x(S_{\mu, \sigma}(x)) \, dx.
    \end{equation*}
    In particular, if the right-hand side of the preceding inequality is 
    finite, then $f_G \in \Fnlc$.
\end{lemma}

\subsubsection{Proof of Example~\ref{ex:gaussian-mixtures}}

\paragraph{Part (i):} 
Since $(\log \varphi)'(x) = -x$ is $1$-Lipschitz, the result follows 
from Proposition~\ref{prop:log-concave-location-mixtures} (i).

\paragraph{Part (ii):}
We use the following lemma (proved in 
Appendix~\ref{pf:finite-gaussian-mixtures}) concerning the tail behavior 
of finite Gaussian mixtures, which will also be used in the proof of 
Example~\ref{ex:shifted-log-normal-mixtures}.

\begin{lemma}\label{lem:finite-gaussian-mixtures}
    Let $m \ge 1$ be an integer, and let $\mu_j \in \R$, $\sigma_j > 0$, 
    and $w_j > 0$, $j = 1, \dots, m$. Define
    \begin{equation*}
        q(x) = \sum_{j = 1}^m w_j \varphi_{\sigma_j}(x - \mu_j),
        \quad x \in \R.
    \end{equation*}
    Let $\sigma_* = \max_{1 \le j \le m} \sigma_j$, and define
    \begin{equation*}
        \mu_- = \min_{j: \sigma_j = \sigma_*} \mu_j
        \quad \text{and} \quad
        \mu_+ = \max_{j: \sigma_j = \sigma_*} \mu_j.
    \end{equation*}
    Then, as $x \to \infty$,
    \begin{equation*}
        (\log q)'(x) = -\frac{x - \mu_+}{\sigma_*^2} + o(1),
        \quad 
        (\log q)''(x) = -\frac{1}{\sigma_*^2} + o(1),
    \end{equation*}
    and, as $x \to -\infty$, 
    \begin{equation*}
        (\log q)'(x) = -\frac{x - \mu_-}{\sigma_*^2} + o(1),
        \quad 
        (\log q)''(x) = -\frac{1}{\sigma_*^2} + o(1).
    \end{equation*}
    In particular, $\log q$ is concave on each of the two 
    sufficiently distant tails.
\end{lemma}

Consider the finite Gaussian mixture density 
\begin{equation*}
    f_G(x) = \sum_{j = 1}^{m} p_j \varphi_{\sigma_j}(x - \mu_j),
    \quad x \in \R.
\end{equation*}
Since $f_G$ is a strictly positive and infinitely differentiable
density on $\R$, it satisfies conditions~(i)–(iii) of the definition of 
$\Fnlc$.

Moreover, by Lemma~\ref{lem:finite-gaussian-mixtures}, there exists 
$M > 0$ such that 
\begin{equation*}
    (\log f_G)''(x) < 0 
\end{equation*}
for every $x \in (-\infty, -M) \cup (M, \infty)$. Consequently, by 
the smooth characterization of $\compl$, 
\begin{equation*}
    \compl(f_G) = \int_{\R} ((\log f_G)''(x))_+ \, dx
    = \int_{-M}^M ((\log f_G)''(x))_+ \, dx 
    < \infty,
\end{equation*}
where the last inequality follows from the continuity of $(\log f_G)''$ 
on the compact interval $[-M, M]$. Therefore, $f_G \in \Fnlc$.

\paragraph{Part (iii):}

Suppose that $G$ is the uniform distribution on 
$[a, A] \times [\sigma_-, \sigma_+]$, where $-\infty < a < A < \infty$ 
and $0 < \sigma_- < \sigma_+ < \infty$. Consider the Gaussian 
location-scale mixture density 
\begin{equation*}
    f_G(x) = \int \varphi_{\sigma}(x - \mu) \, dG(\mu, \sigma),
    \quad x \in \R.
\end{equation*}
Since the standard Gaussian density is strictly positive and twice 
continuously differentiable on $\R$, the discussion following 
Lemma~\ref{lem:mixture-derivative-expressions} shows that the family of 
functions 
\begin{equation*}
    k_{\mu, \sigma}(x) := \varphi_{\sigma}(x - \mu),
    \quad x \in \R,
\end{equation*}
satisfies both conditions~\eqref{eq:first-derivative-bound-k-theta} and 
\eqref{eq:second-derivative-bound-k-theta} of 
Lemma~\ref{lem:mixture-derivative-expressions} and that $f_G$ is a 
strictly positive and twice continuously differentiable density on $\R$ 
satisfying conditions~(i)–(iii) of the definition of $\Fnlc$.

For each $x \in \R$, let $G_x$ denote the probability distribution given 
by 
\begin{equation*}
    dG_x(\mu, \sigma) 
    = \frac{k_{\mu, \sigma}(x)}{f_G(x)} dG(\mu, \sigma).
\end{equation*}
As before, we use $\E_x$, $\var_x$ to denote the expectation and 
variance with respect to $G_x$, respectively. Since 
\begin{equation*}
    (\log k_{\mu, \sigma})'(x) = -\frac{x - \mu}{\sigma^2}
    \quad \text{and} \quad
    (\log k_{\mu, \sigma})''(x) = -\frac{1}{\sigma^2},
    \quad x \in \R,
\end{equation*}
Lemma~\ref{lem:mixture-derivative-expressions} yields
\begin{equation*}
    (\log f_G)''(x) = -\E_x[\sigma^{-2}] 
    + \var_x\!\Big(\frac{x - \mu}{\sigma^2}\Big),
    \quad x \in \R.
\end{equation*}

Since $\sigma \le \sigma_+$ almost surely with respect to $G_x$, it 
follows that
\begin{equation}\label{eq:second-derivative-bound-log-f-G}
    (\log f_G)''(x) \le -\frac{1}{\sigma_+^2} 
    + \var_x\!\Big(\frac{x - \mu}{\sigma^2}\Big),
    \quad x \in \R.
\end{equation}
We will first show that
\begin{equation*}
    \lim_{x \to \infty} \var_x\!\Big(\frac{x - \mu}{\sigma^2}\Big) 
    = 0.
\end{equation*}
Together with the preceding inequality, this implies that $\log f_G$ is 
concave sufficiently far into the right tail. The corresponding result 
for the left tail will then be established by reflection.

Throughout the proof, write
\begin{equation*}
    d := A - a > 0
    \quad \text{and} \quad
    \Delta := \sigma_+ - \sigma_- > 0.
\end{equation*}

\textbf{Step 1: Establish preliminary bounds for the right-tail 
analysis.}

We first consider the right tail. For each $x > A$, introduce the 
variables 
\begin{equation*}
    z := x - A, \quad 
    u := A - \mu, \quad
    v := \sigma_+ - \sigma.
\end{equation*}
We will show that $\E_x[u^2]$ is of order at most $z^{-2}$ and 
$\E_x[v^2]$ is of order at most $z^{-4}$. These bounds will imply that 
the variance term in \eqref{eq:second-derivative-bound-log-f-G} tends 
to zero.

Note that $z > 0$, $u \in [0, d]$, and $v \in [0, \Delta]$. For every 
$z > 0$, define
\begin{equation*}
    D_z(u, v) = \frac{(z + u)^2}{2(\sigma_+ - v)^2} 
    - \frac{z^2}{2 \sigma_+^2},
\end{equation*}
for $(u, v) \in [0, d] \times [0, \Delta]$. Then, we have
\begin{equation*}
    k_{\mu, \sigma}(x) = \frac{1}{\sqrt{2 \pi} \sigma} 
    \exp\!\Big(\!-\frac{(x - \mu)^2}{2\sigma^2}\Big)
    = \frac{1}{\sqrt{2 \pi} (\sigma_+ - v)} 
    \exp\!\Big(\!-\frac{z^2}{2 \sigma_+^2}\Big) \exp(-D_z(u, v)).
\end{equation*}
Since $G$ is the uniform distribution on 
$[a, A] \times [\sigma_-, \sigma_+]$, the density of 
$(u, v) = (A - \mu, \sigma_+ - \sigma)$ under $G_x$, with respect to the 
Lebesgue measure on $[0, d] \times [0, \Delta]$, is given by 
\begin{equation}\label{eq:density-u-v-reparameterization}
    \frac{1}{B_z} \frac{\exp(-D_z(u, v))}{\sigma_+ - v},
\end{equation}
where
\begin{equation*}
    B_z := \int_{0}^d \int_{0}^{\Delta} 
    \frac{\exp(-D_z(u, v))}{\sigma_+ - v} \, dv \, du.
\end{equation*}

We first establish upper and lower bounds on $D_z(u, v)$. Observe that
\begin{equation}\label{eq:D-z-expression}
    D_z(u, v) = \frac{z^2}{2} \Big(\frac{1}{(\sigma_+ - v)^2} 
    - \frac{1}{\sigma_+^2}\Big)
    + \frac{zu + u^2/2}{(\sigma_+ - v)^2}.
\end{equation}
By the fundamental theorem of calculus, for every $v \in [0, \Delta]$,
\begin{equation*}
    \frac{1}{(\sigma_+ - v)^2} - \frac{1}{\sigma_+^2} 
    = \int_{0}^{v} \frac{2}{(\sigma_+ - t)^3} \, dt.
\end{equation*}
Since $\sigma_- \le \sigma_+ - t \le \sigma_+$ for every 
$t \in [0, \Delta]$, it follows that
\begin{equation}\label{eq:D-z-expression-helper-bounds}
    \frac{2v}{\sigma_+^3} 
    \le \frac{1}{(\sigma_+ - v)^2} - \frac{1}{\sigma_+^2} 
    \le \frac{2v}{\sigma_-^3}.
\end{equation}
Combining these inequalities with \eqref{eq:D-z-expression}, we obtain
\begin{equation*}
    \frac{z^2v}{\sigma_+^3} + \frac{zu}{\sigma_+^2} 
    \le D_z(u, v)
    \le \frac{z^2v}{\sigma_-^3} + \frac{zu + u^2/2}{\sigma_-^2}.
\end{equation*}
Moreover, since $u \in [0, d]$, for every $z \ge 1$, 
\begin{equation*}
    zu + \frac{u^2}{2} \le zu + \frac{d u}{2} 
    \le \Big(1 + \frac{d}{2}\Big) zu.
\end{equation*}
Consequently, there exist constants $c_0, C_0 > 0$, depending only on 
$a, A, \sigma_-$, and $\sigma_+$, such that
\begin{equation}\label{eq:D-z-bounds}
    c_0(zu + z^2 v) \le D_z(u, v) \le C_0(zu + z^2 v)
\end{equation}
for every $z \ge 1$ and $(u, v) \in [0, d] \times [0, \Delta]$.

\textbf{Step 2: Bound the second moments of $u$ and $v$ under $G_x$.}

We first derive a lower bound on the normalizing constant $B_z$ 
appearing in \eqref{eq:density-u-v-reparameterization}. Let
\begin{equation*}
    z_0 := \max\!\Big(1, \frac{1}{d}, \frac{1}{\sqrt{\Delta}}\Big).
\end{equation*}
Then, for every $z \ge z_0$, 
\begin{equation*}
    [0, z^{-1}] \times [0, z^{-2}] 
    \subseteq [0, d] \times [0, \Delta].
\end{equation*}
By \eqref{eq:D-z-bounds}, for every 
$(u, v) \in [0, z^{-1}] \times [0, z^{-2}]$,
\begin{equation*}
    D_z(u, v) \le C_0(zu + z^2 v) \le 2C_0.
\end{equation*}
Consequently, for every $z \ge z_0$, 
\begin{equation*}
    B_z \ge \int_{0}^{z^{-1}} \int_{0}^{z^{-2}} 
    \frac{\exp(-D_z(u, v))}{\sigma_+ - v} \, dv \, du
    \ge \frac{\exp(-2C_0)}{\sigma_+} 
    \int_{0}^{z^{-1}} \int_{0}^{z^{-2}} \, dv \, du
    = \frac{\exp(-2C_0)}{\sigma_+ z^3}.
\end{equation*}

We next bound $\E_x[u^2]$ and $\E_x[v^2]$. By 
\eqref{eq:density-u-v-reparameterization}, we have
\begin{equation*}
    \E_x[u^2] = \frac{1}{B_z} \int_0^d \int_0^{\Delta} 
    \frac{u^2 \exp(-D_z(u, v))}{\sigma_+ - v} \, dv \, du.
\end{equation*}
Using the lower bound on $D_z(u, v)$ in \eqref{eq:D-z-bounds} and the 
fact that $\sigma_+ - v \ge \sigma_-$, we obtain, for every $z \ge z_0$,
\begingroup
\allowdisplaybreaks
\begin{align*}
    \E_x[u^2] &\le \frac{1}{\sigma_- B_z} \int_0^d \int_0^{\Delta} 
    u^2 \exp(-c_0(zu + z^2 v)) \, dv \, du \\
    &\le \frac{1}{\sigma_- B_z} \bigg(
    \int_{0}^{\infty} u^2 \exp(-c_0zu) \, du \bigg)
    \bigg(\int_{0}^{\infty} \exp(-c_0 z^2 v) \, dv \bigg) 
    = \frac{1}{\sigma_- B_z} \cdot \frac{2}{c_0^3 z^3} 
    \cdot \frac{1}{c_0 z^2} 
    = \frac{2}{\sigma_- c_0^4 B_z z^5}.
\end{align*}
\endgroup
Similarly, we have
\begingroup
\allowdisplaybreaks
\begin{align*}
    \E_x[v^2] &\le \frac{1}{\sigma_- B_z} \int_0^d \int_0^{\Delta} 
    v^2 \exp(-c_0(zu + z^2 v)) \, dv \, du \\
    &\le \frac{1}{\sigma_- B_z} \bigg(
    \int_{0}^{\infty} \exp(-c_0zu) \, du \bigg)
    \bigg(\int_{0}^{\infty} v^2 \exp(-c_0 z^2 v) \, dv \bigg) 
    = \frac{1}{\sigma_- B_z} \cdot \frac{1}{c_0 z} 
    \cdot \frac{2}{c_0^3 z^6}  
    = \frac{2}{\sigma_- c_0^4 B_z z^7}.
\end{align*}
\endgroup
Combining these inequalities with the lower bound on $B_z$, we conclude 
that there exists a constant $C_1 > 0$, depending only on 
$a, A, \sigma_-$, and $\sigma_+$, such that
\begin{equation*}
    \E_x[u^2] \le \frac{C_1}{z^2} 
    \quad \text{and} \quad
    \E_x[v^2] \le \frac{C_1}{z^4}
\end{equation*}
for every $x \ge A + z_0$, where $z = x - A$.

\textbf{Step 3: Show that $\log f_G$ is concave sufficiently far into 
the right tail.}

We now bound the variance term on the right-hand side of 
\eqref{eq:second-derivative-bound-log-f-G}. Observe that, for every 
$x > A$ and $(\mu, \sigma) \in [a, A] \times [\sigma_-, \sigma_+]$,
\begin{equation*}
    0 \le \frac{x - \mu}{\sigma^2} - \frac{z}{\sigma_+^2}
    = \frac{z + u}{(\sigma_+ - v)^2} - \frac{z}{\sigma_+^2}
    = \frac{u}{(\sigma_+ - v)^2}
    + z\Big(\frac{1}{(\sigma_+ - v)^2} - \frac{1}{\sigma_+^2}\Big)
    \le \frac{u}{\sigma_-^2} + \frac{2zv}{\sigma_-^3},
\end{equation*}
where the last inequality follows from 
\eqref{eq:D-z-expression-helper-bounds}.

Since the variance of a random variable is bounded above by its expected 
squared deviation from any constant, we have
\begin{equation*}
    \var_x\!\Big(\frac{x - \mu}{\sigma^2}\Big)
    \le \E_x\Big[\Big(\frac{x - \mu}{\sigma^2} 
    - \frac{z}{\sigma_+^2}\Big)^2\Big] 
    \le \E_x\Big[\Big(\frac{u}{\sigma_-^2} 
    + \frac{2zv}{\sigma_-^3}\Big)^2\Big]
    \le \frac{2}{\sigma_-^4} \E_x[u^2] 
    + \frac{8z^2}{\sigma_-^6} \E_x[v^2],
\end{equation*}
where the last inequality follows from $(s + t)^2 \le 2(s^2 + t^2)$. 
Applying the second-moment bounds for $u$ and $v$ established in Step 2, 
we obtain
\begin{equation*}
    \var_x\!\Big(\frac{x - \mu}{\sigma^2}\Big)
    \le \frac{2C_1}{\sigma_-^4 z^2} + \frac{8C_1}{\sigma_-^6 z^2}
    = \frac{C_2}{z^2} 
    = \frac{C_2}{(x - A)^2}
\end{equation*}
for every $x \ge A + z_0$, where $C_2 > 0$ is a constant depending only 
on $a, A, \sigma_-$, and $\sigma_+$. Consequently, by 
\eqref{eq:second-derivative-bound-log-f-G},
\begin{equation*}
    (\log f_G)''(x) \le -\frac{1}{\sigma_+^2} + \frac{C_2}{(x - A)^2},
    \quad x \ge A + z_0.
\end{equation*}
Since the right-hand side converges to $-\sigma_+^{-2} < 0$ as 
$x \to \infty$, there exists $M_+ > 0$ such that
\begin{equation*}
    (\log f_G)''(x) < 0,
    \quad x > M_+.
\end{equation*}

\textbf{Step 4: Treat the left tail and show that $f_G \in \Fnlc$.}

We establish the corresponding result for the left tail by considering 
the reflected density
\begin{equation*}
    \widetilde{f}_G(x) := f_G(-x),
    \quad x \in \R.
\end{equation*}
By the symmetry of the standard Gaussian density, we have
\begin{equation*}
    \widetilde{f}_G(x) = \int \varphi_{\sigma}(-x - \mu) 
    \, dG(\mu, \sigma)
    = \int \varphi_{\sigma}(x + \mu) \, dG(\mu, \sigma)
    = \int \varphi_{\sigma}(x - \widetilde{\mu}) 
    \, d\widetilde{G}(\widetilde{\mu}, \sigma),
\end{equation*}
where $\widetilde{G}$ denotes the distribution of $(-\mu, \sigma)$ when
$(\mu, \sigma)$ has distribution $G$. Since $G$ is the uniform 
distribution on $[a, A] \times [\sigma_-, \sigma_+]$, $\widetilde{G}$ is 
the uniform distribution on $[-A, -a] \times [\sigma_-, \sigma_+]$. 
Thus, applying the arguments in Steps 1–3 to $\widetilde{f}_G$, we 
conclude that there exists $M_- > 0$ such that
\begin{equation*}
    (\log \widetilde{f}_G)''(x) < 0,
    \quad x > M_-.
\end{equation*}
Since 
\begin{equation*}
    (\log \widetilde{f}_G)''(x) = (\log f_G)''(-x),
\end{equation*}
it follows that
\begin{equation*}
    (\log f_G)''(x) < 0, \quad x < -M_-.
\end{equation*}
Combining this with the result from Step~3 and taking 
$M = \max(M_+, M_-)$, we obtain
\begin{equation*}
    (\log f_G)''(x) < 0, 
    \quad x \in (-\infty, -M) \cup (M, \infty).
\end{equation*}
Consequently, by the smooth characterization of $\compl$, we have
\begin{equation*}
    \compl(f_G) = \int_{\R} ((\log f_G)''(x))_+ \, dx
    = \int_{-M}^{M} ((\log f_G)''(x))_+ \, dx 
    < \infty,
\end{equation*}
where the last inequality follows from the continuity of 
$(\log f_G)''$ on the compact interval $[-M, M]$. Since the remaining 
conditions in the definition of $\Fnlc$ have been verified at the 
beginning of the proof, we conclude that $f_G \in \Fnlc$.

\subsubsection{Proof of Example~\ref{ex:gaussian-mixture-counterexample}}

\textbf{Step 1: Establish a lower bound on the second derivative of 
$\log f_G$.}

Fix $0 < \sigma_- < \sigma_+ < \infty$. For any probability distribution 
$G$ supported on $[\sigma_-, \sigma_+]$, consider the 
Gaussian scale mixture density
\begin{equation*}
    f_G(x) = \int \varphi_{\sigma}(x) \, dG(\sigma),
    \quad x \in \R,
\end{equation*}
and write
\begin{equation*}
    k_{\sigma}(x) := \varphi_{\sigma}(x),
    \quad x \in \R.
\end{equation*}
The discussion following Lemma~\ref{lem:mixture-derivative-expressions}, 
applied with the location parameter fixed at zero, shows that the family 
of functions $k_{\sigma}$ satisfies both 
conditions~\eqref{eq:first-derivative-bound-k-theta} and 
\eqref{eq:second-derivative-bound-k-theta} of 
Lemma~\ref{lem:mixture-derivative-expressions} and that $f_G$ is a 
strictly positive and twice continuously differentiable density on $\R$. 
In particular, $f_G$ satisfies conditions~(i)–(iii) of the definition of 
$\Fnlc$, and hence $\compl(f_G)$ is well-defined.

For each $x \in \R$, let $G_x$ denote the probability distribution given 
by
\begin{equation*}
    dG_x(\sigma) = \frac{k_{\sigma}(x)}{f_G(x)} dG(\sigma).
\end{equation*}
As before, we use $\E_x$, $\var_x$ to denote the expectation and 
variance with respect to $G_x$, respectively. Since
\begin{equation*}
    (\log k_{\sigma})'(x) = -\frac{x}{\sigma^2}
    \quad \text{and} \quad
    (\log k_{\sigma})''(x) = -\frac{1}{\sigma^2},
\end{equation*}
Lemma~\ref{lem:mixture-derivative-expressions} yields
\begin{equation*}
    (\log f_G)''(x) = -\E_x[\sigma^{-2}] + x^2 \var_x(\sigma^{-2}),
    \quad x \in \R.
\end{equation*}
Throughout the proof, write
\begin{equation*}
    \tau := \sigma^{-2}, \quad
    \tau_- := \sigma_+^{-2}, \quad
    \tau_+ := \sigma_-^{-2}.
\end{equation*}
Note that $0 < \tau_- < \tau_+ < \infty$ and 
$\tau \in [\tau_-, \tau_+]$ almost surely with respect to $G_x$. Thus,
\begin{equation*}
    (\log f_G)''(x) = -\E_x[\tau] + x^2 \var_x(\tau)
    \ge -\tau_+ + x^2 \var_x(\tau),
    \quad x \in \R.
\end{equation*}
We will construct $G$ such that there exist a constant $c > 0$ and 
infinitely many pairwise disjoint intervals of a common positive length 
on which
\begin{equation*}
    x^2 \var_x(\tau) \ge \tau_+ + c.
\end{equation*}
Together with the preceding lower bound on $(\log f_G)''$ and the smooth 
characterization of $\compl$, this will imply that 
$\compl(f_G) = \infty$.

\textbf{Step 2: Construct the mixing distribution.}

We choose the scales and weights so that consecutive components 
contribute equally at increasingly separated points, while the 
difference between their log-density derivatives at those points remains 
fixed.

Fix a constant $K > 6\sqrt{\tau_+}$. For each integer $n \ge 1$, define 
\begin{equation*}
    r_n = (\tau_+ - \tau_-) 2^{-(n - 1)}
    \quad \text{and} \quad
    \tau_n = \tau_- + r_n.
\end{equation*}
Note that $\tau_1 = \tau_+$ and $\tau_n \downarrow \tau_-$ as 
$n \to \infty$. Moreover, for each $n \ge 1$, define
\begin{equation*}
    w_n = \exp\!\Big(\!-\frac{K^2}{r_n}\Big).
\end{equation*}
Since $r_{n + 1} = r_n/2$, we have
\begin{equation*}
    w_{n + 1} = w_n^2,
    \quad n \ge 1.
\end{equation*} 
In particular, since $0 < w_1 < 1$,
\begin{equation*}
    \frac{w_{n + 1}}{w_n} = w_n \le w_1 < 1,
    \quad n \ge 1,
\end{equation*}
which implies that $\sum_{n = 1}^\infty w_n < \infty$. Since 
$\tau_n \ge \tau_- > 0$ for every $n \ge 1$, it follows that
\begin{equation*}
    Z := \sum_{n = 1}^{\infty} \frac{w_n}{\sqrt{\tau_n}} 
    \in (0, \infty).
\end{equation*}
For each $n \ge 1$, define 
\begin{equation*}
    p_n = \frac{w_n}{Z \sqrt{\tau_n}} 
    \quad \text{and} \quad
    \sigma_n = \tau_n^{-1/2},
\end{equation*}
and let $G$ be the discrete probability distribution that assigns mass 
$p_n$ to $\sigma_n$ for each $n \ge 1$. By construction, $p_n > 0$ for 
every $n \ge 1$ and $\sum_{n = 1}^\infty p_n = 1$. Moreover, 
\begin{equation*}
    \sigma_1 = \sigma_- 
    \quad \text{and} \quad
    \sigma_n \uparrow \sigma_+
\end{equation*}
as $n \to \infty$. Thus, $G$ is supported on $[\sigma_-, \sigma_+]$ and 
has infinitely many atoms.

For each $n \ge 1$, write 
\begin{equation*}
    q_n(x) := w_n \exp\!\Big(\!-\frac{\tau_n x^2}{2}\Big),
    \quad x \in \R.
\end{equation*}
By the definition of $p_n$, we have
\begin{equation*}
    p_n \varphi_{\sigma_n}(x) 
    = \frac{w_n}{Z \sqrt{\tau_n}} \frac{\sqrt{\tau_n}}{\sqrt{2 \pi}}
    \exp\!\Big(\!-\frac{\tau_n x^2}{2}\Big)
    = \frac{q_n(x)}{\sqrt{2 \pi} Z},
    \quad x \in \R.
\end{equation*}
Consequently, 
\begin{equation*}
    f_G(x) = \sum_{n = 1}^{\infty} p_n \varphi_{\sigma_n}(x)
    = \frac{1}{\sqrt{2 \pi} Z} \sum_{n = 1}^{\infty} q_n(x),
    \quad x \in \R.
\end{equation*}

For each $x \in \R$ and $n \ge 1$, define
\begin{equation*}
    \pi_n(x) = G_x(\{\sigma_n\}) 
    = \frac{p_n \varphi_{\sigma_n}(x)}{f_G(x)} 
    = \frac{q_n(x)}{\sum_{j = 1}^{\infty} q_j(x)}.
\end{equation*}
Thus, under $G_x$, the random variable $\tau = \sigma^{-2}$ takes the 
value $\tau_n$ with probability $\pi_n(x)$ for each $n \ge 1$.

We now examine the relative contributions of consecutive components to 
$f_G$. Observe that, for every $n \ge 1$ and $x \in \R$, 
\begin{equation*}
    \frac{q_{n + 1}(x)}{q_n(x)} 
    = \frac{w_{n + 1}}{w_n} 
    \exp\!\Big(\frac{(\tau_n - \tau_{n + 1}) x^2}{2}\Big) 
    = \exp\!\Big(\!-\frac{K^2}{r_n} + \frac{\delta_n x^2}{2}\Big),
\end{equation*}
where 
\begin{equation*}
    \delta_n := \tau_n - \tau_{n + 1} = \frac{r_n}{2}.
\end{equation*}
For each $n \ge 1$, define
\begin{equation*}
    x_n = \frac{K}{\delta_n} = \frac{2K}{r_n}.
\end{equation*}
We then have
\begin{equation}\label{eq:q-n-ratio-expression}
    \frac{q_{n + 1}(x)}{q_n(x)} 
    = \exp\!\Big(\frac{\delta_n}{2} (x^2 - x_n^2)\Big)
\end{equation}
for every $n \ge 1$ and $x \in \R$. In particular, 
$q_n(x_n) = q_{n + 1}(x_n)$ for every $n \ge 1$. Moreover, by 
construction,
\begin{equation}\label{eq:x-n-relationships}
    x_{n + 1} = 2x_n
    \quad \text{and} \quad
    \delta_n x_n = K,
    \quad n \ge 1.
\end{equation}

\textbf{Step 3: Identify two dominant components on disjoint intervals.}

Let 
\begin{equation*}
    \eta = \frac{\log 2}{2K} > 0,
\end{equation*}
and, for each $n \ge 1$, define the interval
\begin{equation*}
    I_n = [x_n - \eta, x_n + \eta].
\end{equation*}
Since $x_{n + 1} = 2x_n$ for every $n \ge 1$, we have $x_n \to \infty$ 
as $n \to \infty$. Thus, there exists an integer $n_0 \ge 1$ such~that
\begin{equation*}
    x_n \ge 4 \eta
\end{equation*}
for every $n \ge n_0$. In particular, the intervals $I_n$, $n \ge n_0$, 
are pairwise disjoint, and 
\begin{equation}\label{eq:I-n-bounds}
    \frac{x_n^2}{2} \le x^2 \le 2x_n^2
\end{equation}
for every $x \in I_n$ and $n \ge n_0$.

We first show that the contributions of the $n^{\text{th}}$ and 
$(n + 1)^{\text{st}}$ components are comparable on $I_n$. By 
\eqref{eq:q-n-ratio-expression} and \eqref{eq:x-n-relationships}, for 
every $n \ge n_0$ and $x \in I_n$, we have
\begin{equation*}
    \Big|\log \frac{q_{n + 1}(x)}{q_n(x)}\Big|
    = \frac{\delta_n}{2} |x - x_n| (x + x_n)
    \le \frac{\delta_n}{2} \eta (2 x_n + \eta)
    = K \eta \Big(1 + \frac{\eta}{2 x_n}\Big) 
    \le 2K \eta = \log 2.
\end{equation*}
Consequently, 
\begin{equation}\label{eq:q-n-ratio-bounds}
    \frac{1}{2} \le \frac{q_{n + 1}(x)}{q_n(x)} \le 2
\end{equation}
for every $x \in I_n$ and $n \ge n_0$.

We next show that the combined contribution of these two components 
dominates that of all the other components on $I_n$. For each 
$n \ge 1$, define
\begin{equation*}
    \rho_n = \exp\!\Big(\!-\frac{\delta_n x_n^2}{4}\Big).
\end{equation*}
Since $\delta_n x_n = K$ and $x_n \to \infty$, we have
\begin{equation*}
    \rho_n = \exp\!\Big(\!-\frac{K x_n}{4}\Big) \to 0,
    \quad n \to \infty.
\end{equation*}

Fix $n \ge n_0$ and $x \in I_n$. For every $1 \le j \le n - 1$, it 
follows from \eqref{eq:x-n-relationships} that
\begin{equation*}
    x_j \le \frac{x_n}{2}
    \quad \text{and} \quad
    \delta_j \ge 2 \delta_n.
\end{equation*}
Combining these inequalities with \eqref{eq:I-n-bounds}, we obtain
\begin{equation*}
    x^2 - x_j^2 \ge \frac{x_n^2}{2} - \frac{x_n^2}{4} = \frac{x_n^2}{4}.
\end{equation*}
Consequently, by \eqref{eq:q-n-ratio-expression}, 
\begin{equation*}
    \frac{q_j(x)}{q_{j + 1}(x)} 
    = \exp\!\Big(\!-\frac{\delta_j}{2} (x^2 - x_j^2)\Big)
    \le \exp\!\Big(\!-\frac{\delta_n x_n^2}{4}\Big) = \rho_n.
\end{equation*}
By repeatedly applying this inequality, we obtain
\begin{equation*}
    q_j(x) \le \rho_n^{n - j} q_n(x),
    \quad j = 1, \dots, n - 1.
\end{equation*}
Thus, 
\begin{equation}\label{eq:sum-q-j-x-bound-case-1}
    \sum_{j = 1}^{n - 1} q_j(x) 
    \le q_n(x) \sum_{j = 1}^{n - 1} \rho_n^{n - j}
    \le \frac{\rho_n}{1 - \rho_n} q_n(x).
\end{equation}

Similarly, for every $j \ge n + 1$, we have
\begin{equation*}
    x_j \ge 2 x_n.
\end{equation*}
Combining this with \eqref{eq:I-n-bounds}, we obtain
\begin{equation*}
    x_j^2 - x^2 \ge x_j^2 - 2x_n^2 \ge \frac{x_j^2}{2}.
\end{equation*}
Consequently, by \eqref{eq:q-n-ratio-expression} and 
\eqref{eq:x-n-relationships}, 
\begin{equation*}
    \frac{q_{j + 1}(x)}{q_j(x)} 
    = \exp\!\Big(\!-\frac{\delta_j}{2} (x_j^2 - x^2)\Big)
    \le \exp\!\Big(\!-\frac{\delta_j x_j^2}{4}\Big)
    = \exp\!\Big(\!-\frac{K x_j}{4}\Big)
    \le \exp\!\Big(\!-\frac{K x_n}{4}\Big)
    = \rho_n.
\end{equation*}
By repeatedly applying this inequality, we obtain
\begin{equation*}
    q_j(x) \le \rho_n^{j - n - 1} q_{n + 1}(x),
    \quad j \ge n + 2.
\end{equation*}
Thus, 
\begin{equation}\label{eq:sum-q-j-x-bound-case-2}
    \sum_{j = n + 2}^{\infty} q_j(x) 
    \le q_{n + 1}(x) \sum_{j = n + 2}^{\infty} \rho_n^{j - n - 1}
    = \frac{\rho_n}{1 - \rho_n} q_{n + 1}(x).
\end{equation}

Combining \eqref{eq:sum-q-j-x-bound-case-1} and 
\eqref{eq:sum-q-j-x-bound-case-2}, we conclude that
\begingroup
\allowdisplaybreaks
\begin{align*}
    \sum_{j = 1}^{\infty} q_j(x) 
    &= \sum_{j = 1}^{n - 1} q_j(x) + q_n(x) + q_{n + 1}(x) 
    + \sum_{j = n + 2}^{\infty} q_j(x) \\
    &\le \Big(1 + \frac{\rho_n}{1 - \rho_n}\Big) (q_n(x) + q_{n + 1}(x))
    = \frac{1}{1 - \rho_n} (q_n(x) + q_{n + 1}(x)).
\end{align*}
\endgroup
Consequently, 
\begin{equation*}
    \pi_n(x) + \pi_{n + 1}(x) 
    = \frac{q_n(x) + q_{n + 1}(x)}{\sum_{j = 1}^{\infty} q_j(x)}
    \ge 1 - \rho_n.
\end{equation*}
Since $\rho_n \to 0$ as $n \to \infty$, by increasing $n_0$ if 
necessary, we obtain
\begin{equation}\label{eq:dominance-on-I-n}
    \pi_n(x) + \pi_{n + 1}(x) \ge \frac{1}{2}
\end{equation}
for every $x \in I_n$ and $n \ge n_0$. Moreover, by 
\eqref{eq:q-n-ratio-bounds}, 
\begin{equation}\label{eq:comparability-on-I-n}
    \frac{1}{2} \le \frac{\pi_{n + 1}(x)}{\pi_n(x)} 
    = \frac{q_{n + 1}(x)}{q_n(x)} \le 2
\end{equation}
for every $x \in I_n$ and $n \ge n_0$. Thus, on each interval $I_n$, 
$n \ge n_0$, the $n^{\text{th}}$ and $(n + 1)^{\text{st}}$ components 
make comparable contributions to $f_G$, and together they account for 
at least half of the total contribution to $f_G$.

\textbf{Step 4: Establish a positive curvature lower bound on the 
intervals $I_n$.}

Fix $n \ge n_0$ and $x \in I_n$. Consider the event
\begin{equation*}
    E_n := \{\tau \in \{\tau_n, \tau_{n + 1}\}\}.
\end{equation*}
By \eqref{eq:dominance-on-I-n}, we have
\begin{equation*}
    G_x(E_n) = \pi_n(x) + \pi_{n + 1}(x) \ge \frac{1}{2}.
\end{equation*}
Conditional on $E_n$, the random variable $\tau$ takes the values 
$\tau_n$ and $\tau_{n + 1}$ with probabilities 
\begin{equation*}
    \alpha_n(x) := \frac{\pi_n(x)}{\pi_n(x) + \pi_{n + 1}(x)}
    \quad \text{and} \quad
    1 - \alpha_n(x),
\end{equation*}
respectively. By \eqref{eq:comparability-on-I-n}, we have
\begin{equation*}
    \frac{1}{3} \le \alpha_n(x) \le \frac{2}{3}.
\end{equation*}
Thus, 
\begin{equation*}
    \var_x(\tau \, | \, E_n) 
    = \alpha_n(x) (1 - \alpha_n(x)) (\tau_n - \tau_{n + 1})^2
    = \alpha_n(x) (1 - \alpha_n(x)) \delta_n^2
    \ge \frac{\delta_n^2}{9}.
\end{equation*}
By the law of total variance, it follows that
\begin{equation*}
    \var_x(\tau) \ge G_x(E_n) \var_x(\tau \, | \, E_n)
    \ge \frac{\delta_n^2}{18}.
\end{equation*}
Combining this with \eqref{eq:I-n-bounds} and recalling that 
$\delta_n x_n = K$, we obtain
\begin{equation*}
    x^2 \var_x(\tau) \ge \frac{x^2 \delta_n^2}{18}
    \ge \frac{x_n^2 \delta_n^2}{36} = \frac{K^2}{36}.
\end{equation*}
Consequently, by the lower bound on $(\log f_G)''$ established in 
Step~1,
\begin{equation*}
    (\log f_G)''(x) \ge -\tau_+ + \frac{K^2}{36}.
\end{equation*}
Since $K > 6\sqrt{\tau_+}$, we have
\begin{equation*}
    c := \frac{K^2}{36} - \tau_+ > 0.
\end{equation*}
Thus, we conclude that
\begin{equation*}
    (\log f_G)''(x) \ge c
\end{equation*}
for every $x \in I_n$ and $n \ge n_0$.

Finally, since the intervals $I_n$, $n \ge n_0$, are pairwise disjoint 
and each has length $2\eta$, it follows from the smooth characterization 
of $\compl$ that
\begin{equation*}
    \compl(f_G) = \int_{\R} ((\log f_G)''(x))_+ \, dx
    \ge \sum_{n = n_0}^{\infty} \int_{I_n} ((\log f_G)''(x))_+ \, dx
    \ge \sum_{n = n_0}^{\infty} 2c \eta 
    = \infty.
\end{equation*}
Therefore, $f_G \notin \Fnlc$, as desired.

\subsubsection{Proof of Proposition \ref{prop:log-concave-location-mixtures}}
\begin{proof}[Proof of Proposition \ref{prop:log-concave-location-mixtures}]
For each $\mu \in [a, A]$, write 
\begin{equation*}
    k_{\mu}(x) := \frac{1}{\sigma} f\Big(\frac{x - \mu}{\sigma}\Big),
    \quad x \in \R,
\end{equation*}
so that
\begin{equation*}
    f_G(x) = \int k_{\mu}(x) \, dG(\mu), 
    \quad x \in \R.
\end{equation*}
For each $x \in \R$, let $G_x$ denote the probability distribution given  
by
\begin{equation*}
    dG_x (\mu) = \frac{k_{\mu}(x)}{f_G(x)} dG(\mu),
\end{equation*}
and write 
\begin{equation*}
    S_x(\mu) := \frac{1}{\sigma} \phi\Big(\frac{x - \mu}{\sigma}\Big).
\end{equation*}
As before, we use $\E_x$, $\var_x$, and $\cov_x$ to denote the 
expectation, variance, and covariance with respect to $G_x$, 
respectively.

By Lemma~\ref{lem:variation-bound-log-concave-mixtures}, applied with 
the scale parameter fixed at $\sigma$, $f_G$ is a strictly positive 
density satisfying conditions~(i)–(iii) of the definition of $\Fnlc$, and
\begin{equation}\label{eq:complexity-bound-f-G}
    \compl(f_G) \le \int_{\R} \var_x(S_x(\mu)) \, dx.
\end{equation}
It therefore suffices to establish the desired bounds on the right-hand 
side of \eqref{eq:complexity-bound-f-G} under the two conditions in the 
proposition. If $a = A$, then $G$ is concentrated at $a$, so $f_G = k_a$ 
is log-concave and both conclusions follow immediately. We henceforth 
assume that $a < A$.

\textbf{Step 1: Establish the bound under condition (i).}

Suppose that $\log f$ is differentiable on $\R$ and its derivative 
$\phi = (\log f)'$ is $L$-Lipschitz. Since $\phi$ is $L$-Lipschitz and 
monotonically decreasing, for every $u, v \in [a, A]$ with $u < v$ and 
every $x \in \R$, we have
\begin{equation}\label{eq:S-x-difference-bound}
    0 \le S_x(v) - S_x(u) 
    = \frac{1}{\sigma} \Big(\phi\Big(\frac{x - v}{\sigma}\Big) 
    - \phi\Big(\frac{x - u}{\sigma}\Big)\Big)
    \le \frac{L}{\sigma^2} (v - u).
\end{equation}

For each $x \in \R$, define
\begin{equation*}
    m(x) = \E_x[\mu] = \frac{1}{f_G(x)} \int \mu k_{\mu}(x) \, dG(\mu).
\end{equation*}
Since $\phi$ is continuous, $f' = f\phi$ is also continuous on $\R$. 
Thus, by the discussion following 
Lemma~\ref{lem:mixture-derivative-expressions}, the family of functions 
$k_{\mu}$ satisfies condition \eqref{eq:first-derivative-bound-k-theta} 
of that lemma. Applying Lemma~\ref{lem:mixture-derivative-expressions} 
with $\Theta = [a, A]$ and $B(\mu) = \mu$, we conclude that $m$ is 
continuously differentiable on $\R$, with 
\begin{equation}\label{eq:m-derivative}
    m'(x) = \cov_x(\mu, S_x(\mu)),
    \quad x \in \R.
\end{equation}

Fix $x \in \R$, and let $M_1$ and $M_2$ be independent random variables 
with common distribution $G_x$. By \eqref{eq:S-x-difference-bound}, 
\begin{equation*}
    (S_x(M_1) - S_x(M_2))^2 
    \le \frac{L}{\sigma^2} (M_1 - M_2) (S_x(M_1) - S_x(M_2)).
\end{equation*}
By the independence of $M_1$ and $M_2$, we have
\begin{equation*}
    \E[(S_x(M_1) - S_x(M_2))^2] 
    = 2 \var_x(S_x(\mu))
    \quad \text{and} \quad
    \E[(M_1 - M_2)(S_x(M_1) - S_x(M_2))]
    = 2 \cov_x(\mu, S_x(\mu)).
\end{equation*}
Taking expectations on both sides of the preceding inequality and using 
these identities, we obtain
\begin{equation}\label{eq:var-S-x-bound-case-i}
    \var_x(S_x(\mu)) 
    \le \frac{L}{\sigma^2} \cov_x(\mu, S_x(\mu))
    = \frac{L}{\sigma^2} m'(x),
\end{equation}
where the equality follows from \eqref{eq:m-derivative}. This inequality 
also implies that $m'(x) \ge 0$ for every $x \in \R$.

Since $G_x$ is supported on $[a, A]$ for every $x \in \R$, we have
\begin{equation*}
    a \le m(x) \le A.
\end{equation*}
Moreover, since $m$ is continuously differentiable and $m' \ge 0$, the 
fundamental theorem of calculus and the monotone convergence theorem 
yield
\begin{equation*}
    \int_{\R} m'(x) \, dx 
    = \lim_{T \to \infty} \int_{-T}^T m'(x) \, dx
    = \lim_{T \to \infty} (m(T) - m(-T)) 
    \le A - a.
\end{equation*}
Combining this inequality with \eqref{eq:complexity-bound-f-G} and 
\eqref{eq:var-S-x-bound-case-i}, we obtain
\begin{equation*}
    \compl(f_G) \le \int_{\R} \var_x(S_x(\mu)) \, dx
    \le \frac{L}{\sigma^2} \int_{\R} m'(x) \, dx
    \le \frac{L(A - a)}{\sigma^2}.
\end{equation*}
This proves the desired bound under condition (i).

\textbf{Step 2: Establish the bound under condition (ii).}

Suppose now that
\begin{equation*}
    R := \lim_{x \to -\infty} \phi(x) 
    - \lim_{x \to \infty} \phi(x) < \infty.
\end{equation*}
Since $\phi$ is monotonically decreasing and $R < \infty$, both limits 
are finite. Moreover, for every $x \in \R$ and every $\mu \in [a, A]$, 
we have
\begin{equation*}
    \frac{1}{\sigma} \phi\Big(\frac{x - a}{\sigma}\Big)
    \le S_x(\mu) 
    \le \frac{1}{\sigma} \phi\Big(\frac{x - A}{\sigma}\Big).
\end{equation*}
Thus, for each fixed $x \in \R$, the range of $S_x(\mu)$ on $[a, A]$ is 
contained in an interval of length
\begin{equation*}
    d(x) := \frac{1}{\sigma} \Big(\phi\Big(\frac{x - A}{\sigma}\Big) 
    - \phi\Big(\frac{x - a}{\sigma}\Big)\Big).
\end{equation*}
By the assumption on $\phi$,
\begin{equation}\label{eq:interval-length-bound}
    0 \le d(x) \le \frac{R}{\sigma},
    \quad x \in \R.
\end{equation}

Recall that the variance of a random variable taking values in an 
interval of length $d$ is at most $d^2/4$. Applying this fact to 
$S_x(\mu)$ under $G_x$, which is supported on $[a, A]$, we obtain
\begin{equation}\label{eq:var-S-x-bound-case-ii}
    \var_x(S_x(\mu)) \le \frac{(d(x))^2}{4},
    \quad x \in \R.
\end{equation}
Combining \eqref{eq:interval-length-bound} and 
\eqref{eq:var-S-x-bound-case-ii} with \eqref{eq:complexity-bound-f-G}, 
we obtain
\begin{equation}\label{eq:complexity-bound-f-G-in-d}
    \compl(f_G) \le \frac{1}{4} \int_{\R} (d(x))^2 \, dx
    \le \frac{R}{4 \sigma} \int_{\R} d(x) \, dx.
\end{equation}

It remains to evaluate the integral on the right-hand side of 
\eqref{eq:complexity-bound-f-G-in-d}. Let 
\begin{equation*}
    \delta = \frac{A - a}{\sigma} > 0.
\end{equation*}
By the change of variable $t = (x - A)/\sigma$, 
\begin{equation}\label{eq:integral-interval-length}
    \int_{\R} d(x) \, dx 
    = \int_{\R} (\phi(t) - \phi(t + \delta)) \, dt.
\end{equation}
Observe that, for every $T > \delta$,
\begin{equation*}
    \int_{-T}^{T} (\phi(t) - \phi(t + \delta)) \, dt
    = \int_{-T}^{T} \phi(t) \, dt 
    - \int_{-T + \delta}^{T + \delta} \phi(t) \, dt
    = \int_{-T}^{-T + \delta} \phi(t) \, dt 
    - \int_{T}^{T + \delta} \phi(t) \, dt.
\end{equation*}
Since $\phi$ has finite limits at both ends of the real line, we have
\begin{equation*}
    \lim_{T \to \infty} \int_{-T}^{-T + \delta} \phi(t) \, dt 
    = \delta \lim_{t \to -\infty} \phi(t)
    \quad \text{and} \quad
    \lim_{T \to \infty} \int_{T}^{T + \delta} \phi(t) \, dt 
    = \delta \lim_{t \to \infty} \phi(t).
\end{equation*}
Moreover, since $\phi$ is monotonically decreasing, 
$\phi(t) - \phi(t + \delta) \ge 0$ for every $t \in \R$. The monotone 
convergence theorem therefore yields
\begin{equation*}
    \int_{\R} (\phi(t) - \phi(t + \delta)) \, dt
    = \lim_{T \to \infty} \int_{-T}^{T} 
    (\phi(t) - \phi(t + \delta)) \, dt 
    = \delta \Big(\lim_{t \to -\infty} \phi(t) 
    - \lim_{t \to \infty} \phi(t)\Big) 
    = \delta R.
\end{equation*}
Combining this identity with \eqref{eq:integral-interval-length}, we 
obtain
\begin{equation*}
    \int_{\R} d(x) \, dx = \frac{R(A - a)}{\sigma}.
\end{equation*}
Substituting this expression into \eqref{eq:complexity-bound-f-G-in-d} 
yields
\begin{equation*}
    \compl(f_G) \le \frac{R}{4 \sigma} \cdot \frac{R(A - a)}{\sigma} 
    = \frac{R^2(A - a)}{4 \sigma^2}.
\end{equation*}
This proves the desired bound under condition (ii).

Under either condition, the corresponding bound is finite, which, 
together with the regularity established at the beginning of the proof, 
implies that $f_G \in \Fnlc$. 
\end{proof}

\subsubsection{Construction of the counterexample in \eqref{eq:log-concave-mixture-counterexample}}
\label{pf:log-concave-mixture-counterexample}

\textbf{Step 1: Construct a smooth approximation to the positive-part 
function.}

Let $\rho$ be a nonnegative, even, and infinitely differentiable function 
on $\R$, supported on $[-1, 1]$, such that
\begin{equation*}
    \int_{\R} \rho(u) \, du = 1.
\end{equation*} 
Note that, since $\rho$ is even, we have
\begin{equation*}
    \int_{\R} u \rho(u) \, du = 0.
\end{equation*}
For each $\epsilon > 0$, define
\begin{equation*}
    H_{\epsilon}(t) = \int_{\R} (t - \epsilon u)_+ \rho(u) \, du, 
    \quad t \in \R.
\end{equation*}

We first establish several properties of $H_{\epsilon}$. Since the 
positive-part function is $1$-Lipschitz and differentiable everywhere 
except at zero, the dominated convergence theorem implies that 
$H_{\epsilon}$ is differentiable on $\R$, with 
\begin{equation*}
    H_{\epsilon}'(t) 
    = \int_{-\infty}^{t/\epsilon} \rho(u) \, du,
    \quad t \in \R.
\end{equation*}
Consequently, 
\begin{equation*}
    H_{\epsilon}''(t) = \frac{1}{\epsilon} \rho(t/\epsilon),
    \quad t \in \R.
\end{equation*}
Since $\rho$ is nonnegative and infinitely differentiable on $\R$, it 
follows that $H_{\epsilon}$ is convex and infinitely differentiable on 
$\R$. Moreover, since $\rho$ is supported on $[-1, 1]$, we have
\begin{equation*}
    H_{\epsilon}(t) = 0, \quad t \le -\epsilon
    \quad \text{and} \quad
    H_{\epsilon}(t) = \int_{\R} (t - \epsilon u) \rho(u) \, du = t,
    \quad t \ge \epsilon.
\end{equation*}
Thus, for $|t| \ge \epsilon$,
\begin{equation}\label{eq:H-epsilon-expressions}
    H_{\epsilon}(t) = \begin{cases}
        0, & \text{if } t \le -\epsilon, \\
        t, & \text{if } t \ge \epsilon
    \end{cases}
    \quad \text{and} \quad
    H_{\epsilon}'(t) = \begin{cases}
        0, & \text{if } t \le -\epsilon, \\
        1, & \text{if } t \ge \epsilon.
    \end{cases}
\end{equation}
Finally, by Jensen's inequality and the convexity of the positive-part 
function, 
\begin{equation}\label{eq:H-epsilon-lower-bound}
    H_{\epsilon}(t) = \int_{\R} (t - \epsilon u)_+ \rho(u) \, du
    \ge \Big(\int_{\R} (t - \epsilon u) \rho(u) \, du\Big)_+
    = t_+
\end{equation}
for every $t \in \R$.

\textbf{Step 2: Construct a strictly positive and infinitely 
differentiable log-concave density.}

Define
\begin{equation*}
    B(x) = 2 H_1(x) - x,
    \quad x \in \R.
\end{equation*}
Since $H_1$ is convex and infinitely differentiable on $\R$, so is $B$. 
Moreover, by \eqref{eq:H-epsilon-lower-bound}, we have
\begin{equation}\label{eq:B-lower-bound}
    B(x) \ge 2x_+ - x = |x|,
    \quad x \in \R.
\end{equation}
It also follows from \eqref{eq:H-epsilon-expressions} that
\begin{equation}\label{eq:B-expression-for-large-x}
    B(x) = |x|, \quad |x| \ge 1.
\end{equation}

We now construct a sequence of smooth convex functions to be added to 
$B$. Let $b_0 = 1$, and, for each integer $n \ge 1$, recursively define 
\begin{equation*}
    d_n = \exp(b_{n - 1}) 
    \quad \text{and} \quad
    b_n = b_{n - 1} + d_n.
\end{equation*}
By construction,
\begin{equation}\label{eq:b-n-expression-in-d}
    b_n = 1 + \sum_{j = 1}^{n} d_j, 
    \quad n \ge 0,
\end{equation}
where the sum is understood to be zero when $n = 0$. Since 
$b_{n - 1} \ge 1$ and hence $d_n \ge e$ for every $n \ge 1$, we have 
$b_n \to \infty$ and $d_n \to \infty$ as $n \to \infty$. For each 
$n \ge 1$, define
\begin{equation*}
    \epsilon_n = \frac{1}{d_n}.
\end{equation*}
In particular,
\begin{equation}\label{eq:epsilon-n-bound}
    0 < \epsilon_n \le \frac{1}{e} < \frac{1}{2},
    \quad n \ge 1.
\end{equation}
Consider the function 
\begin{equation}\label{eq:U-definition}
    U(x) = B(x) + \sum_{n = 1}^{\infty} d_n H_{\epsilon_n}(x - 2n),
    \quad x \in \R.
\end{equation}
Observe that the sum on the right-hand side is locally finite. Indeed, 
for any compact interval $[a, A] \subset \R$, 
\begin{equation*}
    x - 2n \le A - 2n \le -\epsilon_n
\end{equation*}
for every $x \in [a, A]$ and all sufficiently large $n$. Thus, by 
\eqref{eq:H-epsilon-expressions}, 
\begin{equation*}
    H_{\epsilon_n}(x - 2n) = 0
\end{equation*}
for every $x \in [a, A]$ and all sufficiently large $n$.

Since $B$ and $H_{\epsilon_n}$, $n \ge 1$, are convex and infinitely 
differentiable on $\R$, and the sum in \eqref{eq:U-definition} is 
locally finite with positive coefficients, it follows that $U$ is also 
convex and infinitely differentiable on $\R$. Moreover, since 
$H_{\epsilon_n}$ is nonnegative for every $n \ge 1$, it follows from 
\eqref{eq:B-lower-bound} that
\begin{equation*}
    U(x) \ge B(x) \ge |x|,
    \quad x \in \R.
\end{equation*}
Consequently, 
\begin{equation*}
    0 < \int_{\R} \exp(-U(x)) \, dx 
    \le \int_{\R} \exp(-|x|) \, dx 
    = 2 < \infty.
\end{equation*}
Let 
\begin{equation*}
    Z = \int_{\R} \exp(-U(x)) \, dx,
\end{equation*}
and define
\begin{equation*}
    f(x) = \frac{1}{Z} \exp(-U(x)),
    \quad x \in \R.
\end{equation*}
By construction, $f$ is a strictly positive and infinitely 
differentiable density on $\R$. Furthermore, since
\begin{equation*}
    \log f(x) = -U(x) - \log Z
\end{equation*}
and $U$ is convex, $f$ is log-concave.

\textbf{Step 3: Derive an expression for the derivative of $\log f_G$ 
on suitable intervals.}

Consider the location mixture density 
\begin{equation*}
    f_G(x) = \frac{1}{2} f(x) + \frac{1}{2} f(x - 1),
    \quad x \in \R.
\end{equation*}
Since $f$ is strictly positive and infinitely differentiable on $\R$, 
so is $f_G$. In particular, $f_G$ satisfies conditions~(i)–(iii) of the 
definition of $\Fnlc$. By the smooth characterization of $\compl$, it 
remains to show that
\begin{equation*}
    \compl(f_G) = \int_{\R} ((\log f_G)''(x))_+ \, dx = \infty.
\end{equation*}

For each $n \ge 1$, define the interval 
\begin{equation*}
    I_n := [2n + \epsilon_n, 2n + 1/2].
\end{equation*}
By \eqref{eq:epsilon-n-bound}, these intervals are nondegenerate and 
pairwise disjoint. Fix $n \ge 1$ and $x \in I_n$. We first derive 
expressions for $U(x)$ and $U(x - 1)$ and their derivatives. Observe 
that, since $x > 1$ and $x - 1 > 1$, it follows from 
\eqref{eq:B-expression-for-large-x} that
\begin{equation*}
    B(x) = x 
    \quad \text{and} \quad
    B(x - 1) = x - 1.
\end{equation*}
Moreover, for every $1 \le j \le n - 1$, we have
\begin{equation*}
    x - 2j > x - 1 - 2j \ge 2(n - j) + \epsilon_n - 1 
    \ge \epsilon_n + 1 > \epsilon_j.
\end{equation*}
Consequently, by \eqref{eq:H-epsilon-expressions}, 
\begin{equation*}
    H_{\epsilon_j}(x - 2j) = x - 2j
    \quad \text{and} \quad
    H_{\epsilon_j}(x - 1 - 2j) = x - 1 - 2j.
\end{equation*}
Similarly, for every $j \ge n + 1$, we have
\begin{equation*}
    x - 1 - 2j < x - 2j \le 2(n - j) + \frac{1}{2} 
    \le -\frac{3}{2} < -\epsilon_j.
\end{equation*}
Consequently,
\begin{equation*}
    H_{\epsilon_j}(x - 2j) = H_{\epsilon_j}(x - 1 - 2j) = 0.
\end{equation*}
Finally, since 
\begin{equation*}
    x - 2n \ge \epsilon_n
    \quad \text{and} \quad
    x - 1 - 2n \le -\frac{1}{2} < -\epsilon_n,
\end{equation*}
we have
\begin{equation*}
    H_{\epsilon_n}(x - 2n) = x - 2n
    \quad \text{and} \quad
    H_{\epsilon_n}(x - 1 - 2n) = 0.
\end{equation*}

Write 
\begin{equation*}
    t := x - 2n \in [\epsilon_n, 1/2].
\end{equation*}
Combining these observations with the definition of $U$ in 
\eqref{eq:U-definition}, we obtain
\begin{equation*}
    U(x) = x + \sum_{j = 1}^{n - 1} d_j (x - 2j) + d_n t
    \quad \text{and} \quad
    U(x - 1) = x - 1 + \sum_{j = 1}^{n - 1} d_j (x - 1 - 2j).
\end{equation*}
Thus, by \eqref{eq:b-n-expression-in-d}, 
\begin{equation}\label{eq:U-x-minus-U-x-1}
    U(x) - U(x - 1) = 1 + \sum_{j = 1}^{n - 1} d_j + d_n t 
    = b_{n - 1} + d_n t.
\end{equation}
Similarly, using \eqref{eq:H-epsilon-expressions}, we obtain
\begin{equation}\label{eq:U-derivative-expressions}
    U'(x) = 1 + \sum_{j = 1}^{n - 1} d_j + d_n = b_n
    \quad \text{and} \quad
    U'(x - 1) = 1 + \sum_{j = 1}^{n - 1} d_j = b_{n - 1}.
\end{equation}

We now derive an expression for $(\log f_G)'(x)$. Since 
\begin{equation*}
    f_G(x) = \frac{1}{2Z} \big(\exp(-U(x)) + \exp(-U(x - 1))\big),
\end{equation*}
direct differentiation yields
\begin{equation*}
    (\log f_G)'(x) = \frac{f_G'(x)}{f_G(x)}
    = - \frac{U'(x) \exp(-U(x)) + U'(x - 1) \exp(-U(x - 1))}{
    \exp(-U(x)) + \exp(-U(x - 1))}.
\end{equation*}
Substituting the expressions in \eqref{eq:U-derivative-expressions} into 
the preceding identity and recalling that $b_n = b_{n - 1} + d_n$, we 
obtain
\begin{equation*}
    (\log f_G)'(x) 
    = - \frac{(b_{n - 1} + d_n) \exp(-U(x)) 
    + b_{n - 1} \exp(-U(x - 1))}{\exp(-U(x)) + \exp(-U(x - 1))}
    = -b_{n - 1} - \frac{d_n}{1 + \exp(U(x) - U(x - 1))}.
\end{equation*}
Consequently, by \eqref{eq:U-x-minus-U-x-1} and the fact that 
$d_n = \exp(b_{n - 1})$,
\begin{equation}\label{eq:log-f-G-derivative-on-I_n}
    (\log f_G)'(2n + t) = -b_{n - 1} 
    - \frac{1}{\exp(-b_{n - 1}) + \exp(d_n t)}
\end{equation}
for every $t \in [\epsilon_n, 1/2]$ and $n \ge 1$.

\textbf{Step 4: Establish that the complexity of $f_G$ is infinite.}

Recall that $\epsilon_n = 1/d_n$. Taking $t = \epsilon_n$ and $t = 1/2$ 
in \eqref{eq:log-f-G-derivative-on-I_n}, we obtain
\begin{equation*}
    (\log f_G)'(2n + \epsilon_n) 
    = -b_{n - 1} - \frac{1}{\exp(-b_{n - 1}) + e}
    \quad \text{and} \quad
    (\log f_G)'\Big(2n + \frac{1}{2}\Big) 
    = -b_{n - 1} - \frac{1}{\exp(-b_{n - 1}) + \exp(d_n / 2)}.
\end{equation*}
Consequently, 
\begin{equation*}
    (\log f_G)'\Big(2n + \frac{1}{2}\Big) - (\log f_G)'(2n + \epsilon_n)
    = \frac{1}{\exp(-b_{n - 1}) + e} 
    - \frac{1}{\exp(-b_{n - 1}) + \exp(d_n / 2)}.
\end{equation*}
Since $b_{n - 1} \to \infty$ and $d_n \to \infty$ as $n \to \infty$, the 
right-hand side converges to $e^{-1}$. Thus, there exists an integer 
$n_0 \ge 1$ such that
\begin{equation*}
    (\log f_G)'\Big(2n + \frac{1}{2}\Big) - (\log f_G)'(2n + \epsilon_n) 
    \ge \frac{1}{2e},
    \quad n \ge n_0.
\end{equation*}
By the fundamental theorem of calculus, it follows that
\begin{equation*}
    \int_{I_n} ((\log f_G)''(x))_+ \, dx 
    \ge \int_{I_n} (\log f_G)''(x) \, dx
    = (\log f_G)'\Big(2n + \frac{1}{2}\Big) 
    - (\log f_G)'(2n + \epsilon_n) 
    \ge \frac{1}{2e}
\end{equation*}
for every $n \ge n_0$. Finally, since the intervals $I_n$, $n \ge n_0$ 
are pairwise disjoint, we obtain
\begin{equation*}
    \compl(f_G) = \int_{\R} ((\log f_G)''(x))_+ \, dx 
    \ge \sum_{n = n_0}^{\infty} \int_{I_n} ((\log f_G)''(x))_+ \, dx
    \ge \sum_{n = n_0}^{\infty} \frac{1}{2e} 
    = \infty.
\end{equation*}
Therefore, $f_G \notin \Fnlc$, as desired.

\subsubsection{Proof of Example \ref{ex:laplace-location-scale-mixtures}}
For each $\mu \in \R$ and $\sigma > 0$, write
\begin{equation*}
    k_{\mu, \sigma}(x) 
    := \frac{1}{2\sigma} \exp\!\Big(\!-\frac{|x - \mu|}{\sigma}\Big),
    \quad x \in \R,
\end{equation*}
so that 
\begin{equation*}
    f_G(x) = \int k_{\mu, \sigma}(x) \, dG(\mu, \sigma).
\end{equation*}
For each $x \in \R$, let $G_x$ denote the probability distribution given 
by 
\begin{equation*}
    dG_x(\mu, \sigma) 
    = \frac{k_{\mu, \sigma}(x)}{f_G(x)} dG(\mu, \sigma).
\end{equation*}
The right derivative of $\log k_{\mu, \sigma}$, denoted by 
$S_{\mu, \sigma}$, is given by
\begin{equation*}
    S_{\mu, \sigma}(x) = \begin{cases}
        \sigma^{-1}, & \text{if } x < \mu, \\
        -\sigma^{-1}, & \text{if } x \ge \mu.
    \end{cases}
\end{equation*}
Since the standard Laplace density is strictly positive and log-concave 
on $\R$, Lemma~\ref{lem:variation-bound-log-concave-mixtures} implies 
that $f_G$ satisfies conditions~(i)–(iii) of the definition of $\Fnlc$ 
and that
\begin{equation*}
    \compl(f_G) \le \int_{\R} v(x) \, dx,
\end{equation*}
where 
\begin{equation*}
    v(x) := \var_x(S_{\mu, \sigma}(x)).
\end{equation*}
As before, we use $\E_x$ and $\var_x$ to denote the expectation and 
variance with respect to $G_x$. We bound the integral on the right-hand 
side by separately considering the contribution from the interval 
$[a, A]$ and those from the two tails.

\textbf{Step 1: Bound the contribution from $[a, A]$.}

Since $\sigma \ge \sigma_-$ almost surely with respect to $G$, and 
$G_x$ is absolutely continuous with respect to $G$, for every 
$x \in \R$, we have
\begin{equation*}
    |S_{\mu, \sigma}(x)| = \frac{1}{\sigma} 
    \le \frac{1}{\sigma_-}
\end{equation*}
almost surely with respect to $G_x$. Consequently,
\begin{equation*}
    v(x) = \var_x(S_{\mu, \sigma}(x)) \le \frac{1}{\sigma_-^2}.
\end{equation*}
It follows that
\begin{equation*}
    \int_{a}^{A} v(x) \, dx \le \frac{A - a}{\sigma_-^2}.
\end{equation*}

\textbf{Step 2: Bound the contribution from the two tails.}

We first consider the contribution from the right tail $(A, \infty)$. 
Since $\mu \le A$ almost surely with respect to $G$, for every $x > A$,
we have
\begin{equation*}
    k_{\mu, \sigma}'(x) = -\frac{1}{\sigma} k_{\mu, \sigma}(x)
    \quad \text{and} \quad
    k_{\mu, \sigma}''(x) = \frac{1}{\sigma^2} k_{\mu, \sigma}(x)
\end{equation*}
for $G$-almost every $(\mu, \sigma)$. Since
\begin{equation*}
    k_{\mu, \sigma}(x) \le \frac{1}{2\sigma} \le \frac{1}{2\sigma_-},
\end{equation*}
it follows that
\begin{equation*}
    |k_{\mu, \sigma}'(x)| \le \frac{1}{2\sigma_-^2}
    \quad \text{and} \quad
    k_{\mu, \sigma}''(x) 
    = \frac{(k_{\mu, \sigma}'(x))^2}{k_{\mu, \sigma}(x)}
    = \frac{1}{\sigma^2} k_{\mu, \sigma}(x)
    \le \frac{1}{2\sigma_-^3}.
\end{equation*}
Thus, both conditions~\eqref{eq:first-derivative-bound-k-theta} and 
\eqref{eq:second-derivative-bound-k-theta} of 
Lemma~\ref{lem:mixture-derivative-expressions} are satisfied on 
$(A, \infty)$. Since 
\begin{equation*}
    S_{\mu, \sigma}(x) = -\frac{1}{\sigma}
    \quad \text{and} \quad
    S_{\mu, \sigma}'(x) = 0
\end{equation*}
for every $x > A$ and $G$-almost every (and hence $G_x$-almost every) 
$(\mu, \sigma)$, applying 
Lemma~\ref{lem:mixture-derivative-expressions} yields
\begin{equation}\label{eq:log-f-G-derivative-right-tail}
    (\log f_G)'(x) = -\E_x[\sigma^{-1}]
    \quad \text{and} \quad
    (\log f_G)''(x) = \var_x(\sigma^{-1}) = v(x) \ge 0
\end{equation}
for every $x > A$. 

Recall that $\sigma_+ = \esssup_G \sigma$ and the convention 
$1/\infty = 0$. Since
\begin{equation*}
    \frac{1}{\sigma_+} \le \frac{1}{\sigma} \le \frac{1}{\sigma_-}
\end{equation*}
almost surely with respect to $G$, the same inequalities hold almost 
surely with respect to $G_x$. Thus, by 
\eqref{eq:log-f-G-derivative-right-tail}, 
\begin{equation*}
    - \frac{1}{\sigma_-} 
    \le (\log f_G)'(x) 
    \le - \frac{1}{\sigma_+},
    \quad x > A.
\end{equation*}
In particular, $(\log f_G)'$ is bounded and monotonically increasing on 
$(A, \infty)$, and hence its limits at $A$ from the right and at 
$\infty$ exist and are finite.

Since $\log f_G$ is twice continuously differentiable on $(A, \infty)$, 
for every $A < c < d < \infty$, the fundamental theorem of calculus 
and \eqref{eq:log-f-G-derivative-right-tail} yield
\begin{equation*}
    \int_{c}^{d} v(x) \, dx 
    = \int_{c}^{d} (\log f_G)''(x) \, dx
    = (\log f_G)'(d) - (\log f_G)'(c).
\end{equation*}
Letting $c \downarrow A$ and $d \to \infty$ and applying the monotone 
convergence theorem, we obtain
\begin{equation*}
    \int_{A}^{\infty} v(x) \, dx 
    = \lim_{x \to \infty} (\log f_G)'(x) 
    - \lim_{x \downarrow A} (\log f_G)'(x)
    \le \frac{1}{\sigma_-} - \frac{1}{\sigma_+}.
\end{equation*}

The contribution from the left tail $(-\infty, a)$ can be bounded 
similarly. Applying Lemma~\ref{lem:mixture-derivative-expressions} gives
\begin{equation*}
    (\log f_G)'(x) = \E_x[\sigma^{-1}]
    \quad \text{and} \quad
    (\log f_G)''(x) = \var_x(\sigma^{-1}) = v(x) \ge 0
\end{equation*}
for every $x < a$. In particular, 
\begin{equation*}
    \frac{1}{\sigma_+} 
    \le (\log f_G)'(x) 
    \le \frac{1}{\sigma_-},
    \quad x < a.
\end{equation*}
Consequently, by the same argument as above, 
\begin{equation*}
    \int_{-\infty}^{a} v(x) \, dx 
    = \lim_{x \uparrow a} (\log f_G)'(x) 
    - \lim_{x \to -\infty} (\log f_G)'(x)
    \le \frac{1}{\sigma_-} - \frac{1}{\sigma_+}.
\end{equation*}

Combining the contributions from $[a, A]$ and the two tails, we obtain
\begin{equation*}
    \compl(f_G) 
    \le \int_{\R} v(x) \, dx 
    = \int_{-\infty}^{a} v(x) \, dx + \int_{a}^{A} v(x) \, dx
    + \int_{A}^{\infty} v(x) \, dx
    \le \frac{A - a}{\sigma_-^2} 
    + 2\Big(\frac{1}{\sigma_-} - \frac{1}{\sigma_+}\Big).
\end{equation*}
Since this bound is finite and conditions~(i)–(iii) of the definition of 
$\Fnlc$ have already been verified by 
Lemma~\ref{lem:variation-bound-log-concave-mixtures}, we conclude that 
$f_G \in \Fnlc$. This completes the proof.

\subsubsection{Proof of Example \ref{ex:t-mixtures}}

\textbf{Step 1: Compute the complexity of the Student's $t$ density.}

Fix $v > 0$. Recall that the Student's $t$ density with $v$ degrees of 
freedom is given by 
\begin{equation*}
    t_v(x) = \frac{\Gamma((v + 1)/2)}{\sqrt{v \pi} \Gamma(v/2)}
    \Big(1 + \frac{x^2}{v}\Big)^{-(v + 1)/2},
    \quad x \in \R.
\end{equation*}
Since $t_v$ is strictly positive and infinitely differentiable on $\R$, 
it satisfies conditions~(i)–(iii) of the definition of $\Fnlc$. 

Direct differentiation gives
\begin{equation*}
    (\log t_v)'(x) = -\frac{(v + 1) x}{v + x^2}
    \quad \text{and} \quad
    (\log t_v)''(x) = \frac{(v + 1)(x^2 - v)}{(v + x^2)^2}.
\end{equation*}
In particular, $(\log t_v)''(x) > 0$ if and only if $|x| > \sqrt{v}$. 
Moreover, we have
\begin{equation*}
    \lim_{x \to -\infty} (\log t_v)'(x) 
    = \lim_{x \to \infty} (\log t_v)'(x) = 0,
    \quad
    (\log t_v)'(-\sqrt{v}) = \frac{v + 1}{2\sqrt{v}},
    \quad \text{and} \quad
    (\log t_v)'(\sqrt{v}) = -\frac{v + 1}{2\sqrt{v}}.
\end{equation*}
Consequently, 
\begin{equation*}
    \compl(t_v) = \int_{\R} ((\log t_v)''(x))_+ \, dx
    = \int_{-\infty}^{-\sqrt{v}} ((\log t_v)''(x))_+ \, dx
    + \int_{\sqrt{v}}^{\infty} ((\log t_v)''(x))_+ \, dx
    = \frac{v + 1}{2\sqrt{v}} + \frac{v + 1}{2\sqrt{v}}
    = \frac{v + 1}{\sqrt{v}}.
\end{equation*}
Thus, $t_v \in \Fnlc$ with the asserted complexity.

\textbf{Step 2: Bound the integral of the negative part of 
$(\log f_G)''$.}

We first bound the integral of the negative part of $(\log f_G)''$. We 
will then use the vanishing limits of $(\log f_G)'$ at both tails to 
show that the integrals of the positive and negative parts are equal.

Suppose that $G$ is supported on $[a, A] \times [\sigma_-, \infty)$, 
where $-\infty < a \le A < \infty$ and $\sigma_- > 0$. For each 
$(\mu, \sigma) \in [a, A] \times [\sigma_-, \infty)$, define
\begin{equation*}
    k_{\mu, \sigma}(x) 
    = \frac{1}{\sigma} t_v\Big(\frac{x - \mu}{\sigma}\Big),
    \quad x \in \R,
\end{equation*}
so that 
\begin{equation*}
    f_G(x) = \int k_{\mu, \sigma}(x) \, dG(\mu, \sigma),
    \quad x \in \R.
\end{equation*}
Since $t_v$ is strictly positive and twice continuously differentiable 
on $\R$, the discussion following 
Lemma~\ref{lem:mixture-derivative-expressions} shows that the family of 
functions $k_{\mu, \sigma}$ satisfies 
\eqref{eq:first-derivative-bound-k-theta} and 
\eqref{eq:second-derivative-bound-k-theta} of 
Lemma~\ref{lem:mixture-derivative-expressions} and that $f_G$ is a
strictly positive and twice continuously differentiable density on $\R$ 
satisfying conditions~(i)–(iii) of the definition of $\Fnlc$.

For each $x \in \R$, let $G_x$ denote the probability distribution 
given by 
\begin{equation*}
    dG_x(\mu, \sigma) 
    = \frac{k_{\mu, \sigma}(x)}{f_G(x)} \, dG(\mu, \sigma)
\end{equation*}
and write $S_{\mu, \sigma} := (\log k_{\mu, \sigma})'$. As before, 
we use $\E_x$ and $\var_x$ to denote the expectation and variance with
respect to $G_x$, respectively.

For every $x \in \R$, we have
\begin{equation*}
    S_{\mu, \sigma}(x) = \frac{1}{\sigma} 
    (\log t_v)'\Big(\frac{x - \mu}{\sigma}\Big) 
    = -\frac{(v + 1)(x - \mu)}{v \sigma^2 + (x - \mu)^2}
\end{equation*}
and 
\begin{equation*}
    S_{\mu, \sigma}'(x) = \frac{1}{\sigma^2}
    (\log t_v)''\Big(\frac{x - \mu}{\sigma}\Big)
    = \frac{(v + 1)((x - \mu)^2 - v \sigma^2)}{
    (v \sigma^2 + (x - \mu)^2)^2}.
\end{equation*}
Consequently, 
\begin{equation}\label{eq:S-mu-sigma-prime-negative-part}
    (S_{\mu, \sigma}'(x))_- 
    =  \frac{(v + 1)(v \sigma^2 - (x - \mu)^2)_+}{
    (v \sigma^2 + (x - \mu)^2)^2}
    \le \frac{v + 1}{v \sigma^2 + (x - \mu)^2},
\end{equation}
where, for $z \in \R$, we write $z_- := \max(-z, 0)$.

By Lemma~\ref{lem:mixture-derivative-expressions}, for every $x \in \R$,
\begin{equation*}
    (\log f_G)''(x) 
    = \E_x[S_{\mu, \sigma}'(x)] + \var_x(S_{\mu, \sigma}(x)).
\end{equation*}
Since the variance term is nonnegative, it follows that
\begin{equation*}
    ((\log f_G)''(x))_- \le (\E_x[S_{\mu, \sigma}'(x)])_-
    \le \E_x[(S_{\mu, \sigma}'(x))_-]
    \le (v + 1) \E_x\Big[\frac{1}{v \sigma^2 + (x - \mu)^2}\Big],
\end{equation*}
where the second inequality follows from Jensen's inequality, and the 
last inequality follows from \eqref{eq:S-mu-sigma-prime-negative-part}.

For each $x \in \R$, define
\begin{equation*}
    d(x) := \text{dist}(x, [a, A]) 
    = \begin{cases}
        a - x, & \text{if } x < a, \\
        0, & \text{if } a \le x \le A, \\
        x - A, & \text{if } x > A.
    \end{cases}
\end{equation*}
Since $\sigma \ge \sigma_-$ and $\mu \in [a, A]$ almost surely with 
respect to $G_x$, we have
\begin{equation*}
    v \sigma^2 + (x - \mu)^2 
    \ge v \sigma_-^2 + (d(x))^2
\end{equation*}
almost surely with respect to $G_x$. Thus, 
\begin{equation*}
    ((\log f_G)''(x))_- 
    \le \frac{v + 1}{v \sigma_-^2 + (d(x))^2},
    \quad x \in \R.
\end{equation*}
Integrating both sides of this inequality over $\R$, we obtain
\begingroup
\allowdisplaybreaks
\begin{align*}
    &\int_{\R} ((\log f_G)''(x))_- \, dx
    \le (v + 1) \int_{\R} \frac{1}{v \sigma_-^2 + (d(x))^2} \, dx \\
    &\qquad= (v + 1) \Big(\frac{A - a}{v \sigma_-^2} 
    + \int_{-\infty}^{a} \frac{1}{v \sigma_-^2 + (a - x)^2} \, dx
    + \int_{A}^{\infty} \frac{1}{v \sigma_-^2 + (x - A)^2} \, dx\Big) \\
    &\qquad= (v + 1) \Big(\frac{A - a}{v \sigma_-^2} 
    + 2 \int_{0}^{\infty} \frac{1}{v \sigma_-^2 + t^2} \, dt\Big)
    = (v + 1) \Big(\frac{A - a}{v \sigma_-^2} 
    + \frac{\pi}{\sqrt{v} \sigma_-}\Big) < \infty.
\end{align*}
\endgroup

\textbf{Step 3: Establish the desired bound on $\compl(f_G)$.}

We first show that $(\log f_G)'(x)$ converges to zero as 
$x \to \pm \infty$. By Lemma~\ref{lem:mixture-derivative-expressions},
for every $x \in \R \setminus [a, A]$, 
\begin{equation*}
    |(\log f_G)'(x)| = |\E_x[S_{\mu, \sigma}(x)]|
    \le \E_x[|S_{\mu, \sigma}(x)|]
    = (v + 1) \E_x \Big[\frac{|x - \mu|}{v \sigma^2 + (x - \mu)^2}\Big]
    \le (v + 1) \E_x \Big[\frac{1}{|x - \mu|}\Big]
    \le \frac{v + 1}{d(x)}.
\end{equation*}
Since $d(x) \to \infty$ as $x \to \pm \infty$, it follows that 
\begin{equation*}
    \lim_{x \to -\infty} (\log f_G)'(x) 
    = \lim_{x \to \infty} (\log f_G)'(x) = 0.
\end{equation*}

Now, since $\log f_G$ is twice continuously differentiable on $\R$, the 
fundamental theorem of calculus implies that, for every $T > 0$,
\begin{equation*}
    \int_{-T}^{T} ((\log f_G)''(x))_+ \, dx
    = \int_{-T}^{T} ((\log f_G)''(x))_- \, dx 
    + (\log f_G)'(T) - (\log f_G)'(-T).
\end{equation*}
Letting $T \to \infty$ and applying the monotone convergence theorem, we 
obtain
\begin{equation*}
    \int_{\R} ((\log f_G)''(x))_+ \, dx
    = \int_{\R} ((\log f_G)''(x))_- \, dx.
\end{equation*}
Combining this with the bound established in Step~2, we conclude that
\begin{equation*}
    \compl(f_G) = \int_{\R} ((\log f_G)''(x))_+ \, dx
    \le (v + 1) \Big(\frac{A - a}{v \sigma_-^2} 
    + \frac{\pi}{\sqrt{v} \sigma_-}\Big) < \infty.
\end{equation*}
Since the remaining conditions in the definition of $\Fnlc$ have already 
been verified in Step~2, this proves that $f_G \in \Fnlc$.

\subsubsection{Proof of Example \ref{ex:shifted-log-normal-mixtures}}

\textbf{Step 1: Establish the smoothness and compute the complexity of 
a log-normal density.} 

Fix $\mu \in \R$ and $\sigma > 0$. We first show that 
$\ell_{\mu, \sigma}$ is infinitely differentiable on $\R$, including at 
$x = 0$. Observe that, for every nonnegative integer $r$ and every 
$x > 0$, we can write
\begin{equation}\label{eq:log-normal-density-derivatives}
    \ell_{\mu, \sigma}^{(r)}(x) 
    = \frac{P_r(\log x)}{x^{r + 1}} 
    \exp\!\Big(\!-\frac{(\log x - \mu)^2}{2\sigma^2}\Big),
\end{equation}
where $P_r$ is a polynomial. Indeed, for $r = 0$, this representation 
holds with
\begin{equation*}
    P_0(u) = \frac{1}{\sqrt{2 \pi} \sigma}, 
    \quad u \in \R.
\end{equation*} 
Moreover, differentiating the right-hand side of 
\eqref{eq:log-normal-density-derivatives} shows that if the 
representation holds for $r$, then it also holds for $r + 1$, with 
\begin{equation*}
    P_{r + 1}(u) = P_r'(u) 
    - \Big(r + 1 + \frac{u - \mu}{\sigma^2}\Big) P_r(u),
    \quad u \in \R.
\end{equation*}
Since $P_{r + 1}$ is also a polynomial, the representation 
\eqref{eq:log-normal-density-derivatives} follows by induction.

For every nonnegative integer $r$ and every $q \ge 0$, 
\eqref{eq:log-normal-density-derivatives} implies that
\begin{equation}\label{eq:log-normal-density-derivatives-decay}
    x^{-q} |\ell_{\mu, \sigma}^{(r)}(x)|
    = |P_r(\log x)| 
    \exp\!\Big(\!-\frac{(\log x - \mu)^2}{2\sigma^2} 
    - (r + 1 + q) \log x\Big)
    \to 0
\end{equation}
as $x \downarrow 0$, since the negative quadratic term in $\log x$ 
dominates the linear term in the exponent, and the resulting 
exponential decay dominates the polynomial factor. In particular, 
taking $r = q = 0$ in 
\eqref{eq:log-normal-density-derivatives-decay} shows that 
$\ell_{\mu, \sigma}$ is continuous at zero. Suppose now that 
$\ell_{\mu, \sigma}$ is $r$ times continuously differentiable on $\R$, 
with $\ell_{\mu, \sigma}^{(r)}(0) = 0$. Taking $q = 1$ in 
\eqref{eq:log-normal-density-derivatives-decay}, we obtain
\begin{equation*}
    \lim_{x \downarrow 0} \frac{\ell_{\mu, \sigma}^{(r)}(x)
    - \ell_{\mu, \sigma}^{(r)}(0)}{x} = 0.
\end{equation*}
Since $\ell_{\mu, \sigma}$ is identically zero on $(-\infty, 0]$, the 
corresponding left-hand limit is also zero. Thus, 
$\ell_{\mu, \sigma}^{(r + 1)}(0)$ exists and equals zero. Furthermore, 
applying \eqref{eq:log-normal-density-derivatives-decay} with $r + 1$ in 
place of $r$ and $q = 0$ shows that
\begin{equation*}
    \lim_{x \downarrow 0} \ell_{\mu, \sigma}^{(r + 1)}(x) = 0.
\end{equation*}
Hence, $\ell_{\mu, \sigma}^{(r + 1)}$ is continuous at zero. By 
induction, we conclude that $\ell_{\mu, \sigma}$ is infinitely 
differentiable on $\R$, with $\ell_{\mu, \sigma}^{(r)}(0) = 0$, 
$r = 0, 1, 2, \dots$. Since $\supp(\ell_{\mu, \sigma}) = [0, \infty)$ 
and $\ell_{\mu, \sigma}$ is strictly positive on $(0, \infty)$, it 
follows that $\ell_{\mu, \sigma}$ satisfies conditions~(i)–(iii) of 
the definition of $\Fnlc$.

We next compute its complexity. Direct differentiation yields
\begin{equation*}
    (\log \ell_{\mu, \sigma})'(x) 
    = -\frac{\log x - \mu + \sigma^2}{\sigma^2 x}
    \quad \text{and} \quad
    (\log \ell_{\mu, \sigma})''(x) 
    = \frac{\log x - \mu + \sigma^2 - 1}{\sigma^2 x^2}
\end{equation*}
for every $x > 0$. Define
\begin{equation*}
    x_0 = \exp(\mu + 1 - \sigma^2).
\end{equation*}
Then, $(\log \ell_{\mu, \sigma})''(x)$ is negative on $(0, x_0)$, 
zero at $x_0$, and positive on $(x_0, \infty)$. Moreover,
\begin{equation*}
    (\log \ell_{\mu, \sigma})'(x_0) = - \frac{1}{\sigma^2 x_0}
    \quad \text{and} \quad
    \lim_{x \to \infty} (\log \ell_{\mu, \sigma})'(x) = 0.
\end{equation*}
Consequently, by the smooth characterization of $\compl$ and the 
fundamental theorem of calculus,
\begingroup
\allowdisplaybreaks
\begin{align*}
    \compl(\ell_{\mu, \sigma}) 
    &= \int_{0}^{\infty} ((\log \ell_{\mu, \sigma})''(x))_+ \, dx
    = \int_{x_0}^{\infty} (\log \ell_{\mu, \sigma})''(x) \, dx
    = \lim_{x \to \infty} (\log \ell_{\mu, \sigma})'(x) 
    - (\log \ell_{\mu, \sigma})'(x_0) \\
    &= \frac{1}{\sigma^2 x_0} 
    = \frac{\exp(\sigma^2 - \mu - 1)}{\sigma^2} 
    < \infty.
\end{align*}
\endgroup
Thus, $\ell_{\mu, \sigma} \in \Fnlc$ with the asserted complexity.

\textbf{Step 2: Establish the regularity of the mixture.}

Fix an integer $m \ge 1$, and let $\mu_j, \gamma_j \in \R$, 
$\sigma_j > 0$, and $p_j > 0$, $j = 1, \dots, m$, with 
$\sum_{j = 1}^{m} p_j = 1$. Consider the mixture density 
\begin{equation*}
    f_G(x) = \sum_{j = 1}^{m} p_j \ell_{\mu_j, \sigma_j}(x - \gamma_j),
    \quad x \in \R.
\end{equation*}
Let
\begin{equation*}
    \gamma_0 = \min_{1 \le j \le m} \gamma_j.
\end{equation*}
By construction, $f_G(x) = 0$ for every $x \le \gamma_0$ and 
$f_G(x) > 0$ for every $x > \gamma_0$. Thus, 
\begin{equation*}
    \supp(f_G) = [\gamma_0, \infty).
\end{equation*}
Moreover, as shown in Step~1, each component density is infinitely 
differentiable on $\R$. Since $f_G$ is a finite mixture of such 
densities, it is also infinitely differentiable on $\R$. In particular,
since $f_G$ is strictly positive on $(\gamma_0, \infty)$, $\log f_G$ is
infinitely differentiable on $(\gamma_0, \infty)$. Therefore, $f_G$ 
satisfies conditions~(i)–(iii) of the definition of $\Fnlc$. 

By the smooth characterization of $\compl$, it remains to show that 
\begin{equation*}
    \compl(f_G) = \int_{\gamma_0}^{\infty} ((\log f_G)''(x))_+ \, dx 
    < \infty.
\end{equation*}

\textbf{Step 3: Establish the concavity near the left endpoint.}

Let 
\begin{equation*}
    J_0 = \{j \in \{1, \dots, m\}: \gamma_j = \gamma_0\}.
\end{equation*}
Choose $\delta_0 > 0$ sufficiently small so that 
\begin{equation*}
    \gamma_0 + \delta_0 < \gamma_j 
\end{equation*}
for every $j \notin J_0$. If $J_0 = \{1, \dots, m\}$, we may take 
$\delta_0 = 1$. For every $t \in (0, \delta_0)$, only the components 
indexed by $J_0$ contribute to $f_G(\gamma_0 + t)$. Consequently, 
\begin{equation}\label{eq:f-g-gamma-0-t-left-endpoint}
    f_G(\gamma_0 + t) = \sum_{j \in J_0} p_j \ell_{\mu_j, \sigma_j}(t)
    = \frac{1}{t} \sum_{j \in J_0} \frac{p_j}{\sigma_j} 
    \varphi\Big(\frac{\log t - \mu_j}{\sigma_j}\Big) 
    = \frac{F(\log t)}{t},
\end{equation}
where 
\begin{equation*}
    F(u) := \sum_{j \in J_0} \frac{p_j}{\sigma_j} 
    \varphi\Big(\frac{u - \mu_j}{\sigma_j}\Big),
    \quad u \in \R.
\end{equation*}
Observe that $F$ is a weighted sum of Gaussian densities with positive 
weights, which need not sum to one.

Write $\Lambda := \log F$, and define
\begin{equation*}
    \sigma_* = \max_{j \in J_0} \sigma_j
    \quad \text{and} \quad
    \mu_* = \min\{\mu_j: j \in J_0, \ \sigma_j = \sigma_*\}.
\end{equation*}
By Lemma~\ref{lem:finite-gaussian-mixtures}, we have
\begin{equation*}
    \Lambda'(u) = -\frac{u - \mu_*}{\sigma_*^2} + o(1)
    \quad \text{and} \quad
    \Lambda''(u) = -\frac{1}{\sigma_*^2} + o(1)
\end{equation*}
as $u \to -\infty$. In particular, 
\begin{equation}\label{eq:lambda-derivatives-asymptotics}
    \lim_{u \to -\infty} \Lambda'(u) = \infty
    \quad \text{and} \quad
    \lim_{u \to -\infty} \Lambda''(u) = -\frac{1}{\sigma_*^2}.
\end{equation}
On the other hand, taking logarithms on both sides of 
\eqref{eq:f-g-gamma-0-t-left-endpoint} gives
\begin{equation*}
    \log f_G(\gamma_0 + t) = \Lambda(\log t) - \log t, 
    \quad 0 < t < \delta_0.
\end{equation*}
Differentiating both sides with respect to $t$ yields 
\begin{equation*}
    (\log f_G)'(\gamma_0 + t) = \frac{\Lambda'(\log t) - 1}{t}
    \quad \text{and} \quad
    (\log f_G)''(\gamma_0 + t) 
    = \frac{\Lambda''(\log t) - \Lambda'(\log t) + 1}{t^2}.
\end{equation*}
Since $\log t \to -\infty$ as $t \downarrow 0$, it follows from 
\eqref{eq:lambda-derivatives-asymptotics} that
\begin{equation*}
    \lim_{t \downarrow 0} (\Lambda''(\log t) - \Lambda'(\log t) + 1) 
    = -\infty.
\end{equation*}
Thus, there exists $\delta \in (0, \delta_0)$ such that
\begin{equation*}
    (\log f_G)''(x) < 0, 
    \quad \gamma_0 < x < \gamma_0 + \delta.
\end{equation*}
Consequently, 
\begin{equation*}
    \int_{\gamma_0}^{\gamma_0 + \delta} 
    ((\log f_G)''(x))_+ \, dx = 0.
\end{equation*}

\textbf{Step 4: Bound the contribution from the right tail.}

Fix $R > \gamma_0 + \delta$ sufficiently large so that
\begin{equation*}
    R > \max_{1 \le j \le m} 
    \big(\gamma_j + \exp(\mu_j + 1 - \sigma_j^2)\big).
\end{equation*}
For each $j = 1, \dots, m$, write
\begin{equation*}
    k_j(x) := \ell_{\mu_j, \sigma_j}(x - \gamma_j),
    \quad x \in \R,
\end{equation*}
so that 
\begin{equation*}
    f_G(x) = \sum_{j = 1}^{m} p_j k_j(x), 
    \quad x \in \R.
\end{equation*}
For every $x > \max_{1 \le j \le m} \gamma_j$, define
\begin{equation*}
    \pi_j(x) = \frac{p_j k_j(x)}{f_G(x)},
    \quad j = 1, \dots, m,
\end{equation*}
and let $S_j = (\log k_j)'$ on this interval. Observe that, for each 
$j = 1, \dots, m$, we have
\begin{equation*}
    S_j(x) = - \frac{\log(x - \gamma_j) - \mu_j + \sigma_j^2}{
    \sigma_j^2 (x - \gamma_j)}
    \quad \text{and} \quad
    S_j'(x) = \frac{\log(x - \gamma_j) - \mu_j + \sigma_j^2 - 1}{
    \sigma_j^2 (x - \gamma_j)^2}.
\end{equation*} 
In particular, by our choice of $R$, 
\begin{equation}\label{eq:S-j-derivative-positive}
    S_j'(x) > 0, 
    \quad x \ge R, \ j = 1, \dots, m.
\end{equation}
Since each $k_j$ is strictly positive and infinitely differentiable 
on $(\max_{1 \le j \le m} \gamma_j, \infty)$ and there are only 
finitely many components, both 
conditions~\eqref{eq:first-derivative-bound-k-theta} and 
\eqref{eq:second-derivative-bound-k-theta} of 
Lemma~\ref{lem:mixture-derivative-expressions} are satisfied on this 
interval. Thus, applying Lemma~\ref{lem:mixture-derivative-expressions}
and using the nonnegativity of the variance term yields
\begin{equation*}
    (\log f_G)'(x) = \sum_{j = 1}^{m} \pi_j(x) S_j(x)
    \quad \text{and} \quad
    (\log f_G)''(x) \ge \sum_{j = 1}^{m} \pi_j(x) S_j'(x).
\end{equation*} 
By \eqref{eq:S-j-derivative-positive}, we have
\begin{equation*}
    (\log f_G)''(x) > 0, 
    \quad x \ge R.
\end{equation*}
Moreover, since $\pi_j(x) > 0$ for every $j = 1, \dots, m$ and 
$\sum_{j = 1}^{m} \pi_j(x) = 1$, it follows from the first derivative 
identity that
\begin{equation*}
    |(\log f_G)'(x)| \le \sum_{j = 1}^{m} \pi_j(x) |S_j(x)|
    \le \max_{1 \le j \le m} |S_j(x)|.
\end{equation*}
Since 
\begin{equation*}
    \lim_{x \to \infty} S_j(x) = 0,
    \quad j = 1, \dots, m,
\end{equation*}
and there are only finitely many components, the right-hand side of 
the preceding inequality converges to zero as $x \to \infty$. Thus, 
\begin{equation*}
    \lim_{x \to \infty} (\log f_G)'(x) = 0.
\end{equation*}
Consequently, by the fundamental theorem of calculus and the 
monotone convergence theorem, 
\begin{equation*}
    \int_{R}^{\infty} ((\log f_G)''(x))_+ \, dx 
    = \int_{R}^{\infty} (\log f_G)''(x) \, dx 
    = \lim_{T \to \infty} \big((\log f_G)'(T) - (\log f_G)'(R)\big)
    = -(\log f_G)'(R) < \infty.
\end{equation*} 

Finally, since $(\log f_G)''$ is continuous on the compact interval 
$[\gamma_0 + \delta, R]$, we have
\begin{equation*}
    \int_{\gamma_0 + \delta}^{R} ((\log f_G)''(x))_+ \, dx < \infty.
\end{equation*}
Combining this with the bounds established above and in Step~3, we 
obtain
\begin{equation*}
    \compl(f_G) 
    = \int_{\gamma_0}^{\gamma_0 + \delta} ((\log f_G)''(x))_+ \, dx 
    + \int_{\gamma_0 + \delta}^{R} ((\log f_G)''(x))_+ \, dx 
    + \int_{R}^{\infty} ((\log f_G)''(x))_+ \, dx 
    < \infty.
\end{equation*}
Since the remaining conditions in the definition of $\Fnlc$ have already 
been verified in Step~2, we conclude that $f_G \in \Fnlc$.

\subsection{Proofs of Results in Appendix \ref{pf:examples}}

\subsubsection{Proof of Lemma \ref{lem:mixture-derivative-expressions}}
\label{pf:mixture-derivative-expressions}
\begin{proof}[Proof of Lemma \ref{lem:mixture-derivative-expressions}]

By modifying $k_{\theta}$ on a $G$-null set if necessary, we may assume 
without loss of generality that $k_{\theta}$ is strictly positive and 
continuously differentiable on $I$ for every $\theta \in \Theta$. Note 
that this modification preserves the measurability assumption and all 
the almost-everywhere assumptions of the lemma. Moreover, since 
$\theta \mapsto k_{\theta}(x)$ is measurable for every $x \in I$, it 
follows by expressing the derivative as a pointwise limit of measurable 
difference quotients that $\theta \mapsto k_{\theta}'(x)$ is also 
measurable for every $x \in I$.

\textbf{Step 1: Establish the regularity of $f_G$ and derive the 
first-order derivative identity.}

Fix $x \in I$, and choose a compact subinterval $K \subset I$ containing 
$x$ in its interior. By \eqref{eq:first-derivative-bound-k-theta}, we 
have
\begin{equation*}
    0 < k_{\theta}(x) \le D_K(\theta)
\end{equation*}
for $G$-almost every $\theta \in \Theta$. Since $D_K$ is $G$-integrable, 
it follows that
\begin{equation*}
    0 < f_G(x) = \int k_{\theta}(x) \, dG(\theta) 
    \le \int D_K(\theta) \, dG(\theta) 
    < \infty.
\end{equation*}
Thus, $f_G$ is finite and strictly positive on $I$.

We next show that $f_G$ is differentiable on $I$. For every nonzero $h$ 
sufficiently close to zero so that $x + h \in K$, the mean value theorem 
and \eqref{eq:first-derivative-bound-k-theta} yield
\begin{equation*}
    \Big|\frac{k_{\theta}(x + h) - k_{\theta}(x)}{h}\Big|
    \le \sup_{y \in K} |k_{\theta}'(y)| \le D_K(\theta)
\end{equation*}
for $G$-almost every $\theta \in \Theta$. Moreover, since $k_{\theta}$ 
is differentiable at $x$, we have
\begin{equation*}
    \lim_{h \to 0} \frac{k_{\theta}(x + h) - k_{\theta}(x)}{h} 
    = k_{\theta}'(x).
\end{equation*}
Hence, by the dominated convergence theorem,
\begin{equation}\label{eq:f-G-first-derivative-identity}
    f_G'(x) = \lim_{h \to 0} \frac{f_G(x + h) - f_G(x)}{h}
    = \lim_{h \to 0} \int \frac{k_{\theta}(x + h) - k_{\theta}(x)}{h} 
    \, dG(\theta)
    = \int k_{\theta}'(x) \, dG(\theta).
\end{equation}
Furthermore, by the continuity of $k_{\theta}'$ on $I$ and 
\eqref{eq:first-derivative-bound-k-theta}, another application of the 
dominated convergence theorem yields
\begin{equation*}
    \lim_{y \to x} f_G'(y) 
    = \lim_{y \to x} \int k_{\theta}'(y) \, dG(\theta)
    = \int k_{\theta}'(x) \, dG(\theta)
    = f_G'(x).
\end{equation*}
Since $x \in I$ was arbitrary, we conclude that $f_G$ is continuously 
differentiable on $I$.

For each $x \in I$, the strict positivity and finiteness of $f_G(x)$ 
ensure that $G_x$ is a well-defined probability distribution on 
$\Theta$. Moreover, by \eqref{eq:first-derivative-bound-k-theta},
\begin{equation*}
    \E_x[|S_{\theta}(x)|] 
    = \frac{1}{f_G(x)} \int |S_{\theta}(x)| k_{\theta}(x) \, dG(\theta)
    = \frac{1}{f_G(x)} \int |k_{\theta}'(x)| \, dG(\theta) 
    < \infty.
\end{equation*}
Consequently, by \eqref{eq:f-G-first-derivative-identity}, we have
\begin{equation*}
    (\log f_G)'(x) = \frac{f_G'(x)}{f_G(x)} 
    = \int S_{\theta}(x) \frac{k_{\theta}(x)}{f_G(x)} \, dG(\theta)
    = \E_x[S_{\theta}(x)]
\end{equation*}
for every $x \in I$. This establishes the first-order derivative 
identity.

\textbf{Step 2: Establish the covariance identity.}

Let $B: \Theta \to \R$ be a bounded measurable function, and define
\begin{equation*}
    N_B(x) = \int B(\theta) k_{\theta}(x) \, dG(\theta),
    \quad x \in I.
\end{equation*} 
By the boundedness of $B$ and \eqref{eq:first-derivative-bound-k-theta}, 
for every compact subinterval $K \subset I$, we have
\begin{equation*}
    \sup_{x \in K}\!\big(|B(\theta) k_{\theta}(x)| 
    + |B(\theta) k_{\theta}'(x)|\big) 
    \le \|B\|_{\infty} D_K(\theta)
\end{equation*}
for $G$-almost every $\theta \in \Theta$, where 
\begin{equation*}
    \|B\|_{\infty} := \sup_{\theta \in \Theta} |B(\theta)| < \infty.
\end{equation*}
Thus, repeating the argument in Step~1, we conclude that $N_B$ is 
continuously differentiable on $I$, with
\begin{equation*}
    N_B'(x) = \int B(\theta) k_{\theta}'(x) \, dG(\theta),
    \quad x \in I.
\end{equation*}
Since 
\begin{equation}\label{eq:E-x-B-theta}
    \E_x[B(\theta)] = \frac{N_B(x)}{f_G(x)}
\end{equation}
and $f_G$ is strictly positive and continuously differentiable on $I$, 
it follows that the function $x \mapsto \E_x[B(\theta)]$ is also 
continuously differentiable on $I$.

Moreover, since $B$ is bounded and $S_{\theta}(x)$ is integrable with 
respect to $G_x$, we have
\begin{equation*}
    \E_x[|B(\theta) S_{\theta}(x)|] 
    \le \|B\|_{\infty} \E_x[|S_{\theta}(x)|] < \infty.
\end{equation*}
In particular, the covariance between $B(\theta)$ and $S_{\theta}(x)$ 
with respect to $G_x$ is well-defined and finite. Differentiating both 
sides of \eqref{eq:E-x-B-theta} with respect to $x$, we obtain
\begin{equation*}
    \frac{d}{dx} \E_x[B(\theta)] 
    = \frac{N_B'(x)}{f_G(x)} - \frac{N_B(x) f_G'(x)}{(f_G(x))^2} 
    = \E_x[B(\theta) S_{\theta}(x)] 
    - \E_x[B(\theta)] \E_x[S_{\theta}(x)]
    = \cov_x(B(\theta), S_{\theta}(x))
\end{equation*}
for every $x \in I$. This establishes the covariance identity.

\textbf{Step 3: Establish the second-order derivative identity.}

Suppose now that $k_{\theta}$ is twice continuously differentiable on 
$I$ for $G$-almost every $\theta \in \Theta$ and that condition 
\eqref{eq:second-derivative-bound-k-theta} holds. By again modifying 
$k_{\theta}$ on a $G$-null set if necessary, we may assume that 
$k_{\theta}$ is twice continuously differentiable on $I$ for every 
$\theta \in \Theta$. As before, the measurability of 
$\theta \mapsto k_{\theta}''(x)$ for every $x \in I$ follows by 
expressing the second derivative as a pointwise limit of measurable 
difference quotients of the first derivative.

Applying the same argument as in Step~1 to the first derivative of 
$f_G$ and using \eqref{eq:second-derivative-bound-k-theta}, we can 
show that $f_G$ is twice continuously differentiable on $I$, with
\begin{equation}\label{eq:f-G-second-derivative-expression}
    f_G''(x) = \int k_{\theta}''(x) \, dG(\theta), 
    \quad x \in I.
\end{equation}

We next verify that $S_{\theta}(x)$ is square-integrable and that 
$S_{\theta}'(x)$ is integrable with respect to $G_x$ for every 
$x \in I$. Observe that
\begin{equation}\label{eq:S-theta-expressions}
    S_{\theta}(x) = \frac{k_{\theta}'(x)}{k_{\theta}(x)}
    \quad \text{and} \quad
    S_{\theta}'(x) = \frac{k_{\theta}''(x)}{k_{\theta}(x)} 
    - \frac{(k_{\theta}'(x))^2}{(k_{\theta}(x))^2}.
\end{equation}
By \eqref{eq:second-derivative-bound-k-theta}, we have
\begin{equation*}
    \E_x[(S_{\theta}(x))^2] 
    = \frac{1}{f_G(x)} 
    \int (S_{\theta}(x))^2 k_{\theta}(x) \, dG(\theta)
    = \frac{1}{f_G(x)} 
    \int \frac{(k_{\theta}'(x))^2}{k_{\theta}(x)} \, dG(\theta) 
    < \infty.
\end{equation*}
Similarly, by \eqref{eq:second-derivative-bound-k-theta} and 
\eqref{eq:S-theta-expressions},
\begin{equation*}
    \E_x[|S_{\theta}'(x)|] 
    = \frac{1}{f_G(x)} \int |S_{\theta}'(x)| k_{\theta}(x) \, dG(\theta)
    \le \frac{1}{f_G(x)} \int \Big(|k_{\theta}''(x)| 
    + \frac{(k_{\theta}'(x))^2}{k_{\theta}(x)}\Big) \, dG(\theta)
    < \infty.
\end{equation*}
Consequently, both $\E_x[S_{\theta}'(x)]$ and $\var_x(S_{\theta}(x))$ 
are well-defined and finite.

Finally, observe from \eqref{eq:S-theta-expressions} that
\begin{equation*}
    \frac{k_{\theta}''(x)}{k_{\theta}(x)} 
    = S_{\theta}'(x) + (S_{\theta}(x))^2.
\end{equation*}
Thus, by \eqref{eq:f-G-second-derivative-expression},
\begin{equation*}
    \frac{f_G''(x)}{f_G(x)} 
    = \int \frac{k_{\theta}''(x)}{k_{\theta}(x)} 
    \frac{k_{\theta}(x)}{f_G(x)} \, dG(\theta)
    = \E_x[S_{\theta}'(x)] + \E_x[(S_{\theta}(x))^2].
\end{equation*}
Combining this with the first-order derivative identity established in 
Step~1, we obtain
\begin{equation*}
    (\log f_G)''(x) = \frac{f_G''(x)}{f_G(x)} 
    - \Big(\frac{f_G'(x)}{f_G(x)}\Big)^2
    = \E_x[S_{\theta}'(x)] + \var_x(S_{\theta}(x))
\end{equation*}
for every $x \in I$. This establishes the second-order derivative 
identity and completes the proof.
\end{proof}

\subsubsection{Proof of Lemma \ref{lem:variation-bound-log-concave-mixtures}}
\label{pf:variation-bound-log-concave-mixtures}
\begin{proof}[Proof of Lemma \ref{lem:variation-bound-log-concave-mixtures}]

\textbf{Step 1: Establish the regularity of $f_G$.}

Since $f$ is strictly positive and log-concave on $\R$, $\log f$ is a 
finite concave function on $\R$. Thus, $\log f$ is locally Lipschitz, and 
its right derivative $\phi$ is finite, monotonically decreasing, and 
right-continuous on $\R$. Moreover, $\phi$ agrees with $(\log f)'$ almost 
everywhere with respect to the Lebesgue measure.

Fix $M > 0$. For every $x \in [-M, M]$ and every 
$(\mu, \sigma) \in [a, A] \times [\sigma_-, \infty)$, we have
\begin{equation*}
    \Big|\frac{x - \mu}{\sigma}\Big|
    \le \frac{M + \max(|a|, |A|)}{\sigma_-} =: M_0.
\end{equation*}
Since $f$ is continuous and strictly positive on $\R$, it follows that
\begin{equation*}
    0 < k_{\mu, \sigma}(x) 
    \le \frac{1}{\sigma_-} \sup_{|u| \le M_0} |f(u)| < \infty.
\end{equation*}
Consequently, $f_G(x)$ is finite and strictly positive for every 
$x \in [-M, M]$. 

Moreover, since $\log f$ is locally Lipschitz, so is $f = \exp(\log f)$. 
Let $L_M$ be a Lipschitz constant of $f$ on $[-M_0, M_0]$. Then, for 
every $x, y \in [-M, M]$ and every 
$(\mu, \sigma) \in [a, A] \times [\sigma_-, \infty)$, we have
\begin{equation}\label{eq:k-mu-sigma-Lipschitz-inequality}
    |k_{\mu, \sigma}(y) - k_{\mu, \sigma}(x)|
    = \frac{1}{\sigma} \Big|f\Big(\frac{y - \mu}{\sigma}\Big) 
    - f\Big(\frac{x - \mu}{\sigma}\Big)\Big|
    \le \frac{L_M}{\sigma^2} |y - x|
    \le \frac{L_M}{\sigma_-^2} |y - x|.
\end{equation}
Integrating both sides with respect to $G$ and using the triangle 
inequality, we obtain
\begin{equation*}
    |f_G(y) - f_G(x)|
    \le \frac{L_M}{\sigma_-^2} |y - x|.
\end{equation*}
Since $M > 0$ was arbitrary, we conclude that $f_G$ is strictly 
positive and locally Lipschitz on $\R$. Furthermore, by Fubini's 
theorem, $f_G$ is a density.

Since $f_G$ is continuous and strictly positive on $\R$, it is bounded 
away from zero on every compact interval. Combining this with the local 
Lipschitz property of $f_G$, we conclude that $\log f_G$ is 
also locally Lipschitz on $\R$, and hence locally absolutely continuous. 
Therefore, $f_G$ satisfies conditions~(i)–(iii) of the definition 
of~$\Fnlc$.

\textbf{Step 2: Establish differentiation identities involving right 
derivatives.}

For every $(\mu, \sigma) \in [a, A] \times [\sigma_-, \infty)$ and 
every $x \in \R$, the right derivative of $k_{\mu, \sigma}$ at $x$ is 
given by
\begin{equation*}
    \lim_{h \downarrow 0} \frac{1}{h} 
    (k_{\mu, \sigma}(x + h) - k_{\mu, \sigma}(x))
    = \frac{1}{\sigma^2} f\Big(\frac{x - \mu}{\sigma}\Big) 
    \phi\Big(\frac{x - \mu}{\sigma}\Big)
    = k_{\mu, \sigma}(x) S_{\mu, \sigma}(x).
\end{equation*}
By \eqref{eq:k-mu-sigma-Lipschitz-inequality}, the difference quotients
\begin{equation*}
    \frac{k_{\mu, \sigma}(x + h) - k_{\mu, \sigma}(x)}{h}
\end{equation*}
are uniformly bounded over the mixing parameters $(\mu, \sigma)$ 
whenever $x$ and $x + h$ belong to a fixed compact interval. Hence, by 
the dominated convergence theorem, 
\begin{equation*}
    \lim_{h \downarrow 0} \frac{1}{h} (f_G(x + h) - f_G(x)) 
    = \int k_{\mu, \sigma}(x) S_{\mu, \sigma}(x) \, dG(\mu, \sigma).
\end{equation*}
Consequently, the right derivative of $\log f_G$, which we denote by 
$r$, exists at every $x \in \R$ and satisfies
\begin{equation}\label{eq:right-derivative-in-expectation}
    r(x) = \frac{\int k_{\mu, \sigma}(x) S_{\mu, \sigma}(x) 
    \, dG(\mu, \sigma)}{f_G(x)} 
    = \E_x[S_{\mu, \sigma}(x)],
\end{equation}
where $\E_x$ denotes the expectation with respect to $G_x$. Since 
$\log f_G$ is locally Lipschitz, it is differentiable almost everywhere 
with respect to the Lebesgue measure, and hence
\begin{equation*}
    r(x) = (\log f_G)'(x)
\end{equation*}
for almost every $x \in \R$.

We next establish a differentiation identity analogous to the covariance 
identity in Lemma~\ref{lem:mixture-derivative-expressions}. Let $B$ be 
a bounded measurable function on $[a, A] \times [\sigma_-, \infty)$, and 
define
\begin{equation*}
    m_B(x) = \E_x[B(\mu, \sigma)] 
    = \frac{\int B(\mu, \sigma) k_{\mu, \sigma}(x) 
    \, dG(\mu, \sigma)}{f_G(x)} .
\end{equation*}
By \eqref{eq:k-mu-sigma-Lipschitz-inequality} and the boundedness of 
$B$, the integral in the numerator is locally Lipschitz on $\R$. Since 
$f_G$ is strictly positive and locally Lipschitz, it follows that $m_B$ 
is also locally Lipschitz on $\R$.

Repeating the preceding argument based on the dominated convergence 
theorem, we can show that the right derivative of the integral in the 
numerator is given by
\begin{equation*}
    \int B(\mu, \sigma) k_{\mu, \sigma}(x) S_{\mu, \sigma}(x) 
    \, dG(\mu, \sigma).
\end{equation*}
Applying the quotient rule for right derivatives, we obtain
\begin{equation*}
    \lim_{h \downarrow 0} \frac{1}{h} (m_B(x + h) - m_B(x))
    = \E_x[B(\mu, \sigma) S_{\mu, \sigma}(x)] 
    - \E_x[B(\mu, \sigma)] \E_x[S_{\mu, \sigma}(x)]
    = \cov_x(B(\mu, \sigma), S_{\mu, \sigma}(x)).
\end{equation*}
Since $m_B$ is locally Lipschitz, its derivative exists almost 
everywhere and agrees with its right derivative whenever the 
former exists. Therefore,
\begin{equation*}
    m_B'(x) = \cov_x\!\big(B(\mu, \sigma), S_{\mu, \sigma}(x)\big)
\end{equation*}
for almost every $x \in \R$.

Moreover, the local Lipschitz continuity of $m_B$ implies that it is 
absolutely continuous on every compact interval. Hence, by the 
fundamental theorem of calculus, for every $x < y$,
\begin{equation}\label{eq:covariance-integral-identity}
    \E_y[B(\mu, \sigma)] - \E_x[B(\mu, \sigma)] 
    = \int_{x}^{y} 
    \cov_t\!\big(B(\mu, \sigma), S_{\mu, \sigma}(t)\big) \, dt.
\end{equation}

\textbf{Step 3: Establish an upper bound on the increments of $r$.}

We show that, for every $x < y$,
\begin{equation}\label{eq:r-increment-bound}
    r(y) - r(x) \le \int_{x}^{y} \var_t(S_{\mu, \sigma}(t)) \, dt.
\end{equation}
Fix $x < y$. We first observe that
\begin{equation}\label{eq:S-mu-sigma-uniform-bound}
    \sup_{t \in [x, y]} \sup_{\mu \in [a, A], \sigma \ge \sigma_-} 
    |S_{\mu, \sigma}(t)| 
    \le \frac{1}{\sigma_-} \sup_{|u| \le M_0} |\phi(u)| < \infty,
\end{equation}
where $M_0$ is as defined in Step~1 with $M = \max(|x|, |y|)$. Here, the 
finiteness follows from the fact that $\phi$ is finite and monotonically 
decreasing on $\R$.

Since $\phi$ is monotonically decreasing, so is $S_{\mu, \sigma}$ for 
every $(\mu, \sigma)$. Consequently, by 
\eqref{eq:right-derivative-in-expectation}, 
\begin{equation*}
    r(y) - r(x) = \E_y[S_{\mu, \sigma}(y)] - \E_x[S_{\mu, \sigma}(x)]
    \le \E_y[S_{\mu, \sigma}(y)] - \E_x[S_{\mu, \sigma}(y)].
\end{equation*}
By \eqref{eq:S-mu-sigma-uniform-bound}, $S_{\mu, \sigma}(y)$ is 
uniformly bounded over 
$(\mu, \sigma) \in [a, A] \times [\sigma_-, \infty)$. Thus, applying 
\eqref{eq:covariance-integral-identity} with 
$B(\mu, \sigma) = S_{\mu, \sigma}(y)$, we obtain
\begin{equation}\label{eq:r-increment-bound-intermediate}
    r(y) - r(x) \le \int_{x}^{y} 
    \cov_t\!\big(S_{\mu, \sigma}(y), S_{\mu, \sigma}(t)\big) \, dt.
\end{equation}

For every positive integer $N$, consider the partition
\begin{equation*}
    x = t_{N, 0} < t_{N, 1} < \cdots < t_{N, N} = y,
\end{equation*}
where 
\begin{equation*}
    t_{N, j} := x + \frac{j}{N} (y - x),
    \quad j = 0, \dots, N.
\end{equation*}
Applying \eqref{eq:r-increment-bound-intermediate} to each subinterval 
and summing the resulting inequalities, we obtain
\begin{equation*}
    r(y) - r(x) = \sum_{j = 1}^{N} (r(t_{N, j}) - r(t_{N, j - 1}))
    \le \sum_{j = 1}^{N} \int_{t_{N, j - 1}}^{t_{N, j}} 
    \cov_t\!\big(S_{\mu, \sigma}(t_{N, j}), 
    S_{\mu, \sigma}(t)\big) \, dt.
\end{equation*}
For each $N$, define $T_N: (x, y] \to (x, y]$ by 
\begin{equation*}
    T_N(t) = t_{N, j}
    \quad \text{if } t \in (t_{N, j - 1}, t_{N, j}],
\end{equation*}
for $j = 1, \dots, N$. Then, the preceding inequality can be rewritten 
as 
\begin{equation}\label{eq:r-increment-bound-grid}
    r(y) - r(x) \le \int_x^y 
    \cov_t\!\big(S_{\mu, \sigma}(T_N(t)), S_{\mu, \sigma}(t)\big) \, dt.
\end{equation}
By construction, for every $t \in (x, y]$, 
\begin{equation*}
    0 \le T_N(t) - t \le \frac{y - x}{N}.
\end{equation*}
Since $\phi$ is right-continuous, so is $S_{\mu, \sigma}$ for every 
$(\mu, \sigma)$. Consequently, 
\begin{equation*}
    \lim_{N \to \infty} S_{\mu, \sigma}(T_N(t)) = S_{\mu, \sigma}(t)
\end{equation*}
for every $t \in (x, y]$ and every 
$(\mu, \sigma) \in [a, A] \times [\sigma_-, \infty)$.

Combining this observation with the uniform bound in 
\eqref{eq:S-mu-sigma-uniform-bound}, the dominated convergence theorem 
applied with respect to $G_t$ yields
\begin{equation*}
    \lim_{N \to \infty} \E_t[S_{\mu, \sigma}(T_N(t))] 
    = \E_t[S_{\mu, \sigma}(t)]
    \quad \text{and} \quad
    \lim_{N \to \infty} \E_t[S_{\mu, \sigma}(T_N(t)) S_{\mu, \sigma}(t)] 
    = \E_t[(S_{\mu, \sigma}(t))^2] 
\end{equation*} 
for every $t \in (x, y]$. Combining these two identities, we obtain
\begin{equation*}
    \lim_{N \to \infty} \cov_t\!\big(S_{\mu, \sigma}(T_N(t)), 
    S_{\mu, \sigma}(t)\big) 
    = \var_t(S_{\mu, \sigma}(t)).
\end{equation*}
Furthermore, by \eqref{eq:S-mu-sigma-uniform-bound}, the integrand on 
the right-hand side of \eqref{eq:r-increment-bound-grid} is uniformly 
bounded in absolute value over $N \ge 1$ and $t \in (x, y]$. Thus, 
applying the dominated convergence theorem once more, this time to the 
integral in \eqref{eq:r-increment-bound-grid}, we obtain
\begin{equation*}
    r(y) - r(x) \le \int_x^y \var_t(S_{\mu, \sigma}(t)) \, dt.
\end{equation*}
Since $x < y$ were arbitrary, this establishes 
\eqref{eq:r-increment-bound}.

\textbf{Step 4: Bound the essential positive variation.} 

Since $r = (\log f_G)'$ almost everywhere on $\R$ and essential positive 
variation is invariant under modification on sets of Lebesgue measure 
zero, we have
\begin{equation*}
    \essV^+((\log f_G)'; \R) = \essV^+(r; \R).
\end{equation*}
For every partition $t_1 < \dots < t_{m + 1}$ consisting of points of 
approximate continuity of $r$, \eqref{eq:r-increment-bound} implies that 
\begin{equation*}
    \sum_{j = 1}^{m} (r(t_{j + 1}) - r(t_j))_+
    \le \sum_{j = 1}^{m} \int_{t_j}^{t_{j + 1}} 
    \var_t(S_{\mu, \sigma}(t)) \, dt
    \le \int_{\R} \var_x(S_{\mu, \sigma}(x)) \, dx.
\end{equation*} 
Taking the supremum over all such partitions yields
\begin{equation*}
    \essV^+((\log f_G)'; \R)
    = \essV^+(r; \R) 
    \le \int_{\R} \var_x(S_{\mu, \sigma}(x)) \, dx,
\end{equation*}
as desired. In particular, if the integral on the right-hand side is 
finite, then, together with the regularity established in Step~1, this 
implies that $f_G \in \Fnlc$.
\end{proof}

\subsubsection{Proof of Lemma \ref{lem:finite-gaussian-mixtures}}
\label{pf:finite-gaussian-mixtures}
\begin{proof}[Proof of Lemma \ref{lem:finite-gaussian-mixtures}]

By combining components with identical location and scale parameters, if 
necessary, we may assume without loss of generality that the parameter 
pairs $(\mu_j, \sigma_j)$, $j = 1, \dots, m$, are distinct. If $m = 1$, 
the conclusions of the lemma follow immediately by direct 
differentiation. We henceforth assume that $m \ge 2$.

\textbf{Step 1: Identify the dominant component in the right tail.}

Let $j_*$ denote the unique index satisfying 
\begin{equation*}
    (\mu_{j_*}, \sigma_{j_*}) = (\mu_+, \sigma_*).
\end{equation*}
For each $j \neq j_*$, define
\begin{equation*}
    R_j(x) = \frac{w_j \varphi_{\sigma_j}(x - \mu_j)}{w_{j_*} 
    \varphi_{\sigma_{*}}(x - \mu_+)},
    \quad x \in \R.
\end{equation*}
By the definition of the Gaussian density, we have
\begin{equation*}
    R_j(x) = C_j \exp(-a_j x^2 + b_j x), 
    \quad x \in \R,
\end{equation*}
where
\begin{equation*}
    a_j := \frac{1}{2\sigma_j^2} - \frac{1}{2\sigma_*^2}, \quad
    b_j := \frac{\mu_j}{\sigma_j^2} - \frac{\mu_+}{\sigma_*^2},
    \quad \text{and} \quad
    C_j := \frac{w_j \sigma_*}{w_{j_*} \sigma_j}
    \exp\!\Big(\!-\frac{\mu_j^2}{2\sigma_j^2} 
    + \frac{\mu_+^2}{2\sigma_*^2}\Big) > 0.
\end{equation*}

Fix $j \neq j_*$. By the definition of $\sigma_*$, we have 
$\sigma_j \le \sigma_*$. If $\sigma_j < \sigma_*$, then $a_j > 0$, and 
hence
\begin{equation*}
    -a_j x^2 + b_j x \le -\frac{a_j}{2} x^2
\end{equation*}
for all sufficiently large $x$. If instead $\sigma_j = \sigma_*$, then 
$a_j = 0$. Moreover, by the definition of $\mu_+$ and the assumption 
that the parameter pairs are distinct, we have $\mu_j < \mu_+$. 
Consequently, 
\begin{equation*}
    b_j = \frac{\mu_j - \mu_+}{\sigma_*^2} < 0.
\end{equation*}
Thus, in either case, we have
\begin{equation}\label{eq:R-j-tail-behavior}
    \lim_{x \to \infty} (1 + x^2) R_j(x) = 0
\end{equation}
for every $j \neq j_*$.

For each $x \in \R$, define
\begin{equation*}
    \pi_j(x) = \frac{w_j \varphi_{\sigma_j}(x - \mu_j)}{q(x)},
    \quad j = 1, \dots, m.
\end{equation*}
By construction, $\pi_j(x) > 0$ for every $j = 1, \dots, m$ and 
$\sum_{j = 1}^{m} \pi_j(x) = 1$. Moreover, by the definition of $R_j$, 
\begin{equation*}
    \pi_{j_*}(x) = \frac{1}{1 + \sum_{j \neq j_*} R_j(x)},
    \quad x \in \R,
\end{equation*}
and, for every $j \neq j_*$,
\begin{equation*}
    \pi_j(x) = \frac{R_j(x)}{1 + \sum_{k \neq j_*} R_k(x)} \le R_j(x),
    \quad x \in \R.
\end{equation*}
Combining these observations with \eqref{eq:R-j-tail-behavior}, we obtain
\begin{equation}\label{eq:limit-of-pi-j-infinity}
    \lim_{x \to \infty} \pi_{j_*}(x) = 1
    \quad \text{and} \quad
    \lim_{x \to \infty} (1 + x^2) \pi_j(x) = 0, 
    \quad j \neq j_*.
\end{equation}

\textbf{Step 2: Establish the asymptotic expressions in the right tail.}

For each $j = 1, \dots, m$, let
\begin{equation*}
    k_j(x) = \varphi_{\sigma_j}(x - \mu_j), 
    \quad x \in \R,
\end{equation*}
and define 
\begin{equation*}
    S_j(x) = (\log k_j)'(x) = -\frac{x - \mu_j}{\sigma_j^2},
    \quad x \in \R.
\end{equation*}
Then, 
\begin{equation*}
    S_j'(x) = -\frac{1}{\sigma_j^2},
    \quad x \in \R.
\end{equation*}
Since each $k_j$ is strictly positive and infinitely differentiable 
and there are only finitely many components, both 
conditions~\eqref{eq:first-derivative-bound-k-theta} and 
\eqref{eq:second-derivative-bound-k-theta} of 
Lemma~\ref{lem:mixture-derivative-expressions} are satisfied. Applying 
Lemma~\ref{lem:mixture-derivative-expressions} with the mixing 
distribution on $\{1, \dots, m\}$ assigning probability 
$w_j/\sum_{k = 1}^{m} w_k$ to $j$, and noting that multiplication by 
a positive constant does not affect the derivatives of the logarithm,
we obtain
\begin{equation}\label{eq:finite-gaussian-mixtures-first-derivative}
    (\log q)'(x) = \sum_{j = 1}^{m} \pi_j(x) S_j(x),
    \quad x \in \R,
\end{equation}
and 
\begin{equation}\label{eq:finite-gaussian-mixtures-second-derivative}
    (\log q)''(x) = -\sum_{j = 1}^{m} \frac{\pi_j(x)}{\sigma_j^2}
    + \var_{\pi(x)}(S_j(x)),
    \quad x \in \R,
\end{equation}
where $\var_{\pi(x)}$ denotes variance with respect to the probability 
distribution on $\{1, \dots, m\}$ with probabilities 
$\pi_1(x), \dots, \pi_m(x)$.

We first establish the asymptotic expression for $(\log q)'(x)$. Since
$\sum_{j = 1}^{m} \pi_j(x) = 1$, it follows from 
\eqref{eq:finite-gaussian-mixtures-first-derivative}~that
\begin{equation*}
    (\log q)'(x) - S_{j_*}(x) 
    = \sum_{j = 1}^{m} \pi_j(x) (S_j(x) - S_{j_*}(x))
    = \sum_{j \neq j_*} \pi_j(x) (S_j(x) - S_{j_*}(x))
\end{equation*}
for every $x \in \R$. Observe that, for each $j = 1, \dots, m$, 
\begin{equation*}
    S_j(x) - S_{j_*}(x) 
    = \Big(\frac{1}{\sigma_*^2} - \frac{1}{\sigma_j^2}\Big)x 
    + \frac{\mu_j}{\sigma_j^2} - \frac{\mu_+}{\sigma_*^2},
    \quad x \in \R.
\end{equation*}
Since there are only finitely many components, there exists a constant 
$C > 0$, depending only on the component parameters, such that
\begin{equation}\label{eq:S-j-difference-bound}
    \max_{1 \le j \le m} |S_j(x) - S_{j_*}(x)| \le C (1 + |x|),
    \quad x \in \R.
\end{equation}
Consequently, 
\begin{equation*}
    |(\log q)'(x) - S_{j_*}(x)| 
    \le \sum_{j \neq j_*} \pi_j(x) |S_j(x) - S_{j_*}(x)|
    \le C(1 + |x|) \sum_{j \neq j_*} \pi_j(x) 
    \to 0 
\end{equation*}
as $x \to \infty$, where the convergence follows from 
\eqref{eq:limit-of-pi-j-infinity}. Since 
\begin{equation*}
    S_{j_*}(x) = -\frac{x - \mu_+}{\sigma_*^2},
    \quad x \in \R,
\end{equation*}
we conclude that
\begin{equation*}
    (\log q)'(x) = -\frac{x - \mu_+}{\sigma_*^2} + o(1),
    \quad x \to \infty.
\end{equation*}

We next establish the asymptotic expression for $(\log q)''(x)$. Since 
$\pi_{j_*}(x) \to 1$ and $\pi_j(x) \to 0$ for every $j \neq j_*$ as 
$x \to \infty$, we have
\begin{equation}
\label{eq:gaussian-mixtures-second-derivative-limit-first-term}
    \lim_{x \to \infty} \sum_{j = 1}^{m} \frac{\pi_j(x)}{\sigma_j^2}
    = \frac{1}{\sigma_*^2}.
\end{equation}
On the other hand, since the mean minimizes the expected squared 
distance from a constant, the variance term in
\eqref{eq:finite-gaussian-mixtures-second-derivative} can be bounded 
as 
\begin{equation*}
    \var_{\pi(x)}(S_j(x)) 
    \le \sum_{j = 1}^{m} \pi_j(x) (S_j(x) - S_{j_*}(x))^2
    = \sum_{j \neq j_*} \pi_j(x) (S_j(x) - S_{j_*}(x))^2
    \le 2C^2 (1 + x^2) \sum_{j \neq j_*} \pi_j(x),
\end{equation*}
where the last inequality follows from \eqref{eq:S-j-difference-bound} 
and the inequality $(1 + |x|)^2 \le 2(1 + x^2)$. It therefore follows 
from \eqref{eq:limit-of-pi-j-infinity} that
\begin{equation*}
    \lim_{x \to \infty} \var_{\pi(x)}(S_j(x)) = 0.
\end{equation*}
Combining this with 
\eqref{eq:finite-gaussian-mixtures-second-derivative} and
\eqref{eq:gaussian-mixtures-second-derivative-limit-first-term}, we 
obtain
\begin{equation*}
    \lim_{x \to \infty} (\log q)''(x) = -\frac{1}{\sigma_*^2}.
\end{equation*}
This completes the proof of the asserted asymptotic expressions in the 
right tail.

\textbf{Step 3: Establish the asymptotic expressions in the left tail.}

Define 
\begin{equation*}
    \widetilde{q}(x) = q(-x),
    \quad x \in \R.
\end{equation*}
By the symmetry of the standard Gaussian density, we have
\begin{equation*}
    \widetilde{q}(x) 
    = \sum_{j = 1}^{m} w_j \varphi_{\sigma_j}(x + \mu_j).
\end{equation*}
Thus, $\widetilde{q}$ is a weighted sum of Gaussian densities with 
location parameters $-\mu_j$ and scale parameters $\sigma_j$, 
$j = 1, \dots, m$. In particular, its largest scale parameter is 
$\sigma_*$, and the largest location parameter among the components with 
scale $\sigma_*$ is 
\begin{equation*}
    \max_{j: \sigma_j = \sigma_*} (-\mu_j) = -\mu_-.
\end{equation*}
Applying the asymptotic expressions in the right tail established in 
Step~2 to $\widetilde{q}$, we obtain
\begin{equation*}
    (\log \widetilde{q})'(x) = -\frac{x + \mu_-}{\sigma_*^2} + o(1)
    \quad \text{and} \quad
    (\log \widetilde{q})''(x) = -\frac{1}{\sigma_*^2} + o(1)
\end{equation*}
as $x \to \infty$. Since $\log \widetilde{q}(x) = \log q(-x)$, we have 
\begin{equation*}
    (\log \widetilde{q})'(x) = -(\log q)'(-x) 
    \quad \text{and} \quad
    (\log \widetilde{q})''(x) = (\log q)''(-x).
\end{equation*}
Consequently, 
\begin{equation*}
    (\log q)'(-x) = \frac{x + \mu_-}{\sigma_*^2} + o(1)
    \quad \text{and} \quad
    (\log q)''(-x) = -\frac{1}{\sigma_*^2} + o(1)
\end{equation*}
as $x \to \infty$. Replacing $x$ by $-x$ yields the desired asymptotic 
expressions in the left tail.

Finally, since 
\begin{equation*}
    \lim_{x \to -\infty} (\log q)''(x)
    = \lim_{x \to \infty} (\log q)''(x)
    = -\frac{1}{\sigma_*^2} < 0,
\end{equation*}
there exists $M > 0$ such that 
\begin{equation*}
    (\log q)''(x) < 0
\end{equation*}
for every $x \in (-\infty, -M) \cup (M, \infty)$. This completes the 
proof.
\end{proof}

\subsection{Proofs of Results in Section \ref{estimator}}

\subsubsection{Proof of Proposition \ref{prop:existence-uniqueness}}
\begin{proof}[Proof of Proposition \ref{prop:existence-uniqueness}]
As discussed in Section~\ref{estimator}, 
Proposition~\ref{prop:representation-gnlc} implies that it suffices to 
establish existence and uniqueness for the optimization problem 
\eqref{nlcmle-nu}.

\textbf{Step 1: Existence.}
For each $\nu \in \calM_{\text{bdry}}$, let $U(\nu)$ denote the negative 
of the objective function in \eqref{nlcmle-nu}:
\begin{equation*}
    U(\nu) = -\frac{1}{n} \sum_{i = 1}^n \log f_{\nu}(X_i) 
    = \frac{1}{n} \sum_{i = 1}^{n} \int |X_i - s| \, d\nu(s) 
    + \log\!\bigg(\int_{X_1}^{X_n} 
    \exp \! \Big(\! -\int |x - s| \, d\nu(s) 
    \Big) \, dx \bigg).
\end{equation*}
Since $|X_i - s| \le X_n - X_1$ for all $i = 1, \dots, n$ and 
$s \in [X_1, X_n]$, we have
\begingroup
\allowdisplaybreaks
\begin{align*}
    U(\nu) &= \frac{1}{n} \sum_{i = 1}^{n} \int |X_i - s| \, d\nu^+(s) 
    - \frac{1}{n} \sum_{i = 1}^{n} \int |X_i - s| \, d\nu^-(s) \\
    &\quad
    + \log\!\bigg(\int_{X_1}^{X_n} 
    \exp \! \Big( \! -\int |x - s| \, d\nu^+(s) 
    + \int |x - s| \, d\nu^-(s) \Big) \, dx \bigg) \\
    &\ge \frac{1}{n} \sum_{i = 1}^{n} \int |X_i - s| \, d\nu^+(s) 
    - (X_n - X_1) \cdot \nu^-([X_1, X_n])
    + \log\!\bigg(\int_{X_1}^{X_n} 
    \exp \! \Big( \! -\int |x - s| \, d\nu^+(s) \Big) \, dx \bigg) \\
    &= U(\nu^+) - (X_n - X_1) \cdot \nu^-([X_1, X_n]).
\end{align*}
\endgroup
By definition, every $\nu \in \calM_{\text{bdry}}$ satisfies 
$\nu^-(\{X_1\}) = \nu^-(\{X_n\}) = 0$. Therefore, if 
$\nu^-((X_1, X_n)) \le V/2$, then
\begin{equation}\label{eq:U-nu-inequality}
    U(\nu) \ge U(\nu^+) - (X_n - X_1) \cdot \frac{V}{2}.
\end{equation} 
Moreover, since $f_{\nu^+}$ is log-concave for every 
$\nu \in \calM_{\text{bdry}}$, it follows that
\begin{equation*}
    \inf_{\nu \in \calM_{\text{bdry}}} U(\nu^+) 
    = \inf_{\nu \in \calM_{\text{bdry}}} \bigg( \!
    -\frac{1}{n} \sum_{i = 1}^{n} \log f_{\nu^+}(X_i)\bigg)
    \ge \inf_{f: \text{log-concave}} \bigg( \!
    -\frac{1}{n} \sum_{i = 1}^{n} \log f(X_i) \bigg).
\end{equation*}
Since the log-concave MLE exists, the right-hand side is finite. 
Combining this with \eqref{eq:U-nu-inequality}, we obtain
\begin{equation*}
    A := \inf_{\substack{\nu \in \calM_{\text{bdry}} \\ 
    \nu^-((X_1, X_n)) \le V/2}} U(\nu) 
    \ge \inf_{f: \text{log-concave}} \bigg( \!
    -\frac{1}{n} \sum_{i = 1}^{n} \log f(X_i) \bigg)
    - (X_n - X_1) \cdot \frac{V}{2}
    > -\infty.
\end{equation*}

Since $A > -\infty$, there exists a sequence $(\nu_k)_{k \ge 1}$ in 
$\calM_{\text{bdry}}$ such that $\nu_k^-((X_1, X_n)) \le V/2$ for 
$k \ge 1$ and 
\begin{equation*}
    \lim_{k \to \infty} U(\nu_k) = A.
\end{equation*}
Applying the following lemma (proved in 
Appendix~\ref{pf:positive-part-support-change}) to each $\nu_k$ and 
replacing $\nu_k$ with the corresponding measure if necessary, we assume 
that $\nu_k^+$ is supported on $\{X_1, \dots, X_n\}$ for every $k \ge 1$.

\begin{lemma}\label{lem:positive-part-support-change}
    For every finite signed Borel measure $\mu \in \calM_{\text{bdry}}$, 
    there exists a finite signed Borel measure 
    $\widetilde{\mu} \in \calM_{\text{bdry}}$ with Jordan decomposition
    $\widetilde{\mu} = \widetilde{\mu}^+ - \widetilde{\mu}^-$ such that
    \begin{equation*}        
        \widetilde{\mu}^+ \text{ is supported on } \{X_1, \dots, X_n\},
        \quad
        \widetilde{\mu}^- \le \mu^-, 
        \quad \text{and} \quad
        U(\widetilde{\mu}) \le U(\mu).
    \end{equation*} 
\end{lemma}

Moreover, by discarding finitely many terms if necessary, we further 
assume that 
\begin{equation*}
    U(\nu_k) \le A + 1, 
    \quad k \ge 1.
\end{equation*}
Combining this with \eqref{eq:U-nu-inequality} yields
\begin{equation}\label{eq:U-nu-plus-inequality}
    U(\nu_k^+) \le A + 1 + (X_n - X_1) \cdot \frac{V}{2},
    \quad k \ge 1.
\end{equation}

Recall the definitions of $f_{\nu, c}$ and $T(\nu_1, \nu_2, c)$ from 
\eqref{eq:definition-of-f-nu-c} and \eqref{eq:definition-of-T}, 
respectively. Observe that, for every $\nu \in \calM_{\text{bdry}}$, we 
have $(\nu^+, \nu^-) \in \calP$, and
\begin{equation*}
    U(\nu) = \min_{c > 0} T(\nu^+, \nu^-, c) - 1.
\end{equation*}
In particular, 
\begin{equation*}
    U(\nu_k^+) = \min_{c > 0} T(\nu_k^+, 0, c) - 1, 
    \quad k \ge 1.
\end{equation*}
Now, for each finite (nonnegative) Borel measure $\mu$, supported on 
$\{X_1, \dots, X_n\}$ and satisfying \eqref{eq:nu1-boundary-condition}, 
and a constant $c > 0$, define
\begin{equation}\label{eq:definition-of-psi}
    \psi_i := \psi_i(\mu, c) = \log f_{\mu, c}(X_i), 
    \quad i = 1, \dots, n.
\end{equation}
Since $\mu$ is supported on $\{X_1, \dots, X_n\}$, $\log f_{\mu, c}$ is 
a continuous piecewise linear function whose slope may change only at 
the points $X_1, \dots, X_n$. Therefore, we can express $T(\mu, 0, c)$ 
as
\begin{equation*}
    T(\mu, 0, c) = -\frac{1}{n} \sum_{i = 1}^n \psi_{i} 
    + \sum_{i = 1}^{n - 1} \delta_i J(\psi_i, \psi_{i + 1})
    =: \widetilde{T}(\psi_1, \dots, \psi_{n}),
\end{equation*}
where $\delta_i = X_{i + 1} - X_i$ and
\begin{equation*}
    J(r, s) = \int_{0}^{1} \exp((1 - t)r + ts) \, dt,
    \quad r, s \in \R.
\end{equation*}
Furthermore, by \eqref{eq:definition-of-psi}, for $i = 1, \dots, n - 1$,
\begin{equation*}
    \frac{\psi_{i + 1} - \psi_i}{\delta_i} 
    = -\frac{1}{\delta_i} \sum_{l = 1}^{n} |X_{i + 1} - X_l| 
    \cdot \mu(\{X_l\})
    +\frac{1}{\delta_i} \sum_{l = 1}^{n} |X_{i} - X_l| 
    \cdot \mu(\{X_l\})
    = \sum_{l = i + 1}^{n} \mu(\{X_l\}) 
    - \sum_{l = 1}^{i} \mu(\{X_l\}).
\end{equation*}
Consequently, 
\begin{equation}\label{eq:expression-mu-via-psi}
    \mu(\{X_i\}) = -\frac{1}{2} \Big(
    \frac{\psi_{i + 1} - \psi_i}{\delta_i} 
    - \frac{\psi_i - \psi_{i - 1}}{\delta_{i - 1}} \Big)
\end{equation}
for $i = 2, \dots, n - 1$, and
\begin{equation*}
    \mu(\{X_1\}) - \mu(\{X_n\}) 
    = -\frac{\psi_2 - \psi_1}{\delta_1} 
    + \sum_{l = 2}^{n - 1} \mu(\{X_l\}).
\end{equation*}
Since $\mu(\{X_1\}) \mu(\{X_n\}) = 0$, the above identity implies that
\begin{equation}\label{eq:expression-mu-via-psi-boundary}
    \mu(\{X_1\}) = \max \! \Big( \! -\frac{\psi_2 - \psi_1}{\delta_1} 
    + \sum_{l = 2}^{n - 1} \mu(\{X_l\}), 0\Big) 
    \quad \text{and} \quad
    \mu(\{X_n\}) = \max \! \Big(\frac{\psi_2 - \psi_1}{\delta_1} 
    - \sum_{l = 2}^{n - 1} \mu(\{X_l\}), 0\Big).
\end{equation}

We now show that the map $\widetilde{T}: \R^n \to \R$ is coercive in 
the sense that if $\|(\psi_1, \dots, \psi_n)\|_2 \to \infty$, then 
$\widetilde{T}(\psi_1, \dots, \psi_n) \to \infty$. Fix $K > 0$ and 
write $\widebar{\psi} := n^{-1} \sum_i \psi_i$. Since $J$ is 
nonnegative, 
\begin{equation*}
    \widetilde{T}(\psi_1, \dots, \psi_n) \ge -\widebar{\psi}.
\end{equation*}
Hence, if $\widebar{\psi} < -K$, then
\begin{equation*}
    \widetilde{T}(\psi_1, \dots, \psi_n) > K. 
\end{equation*}

Assume that $\widebar{\psi} \ge -K$. Let $M = \max_i \psi_i$, and 
choose $l \in \{1, \dots, n\}$ such that $\psi_l = M$. Also, choose a 
neighboring index $l'$ with $|l' - l| = 1$. Since all $\psi_i$ are 
bounded above by $M$, we have
\begin{equation*}
    \psi_{l'} \ge n\widebar{\psi} - (n - 1)M,
\end{equation*}
and thus,
\begin{equation*}
    |\psi_{l'} - \psi_{l}| \le nM - n\widebar{\psi}.
\end{equation*}
We also have the following lower bound on $J$:
\begin{equation*}
    J(r, s) \ge \frac{\exp(\max(r, s))}{1 + |r - s|},
    \quad r, s \in \R.
\end{equation*}
Indeed, if $r \ge s$, then 
\begin{equation*}
    J(r, s) = \frac{e^r - e^s}{r - s} 
    \ge \frac{e^r}{1 + r - s},
\end{equation*}
and the case $r < s$ is analogous. Thus, with 
$\delta_{\text{min}} = \min_i \delta_i$, it follows that
\begin{equation}\label{eq:lower-bound-on-widetilde-T}
    \widetilde{T}(\psi_1, \dots, \psi_n)
    \ge -\widebar{\psi} 
    + \delta_{\text{min}} \cdot 
    \frac{e^M}{1 + n M - n\widebar{\psi}}
    \ge -M + \delta_{\text{min}} \cdot 
    \frac{e^M}{1 + n M + n K}.
\end{equation}

Since
\begin{equation*}
    \|(\psi_1, \dots, \psi_n)\|_2 \le \sqrt{n} \max_i |\psi_i| 
    \le \sqrt{n} \max(M, -n\widebar{\psi} + (n - 1)M)
    \le \sqrt{n} \max(M, nK + (n - 1)M),
\end{equation*}
we have
\begin{equation*}
    M \ge \min \! \bigg(
        \frac{\|(\psi_1, \dots, \psi_n)\|_2}{\sqrt{n}},
        \frac{1}{n - 1}\Big(
            \frac{\|(\psi_1, \dots, \psi_n)\|_2}{\sqrt{n}}
            - nK
        \Big)
    \bigg).
\end{equation*}
Since the right-hand side of \eqref{eq:lower-bound-on-widetilde-T} 
tends to infinity as $M \to \infty$, we conclude that
\begin{equation*}
    \widetilde{T}(\psi_1, \dots, \psi_n) \ge K
\end{equation*}
whenever $\|(\psi_1, \dots, \psi_n)\|_2$ is sufficiently large. Since 
$K > 0$ was arbitrary, $\widetilde{T}$ is coercive.

By the coercivity of $\widetilde{T}$, there exists $\widetilde{R} > 0$ 
such that
\begin{equation*}
    \|(\psi_1, \dots, \psi_n)\|_2 
    > \widetilde{R} \implies 
    \widetilde{T}(\psi_1, \dots, \psi_n) 
    > A + 2 + (X_n - X_1) \cdot \frac{V}{2}.
\end{equation*} 
For each $k \ge 1$, define
\begin{equation*}
    \psi^{(k)}_i = \psi_i(\nu_k^+, c^*_k) 
    = \log f_{\nu_k^+, c^*_k}(X_i),
    \quad i = 1, \dots, n,
\end{equation*}
where
\begin{equation*}
    c^*_k = \argmin_{c > 0} T(\nu_k^+, 0, c).
\end{equation*}
By \eqref{eq:U-nu-plus-inequality}, we have
\begin{equation*}
    \widetilde{T}(\psi^{(k)}_1, \dots, \psi^{(k)}_n)
    = T(\nu_k^+, 0, c^*_k)
    = U(\nu_k^+) + 1
    \le A + 2 + (X_n - X_1) \cdot \frac{V}{2}
\end{equation*}
for every $k \ge 1$. Consequently, 
\begin{equation*}
    \|(\psi^{(k)}_1, \dots, \psi^{(k)}_n)\|_2 \le \widetilde{R},
    \quad k \ge 1.
\end{equation*}
Combining this with \eqref{eq:expression-mu-via-psi} and 
\eqref{eq:expression-mu-via-psi-boundary}, we conclude that there exists 
$R^+ > 0$ such that 
\begin{equation*}
    \nu_k^+([X_1, X_n]) = \sum_{i = 1}^n \nu_k^+(\{X_i\}) \le R^+,
    \quad k \ge 1.
\end{equation*}

For each $R \ge 0$, let $\calB(R)$ denote the collection of all finite 
signed Borel measures $\nu$ on $[X_1, X_n]$ satisfying 
$|\nu|([X_1, X_n]) \le R$. By the above argument, $(\nu_k^+)_{k \ge 1}$ 
is a sequence in $\calB(R^+)$, and $(\nu_k^-)_{k \ge 1}$ is a sequence 
in $\calB(V/2)$. Since $[X_1, X_n]$ is second-countable, i.e., it has a 
countable base, every finite signed Borel measure on $[X_1, X_n]$ is a 
signed Radon measure (see, e.g., \cite[Theorem 7.8]{folland1999real}). 
Therefore, $\calB(R)$ can also be viewed as the collection of all signed 
Radon measures on $[X_1, X_n]$ with total variation norm bounded by $R$. 
Let $\calM$ denote the space of all signed Radon measures on 
$[X_1, X_n]$, equipped with the total variation norm. Recall that 
$\calM$ is the continuous dual of $(C([X_1, X_n]), \|\cdot\|_{\infty})$, 
where $C([X_1, X_n])$ is the space of all continuous real-valued 
functions on $[X_1, X_n]$. Since $\calB(R)$ is a closed ball in $\calM$ 
centered at the origin and with radius $R$, by Alaoglu's theorem, 
$\calB(R)$ is weak-$*$ compact. Moreover, since $[X_1, X_n]$ is a 
compact metric space, $C([X_1, X_n])$ is separable. Therefore, the 
weak-$*$ topology on $\calB(R)$ is metrizable (see, e.g., 
\cite[Theorem 5.1]{conway2007course}). It follows that $\calB(R)$ is 
weak-$*$ sequentially compact.

Since $\calB(R^+)$ and $\calB(V/2)$ are weak-$*$ sequentially compact, 
by passing to subsequences if necessary, we may assume that there exist 
$\mu_1 \in \calB(R^+)$ and $\mu_2 \in \calB(V/2)$ such that
\begin{equation*}
    \nu_k^+ \overset{\text{wk-}*}{\to} \mu_1 
    \quad \text{and} \quad
    \nu_k^- \overset{\text{wk-}*}{\to} \mu_2.
\end{equation*}
Since $\nu_k^+$ and $\nu_k^-$ are nonnegative, their weak-$*$ limits 
$\mu_1$ and $\mu_2$ are also nonnegative. Moreover, testing the 
convergence against the constant function $1$ gives 
\begin{equation*}
    \mu_2([X_1, X_n]) = \lim_{k \to \infty} \nu_k^-([X_1, X_n]) 
    \le \frac{V}{2}.
\end{equation*}

Define $\mu = \mu_1 - \mu_2$. For each $x \in [X_1, X_n]$, since the map 
$s \mapsto |x - s|$ is continuous,
\begin{equation*}
    \int |x - s| \, d\nu_k^+(s) \to \int |x - s| \, d\mu_1(s) 
    \quad \text{and} \quad
    \int |x - s| \, d\nu_k^-(s) \to \int |x - s| \, d\mu_2(s).
\end{equation*}
Therefore, 
\begin{equation*}
    \int |x - s| \, d\nu_k(s) \to \int |x - s| \, d\mu(s)
\end{equation*}
for every $x \in [X_1, X_n]$. Moreover, since
\begin{equation*}
    -\int |x - s| \, d\nu_k(s) \le (X_n - X_1) \cdot \nu_k^-([X_1, X_n]) 
    \le (X_n - X_1) \cdot \frac{V}{2},
    \quad x \in [X_1, X_n],
\end{equation*}
for all $k \ge 1$, the dominated convergence theorem implies that
\begin{equation*}
    \int_{X_1}^{X_n} \exp\!\Big(\!-\int |x - s| \, d\nu_k(s)\Big) \, dx 
    \to \int_{X_1}^{X_n} 
    \exp\!\Big(\!-\int |x - s| \, d\mu(s)\Big) \, dx.
\end{equation*}
Combining these observations, we obtain
\begin{equation*}
    U(\nu_k) \to 
    \frac{1}{n} \sum_{i = 1}^{n} \int |X_i - s| \, d\mu(s) 
    + \log\!\bigg(\int_{X_1}^{X_n} 
    \exp\! \Big( \! -\int |x - s| \, d\mu(s) \Big) \, dx \bigg)
    = -\frac{1}{n} \sum_{i = 1}^n \log f_{\mu}(X_i),
\end{equation*}
where $f_{\mu}$ is the density function satisfying 
\eqref{eq:representation-tildeFnlc} with $\nu = \mu$. 

Lastly, consider the finite signed Borel measure $\widetilde{\mu}$ 
defined by
\begingroup
\allowdisplaybreaks
\begin{align}\label{eq:measure-boundary-correction}
    &\widetilde{\mu}(\{X_1\}) = \max(\mu(\{X_1\}) - \mu(\{X_n\}), 0), 
    \nonumber \\
    &\widetilde{\mu}|_{(X_1, X_n)} = \mu|_{(X_1, X_n)},
    \text{ and } \\
    &\widetilde{\mu}(\{X_n\}) = \max(\mu(\{X_n\}) - \mu(\{X_1\}), 0).
    \nonumber
\end{align}
\endgroup
By construction, $\widetilde{\mu}$ satisfies 
\eqref{eq:nu-boundary-conditions}, and therefore 
$\widetilde{\mu} \in \calM_{\text{bdry}}$. Moreover,
\begin{equation*}
    \widetilde{\mu}^-((X_1, X_n)) = \mu^-((X_1, X_n)) 
    \le \mu_2((X_1, X_n)) \le V/2
\end{equation*}
where the first inequality follows from the minimality of the 
Jordan decomposition of $\mu$. Thus, $\widetilde{\mu}$ is feasible 
for the problem \eqref{nlcmle-nu}. Furthermore, by 
Lemma~\ref{lem:equivalence-of-measures} and the construction of 
$\widetilde{\mu}$, we have $f_{\widetilde{\mu}} \equiv f_{\mu}$. 
Consequently,
\begin{equation*}
    U(\widetilde{\mu}) 
    = -\frac{1}{n} \sum_{i = 1}^n \log f_{\widetilde{\mu}}(X_i)
    = -\frac{1}{n} \sum_{i = 1}^n \log f_{\mu}(X_i)
    = \lim_{k \to \infty} U(\nu_k) = A 
    = \inf_{\substack{\nu \in \calM_{\text{bdry}} \\ 
    \nu^-((X_1, X_n)) \le V/2}} U(\nu).
\end{equation*}
This shows that $\widetilde{\mu}$ is a solution to \eqref{nlcmle-nu}.

\textbf{Step 2: Uniqueness.}
As discussed in Section~\ref{estimator}, if $\nu \in \calM_{\text{bdry}}$ 
solves \eqref{nlcmle-nu}, then the pair 
$(\nu, c) \in \calM_{\text{bdry}} \times (0, \infty)$, where $c$ is 
given by \eqref{eq:normalizing-constant}, solves 
\eqref{eq:silverman-reformulation}. Thus, it suffices to establish 
uniqueness for \eqref{eq:silverman-reformulation}.

Define
\begin{equation*}
    \calG = \Big\{\log f_{\nu, c}: 
    \nu \in \calM_{\text{bdry}}, \ \nu^-((X_1, X_n)) \le \frac{V}{2}, 
    \ \text{and } c > 0\Big\}.
\end{equation*}
We first show that every $g \in \calG$ admits a unique representation of 
the form 
\begin{equation*}
    g = \log f_{\nu, c}, 
    \quad (\nu, c) \in \calM_{\text{bdry}} \times (0, \infty).
\end{equation*}
Suppose that $\log f_{\nu_1, c_1} \equiv \log f_{\nu_2, c_2}$ for some
$\nu_1, \nu_2 \in \calM_{\text{bdry}}$ and $c_1, c_2 > 0$. Then,
\begin{equation*}
    \exp \! \Big( \! -\int |x - s| \, d\nu_1(s) \Big) 
    \ \propto \ 
    \exp \! \Big( \! -\int |x - s| \, d\nu_2(s) \Big),
    \quad x \in [X_1, X_n].
\end{equation*}
By Lemma~\ref{lem:equivalence-of-measures}, it follows that
\begin{equation*}
    \nu_1|_{(X_1, X_n)} = \nu_2|_{(X_1, X_n)} 
    \quad \text{and} \quad
    \nu_1(\{X_1\}) - \nu_1(\{X_n\}) = \nu_2(\{X_1\}) - \nu_2(\{X_n\}).
\end{equation*}
Since $\nu_1$ and $\nu_2$ satisfy \eqref{eq:nu-boundary-conditions}, 
this yields $\nu_1 = \nu_2$. The identity 
$\log f_{\nu_1, c_1} \equiv \log f_{\nu_2, c_2}$ then implies that 
$c_1 = c_2$.

Next, we show that $\calG$ is convex. Let $g_1, g_2 \in \calG$ and 
$0 < \lambda < 1$. By construction, there exist 
$\nu_1, \nu_2 \in \calM_{\text{bdry}}$ and $c_1, c_2 > 0$ such that
\begin{equation*}
    g_1 = \log f_{\nu_1, c_1} 
    \quad \text{and} \quad
    g_2 = \log f_{\nu_2, c_2}.
\end{equation*}
Define 
\begin{equation*}
    \nu = (1 - \lambda) \nu_1 + \lambda \nu_2 
    \quad \text{and} \quad
    c = \exp\!\big((1 - \lambda) \log c_1 + \lambda \log c_2\big).
\end{equation*}
Then, for every $x \in [X_1, X_n]$,
\begin{equation}\label{eq:convex-comb-of-log-density}
    (1 - \lambda) g_1(x) + \lambda g_2(x)
    = -\int |x - s| \, d\nu(s) + \log c.
\end{equation}
Moreover, by the minimality of the Jordan decomposition,
\begin{equation*}
    \nu^- \le (1 - \lambda) \nu_1^- + \lambda \nu_2^-,
\end{equation*}
and thus,
\begin{equation*}
    \nu^-((X_1, X_n)) 
    \le (1 - \lambda) \frac{V}{2} + \lambda \frac{V}{2} 
    = \frac{V}{2}.
\end{equation*}

The measure $\nu$ need not belong to $\calM_{\text{bdry}}$, since it 
may happen that $\nu(\{X_1\}) \nu(\{X_n\}) \neq 0$. To remedy this, let 
$\widetilde{\nu}$ be the finite signed Borel measure on $[X_1, X_n]$ 
defined as in \eqref{eq:measure-boundary-correction}, with $\nu$ in 
place of $\mu$. By construction,
\begin{equation*}
    \widetilde{\nu} \in \calM_{\text{bdry}}
    \quad \text{and} \quad
    \widetilde{\nu}^-((X_1, X_n)) = \nu^-((X_1, X_n)) \le \frac{V}{2}.
\end{equation*}
Moreover, by Lemma~\ref{lem:equivalence-of-measures}, there exists 
$\widetilde{c} > 0$ such that
\begin{equation*}
    \widetilde{c} \exp \! \Big(\! 
    -\int |x - s| \, d\widetilde{\nu}(s)\Big) 
    = c \exp \! \Big( \! -\int |x - s| \, d\nu(s)\Big),
    \quad x \in [X_1, X_n].
\end{equation*}
Combining this with \eqref{eq:convex-comb-of-log-density}, we obtain
\begin{equation*}
    (1 - \lambda) g_1 + \lambda g_2
    = - \int |\cdot - s| \, d\widetilde{\nu}(s) + \log \widetilde{c} 
    = \log f_{\widetilde{\nu}, \widetilde{c}} 
    \in \calG.
\end{equation*}
Therefore, $\calG$ is convex.

Using the function class $\calG$, we can rewrite 
\eqref{eq:silverman-reformulation} as
\begin{equation*}
    \argmin_{g \in \calG} \bigg\{ \!
        -\frac{1}{n} \sum_{i = 1}^{n} g(X_i) 
        + \int \exp(g(x)) \, dx
    \bigg\}.
\end{equation*}
Since every $g \in \calG$ admits a unique representation of the form 
$g = \log f_{\nu, c}$, it suffices to establish uniqueness for this 
optimization problem. Since $\calG$ is convex and the map 
$g \mapsto -n^{-1} \sum_{i = 1}^{n} g(X_i)$ is linear, it only remains 
to show that the functional 
\begin{equation*}
    \Phi(g) = \int \exp(g(x)) \, dx, 
    \quad g \in \calG
\end{equation*}
is strictly convex. Suppose that 
\begin{equation*}
    \int \exp\!\big((1 - \lambda) g_1(x) + \lambda g_2(x)\big) \, dx
    = (1 - \lambda) \int \exp(g_1(x)) \, dx 
    + \lambda \int \exp(g_2(x)) \, dx
\end{equation*}
for some $g_1, g_2 \in \calG$ and $0 < \lambda < 1$. By the strict 
convexity of the exponential function, it follows that
\begin{equation*}
    g_1(x) = g_2(x)
\end{equation*}
almost everywhere on $[X_1, X_n]$. Since every function in $\calG$ is 
continuous on $[X_1, X_n]$, this implies that $g_1 \equiv g_2$. Hence, 
$\Phi$ is strictly convex. Consequently, the above optimization problem 
has at most one minimizer, and thus \eqref{eq:silverman-reformulation} 
admits a unique solution. This completes the proof.
\end{proof}

\subsubsection{Proof of Lemma \ref{lem:measure-separation}}
\begin{proof}[Proof of Lemma \ref{lem:measure-separation}]
Suppose $(\nu_1, \nu_2) \in \calP$ and $\nu_2((X_1, X_n)) \le V/2$. 
Define $\nu = \nu_1 - \nu_2$, and write $\nu = \nu^+ - \nu^-$ for
its Jordan decomposition. By the minimality of the Jordan 
decomposition, 
\begin{equation*}
    \nu_1 \ge \nu^+ \ \text{ and } \ \nu_2 \ge \nu^-.
\end{equation*}
Since $(\nu_1, \nu_2) \in \calP$, it follows that $\nu$ satisfies 
\eqref{eq:nu-boundary-conditions} (with $a = X_1$ and $b = X_n$). 
Hence, $\nu \in \calM_{\text{bdry}}$. Moreover, 
\begin{equation*}
    \nu^-((X_1, X_n)) \le \nu_2((X_1, X_n)) \le V/2.
\end{equation*}
Furthermore, since $\nu^+ - \nu^- = \nu = \nu_1 - \nu_2$, for every 
$c > 0$,
\begin{equation*}
    T(\nu^+, \nu^-, c) 
    = -\frac{1}{n} \sum_{i=1}^n \log f_{\nu, c}(X_i) 
    + \int f_{\nu, c}(x) \, dx 
    = T(\nu_1, \nu_2, c).
\end{equation*}
Conversely, if $\nu \in \calM_{\text{bdry}}$, then 
$(\nu^+, \nu^-) \in \calP$.

Both directions of the lemma immediately follow from the above 
observations.
\end{proof}

\subsubsection{Proof of Lemma \ref{lem:reduction-to-discrete-measure-positive-part}}
\begin{proof}[Proof of Lemma \ref{lem:reduction-to-discrete-measure-positive-part}]
Fix a finite Borel measure $\nu_1$ satisfying 
\eqref{eq:nu1-boundary-condition} and $c > 0$. For each 
$l = 1, \dots, n - 1$, let $\widebar{\nu}_1^{(l)}$ denote the Borel measure 
supported on $\{X_l, X_{l + 1}\}$ with
\begin{equation*}
    \widebar{\nu}_1^{(l)}(\{X_l\}) 
    = \int_{(X_l, X_{l + 1})} 
    \frac{X_{l + 1} - s}{X_{l + 1} - X_l} \, d\nu_1(s)
    \quad \text{and} \quad
    \widebar{\nu}_1^{(l)}(\{X_{l + 1}\}) 
    = \int_{(X_l, X_{l + 1})} 
    \frac{s - X_l}{X_{l + 1} - X_l} \, d\nu_1(s).
\end{equation*}
Then, for every $x \in [X_1, X_n]$,
\begingroup
\allowdisplaybreaks
\begin{align}\label{eq:widebar-nu-1-inequality}
    &|x - X_l| \cdot \widebar{\nu}_1^{(l)}(\{X_l\}) 
    + |x - X_{l + 1}| \cdot \widebar{\nu}_1^{(l)}(\{X_{l + 1}\}) 
    \nonumber \\  
    &\quad 
    \ge \frac{1}{X_{l + 1} - X_l} \int_{(X_l, X_{l + 1})} 
    \big|(X_l - x) (X_{l + 1} - s) + (X_{l + 1} - x) (s - X_l)\big|
    \, d\nu_1(s) \\
    &\quad
    = \int_{(X_l, X_{l + 1})} |x - s| \, d\nu_1(s). \nonumber
\end{align}
\endgroup
If $x \le X_l$ or $x \ge X_{l + 1}$, then equality actually holds in the 
above inequality. Indeed, when $x \le X_l$, 
\begingroup
\allowdisplaybreaks
\begin{align*}
    &|x - X_l| \cdot \widebar{\nu}_1^{(l)}(\{X_l\}) 
    + |x - X_{l + 1}| \cdot \widebar{\nu}_1^{(l)}(\{X_{l + 1}\}) \\  
    &\quad 
    = \frac{1}{X_{l + 1} - X_l} \int_{(X_l, X_{l + 1})} 
    \big((X_l - x) (X_{l + 1} - s) + (X_{l + 1} - x) (s - X_l)\big)
    \, d\nu_1(s) \\
    &\quad 
    = \int_{(X_l, X_{l + 1})} (s - x) \, d\nu_1(s)
    = \int_{(X_l, X_{l + 1})} |x - s| \, d\nu_1(s),
\end{align*}
\endgroup
and the case for $x \ge X_{l + 1}$ is analogous.

Define a finite Borel measure $\widebar{\nu}_1$ by 
\begin{equation*}
    \widebar{\nu}_1
    = \nu_1|_{\{X_1, \dots, X_n\}} 
    + \sum_{l = 1}^{n - 1} \widebar{\nu}_1^{(l)}.
\end{equation*}
By construction, $\widebar{\nu}_1$ is supported on $\{X_1, \dots, X_n\}$. 
Also, by \eqref{eq:widebar-nu-1-inequality}, for every $x \in [X_1, X_n]$,
\begingroup
\allowdisplaybreaks
\begin{align*}
    &\int |x - s| \, d\widebar{\nu}_1(s)
    = \sum_{l = 1}^{n - 1} 
    \Big(|x - X_l| \cdot \widebar{\nu}_1^{(l)}(\{X_l\}) 
    + |x - X_{l + 1}| \cdot \widebar{\nu}_1^{(l)}(\{X_{l + 1}\}) \Big)
    + \int_{\{X_1, \dots, X_n\}} |x - s| \, d\nu_1(s) \\
    &\qquad \ge 
    \sum_{l = 1}^{n - 1} \int_{(X_l, X_{l + 1})} |x - s| \, d\nu_1(s)
    + \int_{\{X_1, \dots, X_n\}} |x - s| \, d\nu_1(s)
    = \int |x - s| \, d\nu_1(s),
\end{align*}
\endgroup
and thus,
\begin{equation}\label{eq:widebar-nu-1-inequality-exponential}
    \exp \! \Big( \! -\int |x - s| \, d\widebar{\nu}_1(s)\Big)
    \le \exp \! \Big( \! -\int |x - s| \, d\nu_1(s)\Big).
\end{equation}
Moreover, since equality holds in \eqref{eq:widebar-nu-1-inequality}
whenever $x \le X_l$ or $x \ge X_{l + 1}$, we have, for every 
$i = 1, \dots, n$,
\begin{equation}\label{eq:widebar-nu-1-inequality-integral}
    \int |X_i - s| \, d\widebar{\nu}_1(s)
    = \sum_{l = 1}^{n - 1} \int_{(X_l, X_{l + 1})} |X_i - s| 
    \, d\nu_1(s)
    + \int_{\{X_1, \dots, X_n\}} |X_i - s| \, d\nu_1(s)
    = \int |X_i - s| \, d\nu_1(s).
\end{equation}

Now, consider the finite Borel measure $\widetilde{\nu}_1$ supported on
$\{X_1, \dots, X_n\}$ defined by 
\begin{align*}
    &\widetilde{\nu}_1(\{X_1\}) 
    = \max(\widebar{\nu}_1(\{X_1\}) - \widebar{\nu}_1(\{X_n\}), 0), \\
    &\widetilde{\nu}_1(\{X_i\}) = \widebar{\nu}_1(\{X_i\}),
    \quad i = 2, \dots, n - 1, \quad \text{and} \\
    &\widetilde{\nu}_1(\{X_n\}) 
    = \max(\widebar{\nu}_1(\{X_n\}) - \widebar{\nu}_1(\{X_1\}), 0).
\end{align*}
By construction, $\widetilde{\nu}_1$ satisfies 
\eqref{eq:nu1-boundary-condition}. Moreover, since 
\begin{equation*}
    \widetilde{\nu}_1|_{(X_1, X_n)} = \widebar{\nu}_1|_{(X_1, X_n)} 
    \quad \text{and} \quad
    \widetilde{\nu}_1(\{X_1\}) - \widetilde{\nu}_1(\{X_n\}) 
    = \widebar{\nu}_1(\{X_1\}) - \widebar{\nu}_1(\{X_n\}),
\end{equation*}
Lemma~\ref{lem:equivalence-of-measures} implies that 
\begin{equation*}
    \exp \! \Big( \! -\int |x - s| \, d\widetilde{\nu}_1(s)\Big)
    \ \propto \ 
    \exp \! \Big( \! -\int |x - s| \, d\widebar{\nu}_1(s)\Big),
    \quad x \in [X_1, X_n].
\end{equation*}
Thus, there exists a constant $\widetilde{c} > 0$ such that
\begin{equation}\label{eq:widebar-nu-1-exponential-constant}
    \widetilde{c} \exp \! \Big( \! -\int |x - s| 
    \, d\widetilde{\nu}_1(s)\Big)
    = c \exp \! \Big( \! -\int |x - s| \, d\widebar{\nu}_1(s)\Big),
    \quad x \in [X_1, X_n].
\end{equation}

By \eqref{eq:widebar-nu-1-inequality-exponential}, 
\eqref{eq:widebar-nu-1-inequality-integral}, and
\eqref{eq:widebar-nu-1-exponential-constant}, for every finite Borel 
measures $\nu_2$ on $[X_1, X_n]$ satisfying 
\eqref{eq:nu2-boundary-condition},
\begingroup
\allowdisplaybreaks
\begin{align*}
    T(\widetilde{\nu}_1, \nu_2, \widetilde{c}) 
    &= -\frac{1}{n} \sum_{i=1}^n 
    \log f_{\widetilde{\nu}_1 - \nu_2, \widetilde{c}}(X_i) 
    + \int f_{\widetilde{\nu}_1 - \nu_2, \widetilde{c}}(x) \, dx \\
    &= -\log \widetilde{c} 
    + \frac{1}{n} \sum_{i=1}^n \int |X_i - s| \, d\widetilde{\nu}_1(s)
    - \frac{1}{n} \sum_{i=1}^n \int |X_i - s| \, d\nu_2(s) \\
    &\qquad 
    + \int_{X_1}^{X_n} 
    \widetilde{c} \exp\!\Big(\! 
    -\int |x - s| \, d\widetilde{\nu}_1(s)\Big) 
    \exp \! \Big(\int |x - s| \, d\nu_2(s)\Big) \, dx \\
    &\le -\log c
    + \frac{1}{n} \sum_{i=1}^n \int |X_i - s| \, d\nu_1(s)
    - \frac{1}{n} \sum_{i=1}^n \int |X_i - s| \, d\nu_2(s) \\
    &\qquad 
    + \int_{X_1}^{X_n} 
    c \exp \! \Big( \! -\int |x - s| \, d\nu_1(s)\Big) 
    \exp \! \Big(\int |x - s| \, d\nu_2(s)\Big) \, dx 
    = T(\nu_1, \nu_2, c).
\end{align*}
\endgroup
This proves the lemma.
\end{proof}

\subsubsection{Proof of Lemma \ref{lem:reduction-to-discrete-measure-negative-part}}
\begin{proof}[Proof of Lemma \ref{lem:reduction-to-discrete-measure-negative-part}]
Fix finite Borel measures $\nu_1$ and $\nu_2$ satisfying 
\eqref{eq:nu1-boundary-condition} and \eqref{eq:nu2-boundary-condition},
respectively, and $c > 0$. 

\textbf{Step 1:} For each $l = 1, \dots, n - 1$, define
\begin{equation*}
    Z_l = \frac{\int_{[X_l, X_{l + 1})} s 
    \, d\nu_2(s)}{\nu_2([X_l, X_{l + 1}))}
    \quad \text{if } \nu_2([X_l, X_{l + 1})) > 0
    \quad \text{and} \quad
    Z_l = (X_l + X_{l + 1}) / 2 
    \quad \text{if } \nu_2([X_l, X_{l + 1})) = 0,
\end{equation*} 
and let $\widebar{\nu}_2^{(l)}$ denote the finite Borel measure 
supported on $\{Z_l\}$ with
\begin{equation*}
    \widebar{\nu}_2^{(l)}(\{Z_l\}) = \nu_2([X_l, X_{l + 1})).
\end{equation*} 
Observe that $Z_l \in [X_l, X_{l + 1})$ for every $l = 1, \dots, n - 1$. 
Moreover, since $\nu_2(\{X_1\}) = 0$, we have $Z_1 \in (X_1, X_2)$.

By definition, for every $x \in [X_1, X_n]$,
\begingroup
\allowdisplaybreaks
\begin{align}\label{eq:widebar-nu-2-inequality}
    &|x - Z_l| \cdot \widebar{\nu}_2^{(l)}(\{Z_l\}) 
    = \bigg|x \cdot \nu_2([X_l, X_{l + 1})) 
    - \int_{[X_l, X_{l + 1})} s \, d\nu_2(s)\bigg| \nonumber \\
    &\qquad
    = \bigg|\int_{[X_l , X_{l + 1})} (x - s) \, d\nu_2(s)\bigg|
    \le \int_{[X_l , X_{l + 1})} |x - s| \, d\nu_2(s).
\end{align}
\endgroup
If $x \le X_l$ or $x \ge X_{l + 1}$, then $x - s$ has the same 
sign on $[X_l, X_{l + 1}]$. Hence, equality holds in 
\eqref{eq:widebar-nu-2-inequality}.

Now, define a finite Borel measure $\widebar{\nu}_2$ by 
\begin{equation*}
    \widebar{\nu}_2 = \sum_{l = 1}^{n - 1} \widebar{\nu}_2^{(l)}.
\end{equation*}
By construction, $\widebar{\nu}_2$ is supported on 
$\{Z_1, \dots, Z_{n - 1}\}$. Also, by \eqref{eq:widebar-nu-2-inequality}, 
for every $x \in [X_1, X_n]$, 
\begin{equation}\label{eq:widebar-nu-2-inequality-exponential}
    \int |x - s| \, d\widebar{\nu}_2(s)
    = \sum_{l = 1}^{n - 1} 
    \Big(|x - Z_l| \cdot \widebar{\nu}_2^{(l)}(\{Z_l\}) \Big)
    \le 
    \sum_{l = 1}^{n - 1} \int_{[X_l, X_{l + 1})} |x - s| \, d\nu_2(s)
    = \int |x - s| \, d\nu_2(s),
\end{equation}
where the last equality follows from the fact that $\nu_2(\{X_n\}) = 0$.
Moreover, since equality holds in \eqref{eq:widebar-nu-2-inequality} 
whenever $x \le X_l$ or $x \ge X_{l + 1}$, we have, for every 
$i = 1, \dots, n$,
\begin{equation}\label{eq:widebar-nu-2-inequality-integral}
    \int |X_i - s| \, d\widebar{\nu}_2(s)
    = \sum_{l = 1}^{n - 1} \int_{[X_l, X_{l + 1})} |X_i - s| 
    \, d\nu_2(s)
    = \int |X_i - s| \, d\nu_2(s).
\end{equation}
Combining \eqref{eq:widebar-nu-2-inequality-exponential} and
\eqref{eq:widebar-nu-2-inequality-integral}, we obtain
\begingroup
\allowdisplaybreaks
\begin{align*}
    T(\nu_1, \widebar{\nu}_2, c) &= -\log c
    + \frac{1}{n} \sum_{i=1}^n \int |X_i - s| \, d\nu_1(s)
    - \frac{1}{n} \sum_{i=1}^n \int |X_i - s| \, d\widebar{\nu}_2(s) \\
    &\qquad 
    + \int_{X_1}^{X_n} 
    c \exp \! \Big( \! -\int |x - s| \, d\nu_1(s)\Big) 
    \exp \! \Big(\int |x - s| \, d\widebar{\nu}_2(s)\Big) \, dx 
    \le T(\nu_1, \nu_2, c).
\end{align*}
\endgroup
Furthermore, 
\begin{equation*}
    \widebar{\nu}_2((X_1, X_n)) 
    = \sum_{l = 1}^{n - 1} \widebar{\nu}_2^{(l)}(\{Z_l\})
    = \sum_{l = 1}^{n - 1} \nu_2([X_l, X_{l + 1}))
    = \nu_2([X_1, X_n)) = \nu_2((X_1, X_n)),
\end{equation*}
where the last equality follows from the fact that $\nu_2(\{X_1\}) = 0$.

\textbf{Step 2:} Recall that $\widebar{\nu}_2$ is supported on 
$\{Z_1, \dots, Z_{n - 1}\}$, where $Z_1 \in (X_1, X_2)$ and 
$Z_l \in [X_l, X_{l + 1})$ for $l = 2, \dots, n - 1$. We now show that 
any support point of $\widebar{\nu}_2$ that coincides with one of the 
samples $X_1, \dots, X_n$ can be moved to a nearby location without 
increasing the objective value.

Suppose $Z_k = X_k$ for 
some $k \in \{2, \dots, n - 1\}$, and let 
$w = \widebar{\nu}_2(\{Z_k\}) > 0$. We claim that there exists a nonzero 
$\epsilon \in (X_{k - 1} - Z_k, X_{k + 1} - Z_k)$
such that
\begin{equation*}
    T(\nu_1, \widebar{\nu}_2 - w\delta_{Z_k} 
    + w\delta_{Z_k + \epsilon}, c)
    \le T(\nu_1, \widebar{\nu}_2, c).
\end{equation*}
In other words, the point mass at $Z_k$ can be moved to a nearby point 
without increasing the objective value. Moreover, since 
$Z_k + \epsilon \in (X_{k - 1}, X_{k + 1}) \subseteq (X_1, X_n)$, this 
perturbation preserves the total mass on $(X_1, X_n)$:
\begin{equation*}
    \big(\widebar{\nu}_2 - w\delta_{Z_k} 
    + w\delta_{Z_k + \epsilon}\big)((X_1, X_n)) 
    = \widebar{\nu}_2((X_1, X_n)).
\end{equation*}

Suppose, to the contrary, that
\begin{equation*}
    T(\nu_1, \widebar{\nu}_2 - w\delta_{Z_k} 
    + w\delta_{Z_k + \epsilon}, c)
    > T(\nu_1, \widebar{\nu}_2, c)
\end{equation*}
for every $0 < \epsilon < X_{k + 1} - Z_k$. Then, 
\begingroup
\allowdisplaybreaks
\begin{align}\label{eq:perturbation-objective-difference}
    0 &< T(\nu_1, \widebar{\nu}_2 - w\delta_{Z_k} 
    + w\delta_{Z_k + \epsilon}, c)
    - T(\nu_1, \widebar{\nu}_2, c) \nonumber \\
    & 
    = \frac{w}{n} \sum_{i = 1}^{n} 
    \Big(|X_i - Z_k| - |X_i - Z_k - \epsilon|\Big) 
    + c \int_{X_1}^{X_n} \exp\!\Big(\!-\int |x - s| 
    \, d(\nu_1 - \widebar{\nu}_2)(s)\Big) \\
    &\qquad \qquad \qquad \qquad \qquad \qquad \qquad \qquad 
    \qquad \qquad 
    \cdot \Big(\exp\!\big(\!-w(|x - Z_k| 
    - |x - Z_k - \epsilon|)\big) - 1\Big) \, dx \nonumber
\end{align}
\endgroup
for every $0 < \epsilon < X_{k + 1} - Z_k$. Since 
$\epsilon < X_{k + 1} - Z_k$, we have $X_i > Z_k + \epsilon$ whenever 
$X_i > Z_k$, and thus,
\begin{equation*}
    |X_i - Z_k| - |X_i - Z_k - \epsilon| 
    = \epsilon - 2\epsilon \ind(X_i \le Z_k).
\end{equation*}
Hence, 
\begin{equation*}
    \frac{w}{n} \sum_{i = 1}^{n} 
    \Big(|X_i - Z_k| - |X_i - Z_k - \epsilon|\Big) 
    = w \epsilon 
    - \frac{2w\epsilon}{n} \sum_{i = 1}^{n} \ind(X_i \le Z_k).
\end{equation*}
Moreover,
\begingroup
\allowdisplaybreaks
\begin{align*}
    &\int_{X_1}^{X_n} \exp\!\Big(\!-\int |x - s| 
    \, d(\nu_1 - \widebar{\nu}_2)(s)\Big)
    \cdot \Big(\exp\!\big(\! -w(|x - Z_k| 
    - |x - Z_k - \epsilon|)\big) - 1\Big) \, dx \\
    &\quad 
    = \int_{X_1}^{Z_k} \exp\! \Big(\! -\int |x - s| 
    \, d(\nu_1 - \widebar{\nu}_2)(s)\Big)
    \cdot \big(\exp(\epsilon w) - 1\big) \, dx \\
    &\quad \qquad
    + \int_{Z_k}^{X_n} \exp\! \Big(\! -\int |x - s| 
    \, d(\nu_1 - \widebar{\nu}_2)(s)\Big)
    \cdot \big(\exp(-\epsilon w) - 1\big) \, dx \\
    &\quad \qquad
    - \int_{Z_k}^{Z_k + \epsilon} \exp\! \Big( \! -\int |x - s| 
    \, d(\nu_1 - \widebar{\nu}_2)(s)\Big)
    \cdot \big(\exp(-\epsilon w) 
    - \exp(-w(2x - 2Z_k - \epsilon))\big) \, dx.
\end{align*}
\endgroup
The last term on the right-hand side can be bounded as 
\begingroup
\allowdisplaybreaks
\begin{align*}
    &\bigg|\int_{Z_k}^{Z_k + \epsilon} \exp\!\Big(\! -\int |x - s| 
    \, d(\nu_1 - \widebar{\nu}_2)(s)\Big)
    \cdot \big(\exp(-\epsilon w) 
    - \exp(-w(2x - 2Z_k - \epsilon))\big) \, dx \bigg| \\
    &\qquad 
    \le \exp\!\big((X_n - X_1) \cdot \widebar{\nu}_2((X_1, X_n))\big)
    \cdot \int_{Z_k}^{Z_k + \epsilon} \big|\exp(-\epsilon w) 
    - \exp(-w(2x - 2Z_k - \epsilon))\big| \, dx \\ 
    &\qquad 
    \le \exp\!\big((X_n - X_1) \cdot \widebar{\nu}_2((X_1, X_n))\big)
    \cdot \epsilon (\exp(\epsilon w) - \exp(-\epsilon w)) \\
    &\qquad
    \le \exp\!\big((X_n - X_1) \cdot \widebar{\nu}_2((X_1, X_n))\big)
    \cdot 2w \epsilon^2 \exp((X_{k + 1} - Z_k)w).
\end{align*}
\endgroup
Here, the last inequality follows from the mean value theorem and the 
assumption $\epsilon < X_{k + 1} - Z_k$. Therefore,
\begingroup
\allowdisplaybreaks
\begin{align*}
    &\lim_{\epsilon \downarrow 0} \frac{1}{\epsilon} 
    \int_{X_1}^{X_n} \exp\!\Big(\!-\int |x - s| 
    \, d(\nu_1 - \widebar{\nu}_2)(s)\Big)
    \cdot \Big(\exp\!\big(\!-w(|x - Z_k| 
    - |x - Z_k - \epsilon|)\big) - 1\Big) \, dx \\
    &\qquad
    = \lim_{\epsilon \downarrow 0} \frac{1}{\epsilon} 
    \int_{X_1}^{Z_k} \exp\!\Big(\! -\int |x - s| 
    \, d(\nu_1 - \widebar{\nu}_2)(s)\Big)
    \cdot \big(\exp(\epsilon w) - 1\big) \, dx \\
    &\qquad \qquad
    + \lim_{\epsilon \downarrow 0} \frac{1}{\epsilon}
    \int_{Z_k}^{X_n} \exp\!\Big(\! -\int |x - s| 
    \, d(\nu_1 - \widebar{\nu}_2)(s)\Big)
    \cdot \big(\exp(-\epsilon w) - 1\big) \, dx \\
    &\qquad
    = w \int_{X_1}^{Z_k} \exp\!\Big(\! -\int |x - s| 
    \, d(\nu_1 - \widebar{\nu}_2)(s)\Big) \, dx 
    - w \int_{Z_k}^{X_n} \exp\!\Big(\! -\int |x - s| 
    \, d(\nu_1 - \widebar{\nu}_2)(s)\Big) \, dx.
\end{align*}
\endgroup
Dividing both sides of 
\eqref{eq:perturbation-objective-difference} by $w\epsilon$
and letting $\epsilon \downarrow 0$ yields
\begingroup
\allowdisplaybreaks
\begin{align*}
    0 &\le 1 - \frac{2}{n} \sum_{i = 1}^{n} \ind(X_i \le Z_k)
    + c \int_{X_1}^{Z_k} \exp\!\Big(\!-\int |x - s| 
    \, d(\nu_1 - \widebar{\nu}_2)(s)\Big) \, dx \\
    &\qquad
    - c \int_{Z_k}^{X_n} \exp\!\Big(\! -\int |x - s| 
    \, d(\nu_1 - \widebar{\nu}_2)(s)\Big) \, dx.
\end{align*}
\endgroup
Let $\mathbb{F}_n$ denote the empirical distribution function of 
$X_1, \dots, X_n$. Rearranging the above inequality gives
\begin{equation}\label{eq:right-perturbation-inequality}
    \mathbb{F}_n(Z_k) \le \frac{1}{2} 
    + \frac{c}{2} \int_{X_1}^{Z_k} \exp\!\Big(\!-\int |x - s| 
    \, d(\nu_1 - \widebar{\nu}_2)(s)\Big) \, dx 
    - \frac{c}{2} \int_{Z_k}^{X_n} \exp\!\Big(\!-\int |x - s| 
    \, d(\nu_1 - \widebar{\nu}_2)(s)\Big) \, dx.
\end{equation}

Now, suppose that
\begin{equation*}
    T(\nu_1, \widebar{\nu}_2 - w\delta_{Z_k} 
    + w\delta_{Z_k + \epsilon}, c)
    > T(\nu_1, \widebar{\nu}_2, c)
\end{equation*}
for every $X_{k - 1} - Z_k < \epsilon < 0$. Since 
$\epsilon > X_{k - 1} - Z_k$, we have $X_i < Z_k + \epsilon$ whenever
$X_i < Z_k$, and thus,
\begin{equation*}
    |X_i - Z_k| - |X_i - Z_k - \epsilon| 
    = \epsilon - 2\epsilon \ind(X_i < Z_k).
\end{equation*}
Therefore, repeating the same argument as above with 
$\epsilon \uparrow 0$ in place of $\epsilon \downarrow 0$ gives
\begingroup
\allowdisplaybreaks
\begin{align*}
    &\frac{1}{2} + \frac{c}{2} \int_{X_1}^{Z_k} 
    \exp\!\Big(\!-\int |x - s| 
    \, d(\nu_1 - \widebar{\nu}_2)(s)\Big) \, dx 
    - \frac{c}{2} \int_{Z_k}^{X_n} \exp\!\Big(\!-\int |x - s| 
    \, d(\nu_1 - \widebar{\nu}_2)(s)\Big) \, dx \\
    &\quad 
    \le \frac{1}{n} \sum_{i = 1}^{n} \ind(X_i < Z_k)
    = \mathbb{F}_n(Z_k-),
\end{align*}
\endgroup
where $\mathbb{F}_n(Z_k-)$ denotes the left limit of $\mathbb{F}_n$ at 
$Z_k$. Combining this inequality with 
\eqref{eq:right-perturbation-inequality}, we obtain
\begin{equation*}
    \mathbb{F}_n(Z_k) \le \mathbb{F}_n(Z_k-).
\end{equation*}
However since $Z_k = X_k$,
\begin{equation*}
    \mathbb{F}_n(Z_k-) < \mathbb{F}_n(Z_k),
\end{equation*}
which is a contradiction. Hence, there exists a nonzero 
$\epsilon \in (X_{k - 1} - Z_k, X_{k + 1} - Z_k)$ such that
\begin{equation*}
    T(\nu_1, \widebar{\nu}_2 - w\delta_{Z_k} 
    + w\delta_{Z_k + \epsilon}, c) 
    \le T(\nu_1, \widebar{\nu}_2, c).
\end{equation*}

\textbf{Step 3:} Applying Step 2 successively to each 
$k \in \{2, \dots, n - 1\}$ for which $Z_k = X_k$, we obtain a 
finite Borel measure $\widecheck{\nu}_2$ supported on 
$\{Z_1', \dots, Z_{n - 1}'\}$ such that
\begin{equation*}
    Z_j' \notin \{X_1, \dots, X_n\}, 
    \quad j = 1, \dots, n - 1,
\end{equation*}
\begin{equation*}
    \widecheck{\nu}_2((X_1, X_n)) = \widebar{\nu}_2((X_1, X_n)) 
    = \nu_2((X_1, X_n)),
\end{equation*}
and 
\begin{equation*}
    T(\nu_1, \widecheck{\nu}_2, c) 
    \le T(\nu_1, \widebar{\nu}_2, c) \le T(\nu_1, \nu_2, c).
\end{equation*}
However, as a result of the perturbations, it may happen that some 
interval $(X_i, X_{i + 1})$ contains two or more support points of 
$\widecheck{\nu}_2$. To eliminate this possibility, we apply 
Step 1 once more to $\widecheck{\nu}_2$ and let $\widetilde{\nu}_2$ 
denote the resulting measure. Unlike in Step 1, we now discard any 
support points whose corresponding mass is zero. 

Since the support of $\widecheck{\nu}_2$ contains none of the samples 
$X_1, \dots, X_n$, the same is true for $\widetilde{\nu}_2$. Moreover, 
each interval $(X_i, X_{i + 1})$ contains at most one support point of 
$\widetilde{\nu}_2$. Since support points with zero mass are removed,
the number of support points of $\widetilde{\nu}_2$ is at most $n - 1$ 
and may be strictly smaller. Lastly, applying Step 1 does not increase 
the objective value and preserves the total mass on $(X_1, X_n)$. 
Therefore, $\widetilde{\nu}_2$ satisfies all the properties asserted 
in the statement of the lemma.
\end{proof}

\subsubsection{Proof of Lemma \ref{lem:positive-part-support-change}}
\label{pf:positive-part-support-change}
\begin{proof}[Proof of Lemma \ref{lem:positive-part-support-change}]
Recall the definition of $T(\nu_1, \nu_2, c)$ from 
\eqref{eq:definition-of-T}, and observe that 
\begin{equation*}
    U(\mu) = \min_{c > 0} T(\mu^+, \mu^-, c) - 1,
\end{equation*}
where $\mu^+$ and $\mu^-$ are the positive and negative parts of $\mu$ 
in its Jordan decomposition. Let 
\begin{equation*}
    c^* = \argmin_{c > 0} T(\mu^+, \mu^-, c).
\end{equation*}
Since $\mu \in \calM_{\text{bdry}}$, $\mu^+$ and $\mu^-$ satisfy
\eqref{eq:nu1-boundary-condition} and \eqref{eq:nu2-boundary-condition}, 
respectively. Thus, by 
Lemma~\ref{lem:reduction-to-discrete-measure-positive-part}, there 
exist a finite Borel measure $\widetilde{\mu}_1$, supported on 
$\{X_1, \dots, X_n\}$ and satisfying \eqref{eq:nu1-boundary-condition}, 
and a constant $\widetilde{c} > 0$ such that
\begin{equation*}
    T(\widetilde{\mu}_1, \mu^-, \widetilde{c}) 
    \le T(\mu^+, \mu^-, c^*) = U(\mu) + 1.
\end{equation*}
Define $\widetilde{\mu} = \widetilde{\mu}_1 - \mu^-$. Since 
$\widetilde{\mu}_1$ and $\mu^-$ satisfy 
\eqref{eq:nu1-boundary-condition} and \eqref{eq:nu2-boundary-condition}, 
respectively, we have $\widetilde{\mu} \in \calM_{\text{bdry}}$. 
Moreover, by the minimality of the Jordan decomposition,
\begin{equation*}
    \widetilde{\mu}^+ \le \widetilde{\mu}_1
    \quad \text{and} \quad
    \widetilde{\mu}^- \le \mu^-.
\end{equation*}
Thus, $\widetilde{\mu}^+$ is supported on $\{X_1, \dots, X_n\}$. Lastly, 
since 
\begin{equation*}
    \widetilde{\mu}_1 - \mu^- = \widetilde{\mu}
    = \widetilde{\mu}^+ - \widetilde{\mu}^-,
\end{equation*}
the definition of $T$ gives
\begin{equation*}
    U(\widetilde{\mu}) 
    = \min_{c > 0} T(\widetilde{\mu}^+, \widetilde{\mu}^-, c) - 1
    \le T(\widetilde{\mu}^+, \widetilde{\mu}^-, \widetilde{c}) - 1
    = T(\widetilde{\mu}_1, \mu^-, \widetilde{c}) - 1
    \le U(\mu).
\end{equation*}
Hence, $\widetilde{\mu}$ has the desired properties.
\end{proof}

\subsection{Proofs of Results in Section \ref{rates}}
\label{pf:rates}
Throughout this section and the proofs of its auxiliary lemmas, 
$A \lesssim B$ means that $A \le C B$ for some universal constant 
$C > 0$, while $A \gtrsim B$ means that $A \ge c B$ for some universal 
$c > 0$. When both $A \lesssim B$ and $A \gtrsim B$ hold, we write 
$A \asymp B$. We also use $c$ and $C$ to denote universal constants, 
whose values may change from one occurrence to the next. When it is 
important to keep track of a particular constant, we use subscripts, 
such as $c_1$, $c_2$, $C_1$, and $C_2$.

\subsubsection{Proof of \eqref{eq:relationship-between-divergences}}
\label{pf:relationship-between-divergences}
\begin{proof}[Proof of \eqref{eq:relationship-between-divergences}]
    Recall that Proposition~\ref{prop:reduction-to-tildeFnlc} implies 
    that $\nlcmle$ belongs to $\tildeFnlc$ and has support $[X_1, X_n]$. 
    In particular, $\nlcmle$ is strictly positive on $[X_1, X_n]$ and 
    vanishes outside this interval. Since $X_1$ and $X_n$ are sampled 
    from $f^*$ and $f^* \in \Fnlc$, $f^*$ is also strictly positive 
    on $[X_1, X_n]$. Moreover, since both $\nlcmle$ and $f^*$ are 
    continuous on $[X_1, X_n]$, they are also bounded above on this 
    interval.

    For each $s \in [0, 1]$, define
    \begin{equation*}
      f_s(x) = \frac{(\nlcmle(x))^{1 - s} (f^*(x))^{s} 
      \ind(x \in [X_1, X_n])}{Z_s},
      \quad x \in \R,
    \end{equation*}
    where 
    \begin{equation*}
        Z_s := \int_{X_1}^{X_n} (\nlcmle(x))^{1 - s} (f^*(x))^{s} \, dx. 
    \end{equation*}
    Equivalently, on $[X_1, X_n]$, 
    \begin{equation*}
        \log f_s(x) = (1-s) \log \nlcmle(x) + s \log f^*(x) 
        - \log Z_s,
    \end{equation*}
    and $f_s(x) = 0$ outside $[X_1, X_n]$. Let $\Fnlc(V)$ denote the 
    class of functions $f \in \Fnlc$ with $\compl(f) \le V$. Since 
    $\nlcmle, f^* \in \Fnlc(V)$, it follows directly from the 
    definition of $\Fnlc$ and the convexity of the essential positive 
    variation that $f_s \in \Fnlc(V)$ for every $s \in [0, 1]$.

    Since $\nlcmle$ maximizes the empirical log-likelihood over 
    $\Fnlc(V)$, 
    \begin{equation*}
        \Prob_n \log \nlcmle \ge \Prob_n \log f_s 
        = (1 - s) \cdot \Prob_n \log \nlcmle 
        + s \cdot \Prob_n \log f^* - \log Z_s,
    \end{equation*}
    where $\Prob_n g$ denotes the expectation of $g$ with respect to 
    the empirical measure $\Prob_n$. Hence, for $s \in (0, 1]$,
    \begin{equation*}
        d_X^2(\nlcmle, f^*) 
        = \Prob_n \log \frac{\nlcmle}{f^*} 
        \ge -\frac{1}{s} \log Z_s. 
    \end{equation*}
    Since $Z_0 = 1$, letting $s \downarrow 0$ yields
    \begin{equation*}
        d_X^2(\nlcmle, f^*) \ge 
        - \frac{d}{ds} \log Z_s\Big\vert_{s = 0+},
    \end{equation*}
    provided that the right derivative exists. 

    For $x \in [X_1, X_n]$, 
    \begin{equation*}
        (\nlcmle(x))^{1 - s} (f^*(x))^{s} 
        = \nlcmle(x) \cdot 
        \exp\!\bigg(s \log \frac{f^*(x)}{\nlcmle(x)} \bigg),
    \end{equation*}
    and its derivative with respect to $s$ is
    \begin{equation*}
        \nlcmle(x) \cdot
        \exp\!\Big(s \log \frac{f^*(x)}{\nlcmle(x)} \Big) 
        \cdot \log \frac{f^*(x)}{\nlcmle(x)}.
    \end{equation*}
    Since $\nlcmle$ and $f^*$ are bounded above and away from zero on 
    $[X_1, X_n]$, the log-ratio $\log (f^*/\nlcmle)$ is bounded on 
    this interval. Hence, the derivative above is uniformly bounded for 
    $x \in [X_1, X_n]$ and $s$ in a neighborhood of $0$. Differentiation 
    under the integral sign is therefore justified, and
    \begin{equation*}
        \frac{d}{ds} \log Z_s\Big\vert_{s = 0+} 
        = \frac{1}{Z_0} \int_{X_1}^{X_n} \nlcmle(x) 
        \cdot \log \frac{f^*(x)}{\nlcmle(x)} \, dx.
    \end{equation*}
    It follows that
    \begin{equation*}
        d_X^2(\nlcmle, f^*) \ge 
        - \int_{X_1}^{X_n} \nlcmle(x) 
        \cdot \log \frac{f^*(x)}{\nlcmle(x)} \, dx
        = \kl(\nlcmle \| f^*),
    \end{equation*}
    where the last equality follows from that $\nlcmle$ vanishes 
    outside $[X_1, X_n]$. This proves the second inequality in 
    \eqref{eq:relationship-between-divergences}. The first inequality 
    is the standard inequality relating KL divergence and squared 
    Hellinger distance.
\end{proof}

\subsubsection{Proof of Theorem \ref{thm:minimax-lower-bound}}
\begin{proof}[Proof of Theorem \ref{thm:minimax-lower-bound}]
    As discussed in Section~\ref{rates}, the first term in the lower 
    bound follows from the proof of \citet[Theorem 1]{kim2016global},
    after minor modifications based on affine rescaling. In this 
    proof, we therefore focus on establishing the second term of the 
    lower bound.

    We further reduce the proof to the case $[a, b] = [0, 1]$. For 
    $f \in \Fnlc(V(b - a); 0, 1)$, define its affine rescaling to 
    $[a, b]$ by
    \begin{equation*}
        \widetilde{f}(x) = \frac{1}{b - a} 
        f\Big(\frac{x - a}{b - a}\Big),
        \quad x \in [a, b],
    \end{equation*}
    and set $\widetilde{f}(x) = 0$ outside $[a, b]$. Then, 
    $\widetilde{f} \in \Fnlc$, and
    \begin{equation*}
        \compl(\widetilde{f}) 
        = \essV^+ \! \big((\log \widetilde{f})'; (a, b)\big) 
        = \frac{1}{b - a} \essV^+ \! \big((\log f)'; (0, 1)\big) 
        \le V,
    \end{equation*}
    and hence, $\widetilde{f} \in \Fnlc(V; a, b)$. Moreover, the squared 
    Hellinger distance is invariant under this affine rescaling. 
    Therefore, the lower bound for the general interval $[a, b]$ follows 
    from the corresponding lower bound on $[0, 1]$, with the parameter 
    $V$ replaced by $V(b - a)$. It thus suffices to prove that
    \begin{equation}\label{eq:lower-bound-for-case-0-1}
        \inf_{\hat{f}_n} \sup_{f^* \in \Fnlc(V; 0, 1)} 
        \E_{f^*} h^2(\hat{f}_n, f^*) 
        \ge c \min \! \big(V^{2/5} n^{-4/5}, 1\big).
    \end{equation}

    We also assume that $nV^2 \ge 1$. Otherwise, if $nV^2 < 1$, then
    \begin{equation*}
        V^{2/5} n^{-4/5} 
        = (nV^2)^{1/5} n^{-1} \le n^{-1} \le n^{-4/5},
    \end{equation*}
    so the second term of the lower bound is dominated by the first term, 
    which has already been established.

    We prove \eqref{eq:lower-bound-for-case-0-1} using Assouad's lemma. 
    Specifically, we use the following version of Assouad's lemma, in 
    which the affinity between two probability measures is bounded below 
    in terms of the KL divergence using Pinsker's inequality. For two 
    probability measures $p_{\thetabf}$ and $p_{\thetabf'}$,
    \begin{equation*}
        \|p_{\thetabf}^{\otimes n} \wedge p_{\thetabf'}^{\otimes n}\| 
        = 1 - \frac{1}{2}\|p_{\thetabf}^{\otimes n} 
        - p_{\thetabf'}^{\otimes n}\|_1
        \ge 1 - \sqrt{\frac{1}{2} 
        \kl(p_{\thetabf}^{\otimes n} \| p_{\thetabf'}^{\otimes n})}
        = 1 - \sqrt{\frac{n}{2} \kl(p_{\thetabf} \| p_{\thetabf'})},
    \end{equation*}
    where $p_{\thetabf}^{\otimes n}$ denotes the $n$-fold product of 
    $p_{\thetabf}$. 

    \begin{lemma}[Lemma 24.3 of \citet{van2000asymptotic}]
    \label{lem:assouad}
        Let $m$ be a positive integer. Suppose that, for each 
        $\thetabf \in \{-1, 1\}^m$, there is a density
        $p_{\thetabf} \in \Fnlc(V; 0, 1)$. Then, the minimax Hellinger 
        risk satisfies 
        \begin{equation*}
            \inf_{\hat{f}_n} \sup_{f^* \in \Fnlc(V; 0, 1)}
            \E_{f^*} h^2(\hat{f}_n, f^*)
            \ge \frac{m}{8} \cdot \min_{\thetabf \neq \thetabf'} 
            \frac{h^2(p_{\thetabf}, p_{\thetabf'})}{H(\thetabf, 
            \thetabf')}
            \cdot \min_{H(\thetabf, \thetabf') = 1} 
            \! \Big(1 - \sqrt{\frac{n}{2}
            \kl(p_{\thetabf} \| p_{\thetabf'})}\Big),
        \end{equation*}
        where $H(\thetabf, \thetabf') 
        = \sum_{k = 1}^m \ind(\theta_k \neq \theta_k')$ denotes the 
        Hamming distance between $\thetabf$ and $\thetabf'$.
    \end{lemma}

    We will apply Lemma~\ref{lem:assouad} to a family of densities of 
    the following form. For each 
    $\thetabf = (\theta_1, \ldots, \theta_m) \in \{-1, 1\}^m$, define
    \begin{equation*}
        p_{\thetabf}(x) = \exp\! \bigg(\eta \sum_{k = 1}^{m}
        \theta_k \psi_k(x) - A_{\thetabf}\bigg) \cdot \ind(x \in [0, 1]),
    \end{equation*}
    where 
    \begin{equation*}
        A_{\thetabf} = \log \! \bigg(\int_{0}^{1} \exp \! \bigg(
        \eta \sum_{k = 1}^{m} \theta_k \psi_k(x)\bigg) \, dx\bigg)
    \end{equation*}
    is the log-normalizing constant ensuring that $p_{\thetabf}$ 
    integrates to $1$. In words, $p_{\thetabf}$ is obtained by locally 
    perturbing the uniform density $p_0(x) = \ind(0 \le x \le 1)$ using 
    the functions $\psi_1, \dots, \psi_m$, with the direction of each 
    perturbation determined by the corresponding sign $\theta_k$. The 
    integer $m$, the scaling parameter $\eta$, and the functions 
    $\psi_1, \dots, \psi_m$ have not been specified yet. We will define 
    them in turn below.

    First, consider the function
    \begin{equation*}
        q(x) = x^3 (1 - x)^3 \Big(x - \frac{1}{2}\Big),
        \quad x \in [0, 1].
    \end{equation*}
    This function is uniformly bounded and twice continuously 
    differentiable on $[0, 1]$, and satisfies
    \begin{equation*}
        q(0) = q(1) = q'(0) = q'(1) = q''(0) = q''(1) = 0
        \quad \text{and} \quad
        \int_{0}^{1} q(x) \, dx = 0.
    \end{equation*}
    Any nonzero function satisfying these conditions can be used in 
    place of $q$. Next, we choose the scaling parameter $\eta$. Fix a 
    constant $c_1 > 0$ such that
    \begin{equation*}
        c_1 \le \Big(\int_{0}^{1} |q''(x)| \, dx\Big)^{-1},
    \end{equation*}
    and set
    \begin{equation*}
        \eta = c_1 \cdot \min(V, n^2).
    \end{equation*}
    By the choice of $c_1$, we have
    \begin{equation*}
        \eta \int_{0}^{1} |q''(x)| \, dx \le \min(V, n^2) \le V.
    \end{equation*}
    Truncating $V$ at $n^2$ will later lead to the truncation of 
    $V^{2/5} n^{-4/5}$ at $1$ in the lower bound 
    \eqref{eq:lower-bound-for-case-0-1}.

    Now, we choose the integer $m$ as
    \begin{equation*}
        m = \lceil c_2 ( n \eta^2)^{1/5}\rceil,
    \end{equation*}
    where $c_2 > 0$ is a universal constant to be specified later. 
    By the assumption $nV^2 \ge 1$, 
    \begin{equation*}
        n \eta^2 \ge c_1^2 \min(nV^2, n^5) \ge c_1^2.
    \end{equation*}
    Hence, 
    \begin{equation*}
        c_2 (n \eta^2)^{1/5} \le m \le c_2 (n \eta^2)^{1/5} + 1
        \le (c_2 + c_1^{-2/5}) (n \eta^2)^{1/5},
    \end{equation*}
    and therefore,
    \begin{equation*}
        m \asymp (n \eta^2)^{1/5}.
    \end{equation*}

    We divide the interval $[0, 1]$ into $m$ subintervals
    \begin{equation*}
        I_k = [(k - 1)\delta, k\delta], 
        \quad k = 1, \dots, m,
    \end{equation*}   
    of equal length $\delta := 1/m$. For each $k = 1, \dots, m$, we then 
    define $\psi_k$ as
    \begin{equation*}
        \psi_k(x) = \delta^2 \cdot 
        q\Big(\frac{x - (k - 1)\delta}{\delta}\Big) 
        \cdot \ind(x \in I_k),
        \quad x \in \R.
    \end{equation*}
    Since $q(0) = q(1) = q'(0) = q'(1) = q''(0) = q''(1) = 0$, each 
    $\psi_k$ is twice continuously differentiable on $\R$. Moreover, 
    since $q$ integrates to $0$, 
    \begin{equation*}
        \int_{I_k} \psi_k(x) \, dx 
        = \delta^3 \int_{0}^{1} q(x) \, dx = 0.
    \end{equation*} 
    Also,
    \begin{equation*}
        \int_{I_k} \psi_k^2(x) \, dx 
        = \delta^5 \int_{0}^{1} q^2(x) \, dx
        \asymp \delta^5,
    \end{equation*}
    since $q$ is uniformly bounded and not identically zero on $[0, 1]$.
    In addition, 
    \begin{equation*}
        \int_{I_k} |\psi_k''(x)| \, dx 
        = \delta \int_{0}^{1} |q''(x)| \, dx.
    \end{equation*}

    By construction, $\log p_{\thetabf}$ is twice continuously 
    differentiable on $(0, 1)$, with
    \begin{equation*}
        (\log p_{\thetabf})''(x) 
        = \eta \sum_{k = 1}^{m} \theta_k \psi_k''(x),
        \quad x \in (0, 1).
    \end{equation*}
    Hence, 
    \begin{equation*}
        \essV^+ \! \big((\log p_{\thetabf})'; (0, 1)\big) 
        = \int_{0}^{1} \big((\log p_{\thetabf})''(x)\big)_+ \, dx 
        \le \eta \sum_{k = 1}^{m} \int_{I_k} |\psi_k''(x)| \, dx
        = \eta \int_{0}^{1} |q''(x)| \, dx \le V.
    \end{equation*}
    Therefore, $p_{\thetabf} \in \Fnlc(V; 0, 1)$. Moreover, since 
    the sets $\{x: \psi_k(x) \neq 0\}$, $k = 1, \dots, m$, are disjoint,
    \begin{equation*}
        \bigg\|\eta \sum_{k = 1}^{m} \theta_k \psi_k\bigg\|_{\infty}
        \lesssim \eta \delta^2 
        \lesssim \eta (n \eta^2)^{-2/5} 
        = n^{-2/5} \eta^{1/5} 
        \lesssim 1,
    \end{equation*}
    where the last inequality follows from $\eta \le c_1 n^2$. It 
    follows from the definition of $A_{\thetabf}$ that
    \begin{equation*}
        |A_{\thetabf}| \lesssim 1,
    \end{equation*}
    and consequently,
    \begin{equation*}
        |\log p_{\thetabf}(x)| \lesssim 1,
        \quad x \in [0, 1],
    \end{equation*}
    uniformly over $\thetabf \in \{-1, 1\}^m$. Furthermore, for 
    $k = 1, \dots, m$,
    \begin{equation*}
        p_{\thetabf}'(x) = \eta \theta_k \psi_k'(x) p_{\thetabf}(x),
        \quad x \in ((k - 1)\delta, k\delta).
    \end{equation*}
    Since 
    \begin{equation*}
        \|\psi_k'\|_{\infty} = \delta \|q'\|_{\infty} 
        \lesssim \delta,
    \end{equation*}
    we have
    \begin{equation*}
        \|p_{\thetabf}'\|_{\infty} 
        \le \eta \max_{k = 1, \dots, m} \|\psi_k'\|_{\infty} 
        \cdot \|p_{\thetabf}\|_{\infty} 
        \lesssim \eta \delta.
    \end{equation*}

    We now apply Lemma~\ref{lem:assouad} to this family of densities 
    $\{p_{\thetabf}: \thetabf \in \{-1, 1\}^m\}$. We compute the 
    terms on the right-hand side of Lemma~\ref{lem:assouad} in three 
    steps.

    \textbf{Step 1: Bound the KL divergence between $p_{\thetabf}$ 
    and $p_{\thetabf'}$, when $H(\thetabf, \thetabf') = 1$.} 

    Suppose that $\thetabf$ and $\thetabf'$ differ only in the 
    $k^{\text{th}}$ coordinate, with $\theta_k = -1$ and 
    $\theta_k' = 1$. The case where $\theta_k = 1$ and 
    $\theta_k' = -1$ can be handled similarly. Observe that
    \begin{equation*}
        A_{\thetabf} - A_{\thetabf'} 
        = -\log \! \bigg( \int_{0}^{1} p_{\thetabf}(x) 
        \exp \! \big( 2 \eta \psi_k(x) \big) \, dx\bigg)
        = -\log \E_{\thetabf} \big[
        \exp \! \big( 2 \eta \psi_k(X) \big)\big],
    \end{equation*}
    where $X$ is a random variable with density $p_{\thetabf}$. Since  
    \begin{equation*}
        \log \frac{p_{\thetabf'}(x)}{p_{\thetabf}(x)}
        = 2 \eta \psi_k(x) + (A_{\thetabf} - A_{\thetabf'}),
        \quad x \in [0, 1],
    \end{equation*}
    the KL divergence between $p_{\thetabf}$ and $p_{\thetabf'}$ is 
    \begin{equation*}
        \kl(p_{\thetabf} \| p_{\thetabf'}) 
        = -\int_{0}^{1} p_{\thetabf}(x) 
        \log \frac{p_{\thetabf'}(x)}{p_{\thetabf}(x)} \, dx
        = \log \E_{\thetabf} \big[
        \exp \! \big( 2 \eta \psi_k(X) \big)\big] 
        - 2\eta \E_{\thetabf}[ \psi_k(X)].
    \end{equation*}

    Let $Y = 2 \eta \psi_k(X)$ and $Z = Y - \E_{\thetabf} Y$. Since 
    $\|\psi_k\|_{\infty} \lesssim \delta^2$,
    \begin{equation*}
        \|Y\|_{\infty} \lesssim 2\eta \delta^2 \lesssim 1,
    \end{equation*} 
    and hence,
    \begin{equation*}
        \|Z\|_{\infty} \lesssim 1.
    \end{equation*}
    In other words, $Z$ is uniformly bounded by a universal constant. 
    Thus, there exists a universal constant $C > 0$ such that
    \begin{equation*}
        e^z \le 1 + z + C z^2
    \end{equation*}
    for all $z$ in the range of $Z$. Since $\E_{\thetabf}[Z] = 0$, it 
    follows that
    \begin{equation*}
        \E_{\thetabf}[\exp(Z)] 
        \le 1 + C \E_{\thetabf}[Z^2].
    \end{equation*}
    Taking logarithms on both sides and using $\log(1 + x) \le x$, we 
    obtain
    \begin{equation*}
        \log \E_{\thetabf}[\exp(Z)]  
        \lesssim \E_{\thetabf}[Z^2].
    \end{equation*}
    Since $Z$ is obtained by centering $Y$,
    \begin{equation*}
        \E_{\thetabf}[Z^2] = \var_{\thetabf}(Y) \le \E_{\thetabf}[Y^2]
        \lesssim \eta^2 \E_{\thetabf}[\psi_k^2(X)].
    \end{equation*}
    Since $p_{\thetabf}$ is uniformly bounded by a universal constant,
    \begin{equation*}
        \E_{\thetabf}[\psi_k^2(X)] 
        \lesssim \int_{I_k} \psi_k^2(x) \, dx 
        \lesssim \delta^5.
    \end{equation*}
    Consequently,
    \begin{equation*}
        \E_{\thetabf}[Z^2] \lesssim \eta^2 \delta^5.
    \end{equation*}
    It follows that
    \begin{equation*}
        \kl(p_{\thetabf} \| p_{\thetabf'}) 
        = \log \E_{\thetabf}[\exp(Y)] - \E_{\thetabf}[Y] 
        = \log \E_{\thetabf}[\exp(Z)]
        \lesssim \eta^2 \delta^5.
    \end{equation*}
    Since $\delta = m^{-1}$ and $m \ge c_2 (n \eta^2)^{1/5}$, we have
    \begin{equation*}
        \eta^2 \delta^5 = \eta^2 m^{-5} 
        \le c_2^{-5} \eta^2 (n \eta^2)^{-1} 
        = c_2^{-5} n^{-1}.
    \end{equation*}
    Therefore, 
    \begin{equation*}
        \kl(p_{\thetabf} \| p_{\thetabf'}) 
        \lesssim c_2^{-5} n^{-1}.
    \end{equation*}
    By choosing the universal constant $c_2$ sufficiently large, 
    \begin{equation*}
        1 - \sqrt{\frac{n}{2} \kl(p_{\thetabf} \| p_{\thetabf'})} 
        \ge \frac{1}{2}.
    \end{equation*}
    Consequently, 
    \begin{equation*}
        \min_{H(\thetabf, \thetabf') = 1} 
        \! \Big(1 - \sqrt{\frac{n}{2}
        \kl(p_{\thetabf} \| p_{\thetabf'})}\Big)
        \ge \frac{1}{2}.
    \end{equation*}

    \textbf{Step 2: Bound the ratio of the squared Hellinger distance 
    between $p_{\thetabf}$ and $p_{\thetabf'}$, to the Hamming 
    distance between $\thetabf$ and $\thetabf'$}.

    Suppose that $\thetabf \neq \thetabf'$. Let 
    $D = \{k: \theta_k \neq \theta_k'\}$ and 
    $d = |D| = H(\thetabf, \thetabf')$. Observe that
    \begin{equation*}
        A_{\thetabf} - A_{\thetabf'} 
        = -\log \! \bigg( \int_{0}^{1} p_{\thetabf}(x) 
        \exp \! \bigg(\eta \sum_{k \in D} 
        (\theta_k' - \theta_k) \psi_k(x) \bigg) \, dx\bigg)
        = -\log \E_{\thetabf}[\exp(W)],
    \end{equation*}
    where 
    \begin{equation*}
        W = \eta \sum_{k \in D} (\theta_k' - \theta_k) \psi_k(X),
    \end{equation*}
    and $X$ is a random variable with density $p_{\thetabf}$.
    Moreover, let $r$ denote the log-ratio of $p_{\thetabf'}$ to 
    $p_{\thetabf}$, namely,
    \begin{equation*}
        r(x) = \log \frac{p_{\thetabf'}(x)}{p_{\thetabf}(x)},
        \quad x \in [0, 1].
    \end{equation*}
    Then,
    \begin{equation*}
        r(X) = W + (A_{\thetabf} - A_{\thetabf'}) 
        = W - \log \E_{\thetabf}[\exp(W)].
    \end{equation*}

    Since the sets $\{x: \psi_k(x) \neq 0\}$, $k = 1, \dots, m$, are 
    disjoint, 
    \begin{equation*}
        \|W\|_{\infty} \le 2 \eta \max_{k \in D} \|\psi_k\|_{\infty} 
        \lesssim \eta \delta^2 
        \lesssim 1.
    \end{equation*}
    Hence, $r(X)$ is uniformly bounded by a universal constant. Therefore, 
    there exists a universal constant $c > 0$ such that, for all $r$ in 
    the range of $r(X)$,
    \begin{equation*}
        \Big(\exp\! \Big(\frac{r}{2}\Big) - 1\Big)^2 \ge c r^2.
    \end{equation*}
    The squared Hellinger distance between $p_{\thetabf}$ and 
    $p_{\thetabf'}$ can thus be bounded as 
    \begin{equation*}
        h^2(p_{\thetabf}, p_{\thetabf'}) 
        = \frac{1}{2} \int_{0}^{1} 
        \Big(\exp \! \Big(\frac{r(x)}{2}\Big) - 1\Big)^2 
        p_{\thetabf}(x) \, dx 
        \gtrsim \E_{\thetabf}[(r(X))^2].
    \end{equation*}
    Moreover,
    \begin{equation*}
        \E_{\thetabf}[(r(X))^2] 
        = \E_{\thetabf}\big[\big(W 
        - \log \E_{\thetabf}[\exp(W)]\big)^2\big] 
        = \var_{\thetabf} W 
        + (\E_{\thetabf}[W] - \log \E_{\thetabf}[\exp(W)])^2
        \ge \var_{\thetabf} W.
    \end{equation*}
    It follows that
    \begin{equation*}
        h^2(p_{\thetabf}, p_{\thetabf'}) 
        \gtrsim \var_{\thetabf} W.
    \end{equation*}

    Again, since the sets $\{x: \psi_k(x) \neq 0\}$, $k = 1, \dots, m$, 
    are disjoint,
    \begin{equation*}
        \E_{\thetabf}[W^2]
        = 4 \eta^2 \sum_{k \in D} \E_{\thetabf}[\psi_k^2(X)] 
        \gtrsim d \eta^2 \delta^5,
    \end{equation*}
    where the last inequality follows from the fact that $p_{\thetabf}$ 
    is uniformly bounded away from $0$ and that 
    \begin{equation*}
        \int_{I_k} \psi_k^2(x) \, dx \asymp \delta^5
    \end{equation*}
    for every $k = 1, \dots, m$. On the other hand,
    \begin{equation*}
        |\E_{\thetabf} W| \le 2 \eta \sum_{k \in D} 
        \big|\E_{\thetabf}[\psi_k (X)]\big|.
    \end{equation*}
    For each $k \in D$, since $\psi_k$ integrates to $0$, 
    \begin{equation*}
        \E_{\thetabf}[\psi_k (X)] 
        = \int_{I_k} \psi_k(x) \big(p_{\thetabf}(x) 
        - p_{\thetabf}((k - 1)\delta)\big) \, dx.
    \end{equation*} 
    Since $\|p_{\thetabf}'\|_{\infty} \lesssim \eta \delta$, the mean
    value theorem gives
    \begin{equation*}
        \big|\E_{\thetabf}[\psi_k (X)]\big|  
        \lesssim \eta \delta^2 \int_{I_k} |\psi_k(x)| \, dx 
        \lesssim \eta \delta^5.
    \end{equation*}
    Therefore,
    \begin{equation*}
        |\E_{\thetabf} W| \lesssim d \eta^2 \delta^5,
    \end{equation*}
    and consequently,
    \begin{equation*}
        \var_{\thetabf} W 
        = \E_{\thetabf}[W^2] - (\E_{\thetabf}[W])^2 
        \ge c d \eta^2 \delta^5 - C d^2 \eta^4 \delta^{10}
        = c d \eta^2 \delta^5 \Big(1 
        - \frac{C}{c} d \eta^2 \delta^5\Big)
    \end{equation*}
    for some universal constants $c, C > 0$. 

    Since $d \le m = \delta^{-1}$ and $\eta \le c_1 n^2$,
    \begin{equation*}
        d \eta^2 \delta^5 \le \eta^2 \delta^4 
        \le c_2^{-4} \eta^2 (n \eta^2)^{-4/5}
        = c_2^{-4} \eta^{2/5} n^{-4/5}
        \le c_1^{2/5} c_2^{-4}.
    \end{equation*}
    Hence, by enlarging the universal constant $c_2$ if necessary,
    \begin{equation*}
        \var_{\thetabf} W \gtrsim d \eta^2 \delta^5.
    \end{equation*}
    Therefore,
    \begin{equation*}
        h^2(p_{\thetabf}, p_{\thetabf'}) 
        \gtrsim d \eta^2 \delta^5.
    \end{equation*}
    Consequently,
    \begin{equation*}
        \min_{\thetabf \neq \thetabf'} 
        \frac{h^2(p_{\thetabf}, p_{\thetabf'})}{H(\thetabf, 
        \thetabf')}
        \gtrsim \eta^2 \delta^5.
    \end{equation*}

    \textbf{Step 3: Apply Assouad's lemma.}

    We complete the proof by applying Lemma~\ref{lem:assouad}. 
    Combining the bounds in Steps~1 and 2 gives
    \begin{equation*}
        \inf_{\hat{f}_n} \sup_{f^* \in \Fnlc(V; 0, 1)}
        \E_{f^*} h^2(\hat{f}_n, f^*)
        \gtrsim \frac{m}{8} \cdot \eta^2 \delta^5
        \cdot \frac{1}{2}
        \gtrsim \eta^2 \delta^4,
    \end{equation*}
    where the last inequality uses $m = \delta^{-1}$.
    Since $\delta \gtrsim (n \eta^2)^{-1/5}$, we have
    \begin{equation*}
        \eta^2 \delta^4 \gtrsim \eta^2 (n \eta^2)^{-4/5}
        = n^{-4/5} \eta^{2/5}
        \gtrsim n^{-4/5} \big(\min(V, n^2)\big)^{2/5}
        = \min(V^{2/5} n^{-4/5}, 1).
    \end{equation*}
    This proves \eqref{eq:lower-bound-for-case-0-1}, and hence 
    completes the proof.
\end{proof}

\subsubsection{Proof of Theorem \ref{thm:risk-upper-bound}}
\begin{proof}[Proof of Theorem \ref{thm:risk-upper-bound}]
    As in the proof of Theorem~\ref{thm:minimax-lower-bound}, we 
    first reduce the proof to the case $[a, b] = [0, 1]$. For each 
    $f \in \Fnlc$, define its affine rescaling by
    \begin{equation*}
        \check{f}(x) = (b - a) f((b - a)x + a), 
        \quad x \in \R.
    \end{equation*}
    By construction, $\check{f}$ is a density. Moreover,
    \begin{equation*}
        (\log \check{f})'(x) = (b - a) (\log f)'((b - a)x + a)
    \end{equation*}
    for almost every $x$ in the support of $\check{f}$, and therefore,
    \begin{equation*}
        \compl(\check{f}) = (b - a) \compl(f).
    \end{equation*}
    The map $f \mapsto \check{f}$ is thus a bijection between
    \begin{equation*}
        \{f \in \Fnlc: \compl(f) \le V\}
        \quad \text{and} \quad
        \{f \in \Fnlc: \compl(f) \le V(b - a)\}.
    \end{equation*}
    Furthermore, if $\supp(f) \subseteq [a, b]$, then 
    $\supp(\check{f}) \subseteq [0, 1]$, and equality holds when 
    $\supp(f) = [a, b]$.

    Now, let
    \begin{equation*}
       Z_i = \frac{X_i - a}{b - a}, 
       \quad i = 1, \dots, n.
    \end{equation*}
    If $\nlcmle$ denotes the MLE based on $X_1, \dots, X_n$, then the 
    MLE over $f \in \Fnlc$ with $\compl(f) \le V(b - a)$ based on 
    $Z_1, \dots, Z_n$ is 
    \begin{equation*}
        \check{\hat{f}}_V(x) = (b - a) \hat{f}_V((b - a)x + a), 
        \quad x \in \R.
    \end{equation*}
    Furthermore,
    \begin{equation*}
        d_Z^2(\check{\hat{f}}_V, \check{f}^*) 
        = \frac{1}{n} \sum_{i = 1}^{n} \log
        \frac{\check{\hat{f}}_V(Z_i)}{\check{f}^*(Z_i)} 
        = \frac{1}{n} \sum_{i = 1}^{n} \log
        \frac{\nlcmle(X_i)}{f^*(X_i)} 
        = d_X^2(\nlcmle, f^*).
    \end{equation*}
    Hence, the risk upper bound for the general interval $[a, b]$ follows 
    from the corresponding bound for $[0, 1]$, with $V$ replaced by 
    $V(b - a)$. Therefore, it suffices to prove that
    \begin{equation*}
        \sup_{f^* \in \Fnlc(V; 0, 1)} \E_{f^*} d_X^2(\nlcmle, f^*) 
        \le C n^{-4/5} \log^{3/5}(en) 
        (V + \log(en))^{2/5} \log^{4/5}(e + V).
    \end{equation*}

    We first consider the case 
    \begin{equation*}
        n \ge 3 
        \quad \text{and} \quad 
        \sqrt{V} \le n - 1.
    \end{equation*}
    The remaining cases, namely $n = 2$ or $\sqrt{V} > n - 1$, will be 
    handled separately at the end of the proof.

    Fix $f^* \in \Fnlc(V; 0, 1)$, and let $F^*$ denote its cumulative 
    distribution function. We introduce the following event, which will 
    be used to control the risk of $\nlcmle$:
    \begin{equation*}
        A = \bigg\{ \min_{i = 1, \dots, n} f^*(X_i) 
        \ge (en)^{-32} \max_{x \in [0, 1]} f^*(x) 
        \ \text{ and } \
        \min_{i = 1, \dots, n - 1} (U_{i + 1} - U_i)  
        \ge \frac{1}{(en)^{16}}\bigg\},
    \end{equation*}
    where $U_i = F^*(X_i)$. The following lemma (proved in 
    Appendix~\ref{pf:high-prob-event}) shows that $A$ is a 
    high-probability event and that, on $A$, $\nlcmle$ is bounded above 
    by a polynomial factor in $n$ relative to the maximum of $f^*$.

    \begin{lemma}\label{lem:high-prob-event}
        Suppose $f^* \in \Fnlc(V; 0, 1)$. Assume also that $n \ge 3$ and 
        $\sqrt{V} \le n - 1$. Then, 
        \begin{equation*}
            \Prob(A) \ge 1 - n^{-14}.
        \end{equation*}
        Moreover, on the event $A$, 
        \begin{equation*}
            \max_{x \in [0, 1]} \nlcmle(x) 
            \le (en)^{168} \max_{x \in [0, 1]} f^*(x).
        \end{equation*}
    \end{lemma}

    One of the key ingredients in the proof of 
    Lemma~\ref{lem:high-prob-event} is the following lemma (proved in 
    Appendix~\ref{pf:high-prob-event-key-ingred}), which will 
    also be used directly below.

    \begin{lemma}\label{lem:high-prob-event-key-ingred} 
        Suppose $f^* \in \Fnlc(V; 0, 1)$. Then, for every $u \ge 0$,
        \begin{equation*}
            \Prob \Big( f^*(X) < e^{-u} \max_{x \in [0, 1]} f^*(x)\Big)
            \le e^{-u} + \sqrt{V} e^{-u/2},
        \end{equation*}
        where $X$ is a random variable with density $f^*$.
    \end{lemma}

    Let $\calF_{\bdd}$ denote the class of all densities 
    $f \in \Fnlc$ satisfying $\compl(f) \le V$, 
    $\supp(f) \subseteq [0, 1]$, and 
    \begin{equation*}
        \max_{x \in [0, 1]} f(x) 
        \le (en)^{168} \max_{x \in [0, 1]} f^*(x).
    \end{equation*}
    By Lemma~\ref{lem:high-prob-event}, on the event $A$, 
    $\nlcmle \in \calF_{\bdd}$. 

    We decompose the risk of $\nlcmle$ according to the event $A$:
    \begin{equation}\label{eq:risk-decomposition}
        \E_{f^*} d_X^2(\nlcmle, f^*) 
        = \E_{f^*}[d_X^2(\nlcmle, f^*) \ind_A] 
        + \E_{f^*}[d_X^2(\nlcmle, f^*) \ind_{A^c}].
    \end{equation}
    We will bound these two terms separately.

    \textbf{Step 1: Bound the first term in 
    \eqref{eq:risk-decomposition}.} 
    Define
    \begin{equation*}
        \calX = \Big\{ x \in [0, 1]: f^*(x) 
        \ge (en)^{-32} \max_{t \in [0, 1]} f^*(t) \Big\}.
    \end{equation*}
    On the event $A$, all observations $X_1, \dots, X_n$ belong to 
    $\calX$. Therefore, 
    \begin{equation}\label{eq:empirical-divergence-calX}
        d_X^2(\nlcmle, f^*) = \Prob_n \log \frac{\nlcmle}{f^*}
        = \Prob_n \Big(\log \frac{\nlcmle}{f^*} 
        \cdot \ind(\cdot \in \calX)\Big),
    \end{equation}
    where $\Prob_n$ denotes integration with respect to the empirical 
    distribution of $X_1, \dots, X_n$. For each density $f$ with 
    $\supp(f) \subseteq [0, 1]$, define
    \begin{equation*}
        g_f(x) = \max \! \Big(\log \frac{f(x)}{f^*(x)}, -2\Big) 
        \cdot \ind(x \in \calX),
        \quad x \in [0, 1].
    \end{equation*} 
    By construction, on the event $A$, 
    \begin{equation}\label{eq:g-nlcmle-bound}
        d_X^2(\nlcmle, f^*) \le \Prob_n g_{\nlcmle}.
    \end{equation}
    The truncation at $-2$ prevents the log-likelihood ratio from becoming 
    arbitrarily negative while retaining an upper bound on the empirical 
    divergence. The following lemma (proved in 
    Appendix~\ref{pf:g-f-properties}) records two properties of $g_f$ that 
    will be used below.

    \begin{lemma}\label{lem:g-f-properties}
        For every density $f$ with $\supp(f) \subseteq [0, 1]$, 
        \begin{equation*}
            \Prob g_f \le -2 h^2(f, f^*) + 2 \Prob(\calX^c)
            \quad \text{and} \quad
            \Prob g_f^2 \le C h^2(f, f^*)
        \end{equation*}
        for some universal constant $C > 0$, where $\Prob$ denotes 
        integration with respect to $f^*$.
    \end{lemma}

    We use standard localized empirical-process arguments to 
    bound the empirical divergence. By \eqref{eq:g-nlcmle-bound} and 
    the first inequality in Lemma~\ref{lem:g-f-properties}, on the 
    event $A$,
    \begin{equation*}
        d_X^2(\nlcmle, f^*) 
        \le (\Prob_n - \Prob) g_{\nlcmle} + \Prob g_{\nlcmle}
        \le (\Prob_n - \Prob) g_{\nlcmle} 
        - 2h^2(\nlcmle, f^*) + 2 \Prob(\calX^c).
    \end{equation*}
    For each $t \ge 0$, define 
    \begin{equation*}
        Z_n(t) = \sup_{g \in \calG(t)} |(\Prob_n - \Prob) g|,
    \end{equation*}
    where
    \begin{equation*}
        \calG(t) = \big\{g_f: f \in \calF_{\bdd} 
        \text{ and } h(f, f^*) \le t\big\}.
    \end{equation*}
    By definition, whenever $0 \le t_1 \le t_2$, 
    $\calG(t_1) \subseteq \calG(t_2)$, and hence, 
    $Z_n(t_1) \le Z_n(t_2)$. Recall that $\nlcmle \in \calF_{\bdd}$
    on the event $A$. Therefore, on $A$, 
    \begin{equation*}
        d_X^2(\nlcmle, f^*) 
        \le Z_n\big(h(\nlcmle, f^*)\big) 
        - 2h^2(\nlcmle, f^*) + 2 \Prob(\calX^c).
    \end{equation*}
    Since $d_X^2(\nlcmle, f^*)$ and $h^2(\nlcmle, f^*)$ are both 
    nonnegative, this implies that
    \begin{equation}\label{eq:empirical-divergence-bound}
        d_X^2(\nlcmle, f^*) \le Z_n\big(h(\nlcmle, f^*)\big) 
        + 2 \Prob(\calX^c)
    \end{equation}
    and 
    \begin{equation}\label{eq:z-n-bound}
        Z_n\big(h(\nlcmle, f^*)\big) 
        \ge 2h^2(\nlcmle, f^*) - 2 \Prob(\calX^c).
    \end{equation}

    We now bound the first term in \eqref{eq:risk-decomposition}
    using a peeling argument, together with 
    \eqref{eq:empirical-divergence-bound} and \eqref{eq:z-n-bound}.
    Fix $\rho > 0$, whose value will be specified later, and let $J$ 
    denote the smallest positive integer such that $2^J \rho \ge 1$. 
    Since the Hellinger distance between two densities is at most 1, 
    \begin{equation*}
        \E\big[d_X^2(\nlcmle, f^*) \ind_A\big]
        = \E\big[d_X^2(\nlcmle, f^*) 
        \ind(h(\nlcmle, f^*) \le \rho)\ind_A\big] 
        + \sum_{j = 1}^{J} \E\big[d_X^2(\nlcmle, f^*) 
        \ind(2^{j - 1} \rho < h(\nlcmle, f^*) \le 2^j \rho)\ind_A\big].
    \end{equation*}
    The first term, corresponding to $h(\nlcmle, f^*) \le \rho$, can be 
    bounded using \eqref{eq:empirical-divergence-bound}. By the 
    monotonicity of $Z_n$, on the event
    \begin{equation*}
        A \cap \{h(\nlcmle, f^*) \le \rho\},
    \end{equation*}
    we have
    \begin{equation*}
        d_X^2(\nlcmle, f^*) \le Z_n(\rho) + 2 \Prob(\calX^c).
    \end{equation*}
    Consequently,
    \begin{equation*}
        \E\big[d_X^2(\nlcmle, f^*) 
        \ind(h(\nlcmle, f^*) \le \rho)\ind_A\big]
        \le \E Z_n(\rho) + 2 \Prob(\calX^c).
    \end{equation*}

    We next bound the terms in the summation. Recall that
    \eqref{eq:empirical-divergence-calX} holds on $A$. Since 
    $\nlcmle \in \calF_{\bdd}$ on $A$,
    \begin{equation*}
        \max_{x \in [0, 1]} \nlcmle(x) 
        \le (en)^{168} \max_{x \in [0, 1]} f^*(x).
    \end{equation*}
    Moreover, for every $x \in \calX$, 
    \begin{equation*}
        f^*(x) \ge (en)^{-32} \max_{t \in [0, 1]} f^*(t).
    \end{equation*}
    Therefore, on the event $A$,
    \begin{equation*}
        d_X^2(\nlcmle, f^*) 
        = \Prob_n \Big(\log \frac{\nlcmle}{f^*} 
        \cdot \ind(\cdot \in \calX)\Big) 
        \le 200 \log(en).
    \end{equation*}
    Hence, for each $j = 1, \dots, J$,
    \begin{equation*}
        \E\big[d_X^2(\nlcmle, f^*) 
        \ind(2^{j - 1} \rho < h(\nlcmle, f^*) \le 2^j \rho)\ind_A\big]
        \le 200 \log(en) \cdot \Prob\big(A \cap 
        \{2^{j - 1} \rho < h(\nlcmle, f^*) \le 2^j \rho\}\big).
    \end{equation*}
    On this event, \eqref{eq:z-n-bound} gives
    \begin{equation*}
        Z_n\big(h(\nlcmle, f^*)\big) 
        \ge 2^{2j - 1} \rho^2 - 2 \Prob(\calX^c).
    \end{equation*}
    On the other hand, the monotonicity of $Z_n$ implies 
    \begin{equation*}
        Z_n\big(h(\nlcmle, f^*)\big) \le Z_n(2^j \rho).
    \end{equation*}
    Consequently,
    \begin{equation*}
        \E\big[d_X^2(\nlcmle, f^*) 
        \ind(2^{j - 1} \rho < h(\nlcmle, f^*) \le 2^j \rho)\ind_A\big]
        \le 200 \log(en) \cdot \Prob\big(Z_n(2^j \rho) 
        \ge 2^{2j - 1} \rho^2 - 2 \Prob(\calX^c)\big).
    \end{equation*}

    Combining these bounds with the bound on the first term yields
    \begin{equation*}
        \E\big[d_X^2(\nlcmle, f^*) \ind_A\big]
        \le \E Z_n(\rho) + 2 \Prob(\calX^c)
        + 200 \log(en) \sum_{j = 1}^{J} \Prob\big(Z_n(2^j \rho) 
        \ge 2^{2j - 1} \rho^2 - 2 \Prob(\calX^c)\big).
    \end{equation*}
    Applying Lemma~\ref{lem:high-prob-event-key-ingred} with 
    $u = 32 \log(en)$, we obtain
    \begin{equation*}
        \Prob(\calX^c) \le (en)^{-32} + \sqrt{V} (en)^{-16}.
    \end{equation*}
    Since $\sqrt{V} \le n - 1$, 
    \begin{equation*}
        \Prob(\calX^c) \le (en)^{-32} + (n - 1)(en)^{-16}
        \le \frac{1}{2} n^{-15}.
    \end{equation*}
    Therefore,
    \begin{equation}\label{eq:empirical-divergence-bound-on-A}
        \E\big[d_X^2(\nlcmle, f^*) \ind_A\big]
        \le \E Z_n(\rho) + n^{-15}
        + 200 \log(en) \sum_{j = 1}^{J} \Prob\big(Z_n(2^j \rho) 
        \ge 2^{2j - 1} \rho^2 - n^{-15}\big).
    \end{equation}

    The next step is to control the empirical process $Z_n(t)$, 
    $t \ge 0$, both in expectation and in tail probabilities. 
    We first bound its expectation. Define
    \begin{equation*}
        m_n(t) = \E Z_n(t), 
        \quad t \ge 0.
    \end{equation*}
    By the second inequality in Lemma~\ref{lem:g-f-properties}, for 
    every $g_f \in \calG(t)$,
    \begin{equation*}
        \Prob g_f^2 \lesssim h^2(f, f^*) \lesssim t^2.
    \end{equation*}
    Hence, there exists a universal constant $C_1 > 0$ such that
    \begin{equation*}
        (\Prob g_f^2)^{1/2} \le C_1 t,
        \quad g_f \in \calG(t).
    \end{equation*}
    Moreover, by the definitions of $\calF_{\bdd}$ and $\calX$, for 
    every $g_f \in \calG(t)$, 
    \begin{equation*}
        -2 \le g_f(x) \le 200 \log(en), 
        \quad x \in [0, 1].
    \end{equation*} 
    Therefore,
    \begin{equation*}
        \sup_{x \in [0, 1]} |g_f(x)| \le 200 \log(en).
    \end{equation*}
    It follows from a standard maximal inequality based on bracketing 
    entropy (see, e.g., \cite[Lemma 19.36]{van2000asymptotic}) that, 
    \begin{equation}\label{eq:maximal-inequality}
        m_n(t) = \E \sup_{g \in \calG(t)} |(\Prob_n - \Prob) g|
        \le C \Big(\frac{J_n(t)}{\sqrt{n}} 
        + \frac{\log(en) J_n^2(t)}{nt^2}\Big), 
        \quad t > 0,
    \end{equation}
    where 
    \begin{equation*}
        J_n(t) = \int_{0}^{C_1 t} \sqrt{1 
        + \log N_{[ \ ]}\big(\epsilon, \calG(t), L_2(\Prob)\big)} 
        \, d\epsilon,
    \end{equation*}
    and $N_{[ \ ]}(\epsilon, \calG(t), L_2(\Prob))$ denotes the 
    $\epsilon$-bracketing number of $\calG(t)$ with respect to 
    $L_2(\Prob)$.

    The following lemma (proved in 
    Appendix~\ref{pf:bracketing-entropy-bound}) provides a bound on the 
    bracketing entropy of a class containing $\calG(t)$. In particular, 
    by the definitions of $\calF_{\bdd}$ and $\calX$, 
    \begin{equation*}
        \calG(t) \subseteq \calG_{u, w},
    \end{equation*}
    where $u = 168 \log(en)$ and $w = 32 \log(en)$, and $\calG_{u, w}$ 
    is defined in Lemma~\ref{lem:bracketing-entropy-bound}.

    \begin{lemma}\label{lem:bracketing-entropy-bound}
        Suppose $f^* \in \Fnlc(V; 0, 1)$, and let $\Prob$ denote the 
        probability measure with density $f^*$. For $u \ge 0$, define 
        \begin{equation*}
            \calF_u = \Big\{f \in \Fnlc: \compl(f) \le V, \
            \supp(f) \subseteq [0, 1], \text{ and } 
            \max_{x \in [0, 1]} f(x) \le e^{u} 
            \max_{x \in [0, 1]} f^*(x)\Big\}.
        \end{equation*}
        For $w \ge 0$, define 
        \begin{equation*}
            \calX_w = \Big\{x \in [0, 1]: 
            f^*(x) \ge e^{-w} \max_{t \in [0, 1]} f^*(t)\Big\}. 
        \end{equation*}
        For each $f \in \calF_u$, define
        \begin{equation*}
            g_f(x) = \max \! \Big(\log \frac{f(x)}{f^*(x)}, -2\Big) 
            \ind(x \in \calX_w),
            \quad x \in [0, 1],
        \end{equation*}
        and let 
        \begin{equation*}
            \calG_{u, w} = \{g_f: f \in \calF_u\}. 
        \end{equation*}
        Write 
        \begin{equation*}
            \Gamma = u + w + 2.
        \end{equation*}
        Then, for every $0 < \epsilon < \Gamma$,
        \begin{equation*}
            \log N_{[ \ ]}\big(\epsilon, \calG_{u, w}, L_2(\Prob)\big) 
            \le C \Big(\frac{\Gamma + V/4}{\epsilon}\Big)^{1/2} 
            \log(e + V),
        \end{equation*}
        where $C > 0$ is a universal constant. For $\epsilon \ge \Gamma$, 
        one bracket suffices to cover $\calG_{u, w}$.
    \end{lemma}

    Write
    \begin{equation*}
        L_n = \log(en), \ \ 
        K_V = \log(e + V), 
        \ \text{ and } \
        D_n = V + L_n.
    \end{equation*}
    By Lemma~\ref{lem:bracketing-entropy-bound}, with 
    $u = 168 L_n$ and $w = 32 L_n$, we have, for every $t > 0$ and 
    $\epsilon > 0$,
    \begin{equation*}
        \log N_{[ \ ]}\big(\epsilon, \calG(t), L_2(\Prob)\big) 
        \lesssim \Big(\frac{D_n}{\epsilon}\Big)^{1/2} K_V.
    \end{equation*}
    Here, we used $\calG(t) \subseteq \calG_{u, w}$ and 
    \begin{equation*}
        \Gamma + \frac{V}{4} \le 200 L_n + 2 + \frac{V}{4} 
        \lesssim D_n.
    \end{equation*}
    This entropy bound is valid for all $\epsilon > 0$, since one 
    bracket suffices whenever $\epsilon \ge \Gamma$. Consequently,
    \begin{equation*}
        J_n(t) = \int_{0}^{C_1 t} 
        \sqrt{1 + \log N_{[ \ ]}\big(\epsilon, \calG(t), L_2(\Prob)\big)} 
        \, d\epsilon
        \lesssim t + D_n^{1/4} K_V^{1/2} 
        \int_{0}^{C_1 t} \epsilon^{-1/4} \, d\epsilon 
        \lesssim t + D_n^{1/4} K_V^{1/2} t^{3/4}.
    \end{equation*}
    To sharpen the bound obtained from \eqref{eq:maximal-inequality}, we 
    apply it at the enlarged radius $t L_n^{1/2}$. This choice cancels 
    the factor $L_n$ in the second term of \eqref{eq:maximal-inequality}. 
    Since $L_n \ge 1$ and $m_n$ is monotonically increasing,
    \begin{equation*}
        m_n(t) \le m_n(t L_n^{1/2}) 
        \lesssim \frac{J_n(t L_n^{1/2})}{\sqrt{n}} 
        + \frac{J_n^2(t L_n^{1/2})}{n t^2}.
    \end{equation*}
    Substituting the bound on $J_n$ and using 
    $(a + b)^2 \le 2a^2 + 2b^2$, we obtain
    \begin{equation*}
        m_n(t) \lesssim \frac{t L_n^{1/2}}{n^{1/2}} 
        + \frac{D_n^{1/4} K_V^{1/2} t^{3/4} L_n^{3/8}}{n^{1/2}} 
        + \frac{L_n}{n} 
        + \frac{D_n^{1/2} K_V L_n^{3/4}}{nt^{1/2}},
        \quad t > 0.
    \end{equation*}

    Observe that 
    \begin{equation*}
        \frac{t L_n^{1/2}}{n^{1/2}} \le t^2 
        \ \text{ and } \
        \frac{L_n}{n} \le t^2
        \quad \text{whenever } 
        t \ge n^{-1/2} L_n^{1/2},
    \end{equation*}
    while
    \begin{equation*}
        \frac{D_n^{1/4} K_V^{1/2} t^{3/4} L_n^{3/8}}{n^{1/2}} 
        \le t^2
        \ \text{ and } \
        \frac{D_n^{1/2} K_V L_n^{3/4}}{nt^{1/2}} \le t^2
        \quad \text{whenever } 
        t \ge n^{-2/5} D_n^{1/5} K_V^{2/5} L_n^{3/10}.
    \end{equation*}
    Moreover, since $D_n \ge L_n$ and $K_V \ge 1$, 
    \begin{equation*}
        \frac{n^{-2/5} D_n^{1/5} K_V^{2/5} 
        L_n^{3/10}}{n^{-1/2} L_n^{1/2}} 
        = n^{1/10} \Big(\frac{D_n}{L_n}\Big)^{1/5} K_V^{2/5} 
        \ge 1.
    \end{equation*}
    Thus, the latter condition also implies the former. We therefore set 
    \begin{equation*}
        \rho = c_1 n^{-2/5} D_n^{1/5} K_V^{2/5} L_n^{3/10},
    \end{equation*}
    where $c_1 \ge 1$ is a universal constant to be chosen sufficiently 
    large. For $t \ge \rho$, the preceding bound on $m_n(t)$ yields 
    \begin{equation*}
        \frac{m_n(t)}{t^2} 
        \lesssim c_1^{-1} + c_1^{-5/4} + c_1^{-2} + c_1^{-5/2}.
    \end{equation*}
    Hence, choosing $c_1$ sufficiently large, we obtain
    \begin{equation*}
        m_n(t) \le \frac{t^2}{8},
        \quad t \ge \rho.
    \end{equation*}

    We next derive a tail bound for $Z_n(t)$. For $t > 0$, consider the 
    centered symmetric class 
    \begin{equation*}
        \calH(t) = \big\{g - \Prob g, \Prob g - g: g \in \calG(t)\big\}.
    \end{equation*}
    Then, 
    \begin{equation*}
        Z_n(t) = \sup_{h \in \calH(t)} \Prob_n h.
    \end{equation*}
    Since 
    \begin{equation*}
        \sup_{x \in [0, 1]} |g(x)| \le 200 L_n,
        \quad g \in \calG(t),
    \end{equation*}
    every $h \in \calH(t)$ satisfies
    \begin{equation*}
        \sup_{x \in [0, 1]} |h(x)| \le 400 L_n.
    \end{equation*}
    Moreover, 
    \begin{equation*}
        \sup_{h \in \calH(t)} \Prob h^2 
        \le \sup_{g \in \calG(t)} \Prob g^2 
        \lesssim t^2.
    \end{equation*}
    Therefore, Bousquet's concentration inequality (see, e.g., 
    \citet[Theorem~3.3.9]{gine2021mathematical}) implies that, 
    for every $x > 0$,
    \begin{equation*}
        \Prob \bigg(Z_n(t) \ge m_n(t) 
        + \sqrt{\frac{2x}{n}\big(Ct^2 + 800L_n m_n(t)\big)} 
        + \frac{400L_n x}{3n}\bigg) 
        \le e^{-x},
    \end{equation*}
    where $C > 0$ is a universal constant. For $t \ge \rho$, the bound
    $m_n(t) \lesssim t^2$, together with $L_n \ge 1$, gives 
    \begin{equation*}
        Ct^2 + 800L_n m_n(t) \lesssim L_n t^2.
    \end{equation*}
    Hence, by taking
    \begin{equation*}
        x = c_2 \frac{n t^2}{L_n}
    \end{equation*}
    for a sufficiently small universal constant $c_2 > 0$, we obtain
    \begin{equation*}
        \sqrt{\frac{2x}{n}\big(Ct^2 + 800L_n m_n(t)\big)} 
        + \frac{400L_n x}{3n} 
        \le \frac{t^2}{8}.
    \end{equation*}
    Together with $m_n(t) \le t^2/8$, this yields
    \begin{equation*}
        \Prob \Big(Z_n(t) \ge \frac{t^2}{4}\Big) 
        \le \exp\!\Big(\!-\frac{c_2 nt^2}{L_n}\Big),
        \quad t \ge \rho.
    \end{equation*}

    Now, set 
    \begin{equation*}
        t_j = 2^j \rho, 
        \quad j = 1, 2, \dots, J.
    \end{equation*}
    Since $c_1 \ge 1$ and $D_n, L_n, K_V \ge 1$, we have
    \begin{equation*}
        \rho^2 = c_1^2 n^{-4/5} D_n^{2/5} K_V^{4/5} L_n^{3/5}
        \ge n^{-4/5} \ge n^{-15}.
    \end{equation*}
    Hence, for $j = 1, \dots, J$, 
    \begin{equation*}
        n^{-15} \le \rho^2 \le \frac{t_j^2}{4},
    \end{equation*}
    and thus,
    \begin{equation*}
        2^{2j - 1} \rho^2 - n^{-15} 
        = \frac{t_j^2}{2} - n^{-15} 
        \ge \frac{t_j^2}{4}.
    \end{equation*}
    Therefore, 
    \begin{equation*}
        \Prob\big(Z_n(2^j \rho) \ge 2^{2j - 1} \rho^2 - n^{-15}\big)
        \le \Prob\Big(Z_n(t_j) \ge \frac{t_j^2}{4}\Big)
        \le \exp\!\Big(\!-\frac{c_2 2^{2j} \rho^2 n}{L_n}\Big).
    \end{equation*}
    Consequently,
    \begin{equation*}
        \sum_{j = 1}^{J} 
        \Prob\big(Z_n(2^j \rho) \ge 2^{2j - 1} \rho^2 - n^{-15}\big)
        \lesssim \exp\!\Big(\!-\frac{c n \rho^2}{L_n}\Big),
    \end{equation*}
    for a universal constant $c > 0$. By the definition of $\rho$, 
    \begin{equation*}
        \frac{n \rho^2}{L_n} 
        = c_1^2 n^{1/5} D_n^{2/5} K_V^{4/5} L_n^{-2/5}
        \gtrsim c_1^2 n^{1/5} 
        \gtrsim c_1^2 L_n.
    \end{equation*}
    Thus, by increasing $c_1$, if necessary, we can ensure that
    \begin{equation*}
        \sum_{j = 1}^{J} 
        \Prob\big(Z_n(2^j \rho) \ge 2^{2j - 1} \rho^2 - n^{-15}\big) 
        \lesssim n^{-16}.
    \end{equation*}

    Substituting this bound and $m_n(\rho) \lesssim \rho^2$ into 
    \eqref{eq:empirical-divergence-bound-on-A}, we obtain
    \begin{equation*}
        \E\big[d_X^2(\nlcmle, f^*) \ind_A\big]
        \lesssim \rho^2 + n^{-15} + n^{-16}L_n
        \lesssim \rho^2,
    \end{equation*}
    where the last inequality uses $L_n \lesssim n$ and 
    $n^{-15} \lesssim \rho^2$. Consequently,
    \begin{equation*}
        \E\big[d_X^2(\nlcmle, f^*) \ind_A\big] 
        \lesssim n^{-4/5} D_n^{2/5} K_V^{4/5} L_n^{3/5}
        = n^{-4/5} \log^{3/5}(en) (V + \log(en))^{2/5}
        \log^{4/5}(e + V).
    \end{equation*}

    \textbf{Step 2: Bound the second term in 
    \eqref{eq:risk-decomposition}.}

    To bound the second term in \eqref{eq:risk-decomposition}, we 
    use the following lemma (proved in 
    Appendix~\ref{pf:coarse-uncensored-likelihood}). Unlike the bounds 
    used in Step~1, this lemma does not require the event $A$ to occur.

    \begin{lemma}\label{lem:coarse-uncensored-likelihood}
        Suppose $f^* \in \Fnlc(V; 0, 1)$. Then, there exists a 
        nonnegative random variable $Y_n$ such that, for every 
        $f \in \Fnlc$ with $\compl(f) \le V$,
        \begin{equation*}
            \Prob_n \log \frac{f}{f^*} \le Y_n
            \quad \text{and} \quad
            \|Y_n\|_2 \le C \big(\log(e + V) + \log(en)\big)
        \end{equation*}
        for some universal constant $C > 0$.
    \end{lemma}

    Since $\nlcmle \in \Fnlc$ and $\compl(\nlcmle) \le V$, 
    Lemma~\ref{lem:coarse-uncensored-likelihood} gives
    \begin{equation*}
        d_X^2(\nlcmle, f^*) = \Prob_n \log \frac{\nlcmle}{f^*} 
        \le Y_n.
    \end{equation*}
    Thus, by the Cauchy–Schwarz inequality,
    \begin{equation*}
        \E_{f^*}[d_X^2(\nlcmle, f^*) \ind_{A^c}]
        \le \E_{f^*}[Y_n \ind_{A^c}] 
        \le \|Y_n\|_2 \cdot \Prob(A^c)^{1/2}.
    \end{equation*}
    By Lemma~\ref{lem:high-prob-event}, $\Prob(A^c) \le n^{-14}$.
    Moreover, since $\sqrt{V} \le n - 1$,
    \begin{equation*}
        \log(e + V) \lesssim \log(en).
    \end{equation*}
    Consequently,
    \begin{equation*}
        \E_{f^*}[d_X^2(\nlcmle, f^*) \ind_{A^c}]
        \le \|Y_n\|_2 \Prob(A^c)^{1/2}
        \lesssim n^{-7} \log(en).
    \end{equation*}

    Combining the bounds from Steps~1 and~2, we obtain
    \begingroup
    \allowdisplaybreaks
    \begin{align*}
        \E_{f^*}[d_X^2(\nlcmle, f^*)] 
        &\lesssim n^{-4/5} \log^{3/5}(en) (V + \log(en))^{2/5}
        \log^{4/5}(e + V)
        + n^{-7} \log(en) \\
        &\lesssim n^{-4/5} \log^{3/5}(en) (V + \log(en))^{2/5}
        \log^{4/5}(e + V).
    \end{align*}
    \endgroup
    This establishes the desired bound in the case $n \ge 3$ and 
    $\sqrt{V} \le n - 1$.

    We now consider the remaining cases, namely $n = 2$ or 
    $\sqrt{V} > n - 1$. These cases can also be handled using 
    Lemma~\ref{lem:coarse-uncensored-likelihood}, which gives 
    \begin{equation*}
        \E_{f^*}[d_X^2(\nlcmle, f^*)] 
        \le \E_{f^*}[Y_n] \le \|Y_n\|_2 
        \lesssim \log(e + V) + \log(en).
    \end{equation*}
    The case $n = 2$ follows directly from this inequality and the fact 
    that
    \begin{equation*}
        \log(e + V) \lesssim (V + \log(en))^{2/5},
        \quad V \ge 0.
    \end{equation*}
    For the case $\sqrt{V} > n - 1$, define
    \begin{equation*}
        r = \frac{\sqrt{V} + 1}{n} > 1.
    \end{equation*}
    Since 
    \begin{equation*}
        V < (\sqrt{V} + 1)^2 = n^2 r^2,
    \end{equation*}
    we have 
    \begin{equation*}
        \log(e + V) \lesssim \log(en) + \log r.
    \end{equation*}
    It follows that 
    \begin{equation*}
        \log^{1/5}(e + V) 
        \lesssim \log^{1/5}(en) + \log^{1/5} r.
    \end{equation*}
    Because $r > 1$,
    \begin{equation*}
        \log^{1/5} r \lesssim r^{4/5}
        \lesssim n^{-4/5} (V + \log(en))^{2/5}.
    \end{equation*}
    Moreover, the assumption $\sqrt{V} > n - 1$ implies 
    \begin{equation*}
        \log(en) \lesssim \log(e + V)
        \quad \text{and} \quad 
        n^{-4/5} (V + \log(en))^{2/5} \gtrsim 1.
    \end{equation*}
    Therefore,
    \begingroup
    \allowdisplaybreaks
    \begin{align*}
        &\log(e + V) + \log(en) \lesssim \log(e + V) 
        = \log^{1/5}(e + V) \cdot \log^{4/5}(e + V) \\
        &\qquad
        \lesssim \log^{1/5}(en) \log^{4/5}(e + V) 
        + n^{-4/5} (V + \log(en))^{2/5} \log^{4/5}(e + V) \\
        &\qquad
        \lesssim n^{-4/5} \log^{1/5}(en) (V + \log(en))^{2/5} 
        \log^{4/5}(e + V) 
        + n^{-4/5} (V + \log(en))^{2/5} \log^{4/5}(e + V) \\
        &\qquad
        \lesssim n^{-4/5} \log^{3/5}(en) (V + \log(en))^{2/5}
        \log^{4/5}(e + V).
    \end{align*}
    \endgroup
    Thus, the desired bound also holds in all remaining cases. This 
    completes the proof.
\end{proof}

\subsubsection{Proof of Proposition \ref{prop:infinite-empirical-divergence}}
\begin{proof}[Proof of Proposition \ref{prop:infinite-empirical-divergence}]
    We first verify that $f^*$ is a density in $\Fnlc$ with 
    $\compl(f^*) = 3/e$. Observe that 
    \begin{equation*}
        \int_e^{\infty} \frac{1}{x (\log x)^2} \, dx 
        = \Big[ \! - \frac{1}{\log x}\Big]_e^{\infty} = 1.
    \end{equation*}
    Thus, $f^*$ is a density with support $[e, \infty)$. Moreover, $f^*$ 
    is continuous on its support, and $\log f^*$ is twice continuously 
    differentiable on $(e, \infty)$. For every $x > e$, 
    \begin{equation*}
        (\log f^*)'(x) = -\frac{1}{x} - \frac{2}{x \log x}
        \quad \text{and} \quad
        (\log f^*)''(x) = \frac{1}{x^2}\Big(1 + \frac{2}{\log x} 
        + \frac{2}{(\log x)^2}\Big) > 0.
    \end{equation*}
    Consequently, $(\log f^*)'$ is monotonically increasing on 
    $(e, \infty)$, and hence, 
    \begin{equation*}
        \essV^+ ((\log f^*)'; (e, \infty)) 
        = \lim_{x \to \infty} (\log f^*)'(x) 
        - \lim_{x \downarrow e} (\log f^*)'(x) 
        = \frac{3}{e}.
    \end{equation*}
    Therefore, $f^* \in \Fnlc$ with $\compl(f^*) = 3/e$.

    We now fix $V \ge 3/e$ and $n \ge 2$ and show that 
    $\E_{f^*}[d_X^2(\nlcmle, f^*)] = \infty$. Let $X_1 < \dots < X_n$ 
    denote the observations from $f^*$, which are almost surely distinct.
    Define
    \begin{equation*}
        \lambda = \frac{V}{2(n - 1)}
        \quad \text{and} \quad
        r_X(x) = \min_{1 \le i \le n} |x - X_i|,
        \quad x \in \R.
    \end{equation*}
    Consider the density 
    \begin{equation*}
        g_X(x) = \frac{1}{Z_X} \exp(-\lambda r_X(x)) 
        \cdot \ind(X_1 \le x \le X_n),
    \end{equation*}
    where
    \begin{equation*}
        Z_X := \int_{X_1}^{X_n} \exp(-\lambda r_X(x)) \, dx.
    \end{equation*}
    By construction, $g_X$ is strictly positive and continuous on its 
    support $[X_1, X_n]$, and $\log g_X$ is continuous and piecewise 
    affine on this interval. Specifically, on each interval 
    $(X_j, X_{j + 1})$, $j = 1, \dots, n - 1$, we have
    \begin{equation*}
        (\log g_X)'(x) = 
        \begin{cases}
            -\lambda, & \text{if } X_j < x < (X_j + X_{j + 1})/2, \\
            \lambda, & \text{if } (X_j + X_{j + 1})/2 < x < X_{j + 1}.
        \end{cases}
    \end{equation*}
    Thus, $(\log g_X)'$ has an upward jump of size $2 \lambda$ at the 
    midpoint of each interval $(X_j, X_{j + 1})$, while its jumps at the 
    interior observations $X_2, \dots, X_{n - 1}$ are all downward. It 
    follows that 
    \begin{equation*}
        \essV^+ \! \big((\log g_X)'; (X_1, X_n)\big) 
        = 2\lambda (n - 1) = V.
    \end{equation*}
    Therefore, $g_X \in \Fnlc$ with $\compl(g_X) = V$.

    We next obtain an upper bound on the normalizing constant $Z_X$.  
    Since 
    \begin{equation*}
        r_X(x) = \min(x - X_j, X_{j + 1} - x),
        \quad x \in [X_j, X_{j + 1}]
    \end{equation*}
    for each $j = 1, \dots, n - 1$, we have
    \begingroup
    \allowdisplaybreaks
    \begin{align*}
        Z_X &= \sum_{j = 1}^{n - 1} \int_{X_j}^{X_{j + 1}} 
        \exp(- \lambda r_X(x)) \, dx
        = 2 \sum_{j = 1}^{n - 1} \int_{0}^{(X_{j + 1} - X_j)/2} 
        \exp(- \lambda t) \, dt \\
        &= \frac{2}{\lambda} \sum_{j = 1}^{n - 1} \big(1 
        - \exp(-\lambda (X_{j + 1} - X_j)/2)\big)
        \le \frac{2(n - 1)}{\lambda} 
        = \frac{4(n - 1)^2}{V}.
    \end{align*}
    \endgroup
    Moreover, since $r_X(X_i) = 0$ for every $i = 1, \dots, n$, it 
    follows that 
    \begin{equation*}
        g_X(X_i) = \frac{1}{Z_X} 
        \ge \frac{V}{4(n - 1)^2},
        \quad i = 1, \dots, n.
    \end{equation*}

    Recall that $\nlcmle$ maximizes the empirical log-likelihood over 
    all densities $f \in \Fnlc$ with $\compl(f) \le V$. Since $g_X$ 
    belongs to this class, we have
    \begin{equation*}
        \frac{1}{n} \sum_{i = 1}^{n} \log \nlcmle(X_i) 
        \ge \frac{1}{n} \sum_{i = 1}^{n} \log g_X(X_i) 
        \ge \log \frac{V}{4(n - 1)^2}.
    \end{equation*}
    Consequently, 
    \begin{equation*}
        d_X^2(\nlcmle, f^*) 
        = \frac{1}{n} \sum_{i = 1}^{n} \log\frac{\nlcmle(X_i)}{f^*(X_i)}
        \ge \log \frac{V}{4(n - 1)^2}
        + \frac{1}{n} \sum_{i = 1}^{n} (-\log f^*(X_i)).
    \end{equation*}
    Taking expectations on both sides yields
    \begin{equation*}
        \E_{f^*}[d_X^2(\nlcmle, f^*)] 
        \ge \log \frac{V}{4(n - 1)^2} 
        + \E_{f^*}[-\log f^*(X)],
    \end{equation*}
    where $X$ is a random variable with density $f^*$. Observe that 
    \begin{equation*}
        -\log f^*(x) = \log x + 2 \log \log x, 
        \quad x \ge e.
    \end{equation*}
    Hence, 
    \begin{equation*}
        \E_{f^*}[-\log f^*(X)]  
        \ge \E_{f^*}[\log X] 
        = \int_{e}^{\infty} \frac{1}{x \log x} \, dx 
        = \infty.
    \end{equation*}
    We therefore conclude that
    \begin{equation*}
        \E_{f^*}[d_X^2(\nlcmle, f^*)] = \infty.
    \end{equation*}
\end{proof}

\subsubsection{Proof of Theorem \ref{thm:risk-upper-bound-moment}}
\begin{proof}[Proof of Theorem \ref{thm:risk-upper-bound-moment}]
    Let $W = sV$. Throughout the proof, we use $C > 0$ to denote a 
    universal constant and $C_p, C_W, C_{p, W} > 0$ to denote constants 
    depending only on $p$, $W$, and the pair $(p, W)$, respectively. 
    These constants may vary from line to line. 

    The main idea of the proof is to partition $\R$ into bounded 
    intervals and apply Theorem~\ref{thm:risk-upper-bound} separately to 
    the observations in each interval containing at least two 
    observations. We control the remaining contributions to the 
    empirical divergence using the moment assumption and the complexity 
    constraint.

    \textbf{Step 1: Reduce to a normalized setting.}

    We first apply an affine transformation to reduce the problem to a 
    setting in which the centered moment of order $p$ is equal to 
    one. Define
    \begin{equation*}
        r = \Big(\inf_{a \in \R} \E_{f^*}|X - a|^{p}\Big)^{1/p}.
    \end{equation*}
    By assumption, $r \le s$. Moreover, the function 
    \begin{equation*}
        a \mapsto (\E_{f^*}|X - a|^{p})^{1/p}
    \end{equation*}
    is continuous and tends to infinity as $|a| \to \infty$. Indeed, 
    continuity follows from Minkowski's inequality, which gives
    \begin{equation*}
        \big|(\E_{f^*}|X - a|^{p})^{1/p}
        - (\E_{f^*}|X - b|^{p})^{1/p}\big|
        \le |a - b|, 
        \quad a, b \in \R, 
    \end{equation*}
    while the triangle inequality gives
    \begin{equation*}
        (\E_{f^*}|X - a|^{p})^{1/p} 
        \ge |a| - (\E_{f^*}|X|^{p})^{1/p}.
    \end{equation*}
    Consequently, the infimum defining $r$ is attained at some 
    $a_0 \in \R$. Since $X$ has a density, it is not almost surely 
    constant, and hence $r > 0$.
    
    Consider the transformed random variable
    \begin{equation*}
        Y := \frac{X - a_0}{r}
    \end{equation*}
    whose density is given by 
    \begin{equation*}
        f_0(y) := r f^*(a_0 + ry),
        \quad y \in \R.
    \end{equation*}
    It follows directly from the definition of $\compl$ that 
    $f_0 \in \Fnlc$ and 
    \begin{equation*}
        \compl(f_0) = r \compl(f^*) \le rV =: v.
    \end{equation*}
    In particular, since $r \le s$, we have $v \le sV = W$. 
    Furthermore, by the choice of $a_0$ and $r$, 
    \begin{equation}\label{eq:moment-condition-transformed}
        \int_{\R} |y|^{p} f_0(y) \, dy 
        = \inf_{b \in \R} \int_{\R} |y - b|^{p} f_0(y) \, dy = 1.
    \end{equation}

    The transformation 
    \begin{equation*}
        f(\cdot) \mapsto r f(a_0 + r \cdot)
    \end{equation*}
    defines a bijection between the class of densities $f \in \Fnlc$ 
    satisfying $\compl(f) \le V$ and the class of densities 
    $f \in \Fnlc$ satisfying $\compl(f) \le v$. Moreover, under this 
    transformation, the empirical log-likelihood changes only by the 
    additive constant $\log r$. Consequently, the nearly log-concave 
    density estimator with the constraint $\compl(f) \le v$, based on 
    the transformed observations $Y_i = (X_i - a_0)/r$, 
    $i = 1, \dots, n$, is given by 
    \begin{equation*}
        \hat{f}_v(y) = r \nlcmle(a_0 + ry),
        \quad y \in \R.
    \end{equation*}
    It follows that
    \begin{equation*}
        d_Y^2(\hat{f}_v, f_0) 
        = \frac{1}{n} \sum_{i = 1}^{n} 
        \log\frac{\hat{f}_v(Y_i)}{f_0(Y_i)}
        = \frac{1}{n} \sum_{i = 1}^{n} 
        \log\frac{r \nlcmle(X_i)}{r f^*(X_i)}
        = d_X^2(\nlcmle, f^*).
    \end{equation*}
    Thus, it suffices to establish the desired risk bound in the 
    normalized setting. 

    For the remainder of the proof, we relabel the transformed 
    observations as $X_1 < \dots < X_n$, and let $\hat{f}_v$ denote 
    the nearly log-concave density estimator based on these 
    observations. We use $\Prob$ and $\E$ to denote probability and 
    expectation under the normalized model, and $X$ to denote a random 
    variable with density~$f_0$.

    \textbf{Step 2: Establish upper and lower bounds on 
    $\|f_0\|_{\infty}$.}

    We first establish a useful inequality that will also be used in 
    Step~6. For every density $f \in \Fnlc$ with $\compl(f) \le v$, 
    Proposition~\ref{prop:alternative-charac-fnlc} implies that $\log f$ 
    admits a representation as the sum of a concave and a convex 
    function, with the derivative of the latter having essential 
    variation at most $v$ on the interior of the support of $f$. Thus, 
    for every $x < y$ in the interior of the support of $f$, 
    Lemma~\ref{lem:high-prob-event-key-ingred-2} gives
    \begin{equation*}
        \int_x^y f(t) \, dt 
        \ge \frac{(y - x) \sqrt{f(x) f(y)}}{2 (1 + v(y - x))}.
    \end{equation*}
    Since $f$ is a density, the integral on the left-hand side is 
    bounded above by one. Consequently, 
    \begin{equation}\label{eq:sqrt-f-bound}
        \sqrt{f(x) f(y)} \le 2 \Big(v + \frac{1}{y - x}\Big).
    \end{equation}
    By continuity of $f$ on its support, the same inequality holds 
    when either $x$ or $y$ is an endpoint of its support.

    We now show that there exist constants $c_p, C_p > 0$, depending 
    only on $p$, such that
    \begin{equation}\label{eq:f0-sup-norm-bound}
        c_p \le M := \|f_0\|_{\infty} \le C_p (1 + W).
    \end{equation}
    Recall that $W = sV$. First, to see that $M < \infty$, fix 
    $x_0 \in \interior(\supp(f_0))$ and choose $\eta > 0$ such that
    \begin{equation*}
        [x_0 - \eta, x_0 + \eta] \subseteq \interior(\supp(f_0)).
    \end{equation*}
    By the continuity of $f_0$, it is bounded on this compact interval. 
    Moreover, by \eqref{eq:sqrt-f-bound} with $f = f_0$, 
    \begin{equation*}
        f_0(x) \le \frac{4(v + \eta^{-1})^2}{f_0(x_0)}
    \end{equation*}
    for every $x \in \supp(f_0)$ satisfying $|x - x_0| \ge \eta$. 
    Therefore, $M < \infty$.

    The lower bound in \eqref{eq:f0-sup-norm-bound} follows  
    from the moment condition \eqref{eq:moment-condition-transformed}. 
    Specifically, Markov's inequality gives
    \begin{equation*}
        \Prob(|X| > 2) \le 2^{-p} \E|X|^p = 2^{-p}.
    \end{equation*}
    Consequently, 
    \begin{equation*}
        4M \ge \int_{-2}^{2} f_0(x) \, dx 
        = \Prob(|X| \le 2) \ge 1 - 2^{-p},
    \end{equation*}
    which proves the lower bound in \eqref{eq:f0-sup-norm-bound} with 
    $c_p = (1 - 2^{-p})/4$.

    We next establish the upper bound in \eqref{eq:f0-sup-norm-bound}. 
    To this end, observe that, since 
    \begin{equation*}
        \essV^+\!\big((\log f_0)'; \interior(\supp(f_0))\big) \le v,
    \end{equation*}
    we have
    \begin{equation*}
        (\log f_0)'(t) - (\log f_0)'(u) \le v
    \end{equation*}
    for almost every pair $u < t$ in the interior of the support of 
    $f_0$. Thus, for any $x < y < z$ in the interior of the support,
    \begin{equation}\label{eq:log-f0-slope-change-bound}
        \frac{\log f_0(z) - \log f_0(y)}{z - y}
        - \frac{\log f_0(y) - \log f_0(x)}{y - x} 
        = \frac{1}{(z - y)(y - x)} 
        \int_{y}^{z} \int_{x}^{y} ((\log f_0)'(t) - (\log f_0)'(u)) 
        \, du \, dt
        \le v.
    \end{equation}
    Let $A > 0$ be a sufficiently large universal constant to be 
    specified below. If $M \le A v$, then $M \le A W$, and the desired 
    upper bound follows immediately. We therefore assume that 
    $M > A v$. 

    Choose $z \in \interior(\supp(f_0))$ such that $f_0(z) \ge M/2$. We 
    first consider the behavior of $f_0$ to the right of $z$. If the 
    right endpoint of the support of $f_0$ is greater than $z + 8/M$, 
    then there exists 
    \begin{equation*}
        y \in (z, z + 8/M]
    \end{equation*}
    such that $f_0(y) \le M/4$. Indeed, if no such point exists, then
    \begin{equation*}
        \int_{z}^{z + 8/M} f_0(x) \, dx 
        \ge \frac{M}{4} \cdot \frac{8}{M} = 2,
    \end{equation*} 
    contradicting the fact that $f_0$ is a density. By the choice of 
    $z$ and $y$, 
    \begin{equation*}
        \frac{\log f_0(y) - \log f_0(z)}{y - z} 
        \le -\frac{\log 2}{8} M.
    \end{equation*}
    Write $c_0 = (\log 2)/8$. By \eqref{eq:log-f0-slope-change-bound}, 
    for every $x > y$ in the interior of the support of $f_0$, 
    \begin{equation*}
        \frac{\log f_0(x) - \log f_0(y)}{x - y} 
        \le \frac{\log f_0(y) - \log f_0(z)}{y - z} + v
        \le -c_0 M + v.
    \end{equation*}
    Taking $A \ge 2/c_0$, the assumption $M > Av$ implies that 
    $v \le c_0 M/2$. Hence, 
    \begin{equation*}
        \log f_0(x) - \log f_0(y) \le - \frac{c_0 M}{2} (x - y).
    \end{equation*}
    Since $f_0(y) \le M$ and $y \le z + 8/M$, it follows that
    \begin{equation*}
        f_0(x) \le M \exp\!\Big(\! 
        -\frac{c_0 M}{2} \Big(x - z - \frac{8}{M}\Big)\Big)
    \end{equation*}
    for every $x > z + 8/M$ in the interior of the support of $f_0$.

    If instead the right endpoint of the support of $f_0$ is at most 
    $z + 8/M$, then the same bound holds trivially for every 
    $x > z + 8/M$, since $f_0(x) = 0$ for such $x$. Thus, by the
    continuity of $f_0$ on its support and the definition of $M$, 
    \begin{equation*}
        f_0(x) \le M \exp\!\Big(\! 
        -\frac{c_0 M}{2} \Big(x - z - \frac{8}{M}\Big)_+\Big),
        \quad x \ge z.
    \end{equation*}
    By an analogous argument on the left of $z$, we obtain
    \begin{equation*}
        f_0(x) \le M \exp\!\Big(\! 
        -\frac{c_0 M}{2} \Big(z - x - \frac{8}{M}\Big)_+\Big),
        \quad x \le z.
    \end{equation*}
    Combining these two bounds yields
    \begin{equation*}
        f_0(x) \le M \exp\!\Big(\! 
        -cM \Big(|x - z| - \frac{8}{M}\Big)_+\Big),
        \quad x \in \R,
    \end{equation*}
    where $c = c_0/2 > 0$ is a universal constant.

    It follows that
    \begingroup
    \allowdisplaybreaks
    \begin{align*}
        \E|X - z|^p 
        &= \int_{\R} |x - z|^p f_0(x) \, dx
        \le 2M \int_0^{\infty} t^p \exp\!\Big(\! 
        -cM \Big(t - \frac{8}{M}\Big)_+\Big) \, dt \\
        &= 2M^{-p} \int_0^{\infty} u^p \exp(-c(u - 8)_+) \, du
        \le C_p M^{-p}.
    \end{align*}
    \endgroup
    On the other hand, by \eqref{eq:moment-condition-transformed}, 
    \begin{equation*}
        1 = \inf_{b \in \R} \E|X - b|^p 
        \le \E|X - z|^p.
    \end{equation*}
    Consequently, $M \le C_p^{1/p}$. Combining this bound with the 
    bound $M \le AW$ obtained in the case $M \le Av$ proves the upper 
    bound in \eqref{eq:f0-sup-norm-bound}.

    \textbf{Step 3: Decompose the empirical divergence using a partition 
    of $\R$.}
    
    We next construct a partition of $\R$ into bounded intervals, which 
    will allow us to apply the risk bound in 
    Theorem~\ref{thm:risk-upper-bound} locally. Specifically, consider 
    the intervals
    \begin{equation*}
        I_0 := [-1, 1]
        \quad \text{and} \quad
        I_j^+ := (2^j, 2^{j + 1}], \
        I_j^- := [-2^{j + 1}, -2^j),
        \quad j = 0, 1, \dots.
    \end{equation*}
    Let $\calI$ denote the collection of these intervals. For each 
    $I \in \calI$, define
    \begin{equation*}
        \ell_I = |I|, \quad 
        \pi_I = \int_I f_0(x) \, dx, \quad
        N_I = \sum_{i = 1}^{n} \ind(X_i \in I),
        \quad \text{and} \quad
        w_I = \frac{N_I}{n}.
    \end{equation*}
    Here, $\ell_I$ denotes the length of $I$, $\pi_I$ denotes its 
    probability under $f_0$, and $w_I$ denotes its empirical 
    probability. Intervals with $\pi_I = 0$ contain no observations 
    almost surely and can therefore be ignored in the following 
    arguments.

    For each $I \in \calI$ with $\pi_I > 0$, define the normalized 
    restriction of $f_0$ to $I$ by 
    \begin{equation*}
        f_I(x) = \frac{f_0(x)}{\pi_I} \ind(x \in \bar{I}),
        \quad x \in \R,
    \end{equation*}
    where $\bar{I}$ denotes the closure of $I$. Using the closure rather 
    than the interval itself ensures that $f_I$ is continuous on its 
    support without affecting its integral.

    Since $f_0 \in \Fnlc$ and $\pi_I > 0$, the set 
    $\bar{I} \cap \supp(f_0)$ is a nondegenerate compact interval. Write 
    \begin{equation*}
        [a_I, b_I] := \bar{I} \cap \supp(f_0).
    \end{equation*}
    By construction, 
    \begin{equation*}
        \supp(f_I) = [a_I, b_I]
        \quad \text{and} \quad
        0 < b_I - a_I \le \ell_I.
    \end{equation*}
    Moreover, since 
    \begin{equation*}
        \log f_I(x) = \log f_0(x) - \log \pi_I,
        \quad x \in (a_I, b_I),
    \end{equation*}
    we have
    \begin{equation*}
        \compl(f_I) = \essV^+\!\big((\log f_I)'; (a_I, b_I)\big) 
        = \essV^+\!\big((\log f_0)'; (a_I, b_I)\big)
        \le \compl(f_0) \le v.
    \end{equation*}
    Thus, $f_I \in \Fnlc(v; a_I, b_I)$.

    For each interval $I \in \calI$ with $N_I \ge 2$, let 
    $\hat{f}_{v, I}$ denote the nearly log-concave density estimator 
    with the constraint $\compl(f) \le v$ based on the $N_I$ observations 
    in $I$. Define
    \begin{equation*}
        D_I := \frac{1}{N_I} \sum_{i: X_i \in I} 
        \log \frac{\hat{f}_{v, I}(X_i)}{f_I(X_i)}.
    \end{equation*}
    Also, for every $I \in \calI$, write
    \begin{equation*}
        q_I := \int_I \hat{f}_v(x) \, dx.
    \end{equation*}
    We now relate the contribution to $d_X^2(\hat{f}_v, f_0)$ from the 
    observations in $I$ to $D_I$. Since $\hat{f}_v$ is strictly positive 
    at every observation and continuous on its support, we have 
    $q_I > 0$ whenever $N_I \ge 2$. By the same argument as that used for 
    $f_I$, the normalized restriction 
    \begin{equation*}
        \frac{\hat{f}_v}{q_I} \ind(\cdot \in \bar{I})
    \end{equation*}
    belongs to $\Fnlc$ and has complexity at most $v$. Therefore, by the 
    definition of $\hat{f}_{v, I}$, 
    \begin{equation*}
        \sum_{i: X_i \in I} \log \frac{\hat{f}_v(X_i)}{q_I}
        \le \sum_{i: X_i \in I} \log \hat{f}_{v, I}(X_i).
    \end{equation*}
    Since $f_0(X_i) = \pi_I f_I(X_i)$ for every $X_i \in I$, it follows 
    that
    \begin{equation*}
        \frac{1}{n} \sum_{i: X_i \in I} 
        \log \frac{\hat{f}_v(X_i)}{f_0(X_i)}
        = \frac{1}{n} \sum_{i: X_i \in I} 
        \log \frac{\hat{f}_v(X_i)/q_I}{f_I(X_i)} 
        + w_I \log \frac{q_I}{\pi_I}
        \le w_I D_I + w_I \log \frac{q_I}{\pi_I} 
    \end{equation*}
    whenever $N_I \ge 2$. 

    To combine these bounds over the intervals in $\calI$, define 
    \begin{equation*}
        \calI_{\ge 2} = \{I \in \calI: N_I \ge 2\}, \quad
        \calI_{1} = \{I \in \calI: N_I = 1\}, \quad
        K = |\calI_{1}|, 
        \quad \text{and} \quad
        B = \max_{1 \le i \le n} 
        \Big(\log \frac{\hat{f}_v(X_i)}{f_0(X_i)}\Big).
    \end{equation*}
    Note that $B \ge 0$, since $d_X^2(\hat{f}_v, f_0) \ge 0$. The total 
    contribution to the empirical divergence from the observations 
    belonging to intervals in $\calI_1$ is bounded above by $KB/n$. 
    Combining this observation with the preceding inequality, we obtain
    \begin{equation}\label{eq:divergence-decomp-intermediate}
        d_X^2(\hat{f}_v, f_0) 
        \le \sum_{I \in \calI_{\ge 2}} w_I D_I 
        + \sum_{I \in \calI_{\ge 2}} w_I \log \frac{q_I}{\pi_I} 
        + \frac{KB}{n}.
    \end{equation}

    We next bound the second term on the right-hand side of 
    \eqref{eq:divergence-decomp-intermediate}. Observe that
    \begin{equation*}
        \sum_{I \in \calI_{\ge 2}} w_I \log \frac{q_I}{\pi_I} 
        = \sum_{I \in \calI_{\ge 2}} w_I \log \frac{q_I}{w_I} 
        + \sum_{I \in \calI_{\ge 2}} w_I \log \frac{w_I}{\pi_I}.
    \end{equation*}
    Using the inequality $\log t \le t - 1$ for $t > 0$, we obtain
    \begin{equation*}
        \sum_{I \in \calI_{\ge 2}} w_I \log \frac{q_I}{w_I} 
        \le \sum_{I \in \calI_{\ge 2}} (q_I - w_I)
        \le 1 - \sum_{I \in \calI_{\ge 2}} w_I 
        = \frac{K}{n},
    \end{equation*}
    where the second inequality follows from 
    $\sum_{I \in \calI} q_I = 1$, and the last equality follows from the 
    fact that there are exactly $K$ observations belonging to intervals 
    in $\calI_1$. For the other sum, define the KL divergence between 
    the discrete probability distributions $\wbf := (w_I)_{I \in \calI}$ 
    and $\pibf := (\pi_I)_{I \in \calI}$ by
    \begin{equation*}
        \kl(\wbf \| \pibf) 
        = \sum_{I \in \calI} w_I \log \frac{w_I}{\pi_I},
    \end{equation*}
    with the convention that the summands corresponding to $w_I = 0$ are 
    zero. Since $w_I = 1/n$ for every $I \in \calI_1$, we have
    \begin{equation*}
        \sum_{I \in \calI_{\ge 2}} w_I \log \frac{w_I}{\pi_I}
        = \kl(\wbf \| \pibf) 
        - \sum_{I \in \calI_1} w_I \log \frac{w_I}{\pi_I}
        = \kl(\wbf \| \pibf) 
        + \frac{1}{n} \sum_{I \in \calI_1} \log(n \pi_I)
        \le \kl(\wbf \| \pibf) + \frac{K \log n}{n},
    \end{equation*} 
    where the inequality follows from $\pi_I \le 1$. 

    Combining these bounds, we conclude that
    \begin{equation}\label{eq:divergence-decomp-final}
        d_X^2(\hat{f}_v, f_0) 
        \le \sum_{I \in \calI_{\ge 2}} w_I D_I 
        + \kl(\wbf \| \pibf) + \frac{K}{n}(B + \log(en)).
    \end{equation}
    We bound the expectations of the three terms on the right-hand side 
    separately in the following steps.

    \textbf{Step 4: Bound the first term in 
    \eqref{eq:divergence-decomp-final}.}

    Fix $I \in \calI$ with $\pi_I > 0$. Conditionally on $N_I = m$, the 
    (ordered) observations belonging to $I$ have the joint distribution 
    of the order statistics of $m$ i.i.d. observations from $f_I$. Recall 
    from Step~3 that $f_I \in \Fnlc(v; a_I, b_I)$ with 
    $b_I - a_I \le \ell_I$. Therefore, by 
    Theorem~\ref{thm:risk-upper-bound}, for every $m = 2, \dots, n$ with 
    $\Prob(N_I = m) > 0$,
    \begin{equation*}
        \E[D_I \, | \, N_I = m] 
        \le C m^{-4/5} \log^{3/5}(em) \cdot (v\ell_I + \log(em))^{2/5}
        \log^{4/5}(e + v\ell_I).
    \end{equation*}

    Since $\log(em) \ge 1$ and $m \le n$, we have
    \begin{equation*}
        v \ell_I + \log(em) \le (1 + v \ell_I) \log(em)
        \quad \text{and} \quad
        \log(em) \le \log(en) =: L_n.
    \end{equation*}
    Consequently, 
    \begin{equation*}
        \E[D_I \, | \, N_I = m] 
        \le C m^{-4/5} L_n (1 + v \ell_I)^{2/5} 
        \log^{4/5}(e + v\ell_I).
    \end{equation*}
    For notational convenience, set $D_I = 0$ whenever $N_I < 2$. 
    Multiplying the preceding inequality by $m/n$ and taking 
    expectations with respect to $N_I$, we obtain
    \begingroup
    \allowdisplaybreaks
    \begin{align*}
        \E[w_I D_I] 
        &= \sum_{m = 2}^{n} \frac{m}{n} \E[D_I \, | \, N_I = m] 
        \Prob(N_I = m)
        \le \frac{C L_n}{n} (1 + v \ell_I)^{2/5} 
        \log^{4/5}(e + v\ell_I)
        \cdot \E[N_I^{1/5} \ind(N_I \ge 2)] \\
        &\le \frac{C L_n}{n} (1 + v \ell_I)^{2/5} 
        \log^{4/5}(e + v\ell_I) \cdot (\E N_I)^{1/5} 
        = C n^{-4/5} L_n \pi_I^{1/5} (1 + v \ell_I)^{2/5} 
        \log^{4/5}(e + v\ell_I),
    \end{align*}
    \endgroup
    where the second inequality follows from Jensen's inequality, and 
    the last equality follows from the fact that 
    $N_I \sim \binomial(n, \pi_I)$. Moreover, $D_I \ge 0$ whenever 
    $N_I \ge 2$, since $f_I$ belongs to the class over which the local 
    likelihood is maximized. Therefore, by Fubini's theorem,
    \begin{equation}\label{eq:divergence-decomp-first-term}
        \E\Big[\sum_{I \in \calI_{\ge 2}} w_I D_I\Big]
        \le C n^{-4/5} L_n \sum_{I \in \calI} \pi_I^{1/5} 
        (1 + v \ell_I)^{2/5} \log^{4/5}(e + v\ell_I).
    \end{equation}

    We next show that the sum on the right-hand side of 
    \eqref{eq:divergence-decomp-first-term} is bounded by a constant 
    depending only on $p$ and $W$. For $I = I_0$, we have $\pi_I \le 1$ 
    and $\ell_I = 2$. Since $v \le W$, the corresponding summand is 
    bounded above by 
    \begin{equation*}
        (1 + 2W)^{2/5} \log^{4/5}(e + 2W).
    \end{equation*}
    For every $j \ge 0$ and $\epsilon \in \{+, -\}$, Markov's inequality
    and the moment condition \eqref{eq:moment-condition-transformed} give 
    \begin{equation*}
        \pi_{I_j^{\epsilon}} \le \Prob(|X| > 2^j)
        \le 2^{-pj} \E|X|^p = 2^{-pj}.
    \end{equation*}
    Furthermore, $\ell_{I_j^{\epsilon}} = 2^{j}$. Using $v \le W$, we 
    obtain 
    \begin{equation*}
        1 + v \ell_{I_j^{\epsilon}} 
        \le (1 + W) 2^j
        \quad \text{and} \quad
        \log(e + v \ell_{I_j^{\epsilon}}) 
        \le \log(e + W) + j \log 2.
    \end{equation*}
    Consequently, 
    \begin{equation*}
        \sum_{I \in \calI} \pi_I^{1/5} 
        (1 + v \ell_I)^{2/5} \log^{4/5}(e + v\ell_I)
        \le C_W \bigg(1 + \sum_{j = 0}^{\infty} 2^{-(p - 2)j/5}
        (1 + j)^{4/5}\bigg)
        \le C_{p, W},
    \end{equation*}
    where the last inequality follows from $p > 2$. Substituting this 
    bound into \eqref{eq:divergence-decomp-first-term}, we obtain
    \begin{equation*}
        \E\Big[\sum_{I \in \calI_{\ge 2}} w_I D_I\Big]
        \le C_{p, W} n^{-4/5} L_n.
    \end{equation*}

    \textbf{Step 5: Bound the second term in 
    \eqref{eq:divergence-decomp-final}.}

    We now establish an upper bound on $\E[\kl(\wbf \| \pibf)]$. For 
    each $I \in \calI$ with $\pi_I > 0$, recall that 
    $N_I \sim \binomial(n, \pi_I)$. Let $\widetilde{N}_I$ be a random 
    variable with distribution $\binomial(n - 1, \pi_I)$. Using the 
    identity 
    \begin{equation*}
        \frac{m}{n} \binom{n}{m} = \binom{n - 1}{m - 1},
        \quad m = 1, \dots, n,
    \end{equation*}
    we obtain
    \begingroup
    \allowdisplaybreaks
    \begin{align*}
        \E\Big[w_I \log \frac{w_I}{\pi_I}\Big] 
        &= \sum_{m = 1}^{n} \frac{m}{n} \log \frac{m}{n \pi_I} 
        \binom{n}{m} \pi_I^m (1 - \pi_I)^{n - m}
        = \pi_I \sum_{m = 1}^{n} \log \frac{m}{n \pi_I} 
        \binom{n - 1}{m - 1} \pi_I^{m - 1} (1 - \pi_I)^{n - m} \\
        &= \pi_I \E\Big[\log \frac{1 + \widetilde{N}_I}{n \pi_I}\Big].
    \end{align*}
    \endgroup
    By Jensen's inequality and the fact that 
    $\E \widetilde{N}_I = (n - 1) \pi_I$, it follows that
    \begin{equation*}
        \E\Big[w_I \log \frac{w_I}{\pi_I}\Big]
        \le \pi_I \log \frac{1 + (n - 1)\pi_I}{n \pi_I}
        \le \pi_I \log\!\Big(1 + \frac{1}{n \pi_I}\Big).
    \end{equation*}
    Since $t \log t \ge -1/e$ for every $t \ge 0$, we have
    \begin{equation*}
        w_I \log \frac{w_I}{\pi_I} \ge -\frac{\pi_I}{e}.
    \end{equation*}
    Moreover, $\sum_{I \in \calI} \pi_I = 1$. Thus, applying Fubini's 
    theorem after adding $\pi_I/e$ to each summand justifies 
    interchanging the sum and expectation, yielding
    \begin{equation*}
        \E[\kl(\wbf \| \pibf)] 
        \le \sum_{I \in \calI} \pi_I 
        \log\!\Big(1 + \frac{1}{n \pi_I}\Big),
    \end{equation*}
    where the summands corresponding to $\pi_I = 0$ are interpreted as 
    zero.

    To bound the sum on the right-hand side of the preceding inequality,
    define
    \begin{equation*}
        J_n = \Big\lceil \frac{\log_2 n}{p} \Big\rceil.
    \end{equation*}
    We divide the collection $\calI$ into 
    \begin{equation*}
        \calI_{\text{in}} := \{I_0\} 
        \cup \big\{I_j^{\epsilon}: 
        0 \le j \le J_n, \, \epsilon \in \{+, -\}\big\}
        \quad \text{and} \quad 
        \calI_{\text{out}} := \calI \setminus \calI_{\text{in}}.
    \end{equation*}
    Since $\log(1 + t) \le t$ for $t \ge 0$, we have
    \begin{equation*}
        \pi_I \log\!\Big(1 + \frac{1}{n \pi_I}\Big)
        \le \frac{1}{n}.
    \end{equation*}
    Moreover, $\calI_{\text{in}}$ consists of $2 J_n + 3$ intervals. 
    Consequently, 
    \begin{equation*}
        \sum_{I \in \calI_{\text{in}}} 
        \pi_I \log\!\Big(1 + \frac{1}{n \pi_I}\Big)
        \le \frac{2 J_n + 3}{n}
        \le \frac{C_p L_n}{n}.
    \end{equation*}

    We next bound the contribution from the intervals in 
    $\calI_{\text{out}}$. Observe that the function 
    \begin{equation*}
        u \mapsto u \log\!\Big(1 + \frac{1}{nu}\Big)
    \end{equation*}
    is monotonically increasing on $(0, \infty)$. Indeed, its derivative 
    is given by 
    \begin{equation*}
        \log\!\Big(1 + \frac{1}{nu}\Big) - \frac{1}{1 + nu} \ge 0,
    \end{equation*}
    where the inequality follows from $\log(1 + t) \ge t/(1 + t)$ for 
    $t \ge 0$. Recall from Step~4 that 
    $\pi_{I_j^{\epsilon}} \le 2^{-pj}$. It follows that 
    \begin{equation*}
        \sum_{I \in \calI_{\text{out}}} 
        \pi_I \log\!\Big(1 + \frac{1}{n \pi_I}\Big)
        \le 2 \sum_{j = J_n + 1}^{\infty} 2^{-pj} 
        \log\!\Big(1 + \frac{2^{pj}}{n}\Big)
        = 2 \sum_{k = 1}^{\infty} 2^{-p(J_n + k)} 
        \log\!\Big(1 + \frac{2^{p(J_n + k)}}{n}\Big).
    \end{equation*}
    By the definition of $J_n$, 
    \begin{equation*}
        n \le 2^{pJ_n} \le 2^p n.
    \end{equation*}
    Therefore, for every $k \ge 1$,
    \begin{equation*}
        2^{-p(J_n + k)} \le \frac{2^{-pk}}{n}
        \quad \text{and} \quad
        \log\!\Big(1 + \frac{2^{p(J_n + k)}}{n}\Big)
        \le \log(1 + 2^{p(k + 1)}) 
        \le C_p (1 + k).
    \end{equation*}
    Consequently, 
    \begin{equation*}
        \sum_{I \in \calI_{\text{out}}} 
        \pi_I \log\!\Big(1 + \frac{1}{n \pi_I}\Big)
        \le \frac{C_p}{n} 
        \sum_{k = 1}^{\infty} 2^{-pk} (1 + k)
        \le \frac{C_p}{n}.
    \end{equation*}

    Combining the preceding bounds, we obtain
    \begin{equation*}
        \E[\kl(\wbf \| \pibf)] \le \frac{C_p L_n}{n}.
    \end{equation*}

    \textbf{Step 6: Bound the third term in 
    \eqref{eq:divergence-decomp-final}.}

    For a random variable $Z$, write $\|Z\|_2 := \E [Z^2]^{1/2}$.
    To bound the third term in \eqref{eq:divergence-decomp-final}, we 
    establish separate bounds on $\|K\|_2$ and $\|B\|_2$. 

    We first bound $\|K\|_2$. Recall from Step~5 that 
    \begin{equation*}
        J_n = \Big\lceil \frac{\log_2 n}{p} \Big\rceil
    \end{equation*}
    and that $\calI_{\text{in}}$ consists of $2 J_n + 3$ intervals 
    whose union is $[-2^{J_n + 1}, 2^{J_n + 1}]$. Thus, at most 
    $2 J_n + 3$ intervals in $\calI_{\text{in}}$ contain exactly one 
    observation. On the other hand, the number of intervals in 
    $\calI_{\text{out}}$ containing exactly one observation is bounded 
    above by the total number of observations outside 
    $[-2^{J_n + 1}, 2^{J_n + 1}]$. Hence, defining
    \begin{equation*}
        Z_n = \sum_{i = 1}^{n} \ind(|X_i| > 2^{J_n + 1}),
    \end{equation*}
    we have
    \begin{equation*}
        K \le 2J_n + 3 + Z_n.
    \end{equation*}

    Observe that $Z_n$ has the binomial distribution with parameters 
    $n$ and $\Prob(|X| > 2^{J_n + 1})$. By Markov's inequality and the 
    moment condition \eqref{eq:moment-condition-transformed}, 
    \begin{equation*}
        \Prob(|X| > 2^{J_n + 1}) \le 2^{-p(J_n + 1)}.
    \end{equation*}
    Moreover, since $2^{p J_n} \ge n$, 
    \begin{equation*}
        \E Z_n = n \Prob(|X| > 2^{J_n + 1}) \le n 2^{-p(J_n + 1)} \le 1.
    \end{equation*}
    Consequently, 
    \begin{equation*}
        \E Z_n^2 = \var(Z_n) + (\E Z_n)^2 \le \E Z_n + (\E Z_n)^2 \le 2.
    \end{equation*}
    It follows from the triangle inequality that
    \begin{equation}\label{eq:L2-bound-K}
        \|K\|_2 \le 2 J_n + 3 + \|Z_n\|_2 \le C_p L_n.
    \end{equation}

    We next bound $\|B\|_2$. Recall that
    \begin{equation*}
        B = \max_{1 \le i \le n}
        \log \frac{\hat{f}_v(X_i)}{f_0(X_i)}.
    \end{equation*}
    We separately control the values of $f_0$ and $\hat{f}_v$ at the 
    observations relative to $M = \|f_0\|_{\infty}$. 
    
    For each $i = 1, \dots, n$, define
    \begin{equation*}
        H_i = \log \frac{M}{f_0(X_i)}
        \quad \text{and} \quad
        H = \max_{1 \le i \le n} H_i.
    \end{equation*}
    We first show that 
    \begin{equation}\label{eq:L2-bound-H}
        \|H\|_2 \le C_{p, W} L_n.
    \end{equation}
    For every $u \ge 0$ and $R \ge 1$, we have
    \begin{equation*}
        \Prob\Big(\log \frac{M}{f_0(X)} > u\Big) 
        = \Prob(f_0(X) < M e^{-u})
        \le \Prob(|X| > R) + \Prob(|X| \le R, \, f_0(X) < M e^{-u}).
    \end{equation*}
    By Markov's inequality and the moment condition
    \eqref{eq:moment-condition-transformed}, 
    \begin{equation*}
        \Prob(|X| > R) \le R^{-p}.
    \end{equation*}
    Moreover, 
    \begin{equation*}
        \Prob(|X| \le R, \, f_0(X) < M e^{-u})
        = \int_{-R}^{R} f_0(x) \ind(f_0(x) < M e^{-u}) \, dx
        \le 2R M e^{-u}.
    \end{equation*}
    Combining these bounds, we obtain
    \begin{equation*}
        \Prob\Big(\log \frac{M}{f_0(X)} > u\Big)
        \le R^{-p} + 2R M e^{-u}.
    \end{equation*}
    Taking $R = \exp(u/(p + 1))$ gives
    \begin{equation*}
        \Prob\Big(\log \frac{M}{f_0(X)} > u\Big)
        \le (1 + 2M) \exp\!\Big(\!-\frac{pu}{p + 1}\Big)
        \le C_{p, W} \exp\!\Big(\!-\frac{pu}{p + 1}\Big),
    \end{equation*}
    where the last inequality follows from the upper bound on $M$ in 
    \eqref{eq:f0-sup-norm-bound}. The union bound then yields 
    \begin{equation*}
        \Prob(H > u) 
        \le \min \! \Big(1, 
        C_{p, W} n \exp\!\Big(\!-\frac{pu}{p + 1}\Big)\Big),
        \quad u \ge 0.
    \end{equation*}
    Write $\beta := p/(p + 1)$ and $u_n := \beta^{-1} \log(C_{p, W} n)$, 
    where we may assume that $C_{p, W} n \ge 1$ in the preceding 
    inequality. Then, 
    \begingroup
    \allowdisplaybreaks
    \begin{align*}
        \E[H^2] &= 2\int_0^{\infty} u \Prob(H > u) \, du
        \le 2\int_0^{u_n} u \, du 
        + 2 C_{p, W} n \int_{u_n}^{\infty} u e^{-\beta u} \, du \\
        &= u_n^2 + 2 C_{p, W} n e^{-\beta u_n} 
        \Big(\frac{u_n}{\beta} + \frac{1}{\beta^2}\Big)
        = u_n^2 + \frac{2u_n}{\beta} + \frac{2}{\beta^2}
        \le C_{p, W} L_n^2.
    \end{align*}
    \endgroup
    This proves \eqref{eq:L2-bound-H}.

    We next control the values of $\hat{f}_v$ at the observations. 
    Let $F_0$ denote the cumulative distribution function corresponding to 
    $f_0$, and define
    \begin{equation*}
        U_i = F_0(X_i), \quad i = 1, \dots, n.
    \end{equation*}
    Since $X_1 < \dots < X_n$ are the ordered observations from $f_0$, the 
    random variables $U_1 < \dots < U_n$ have the joint distribution of 
    the order statistics of $n$ independent uniform random variables on 
    $(0, 1)$. Define
    \begin{equation*}
        \delta_n = \min_{1 \le i \le n - 1} (U_{i + 1} - U_i)
        \quad \text{and} \quad
        T_n = \log\!\Big(2\Big(1 + \frac{v}{M}\Big)\Big) 
        + \log \frac{1}{\delta_n}.
    \end{equation*}
    We first show that
    \begin{equation}\label{eq:L2-bound-T}
        \|T_n\|_2 \le C_{p, W} L_n.
    \end{equation}

    Recall that each spacing $U_{i + 1} - U_i$, $i = 1, \dots, n - 1$, 
    has the $\betadist(1, n)$ distribution. Thus, for $u \ge 0$,
    \begin{equation*}
        \Prob(U_{i + 1} - U_i < e^{-u}) 
        = 1 - (1 - e^{-u})^n \le n e^{-u}.
    \end{equation*}
    By the union bound, 
    \begin{equation*}
        \Prob\Big(\log\frac{1}{\delta_n} > u\Big)
        = \Prob(\delta_n < e^{-u}) 
        \le n(n - 1) e^{-u} \le n^2 e^{-u}.
    \end{equation*}
    Hence,
    \begin{equation*}
        \E\Big[\Big(\log\frac{1}{\delta_n}\Big)^2\Big] 
        \le 2 \int_{0}^{2 \log n} u \, du 
        + 2n^2 \int_{2 \log n}^{\infty} u e^{-u} \, du 
        = 4(\log n)^2 + 4 \log n + 2
        \le C L_n^2.
    \end{equation*}
    Moreover, since $v \le W$ and $M \ge c_p > 0$ by 
    \eqref{eq:f0-sup-norm-bound}, 
    \begin{equation*}
        \log\!\Big(2\Big(1 + \frac{v}{M}\Big)\Big) \le C_{p, W}.
    \end{equation*}
    Combining these bounds proves \eqref{eq:L2-bound-T}.

    Now, observe that, for every pair of distinct indices 
    $i, j \in \{1, \dots, n\}$, 
    \begin{equation*}
        \delta_n \le |U_i - U_j| = |F_0(X_i) - F_0(X_j)| 
        \le M |X_i - X_j|.
    \end{equation*}
    Consequently, 
    \begin{equation*}
        \frac{1}{|X_i - X_j|} \le \frac{M}{\delta_n}.
    \end{equation*}
    Since $\hat{f}_v \in \Fnlc$ with $\compl(\hat{f}_v) \le v$, applying 
    \eqref{eq:sqrt-f-bound}, established in Step~2, gives
    \begin{equation*}
        \sqrt{\hat{f}_v(X_i) \hat{f}_v(X_j)} 
        \le 2 \Big(v + \frac{1}{|X_i - X_j|}\Big)
        \le 2 \Big(v + \frac{M}{\delta_n}\Big).
    \end{equation*}
    Dividing both sides by $M$ and using $\delta_n \le 1$, we obtain
    \begin{equation*}
        \frac{\sqrt{\hat{f}_v(X_i) \hat{f}_v(X_j)}}{M} 
        \le \frac{2(1 + v/M)}{\delta_n}.
    \end{equation*}
    Therefore, defining 
    \begin{equation*}
        z_i = \log \frac{\hat{f}_v(X_i)}{M},
        \quad i = 1, \dots, n
    \end{equation*}
    and taking logarithms on both sides of the preceding inequality, we 
    obtain
    \begin{equation}\label{eq:z-sum-bound}
        z_i + z_j \le 2T_n 
    \end{equation}
    for every $i \neq j$. On the other hand, since $f_0 \in \Fnlc$ with 
    $\compl(f_0) \le v$, the definition of $\hat{f}_v$ implies that
    \begin{equation*}
        \sum_{i = 1}^{n} \log \hat{f}_v(X_i) 
        \ge \sum_{i = 1}^{n} \log f_0(X_i).
    \end{equation*}
    Consequently, 
    \begin{equation*}
        \sum_{i = 1}^{n} z_i 
        = \sum_{i = 1}^{n} \log \frac{\hat{f}_v(X_i)}{M}
        \ge \sum_{i = 1}^{n} \log \frac{f_0(X_i)}{M} 
        = -\sum_{i = 1}^{n} H_i \ge -n H.
    \end{equation*}

    Let $k \in \{1, \dots, n\}$ be such that 
    $z_k = \max_{1 \le i \le n} z_i$. By \eqref{eq:z-sum-bound}, we have
    $z_i \le 2T_n - z_k$ for every $i \neq k$. Thus, combining this 
    inequality with the preceding inequality, we obtain
    \begin{equation*}
        -nH \le \sum_{i = 1}^{n} z_i 
        \le z_k + (n - 1)(2T_n - z_k)
        = 2(n - 1)T_n - (n - 2)z_k.
    \end{equation*}
    Assume now that $n \ge 3$. Then, it follows that
    \begin{equation*}
        \max_{1 \le i \le n} z_i = z_k 
        \le \frac{nH + 2(n - 1)T_n}{n - 2}
        \le 3H + 4T_n.
    \end{equation*}
    Moreover, by the definition of $z_i$ and $H_i$, 
    \begin{equation*}
        \log \frac{\hat{f}_v(X_i)}{f_0(X_i)} = z_i + H_i.
    \end{equation*}
    Consequently, 
    \begin{equation*}
        B = \max_{1 \le i \le n} (z_i + H_i)
        \le 4(H + T_n).
    \end{equation*}

    Since $B \ge 0$, as noted in Step~3, combining this inequality with 
    \eqref{eq:L2-bound-H} and \eqref{eq:L2-bound-T} gives
    \begin{equation*}
        \|B\|_2 \le 4(\|H\|_2 + \|T_n\|_2) \le C_{p, W} L_n
    \end{equation*}
    whenever $n \ge 3$. Therefore, by \eqref{eq:L2-bound-K}, the 
    Cauchy-Schwarz inequality, and the preceding inequality, 
    \begin{equation*}
        \E\Big[\frac{K}{n}(B + L_n)\Big] 
        \le \frac{\|K\|_2}{n} (\|B\|_2 + L_n)
        \le \frac{C_{p, W} L_n^2}{n},
        \quad n \ge 3.
    \end{equation*}

    \textbf{Step 7: Complete the proof.}

    We first consider the case $n \ge 3$. Taking expectations on both
    sides of \eqref{eq:divergence-decomp-final} and applying the bounds 
    established in Steps~4,~5,~and~6, we obtain 
    \begin{equation*}
        \E[d_X^2(\hat{f}_v, f_0)] 
        \le C_{p, W} n^{-4/5} L_n + C_p n^{-1} L_n 
        + C_{p, W} n^{-1} L_n^2
        \le C_{p, W} (n^{-4/5} L_n + n^{-1} L_n^2).
    \end{equation*}
    Since there exists a universal constant $C > 0$ such that
    \begin{equation*}
        L_n = \log(en) \le C n^{1/5}, 
        \quad n \ge 2,
    \end{equation*}
    we have
    \begin{equation*}
        n^{-1} L_n^2 \le C n^{-4/5} L_n.
    \end{equation*}
    Consequently, 
    \begin{equation}\label{eq:transformed-divergence-bound}
        \E[d_X^2(\hat{f}_v, f_0)] \le C_{p, W} n^{-4/5} L_n
        = C_{p, W} n^{-4/5} \log(en).
    \end{equation}

    It remains to consider the case $n = 2$. Recall that 
    \eqref{eq:z-sum-bound} holds for every $n \ge 2$, and hence 
    $z_1 + z_2 \le 2T_2$. Therefore, by the definition of $z_i$, $H_i$, 
    and $H$, 
    \begin{equation*}
        d_X^2(\hat{f}_v, f_0) = \frac{1}{2} (z_1 + z_2 + H_1 + H_2)
        \le T_2 + H.
    \end{equation*}
    Since the bounds in \eqref{eq:L2-bound-H} and \eqref{eq:L2-bound-T} 
    also hold for $n = 2$, it follows that
    \begin{equation*}
        \E[d_X^2(\hat{f}_v, f_0)] \le \E[T_2] + \E[H]
        \le \|T_2\|_2 + \|H\|_2
        \le C_{p, W} L_2.
    \end{equation*}
    Thus, after enlarging $C_{p, W}$ if necessary, 
    \eqref{eq:transformed-divergence-bound} also holds for $n = 2$.

    Finally, by the affine transformation in Step~1, 
    \begin{equation*}
        \E_{f^*}[d_X^2(\nlcmle, f^*)] = \E[d_X^2(\hat{f}_v, f_0)]
        \le C_{p, W} n^{-4/5} \log(en).
    \end{equation*}
    Since $W = sV$, this completes the proof.
\end{proof}

\subsubsection{Proof of Proposition \ref{prop:nlc-polynomial-gaussian-mixtures}}
\begin{proof}[Proof of Proposition \ref{prop:nlc-polynomial-gaussian-mixtures}]
    Fix $p \in (2, 4)$, and let $G_p$ denote the probability 
    distribution with density $g_p$. Throughout the proof, we use 
    $c_p, C_p > 0$ to denote constants depending only on $p$, which 
    may vary from line to line.

    We first verify the weak moment properties of $G_p$. By the 
    definition of $g_p$, for every $|x| \ge 1$, 
    \begin{equation*}
        c_p |x|^{-(p + 1)} \le g_p(x) \le C_p |x|^{-(p + 1)}.
    \end{equation*}
    Consequently, for every $t \ge 1$,
    \begin{equation*}
        G_p(\{x: |x| > t\}) = 2 \int_{t}^{\infty} g_p(x) \, dx
        \le C_p \int_{t}^{\infty} x^{-(p + 1)} \, dx
        \le C_p t^{-p}.
    \end{equation*}
    Moreover, for every $t \in (0, 1)$,
    \begin{equation*}
        t^p G_p(\{x: |x| > t\}) \le t^p \le 1.
    \end{equation*}
    Combining these bounds, we obtain
    \begin{equation*}
        \sup_{t > 0} t^p G_p(\{x: |x| > t\}) < \infty.
    \end{equation*}
    Thus, $G_p$ satisfies the weak moment condition of order $p$. On the 
    other hand, for every $t \ge 1$, 
    \begin{equation*}
        G_p(\{x: |x| > t\}) = 2 \int_{t}^{\infty} g_p(x) \, dx
        \ge c_p \int_{t}^{\infty} x^{-(p + 1)} \, dx
        \ge c_p t^{-p}.
    \end{equation*}
    It follows that, for every $q > p$, 
    \begin{equation*}
        \sup_{t > 0} t^q G_p(\{x: |x| > t\}) 
        \ge c_p \sup_{t \ge 1} t^{q - p} = \infty.
    \end{equation*}
    Therefore, $G_p$ does not satisfy the weak moment condition of any 
    order greater than $p$. 

    We next show that $f_p \in \Fnlc$. Let $\varphi$ denote the standard 
    normal density. By construction,
    \begin{equation*}
       f_p(x) = \int_{\R} \varphi(x - z) g_p(z) \, dz
       = \int_{\R} \varphi(z) g_p(x - z) \, dz.
    \end{equation*}
    In particular, $f_p$ is strictly positive on $\R$, so that 
    $\supp(f_p) = \R$. To show that $\compl(f_p)$ is finite, we first 
    derive bounds on $f_p$ and its second derivative.

    Observe that, for every $x, z \in \R$,
    \begin{equation*}
        \frac{1 + x^2}{2(1 + z^2)} 
        \le 1 + (x - z)^2
        \le 2(1 + x^2)(1 + z^2).
    \end{equation*}
    Consequently, for every $r > 0$, 
    \begin{equation*}
        2^{-r} (1 + x^2)^{-r} (1 + z^2)^{-r}
        \le (1 + (x - z)^2)^{-r}
        \le 2^r (1 + x^2)^{-r} (1 + z^2)^r.
    \end{equation*}
    Multiplying these inequalities by $\varphi(z)$ and integrating over 
    $z \in \R$, we obtain
    \begin{equation}\label{eq:normal-integral-bound}
        c_r (1 + x^2)^{-r}
        \le \int_{\R} \varphi(z) (1 + (x - z)^2)^{-r} \, dz
        \le C_r (1 + x^2)^{-r},
    \end{equation}
    where $c_r, C_r > 0$ depend only on $r$. Here, the finiteness of 
    $C_r$ follows from the fact that the standard normal 
    distribution has finite moments of every positive order. Applying 
    these bounds with $r = (p + 1)/2$, we obtain
    \begin{equation}\label{eq:f-p-bound}
        c_p (1 + x^2)^{-(p + 1)/2} \le f_p(x) 
        \le C_p (1 + x^2)^{-(p + 1)/2},
        \quad x \in \R.
    \end{equation}

    On the other hand, direct differentiation gives
    \begin{equation*}
        g_p'(x) = - \frac{(p + 1)x}{1 + x^2} \cdot g_p(x)
        \quad \text{and} \quad
        g_p''(x) = (p + 1) \cdot \frac{(p + 2)x^2 - 1}{(1 + x^2)^2} 
        \cdot g_p(x).
    \end{equation*}
    In particular, 
    \begin{equation*}
        |g_p''(x)| \le \frac{C_p}{1 + x^2} \cdot g_p(x)
        \le C_p (1 + x^2)^{-(p + 3)/2},
        \quad x \in \R.
    \end{equation*}
    Since $g_p$, $g_p'$, $g_p''$ are continuous and bounded on $\R$, 
    differentiation under the integral sign is justified by the 
    dominated convergence theorem. Consequently, $f_p$ is twice 
    continuously differentiable on $\R$, with
    \begin{equation*}
        f_p''(x) = \int_{\R} \varphi(z) g_p''(x - z) \, dz.
    \end{equation*}
    It follows that
    \begin{equation}\label{eq:f-p-second-bound}
        |f_p''(x)| \le \int_{\R} \varphi(z) |g_p''(x - z)| \, dz
        \le C_p \int_{\R} \varphi(z) (1 + (x - z)^2)^{-(p + 3)/2} \, dz
        \le C_p (1 + x^2)^{-(p + 3)/2},
    \end{equation}
    where the last inequality follows from 
    \eqref{eq:normal-integral-bound} with $r = (p + 3)/2$.

    Since $f_p$ is strictly positive and twice continuously 
    differentiable on $\R$, $\log f_p$ is also twice continuously 
    differentiable. Moreover, by \eqref{eq:f-p-bound} and 
    \eqref{eq:f-p-second-bound},
    \begin{equation*}
        \big((\log f_p)''(x)\big)_+ 
        = \Big(\frac{f_p''(x)}{f_p(x)} 
        - \Big(\frac{f_p'(x)}{f_p(x)}\Big)^2\Big)_+
        \le \frac{|f_p''(x)|}{f_p(x)} 
        \le \frac{C_p}{1 + x^2}.
    \end{equation*}
    Consequently, 
    \begin{equation*}
        \essV^+((\log f_p)'; \R) 
        = \int_{\R} \big((\log f_p)''(x)\big)_+ \, dx
        \le C_p \int_{\R} \frac{1}{1 + x^2} \, dx 
        < \infty.
    \end{equation*}
    Therefore, $f_p \in \Fnlc$ with $V_p := \compl(f_p) < \infty$.

    Finally, we apply Theorem~\ref{thm:risk-upper-bound-moment} to 
    obtain the desired risk bound. By the upper bound in 
    \eqref{eq:f-p-bound}, for every $q \in (0, p)$,
    \begin{equation*}
        \E_{f_p} |X|^q = \int_{\R} |x|^q f_p(x) \, dx
        \le C_p \int_{\R} |x|^q (1 + x^2)^{-(p + 1)/2} \, dx
        < \infty,
    \end{equation*}
    where the finiteness of the integral follows from $q < p$. In 
    particular, since $p > 2$, we can choose $q = (p + 2)/2 \in (2, p)$.
    Writing $s_p := (\E_{f_p}|X|^q)^{1/q}$, we have
    \begin{equation*}
        \inf_{a \in \R} \E_{f_p} |X - a|^q 
        \le \E_{f_p} |X|^q = s_p^q.
    \end{equation*}
    Thus, for every $V \ge V_p$, 
    Theorem~\ref{thm:risk-upper-bound-moment} gives
    \begin{equation*}
        \E_{f_p} d_X^2(\nlcmle, f_p) 
        \le C_{q, s_p V} n^{-4/5} \log(en),
        \quad n \ge 2.
    \end{equation*}
    Since both $q$ and $s_p$ depend only on $p$, the constant 
    $C_{q, s_p V}$ depends only on $p$ and $V$. 
\end{proof}

\subsection{Proofs of Results in Appendix \ref{pf:rates}} 

\subsubsection{Proof of Lemma \ref{lem:high-prob-event}}
\label{pf:high-prob-event}
The following auxiliary lemma is another key ingredient in the 
proof of Lemma~\ref{lem:high-prob-event}. While 
Lemma~\ref{lem:high-prob-event-key-ingred} will be used to establish 
the lower bound on $\Prob(A)$, the lemma below will be used to control 
the maximum of $\nlcmle$ on the event $A$. This lemma will also be used 
later in the proof of Lemma~\ref{lem:coarse-uncensored-likelihood}. Its 
proof is given after that of Lemma~\ref{lem:high-prob-event}.

\begin{lemma}\label{lem:high-prob-event-key-ingred-2}
    Suppose $\phi: [a, b] \to \R$ admits the representation
    \begin{equation*}
        \phi = p + q,
    \end{equation*}
    where $p$ is continuous and concave and $q$ is continuous and 
    convex, with 
    \begin{equation*}
        \essV(q'; (a, b)) \le V.
    \end{equation*}
    Then, 
    \begin{equation*}
        \int_{a}^{b} \exp(\phi(x)) \, dx
        \ge \frac{(b - a) 
        \exp((\phi(a) + \phi(b))/2)}{2 (1 + V(b - a))}.
    \end{equation*}
\end{lemma}

\begin{proof}[Proof of Lemma \ref{lem:high-prob-event}]
    We first bound the probability of the event $A$. Write
    \begin{equation*}
        M^* = \max_{x \in [0, 1]} f^*(x)
        \quad \text{and} \quad
        \eta_n = (en)^{-16}.
    \end{equation*}
    Consider the events
    \begin{equation*}
        A_1 = \big\{ f^*(X_i) \ge (en)^{-32} M^*  
        \text{ for every } i = 1, \dots, n \big\}
    \end{equation*}
    and 
    \begin{equation*}
        A_2 = \big\{ U_{i + 1} - U_i \ge \eta_n 
        \text{ for every } i = 1, \dots, n - 1 \big\}.
    \end{equation*}
    By definition, $A = A_1 \cap A_2$. Applying
    Lemma~\ref{lem:high-prob-event-key-ingred} with 
    $u = 32 \log(en)$ and using the union bound, we obtain 
    \begin{equation*}
        \Prob(A_1^c) 
        \le n \big((en)^{-32} + \sqrt{V} (en)^{-16}\big).
    \end{equation*}
    Since $\sqrt{V} \le n - 1$, it follows that
    \begin{equation*}
        \Prob(A_1^c) \le n (en)^{-32} + n(n - 1)(en)^{-16} 
        \le \frac{1}{2} n^{-14},
    \end{equation*}
    where the last inequality holds because $n \ge 3$.

    Next, consider the event $A_2$. Since $U_1, \dots, U_n$ are the 
    order statistics of $n$ samples from $\unif(0, 1)$, the spacings
    \begin{equation*}
        U_{i + 1} - U_{i}, 
        \quad i = 1, \dots, n - 1,
    \end{equation*}
    each have the $\betadist(1, n)$ distribution. Hence, for every 
    $i = 1, \dots, n - 1$,
    \begin{equation*}
        \Prob(U_{i + 1} - U_{i} < \eta_n) 
        = 1 - (1 - \eta_n)^n 
        \le n \eta_n,
    \end{equation*}
    and thus,
    \begin{equation*}
        \Prob(A_2^c) 
        \le \sum_{i = 1}^{n - 1} \Prob(U_{i + 1} - U_{i} < \eta_n) 
        \le n(n - 1) \eta_n 
        \le \frac{1}{2} n^{-14}.
    \end{equation*}
    Consequently, 
    \begin{equation*}
        \Prob(A) \ge 1 - \Prob(A_1^c) - \Prob(A_2^c)
        \ge 1 - n^{-14}.
    \end{equation*}

    We now bound the maximum of $\nlcmle$ on the event $A$. We first 
    show that 
    \begin{equation*}
        \max_{x \in [0, 1]} \nlcmle(x) 
        = \max_{i = 1, \dots, n} \nlcmle(X_i).
    \end{equation*}
    Although this follows readily from 
    Lemma~\ref{lem:reduction-to-discrete-measure-positive-part}, we 
    provide a direct argument for completeness. By 
    Proposition~\ref{prop:reduction-to-tildeFnlc}, 
    $\nlcmle \in \tildeFnlc$ and its support is $[X_1, X_n]$. Moreover, 
    by Proposition~\ref{prop:alternative-charac-fnlc}, we can write 
    \begin{equation}\label{eq:nlcmle-decomposition}
        \log \nlcmle = p + q
        \quad \text{on } \ [X_1, X_n],
    \end{equation}
    where $p$ is continuous and concave and $q$ is 
    continuous and convex, with $\essV(q'; (X_1, X_n)) \le V$. Let 
    $\widetilde{p}$ be the piecewise affine function that interpolates 
    $p$ at $X_1, \dots, X_n$. Since $p$ is concave, $\widetilde{p}$ is 
    also concave and
    \begin{equation*}
        \widetilde{p}(x) \le p(x),
        \quad x \in [X_1, X_n],
    \end{equation*}
    with equality at each $X_i$. Define 
    \begin{equation*}
        \widetilde{f}(x) 
        = \frac{\exp(\widetilde{p}(x) + q(x))}{\int_{X_1}^{X_n} 
        \exp(\widetilde{p}(t) + q(t)) \, dt} \ind(x \in [X_1, X_n]).
    \end{equation*}
    Since $\widetilde{p}$ is continuous and concave and $q$ is 
    continuous and convex with $\essV(q'; (X_1, X_n)) \le V$, we have 
    $\widetilde{f} \in \Fnlc$ and $\compl(\widetilde{f}) \le V$. Thus, 
    $\widetilde{f}$ is feasible for the optimization problem defining 
    $\nlcmle$. Moreover, since $\widetilde{p} \le p$ and $\nlcmle$ is a 
    density,
    \begin{equation*}
        \int_{X_1}^{X_n} \exp(\widetilde{p}(t) + q(t)) \, dt
        \le \int_{X_1}^{X_n} \exp(p(t) + q(t)) \, dt = 1.
    \end{equation*}
    Hence, at each observation, 
    \begin{equation*}
        \widetilde{f}(X_i) \ge \exp(\widetilde{p}(X_i) + q(X_i))
        = \exp(p(X_i) + q(X_i)) = \nlcmle(X_i).
    \end{equation*}
    It follows that the empirical likelihood of $\widetilde{f}$ is at 
    least that of $\nlcmle$. Since $\nlcmle$ is the MLE, $\widetilde{f}$ 
    is also a maximizer. By uniqueness of $\nlcmle$, we conclude that 
    $\widetilde{f} = \nlcmle$. Absorbing the normalizing constant in the 
    definition of $\widetilde{f}$ into $\widetilde{p}$, we can therefore 
    take $p$ in \eqref{eq:nlcmle-decomposition} to be piecewise affine, 
    with possible changes of slope only at $X_1, \dots, X_n$.

    On each interval $[X_i, X_{i + 1}]$, $p$ is affine and $q$ is 
    convex. Hence, $\log \nlcmle = p + q$ is convex on
    $[X_i, X_{i + 1}]$, so its maximum over this interval is attained at 
    one of the endpoints. Consequently, 
    \begin{equation*}
        \max_{x \in [X_1, X_n]} \nlcmle(x) 
        = \max_{i = 1, \dots, n} \nlcmle(X_i).
    \end{equation*}
    Since $\nlcmle$ vanishes outside $[X_1, X_n]$, it follows that
    \begin{equation*}
        \max_{x \in [0, 1]} \nlcmle(x) 
        = \max_{i = 1, \dots, n} \nlcmle(X_i).
    \end{equation*}

    Let
    \begin{equation*}
        z_i = \log \frac{\nlcmle(X_i)}{M^*},
        \quad i = 1, \dots, n,
    \end{equation*}
    and define
    \begin{equation*}
        z_{\text{max}} = \max_{i = 1, \dots, n} z_i
        = \log \! \Big(\max_{x \in [0, 1]} \frac{\nlcmle(x)}{M^*}\Big)
        \quad \text{and} \quad
        \bar{z} = \frac{1}{n} \sum_{i = 1}^{n} z_i.
    \end{equation*}
    Choose $k \in \{1, \dots, n\}$ such that $z_k = z_{\text{max}}$, 
    and choose $j \neq k$ such that
    \begin{equation*}
        z_j = \max_{i \neq k} z_i.
    \end{equation*}
    By definition,
    \begin{equation}\label{eq:z-j-bound}
        z_{\text{max}} - z_j \le 
        \frac{1}{n - 1} 
        \sum_{i \neq k} (z_{\text{max}} - z_i) 
        = \frac{1}{n - 1} \sum_{i = 1}^{n} (z_{\text{max}} - z_i) 
        = \frac{n(z_{\text{max}} - \bar{z})}{n - 1}.
    \end{equation}

    Define $\Delta = |X_j - X_k|$. Recall that $U_{1}, \dots, U_{n}$
    are the order statistics of $F^*(X_i)$, $i = 1, \dots, n$. On the 
    event $A_2$, every pair of distinct order statistics is separated by 
    at least $\eta_n$. Thus,
    \begin{equation*}
        |F^*(X_j) - F^*(X_k)| \ge \eta_n.
    \end{equation*}
    On the other hand, since $f^*(x) \le M^*$ for every $x \in [0, 1]$, 
    \begin{equation*}
        |F^*(X_j) - F^*(X_k)| \le M^* \Delta.
    \end{equation*}
    Combining these two inequalities gives
    \begin{equation*}
        \Delta \ge \frac{\eta_n}{M^*}.
    \end{equation*}
    Applying Lemma~\ref{lem:high-prob-event-key-ingred-2} to 
    $\phi = \log\nlcmle$ on the interval with endpoints $X_j$ and $X_k$, 
    we obtain
    \begin{equation*}
        1 \ge \int_{X_j \wedge X_k}^{X_j \vee X_k} \nlcmle(x) \, dx
        \ge \frac{\Delta}{2(1 + V \Delta)} 
        \sqrt{\nlcmle(X_j) \nlcmle(X_k)} 
        \ge \frac{\eta_n}{2M^*(1 + V)} 
        \sqrt{\nlcmle(X_j) \nlcmle(X_k)},
    \end{equation*}
    where $X_j \wedge X_k = \min(X_j, X_k)$, 
    $X_j \vee X_k = \max(X_j, X_k)$, and the last inequality uses
    \begin{equation*}
        \frac{\eta_n}{M^*} \le \Delta \le 1.
    \end{equation*}
    Taking logarithms and recalling the definition of $z_i$, we obtain
    \begin{equation*}
        \frac{1}{2}(z_j + z_k)
        \le \log \frac{2(1 + V)}{\eta_n}.
    \end{equation*}
    Combining this with \eqref{eq:z-j-bound} gives
    \begin{equation*}
        z_{\text{max}} \le \frac{n}{2(n - 1)}(z_{\text{max}} - \bar{z}) 
        + \log \frac{2(1 + V)}{\eta_n}.
    \end{equation*}
    Since $n \ge 3$, rearranging yields
    \begin{equation}\label{eq:z-max-bound}
        z_{\text{max}} \le -\frac{n}{n - 2} \bar{z} 
        + \frac{2(n - 1)}{n - 2} \log \frac{2(1 + V)}{\eta_n}.
    \end{equation}

    Since $\nlcmle$ maximizes the likelihood over all densities 
    $f \in \Fnlc$ with $\compl(f) \le V$, and $f^*$ belongs to this 
    class, on the event $A_1$, we have
    \begin{equation*}
        \bar{z} = \frac{1}{n} \sum_{i = 1}^{n} \log 
        \frac{\nlcmle(X_i)}{M^*} 
        \ge \frac{1}{n} \sum_{i = 1}^{n} \log 
        \frac{f^*(X_i)}{M^*} 
        \ge -32 \log(en).
    \end{equation*}
    Moreover, since $\sqrt{V} \le n - 1$, 
    \begin{equation*}
        \log(2(1 + V)) \le \log\!\big(2(1 + (n - 1)^2)\big) 
        \le 2\log(en).
    \end{equation*}
    Since $n \ge 3$, we also have
    \begin{equation*}
        \frac{n}{n - 2} \le 3 
        \quad \text{and} \quad
        \frac{2(n - 1)}{n - 2} \le 4.
    \end{equation*}
    Substituting these bounds into \eqref{eq:z-max-bound} and 
    recalling that $\eta_n = (en)^{-16}$, we obtain
    \begin{equation*}
        z_{\text{max}} \le 96 \log(en) + 8 \log(en) 
        + 64 \log(en) = 168 \log(en).
    \end{equation*}
    Consequently, on the event $A = A_1 \cap A_2$, 
    \begin{equation*}
        \max_{x \in [0, 1]} \nlcmle(x) 
        \le \exp(z_{\text{max}}) M^* 
        \le (en)^{168} \max_{x \in [0, 1]} f^*(x).
    \end{equation*}
\end{proof}

\begin{proof}[Proof of Lemma \ref{lem:high-prob-event-key-ingred-2}]
    For each function $f: [a, b] \to \R$, define its \emph{chord} by
    \begin{equation*}
        \ch(f)(x) = f(a) + \frac{f(b) - f(a)}{b - a} (x - a),
        \quad x \in [a, b].
    \end{equation*}
    This function is simply an affine function interpolating $f$ 
    at the endpoints $a$ and $b$. Since $q$ is convex,
    \begin{equation*}
        q(x) \le \ch(q)(x).
    \end{equation*}
    Moreover, since $q$ is continuous and convex and 
    $\essV(q'; (a, b)) \le V$, we have
    \begin{equation*}
        \frac{q(b) - q(a)}{b - a} 
        \le \frac{q(x) - q(a)}{x - a} + V,
        \quad x \in (a, b).
    \end{equation*}
    Therefore, for every $x \in (a, b)$,
    \begin{equation*}
        \ch(q)(x) - q(x) \le V(x - a).
    \end{equation*}
    Similarly, we have
    \begin{equation*}
        \frac{q(b) - q(a)}{b - a} 
        \ge \frac{q(b) - q(x)}{b - x} - V,
        \quad x \in (a, b),
    \end{equation*}
    from which it follows that
    \begin{equation*}
        \ch(q)(x) - q(x) \le V(b - x),
        \quad x \in (a, b).
    \end{equation*}
    Combining these bounds yields
    \begin{equation*}
        0 \le \ch(q)(x) - q(x) \le V \min(x - a, b - x),
        \quad x \in (a, b).
    \end{equation*}

    On the other hand, since $p$ is concave,
    \begin{equation*}
        p(x) \ge \ch(p)(x),
        \quad x \in [a, b].
    \end{equation*}
    Hence, for every $x \in (a, b)$,
    \begin{equation*}
        \ch(\phi)(x) = \ch(p)(x) + \ch(q)(x) 
        \le p(x) + q(x) + V \min(x - a, b - x) 
        = \phi(x) + V \min(x - a, b - x).
    \end{equation*}
    We first consider the case $\phi(a) \ge \phi(b)$. 
    In this case, for every $x \in [a, (a + b)/2]$, we have
    \begin{equation*}
        \ch(\phi)(x) \ge \frac{\phi(a) + \phi(b)}{2}.
    \end{equation*}
    Thus, 
    \begin{equation*}
        \phi(x) \ge \frac{\phi(a) + \phi(b)}{2} 
        - V \min(x - a, b - x)
        = \frac{\phi(a) + \phi(b)}{2} - V (x - a),
        \quad x \in \Big[a, \frac{a + b}{2}\Big].
    \end{equation*}
    Exponentiating and then integrating gives
    \begin{equation*}
        \int_{a}^{(a + b)/2} \exp(\phi(x)) \, dx
        \ge \exp \! \Big(\frac{\phi(a) + \phi(b)}{2}\Big) 
        \cdot \int_{a}^{(a + b)/2} \exp(-V (x - a)) \, dx.
    \end{equation*}
    We now bound the integral on the right-hand side. If $V > 0$,
    then
    \begin{equation*}
        \int_{a}^{(a + b)/2} \exp(-V (x - a)) \, dx 
        = \frac{1}{V} \Big(1 - \exp \! 
        \Big(\! -\frac{V(b - a)}{2}\Big)\Big).
    \end{equation*}
    Since 
    \begin{equation*}
        1 - e^{-x} \ge \frac{x}{1 + x},  
        \quad x \ge 0,
    \end{equation*}
    we have
    \begin{equation*}
        \int_{a}^{(a + b)/2} \exp(-V (x - a)) \, dx
        \ge \frac{b - a}{2} \frac{1}{1 + V(b - a)/2} 
        \ge \frac{b - a}{2(1 + V(b - a))}.
    \end{equation*}
    The same bound clearly holds when $V = 0$. Consequently,
    \begin{equation*}
        \int_{a}^{(a + b)/2} \exp(\phi(x)) \, dx 
        \ge \exp\!\Big(\frac{\phi(a) + \phi(b)}{2}\Big) 
        \cdot \frac{b - a}{2(1 + V(b - a))},
    \end{equation*}
    which proves the desired inequality. The case $\phi(a) < \phi(b)$ 
    follows analogously by considering the right half interval 
    $[(a + b)/2, b]$ instead of $[a, (a + b)/2]$.
\end{proof}

\subsubsection{Proof of Lemma~\ref{lem:high-prob-event-key-ingred}}
\label{pf:high-prob-event-key-ingred}
\begin{proof}[Proof of Lemma \ref{lem:high-prob-event-key-ingred}]
    Let $M^* = \max_{x \in [0, 1]} f^*(x)$ and $z = \exp(-u)$. Since 
    $u \ge 0$, we have $z \in (0, 1]$. The probability on the left-hand 
    side of the desired inequality is then
    \begin{equation*}
        \Prob( f^*(X) < z M^*).
    \end{equation*}
    This probability admits the direct bound
    \begin{equation}\label{eq:trivial-bound-for-key-ingred-lemma}
        \Prob (f^*(X) < z M^*) 
        = \int_{0}^{1} \ind(f^*(x) < z M^*) f^*(x) \, dx 
        \le z M^*.
    \end{equation}
    Let $F^*: [0, 1] \to [0, 1]$ denote the cumulative distribution 
    function of $f^*$. Since $f^* > 0$ on $(0, 1)$, $F^*$ is strictly 
    increasing and hence invertible. Define
    \begin{equation*}
        h(\alpha) = f^*\big((F^*)^{-1}(\alpha)\big),
        \quad \alpha \in [0, 1].
    \end{equation*}
    Since $(F^*)^{-1}$ maps $[0, 1]$ onto $[0, 1]$, 
    \begin{equation*}
        \max_{\alpha \in [0, 1]} h(\alpha) 
        = \max_{x \in [0, 1]} f^*(x) = M^*.
    \end{equation*}
    Moreover, since $F^*(X)$ is uniformly distributed on $[0, 1]$, 
    \begin{equation*}
        \Prob (f^*(X) < z M^*) = \Prob(h(F^*(X)) < z M^*)
        = \int_{0}^{1} \ind(h(\alpha) < z M^*) \, d\alpha
        = \big|\{\alpha \in [0, 1]: h(\alpha) < z M^*\}\big|,
    \end{equation*}
    where $|\cdot|$ denotes the Lebesgue measure.

    Since $f^* \in \Fnlc(V; 0, 1)$, $\log f^*$ is absolutely continuous 
    on every compact subinterval of $(0, 1)$, and hence is 
    differentiable almost everywhere on $(0, 1)$. Moreover, $f^*$ is 
    continuous and strictly positive on $(0, 1)$. Thus, $F^*$ is 
    continuously differentiable with strictly positive derivative on 
    $(0, 1)$, and $(F^*)^{-1}$ is continuously differentiable on 
    $(0, 1)$ as well. It follows that $h$ is absolutely continuous on 
    every compact subinterval of $(0, 1)$, and 
    \begin{equation*}
        h'(\alpha) = (\log f^*)'\big((F^*)^{-1}(\alpha)\big)
    \end{equation*}
    for almost every $\alpha \in (0, 1)$. Since $(F^*)^{-1}$ is an 
    increasing continuously differentiable bijection of $(0, 1)$ with 
    strictly positive derivative, composition with $(F^*)^{-1}$ 
    preserves points of approximate continuity and their order. 
    Therefore,
    \begin{equation*}
        \essV^+(h'; (0, 1)) 
        = \essV^+((\log f^*)'; (0, 1)) = \compl(f^*) \le V.
    \end{equation*} 
    This means that the density
    \begin{equation*}
        \alpha \mapsto 
        \frac{\exp(h(\alpha))}{\int_{0}^{1} \exp(h(t)) \, dt} 
        \cdot \ind(\alpha \in [0, 1])
    \end{equation*}
    belongs to $\Fnlc(V; 0, 1)$. By 
    Proposition~\ref{prop:alternative-charac-fnlc}, we can therefore 
    write 
    \begin{equation*}
        h = p + q
    \end{equation*}
    on $[0, 1]$, where $p$ is continuous and concave and $q$ is 
    continuous and convex, with 
    \begin{equation*}
        \essV(q'; (0, 1)) 
        = q'_-(1) - q'_+(0) \le V,
    \end{equation*}
    where
    \begin{equation*}
        q'_+(0) = \lim_{t \downarrow 0} \frac{q(t) - q(0)}{t - 0}
        \quad \text{and} \quad
        q'_-(1) = \lim_{t \uparrow 1} \frac{q(1) - q(t)}{1 - t}.
    \end{equation*}
    Since adding an affine function preserves both convexity and 
    concavity, we can subtract the affine function 
    \begin{equation*}
        \alpha \mapsto q(0) + q'_+(0) \cdot \alpha
    \end{equation*}
    from $q$ and add it to $p$. We can therefore assume, without 
    loss of generality, that
    \begin{equation*}
        q(0) = 0 
        \quad \text{and} \quad 
        q'_+(0) = 0.
    \end{equation*}
    Since $q$ is convex, $q'$ is nondecreasing. Hence,
    \begin{equation*}
        0 \le q'(\alpha) \le q'_-(1) \le V
    \end{equation*}
    for almost every $\alpha \in (0, 1)$. This implies that
    \begin{equation*}
        0 \le q(\alpha) \le V\alpha \le V,
        \quad \alpha \in [0, 1].
    \end{equation*}

    Now, define $\widetilde{h}: [0, 1] \to \R$ by
    \begin{equation*}
        \widetilde{h} = p + V = h + V - q.
    \end{equation*}
    Since $p$ is concave, $\widetilde{h}$ is concave. Moreover, because 
    $0 \le q(\alpha) \le V$ for every $\alpha \in [0, 1]$,
    \begin{equation*}
        0 \le h(\alpha) \le \widetilde{h}(\alpha) \le h(\alpha) + V,
        \quad \alpha \in [0, 1].
    \end{equation*}
    In particular,
    \begin{equation*}
        \max_{\alpha \in [0, 1]} \widetilde{h}(\alpha)  
        \ge \max_{\alpha \in [0, 1]} h(\alpha) = M^*.
    \end{equation*}
    Let $\alpha_0$ be a point at which $\widetilde{h}$ attains its 
    maximum. Suppose first that $\alpha_0 \in (0, 1)$. By the concavity 
    and nonnegativity of $\widetilde{h}$, 
    \begin{equation*}
        \widetilde{h}(\alpha) \ge M^* \frac{\alpha}{\alpha_0},
        \quad \alpha \in [0, \alpha_0]
    \end{equation*}
    and 
    \begin{equation*}
        \widetilde{h}(\alpha) \ge M^* \frac{1 - \alpha}{1 - \alpha_0},
        \quad \alpha \in [\alpha_0, 1].
    \end{equation*}
    It follows that
    \begin{equation*}
        \big|\{ \alpha \in [0, 1]: 
        \widetilde{h}(\alpha) < z M^* + V\}\big|
        \le \alpha_0 \Big(z + \frac{V}{M^*}\Big) 
        + (1 - \alpha_0) \Big(z + \frac{V}{M^*}\Big) 
        = z + \frac{V}{M^*}.
    \end{equation*}
    The same bound holds when $\alpha_0 = 0$ or $\alpha_0 = 1$, by 
    applying the corresponding one-sided inequality. Since 
    $\widetilde{h}(\alpha) \le h(\alpha) + V$ for $\alpha \in [0, 1]$,
    we have
    \begin{equation*}
        \{\alpha \in [0, 1]: h(\alpha) < z M^*\}
        \subseteq
        \{\alpha \in [0, 1]: \widetilde{h}(\alpha) < z M^* + V\}.
    \end{equation*}
    Therefore, 
    \begin{equation*}
        \Prob(f^*(X) < z M^*) 
        = |\{\alpha \in [0, 1]: h(\alpha) < z M^*\}|
        \le z + \frac{V}{M^*}.
    \end{equation*}

    Combining this with 
    \eqref{eq:trivial-bound-for-key-ingred-lemma}, we obtain
    \begin{equation*}
        \Prob (f^*(X) < z M^*) 
        \le \min \! \Big(zM^*, z + \frac{V}{M^*}\Big)
        \le z + \min \! \Big(z M^*, \frac{V}{M^*} \Big) 
        \le z + \sqrt{V z}.
    \end{equation*}
    Recalling that $z = \exp(-u)$ gives the desired inequality.
\end{proof}

\subsubsection{Proof of Lemma~\ref{lem:g-f-properties}}
\label{pf:g-f-properties}
\begin{proof}[Proof of Lemma~\ref{lem:g-f-properties}]
    Define 
    \begin{equation*}
        \phi(r) = \max(\log r, -2), 
        \quad r > 0,
    \end{equation*}
    and set $\phi(0) = -2$. For every $r \ge 0$, 
    \begin{equation*}
        \phi(r) \le 2(\sqrt{r} - 1).
    \end{equation*}
    Indeed, if $0 \le r \le e^{-2}$, then
    \begin{equation*}
        \phi(r) = -2 \le 2(\sqrt{r} - 1),
    \end{equation*}
    while if $r \ge e^{-2}$, then
    \begin{equation*}
        \phi(r) = \log r = 2\log\sqrt{r} 
        \le 2(\sqrt{r} - 1),
    \end{equation*}
    where the last inequality uses $\log x \le x - 1$. Since $f^* > 0$ 
    on $\calX$, we can apply this inequality to
    \begin{equation*}
        r(x) = \frac{f(x)}{f^*(x)},
        \quad x \in \calX
    \end{equation*}
    to obtain
    \begin{equation*}
        \Prob g_f \le 2 \int_{\calX} 
        \Big(\sqrt{\frac{f}{f^*}} - 1\Big) f^*
        = 2 \int_{\calX} \big(\sqrt{ff^*} - f^*\big).
    \end{equation*}
    Since
    \begin{equation*}
        h^2(f, f^*) = \frac{1}{2} \int_{0}^{1} 
        \big(\sqrt{f} - \sqrt{f^*}\big)^2 
        = 1 - \int_{0}^{1} \sqrt{f f^*},
    \end{equation*}
    it follows that
    \begin{equation*}
        \Prob g_f \le -2h^2(f, f^*) 
        - 2 \int_{\calX^c} \big(\sqrt{ff^*} - f^*\big) 
        \le -2h^2(f, f^*) + 2 \int_{\calX^c} f^*
        \le -2h^2(f, f^*) + 2 \Prob(\calX^c),
    \end{equation*}
    which proves the first inequality.

    For the second inequality, we first note that there exists a 
    universal constant $C_0 > 0$ such that
    \begin{equation*}
        \phi^2(r) \le C_0 (\sqrt{r} - 1)^2, 
        \quad r \ge 0.
    \end{equation*}
    To see this, set $s = \sqrt{r}$. When $0 \le s \le e^{-1}$,
    \begin{equation*}
        \phi^2(r) = 4 \le \frac{4}{(1 - e^{-1})^2} (s - 1)^2.
    \end{equation*}
    When $e^{-1} < s \le 1$, the mean value theorem gives
    \begin{equation*}
        |\log s| \le e|s - 1|,
    \end{equation*}
    and therefore,
    \begin{equation*}
        \phi^2(r) = 4\log^2 s \le 4e^2 (s - 1)^2.
    \end{equation*}
    Lastly, when $s > 1$, the inequality $\log s \le s - 1$ gives 
    \begin{equation*}
        \phi^2(r) = 4\log^2 s \le 4(s - 1)^2.
    \end{equation*}
    Thus, for example, $C_0 = 4e^2$ suffices. It follows that
    \begin{equation*}
        \Prob g_f^2 
        \le C_0 \int_{\calX} \Big(\sqrt{\frac{f}{f^*}} - 1\Big)^2 f^*
        = C_0 \int_{\calX} \big(\sqrt{f} - \sqrt{f^*}\big)^2
        \le 2C_0 h^2(f, f^*).
    \end{equation*}
    This proves the second inequality.
\end{proof}

\subsubsection{Proof of Lemma~\ref{lem:bracketing-entropy-bound}}
\label{pf:bracketing-entropy-bound}

The following two auxiliary lemmas are key ingredients in the proof of 
Lemma~\ref{lem:bracketing-entropy-bound}. Their roles will become 
clear in the course of the proof. Their proofs are deferred to 
Appendix~\ref{pf:bracketing-entropy-bound-auxiliary}.

\begin{lemma}\label{lem:bracketing-entropy-truncated-class}
    Let $J$ be a compact interval of length $L$. Suppose $V \ge 0$ and 
    $\alpha < \beta$, and write $\Gamma := \beta - \alpha$. 
    Let $\calH(J; \alpha, \beta, V)$ denote the class of functions of 
    the form
    \begin{equation}\label{eq:truncated-function-class}
        x \mapsto \min(\max(\phi(x), \alpha), \beta),
        \quad x \in J,
    \end{equation}
    where $\phi = -\infty$ outside a compact interval $K \subseteq J$, 
    and, on $K$, 
    \begin{equation*}
        \phi = p + q.
    \end{equation*} 
    Here, $p: K \to [-\infty, \infty)$ is continuous (in the 
    extended-real sense) and concave, and is finite on the interior 
    $\interior(K)$ of $K$; it is only allowed to take the value 
    $-\infty$ at either endpoint of $K$. The function $q: K \to \R$ is 
    continuous and convex and satisfies $\essV(q'; \interior(K)) \le V$. 
    The empty set is allowed for $K$. If $K$ is a singleton, the finite 
    value of $\phi$ on $K$ is unrestricted, and no derivative condition 
    is imposed. Then, for every $1 \le r < \infty$ and 
    $0 < \delta < \Gamma L^{1/r}$, 
    \begin{equation*}
        \log N_{[ \ ]}\big(\delta, \calH(J; \alpha, \beta, V), L_r\big)
        \le C r \Big(\frac{(\Gamma + VL/4) L^{1/r}}{\delta}\Big)^{1/2},
    \end{equation*}
    where $C > 0$ is a universal constant. For 
    $\delta \ge \Gamma L^{1/r}$, one bracket suffices to cover 
    $\calH(J; \alpha, \beta, V)$.
\end{lemma}

\begin{lemma}\label{lem:conversion-from-lebesgue}
    Suppose $f^* \in \Fnlc(V; 0, 1)$. There exists an at most countable 
    collection of pairwise disjoint open intervals 
    \begin{equation*}
        \{J_j: j \in \calJ\}, 
        \quad \calJ \subseteq \N,
    \end{equation*}
    contained in $(0, 1)$, whose union has at most countable complement 
    in $[0, 1]$, and $\kappa_j \ge 1$, $j \in \calJ$, such that, writing
    \begin{equation*}
        L_j = |J_j| 
        \ \text{ and } \
        \pi_j = \Prob(J_j),
    \end{equation*}
    we have
    \begin{equation}\label{eq:condition-on-pi-j}
        \sum_{j \in \calJ} \pi_j = 1,
        \quad
        \sum_{j \in \calJ} \pi_j^{1/5} \lesssim 1,
    \end{equation}
    and 
    \begin{equation}\label{eq:bound-on-f-star-on-interval}
        \frac{L_j \sup_{x \in J_j} f^*(x)}{\pi_j} 
        \le \kappa_j
        \lesssim 1 + V, 
        \quad j \in \calJ.
    \end{equation}
    Here, $|J_j|$ denotes the Lebesgue measure of $J_j$.
\end{lemma}

\begin{proof}[Proof of Lemma~\ref{lem:bracketing-entropy-bound}]
    By the definitions of $\calF_{u}$ and $\calX_{w}$, every 
    $g_f \in \calG_{u, w}$ satisfies
    \begin{equation*}
        -2 \ind(x \in \calX_w) \le g_f(x)
        \le (u + w) \ind(x \in \calX_w),
        \quad x \in [0, 1].
    \end{equation*}
    The bracket with endpoints 
    \begin{equation*}
        -2 \ind(\cdot \in \calX_w)
        \quad \text{and} \quad
        (u + w) \ind(\cdot \in \calX_w)
    \end{equation*}
    has $L_2(\Prob)$-width 
    \begin{equation*}
        (u + w + 2) \Prob(\calX_w)^{1/2} 
        = \Gamma \Prob(\calX_w)^{1/2} \le \Gamma.
    \end{equation*}
    Thus, one bracket suffices whenever $\epsilon \ge \Gamma$. We 
    henceforth assume that $0 < \epsilon < \Gamma$.

    \textbf{Step 1: Reduce the problem to bracketing truncated 
    log-densities.}

    We will use Lemma~\ref{lem:bracketing-entropy-truncated-class} to 
    obtain the desired bracketing entropy bound for $\calG_{u, w}$. We 
    first reduce the problem to bracketing a class of truncated 
    log-densities, to which this lemma applies.

    Define
    \begin{equation*}
        M^* = \max_{x \in [0, 1]} f^*(x), \ \
        \alpha = \log M^* - w - 2, 
        \ \text{ and } \
        \beta = \log M^* + u.
    \end{equation*}
    For each $f \in \calF_{u}$, define
    \begin{equation*}
        \phi_f(x) = \min(\max(\log f(x), \alpha), \beta),
        \quad x \in [0, 1],
    \end{equation*}
    where we use the convention $\log 0 = -\infty$. Also, write 
    $\phi^* := \log f^*$. By the definition of $\calF_u$, 
    \begin{equation*}
        \log f(x) \le \beta, 
        \quad x \in [0, 1],
    \end{equation*}
    while, for every $x \in \calX_w$,
    \begin{equation*}
        \phi^*(x) - 2 \ge \log M^* - w - 2 = \alpha.
    \end{equation*}
    Therefore, for every $x \in \calX_w$,
    \begin{equation*}
        \max(\phi_f(x), \phi^*(x) - 2)
        = \max(\log f(x), \phi^*(x) - 2),
    \end{equation*}
    and hence, 
    \begin{equation*}
        g_f(x) = \max(\phi_f(x), \phi^*(x) - 2) - \phi^*(x),
        \quad x \in \calX_w.
    \end{equation*}

    For each fixed $x \in \calX_w$, the map
    \begin{equation*}
        z \mapsto \max(z, \phi^*(x) - 2) - \phi^*(x)
    \end{equation*}
    is monotonically increasing and $1$-Lipschitz. Thus, applying this 
    map to the endpoints of a bracket for $\phi_f$ produces a bracket 
    for $g_f$ on $\calX_w$, without increasing its pointwise width. 
    Outside $\calX_w$, both endpoints are set equal to zero. 
    Consequently, 
    \begin{equation*}
        N_{[ \ ]}\big(\epsilon, \calG_{u, w}, L_2(\Prob)\big) 
        \le N_{[ \ ]}\big(\epsilon, 
        \{\phi_f: f \in \calF_u\}, L_2(\Prob)\big).
    \end{equation*}
    Hence, the remainder of the proof focuses on bracketing the 
    truncated log-density class $\{\phi_f: f \in \calF_u\}$.

    \textbf{Step 2: Relate conditional $L_2$ norms to Lebesgue norms.}

    Step~1 reduces the problem to bracketing a class of truncated 
    log-densities. There is, however, still a difference between the 
    bracketing bound provided by 
    Lemma~\ref{lem:bracketing-entropy-truncated-class} and the one we 
    need: the former is in $L_r$ with respect to the Lebesgue 
    measure, whereas our target bracketing entropy is in $L_2(\Prob)$. 

    To bridge these two norms, we use the decomposition of $[0, 1]$ 
    provided by Lemma~\ref{lem:conversion-from-lebesgue}. On each of 
    the resulting intervals, we condition $\Prob$ on that interval and 
    compare the corresponding conditional $L_2$ norm with the 
    Lebesgue $L_r$ norm. In the next step, this comparison will allow 
    us to convert the Lebesgue brackets from 
    Lemma~\ref{lem:bracketing-entropy-truncated-class} into conditional 
    $L_2$-brackets on each interval. We will then combine these 
    intervalwise brackets in Step~4.

    Let $J_j$, $L_j$, $\pi_j$, and $\kappa_j$, $j \in \calJ$, be as in 
    Lemma~\ref{lem:conversion-from-lebesgue}. For each $j$, define
    \begin{equation*}
        \Prob_j(A) = \frac{\Prob(A \cap J_j)}{\pi_j}
    \end{equation*}
    for measurable sets $A \subseteq [0, 1]$. Then, $\Prob_j$ is the 
    conditional distribution of $\Prob$ given $J_j$, with density 
    \begin{equation*}
        v_j(x) = \frac{f^*(x)}{\pi_j} \ind(x \in J_j).
    \end{equation*}
    By \eqref{eq:bound-on-f-star-on-interval},
    \begin{equation*}
        0 \le v_j(x) \le \frac{\kappa_j}{L_j}, 
        \quad x \in J_j.
    \end{equation*}
    We claim that, for every $r \ge 2$ and every measurable function $h$ 
    on $J_j$, 
    \begin{equation}\label{eq:norm-conversion}
        \|h\|_{L_2(\Prob_j)} 
        \le \|h\|_{L_r(J_j)} \Big(\frac{\kappa_j}{L_j}\Big)^{1/r},
    \end{equation}
    where $L_r(J_j)$ denotes the $L_r$ norm on $J_j$ with respect to 
    the Lebesgue measure. For $r = 2$, this follows directly from the 
    bound on $v_j$. For $r > 2$, H\"older inequality gives
    \begin{equation*}
        \int_{J_j} |h(x)|^2 v_j(x) \, dx 
        \le \Big(\int_{J_j} |h(x)|^r \, dx\Big)^{2/r} 
        \Big(\int_{J_j} v_j^{r/(r - 2)}(x) \, dx\Big)^{(r - 2)/r}.
    \end{equation*}
    Since $v_j \le \kappa_j/L_j$, 
    \begin{equation*}
        \int_{J_j} v_j^{r/(r - 2)}(x) \, dx 
        \le \Big(\frac{\kappa_j}{L_j}\Big)^{2/(r - 2)} 
        \int_{J_j} v_j(x) \, dx 
        = \Big(\frac{\kappa_j}{L_j}\Big)^{2/(r - 2)}.
    \end{equation*}
    Consequently, 
    \begin{equation*}
        \int_{J_j} |h(x)|^2 v_j(x) \, dx 
        \le \Big(\int_{J_j} |h(x)|^r \, dx\Big)^{2/r}  
        \Big(\frac{\kappa_j}{L_j}\Big)^{2/r}.
    \end{equation*}
    Taking square roots of both sides proves \eqref{eq:norm-conversion}.

    \textbf{Step 3: Construct brackets on each interval.}

    We now apply Lemma~\ref{lem:bracketing-entropy-truncated-class} on
    each interval $J_j$ and use \eqref{eq:norm-conversion} to convert 
    the resulting Lebesgue $L_r$-brackets into conditional 
    $L_2$-brackets. The choice of $r$ will be optimized to minimize the 
    resulting bracketing entropy bound.

    Fix $j \in \calJ$ and $0 < \eta < \Gamma$. By 
    Proposition~\ref{prop:alternative-charac-fnlc}, for every 
    $f \in \calF_u$, on its support, its log-density admits a 
    representation, 
    \begin{equation*}
        \log f = p + q,
    \end{equation*}
    where $p$ is continuous (in the extended-real sense) and concave, is 
    finite on $\interior(\supp(f))$, and may take the value $-\infty$ 
    at either endpoint of $\supp(f)$, while $q$ is continuous and 
    convex, with $\essV(q'; \interior(\supp(f))) \le V$. Restricting 
    this representation to $\supp(f) \cap \bar{J}_j$ shows that
    \begin{equation*}
        \phi_f|_{\bar{J}_j} \in \calH(\bar{J}_j; \alpha, \beta, V).
    \end{equation*}

    For $r \ge 2$, set
    \begin{equation*}
        \delta_r = \eta \Big(\frac{L_j}{\kappa_j}\Big)^{1/r}.
    \end{equation*}
    Since $\kappa_j \ge 1$ and 
    $\eta < \Gamma$, we have $\delta_r < \Gamma L_j^{1/r}$. We can 
    therefore apply Lemma~\ref{lem:bracketing-entropy-truncated-class}, 
    with $J = \bar{J}_j$, to construct $L_r(\bar{J}_j)$-brackets for 
    $\calH(\bar{J}_j; \alpha, \beta, V)$ of width $\delta_r$. By 
    \eqref{eq:norm-conversion}, upon restriction to $J_j$, the resulting 
    brackets have $L_2(\Prob_j)$-width at most 
    \begin{equation*}
        \delta_r \Big(\frac{\kappa_j}{L_j}\Big)^{1/r} = \eta.
    \end{equation*}
    Moreover, their log-cardinality is bounded by
    \begin{equation*}
        Cr \Big(\frac{(\Gamma + VL_j/4) L_j^{1/r}}{\delta_r}\Big)^{1/2}
        = C r \kappa_j^{1/(2r)} 
        \Big(\frac{\Gamma + VL_j/4}{\eta}\Big)^{1/2}.
    \end{equation*}

    It remains to choose $r$. The preceding bound contains the factor 
    $r \kappa_j^{1/(2r)}$, where increasing $r$ enlarges the first 
    factor but decreases the second. We therefore choose $r$ to balance 
    these two effects:
    \begin{equation*}
        r = r_j := \max \! \Big(2, \frac{1}{2}\log \kappa_j\Big).
    \end{equation*}
    This choice minimizes $r \kappa_j^{1/(2r)}$ over $r \ge 2$. 
    Moreover, 
    \begin{equation*}
        r_j \kappa_j^{1/(2r_j)} \lesssim 1 + \log \kappa_j.
    \end{equation*}
    Since 
    \begin{equation*}
        \kappa_j \lesssim 1 + V
    \end{equation*}
    it follows that
    \begin{equation*}
        r_j \kappa_j^{1/(2r_j)} 
        \lesssim \log(e + V).
    \end{equation*}
    Also, since $L_j \le 1$, 
    \begin{equation*}
        \Gamma + \frac{VL_j}{4} \le \Gamma + \frac{V}{4}.
    \end{equation*}
    Therefore, if $H_j(\eta)$ denotes the logarithm of the 
    $L_2(\Prob_j)$-bracketing number of 
    \begin{equation*}
        \{\phi_f|_{\bar{J}_j}: f \in \calF_u\},
    \end{equation*}
    then
    \begin{equation}\label{eq:log-cardinality-of-conditional-bracket}
        H_j(\eta) \lesssim
       \Big(\frac{\Gamma + V/4}{\eta}\Big)^{1/2} \log(e + V),
        \quad 0 < \eta < \Gamma.
    \end{equation}
    For $\eta \ge \Gamma$, the constant bracket $[\alpha, \beta]$ 
    has $L_2(\Prob_j)$-width at most $\Gamma$, so one bracket suffices, 
    and $H_j(\eta) = 0$.

    \textbf{Step 4: Combine the conditional brackets.}

    As a last step, we combine the intervalwise conditional 
    $L_2(\Prob_j)$-brackets into a global $L_2(\Prob)$-bracketing family 
    on $[0, 1]$. The intervalwise entropy bound in 
    \eqref{eq:log-cardinality-of-conditional-bracket} is proportional to 
    $\eta^{-1/2}$, while the squared $L_2(\Prob)$-width of the combined 
    bracket is the weighted sum of the squared conditional widths. We 
    therefore choose the intervalwise widths to balance these two 
    quantities.

    Set
    \begin{equation*}
        \eta_j = \frac{\epsilon}{\sqrt{S}} \pi_j^{-2/5},
        \quad j \in \calJ,
    \end{equation*}
    where 
    \begin{equation*}
        S = \sum_{j \in \calJ} \pi_j^{1/5}.
    \end{equation*}
    By \eqref{eq:condition-on-pi-j}, $S \lesssim 1$. Moreover, by 
    construction,
    \begin{equation*}
        \sum_{j \in \calJ} \pi_j \eta_j^2 = \epsilon^2
        \quad \text{and} \quad
        \sum_{j \in \calJ} \eta_j^{-1/2} 
        = \epsilon^{-1/2} S^{5/4}.
    \end{equation*}
    For each $j \in \calJ$, if $\eta_j < \Gamma$, take an 
    $L_2(\Prob_j)$-bracketing family of 
    \begin{equation*}
        \{\phi_f|_{\bar{J}_j}: f \in \calF_u\}
    \end{equation*}
    of width at most $\eta_j$, as constructed in the previous step. If 
    $\eta_j \ge \Gamma$, take the single bracket $[\alpha, \beta]$. 
    Although $\calJ$ may be countably infinite, only finitely many 
    intervals require a nontrivial bracketing family. Indeed, if 
    $\eta_j < \Gamma$, then
    \begin{equation*}
        \pi_j > \Big(\frac{\epsilon}{\Gamma \sqrt{S}}\Big)^{5/2}.
    \end{equation*}
    Since $\sum_{j \in \calJ} \pi_j = 1$, this can hold for only 
    finitely many $j$. Thus, 
    \begin{equation*}
        \calJ_{\epsilon} := \{j \in \calJ: \eta_j < \Gamma\}
    \end{equation*}
    is finite. We combine the selected brackets across the pairwise 
    disjoint intervals $J_j$, $j \in \calJ$. On the at most countable set 
    \begin{equation*}
        [0, 1] \setminus \bigcup_{j \in \calJ} J_j,
    \end{equation*}
    we use the bracket $[\alpha, \beta]$. Since 
    $\phi_f \in [\alpha, \beta]$ everywhere, this guarantees pointwise 
    containment on all of $[0, 1]$. Moreover, the at most countable 
    complement has $\Prob$-measure zero and therefore contributes 
    nothing to the $L_2(\Prob)$-width. 

    If $[l, h]$ is any bracket assembled in this way, then
    \begin{equation*}
        \|h - l\|_{L_2(\Prob)}^2 
        = \sum_{j \in \calJ} \pi_j \|h - l\|_{L_2(\Prob_j)}^2
        \le \sum_{j \in \calJ} \pi_j (\min(\eta_j, \Gamma))^2 
        \le \epsilon^2.
    \end{equation*}
    Thus, the assembled brackets have $L_2(\Prob)$-width at most 
    $\epsilon$. Since only finitely many indices in $\calJ_{\epsilon}$ 
    require nontrivial choices, the assembled bracketing family is 
    finite, and its log-cardinality is 
    \begin{equation*}
        \sum_{j \in \calJ_{\epsilon}} H_j(\eta_j).
    \end{equation*} 
    By \eqref{eq:log-cardinality-of-conditional-bracket}, 
    \begingroup
    \allowdisplaybreaks
    \begin{align*}
        \sum_{j \in \calJ_{\epsilon}} H_j(\eta_j) 
        &\lesssim \Big(\Gamma + \frac{V}{4}\Big)^{1/2} 
        \log(e + V) \sum_{j \in \calJ_{\epsilon}} \eta_j^{-1/2} 
        \le \Big(\Gamma + \frac{V}{4}\Big)^{1/2} 
        \log(e + V) \sum_{j \in \calJ} \eta_j^{-1/2} \\
        &= \Big(\Gamma + \frac{V}{4}\Big)^{1/2} \log(e + V)
        \cdot \epsilon^{-1/2} S^{5/4} 
        \lesssim \Big(\frac{\Gamma + V/4}{\epsilon}\Big)^{1/2} 
        \log(e + V),
    \end{align*}
    \endgroup
    where the last inequality uses $S \lesssim 1$. 

    We have constructed $L_2(\Prob)$-brackets for 
    \begin{equation*}
        \{\phi_f: f \in \calF_u\}
    \end{equation*}
    with the desired width and cardinality. Applying the transformation 
    from Step~1 then yields
    \begin{equation*}
        \log N_{[ \ ]}\big(\epsilon, \calG_{u, w}, L_2(\Prob)\big)
        \lesssim \Big(\frac{\Gamma + V/4}{\epsilon}\Big)^{1/2} 
        \log(e + V),
    \end{equation*}
    which completes the proof.
\end{proof}

\subsubsection{Proof of Lemma~\ref{lem:coarse-uncensored-likelihood}}
\label{pf:coarse-uncensored-likelihood}
\begin{proof}[Proof of Lemma~\ref{lem:coarse-uncensored-likelihood}]
    Fix $f \in \Fnlc$ with $\compl(f) \le V$. If $f(X_i) = 0$ for some 
    $i$, then 
    \begin{equation*}
        \Prob_n \log \frac{f}{f^*} = -\infty,
    \end{equation*}
    so there is nothing to prove. We therefore assume that $f(X_i) > 0$ 
    for every $i = 1, \dots, n$. Applying 
    Lemma~\ref{lem:high-prob-event-key-ingred-2} with $\phi = \log f$ 
    and $(a, b) = (X_i, X_{i + 1})$, for $i = 1, \dots, n - 1$, gives
    \begin{equation*}
        \int_{X_i}^{X_{i + 1}} f(x) \, dx 
        \ge \frac{(X_{i + 1} - X_i) 
        \exp((\log f(X_i) + \log f(X_{i + 1})) / 2)}{2(1 
        + V(X_{i + 1} - X_i))}.
    \end{equation*}
    Taking logarithms and rearranging yields
    \begin{equation*}
        \frac{1}{2}\big(\log f(X_i) + \log f(X_{i + 1})\big) 
        \le \log \! \big(2(1 + V(X_{i + 1} - X_i))\big)
        - \log(X_{i + 1} - X_i) 
        + \log \int_{X_i}^{X_{i + 1}} f(x) \, dx.
    \end{equation*}
    Since $X_{i + 1} - X_i \le 1$ and the integral is at most $1$,
    \begin{equation}
        \label{eq:key-inequality-for-coarse-uncensored-likelihood}
        \frac{1}{2}\big(\log f(X_i) + \log f(X_{i + 1})\big) 
        \le \log(2(1 + V)) - \log(X_{i + 1} - X_i).
    \end{equation}
    Applying the same argument with $(a, b) = (X_1, X_n)$ gives
    \begin{equation*}
        \frac{1}{2}\big(\log f(X_1) + \log f(X_{n})\big) 
        \le \log(2(1 + V)) - \log(X_{n} - X_1) 
        \le \log(2(1 + V)) 
        - \frac{1}{n - 1} \sum_{i = 1}^{n - 1} \log(X_{i + 1} - X_i).
    \end{equation*}
    Adding this inequality to the preceding inequality summed over 
    $i = 1, \dots, n - 1$, we obtain
    \begin{equation*}
        \sum_{i = 1}^{n} \log f(X_i) \le n \log(2(1 + V)) 
        - \frac{n}{n - 1} \sum_{i = 1}^{n - 1} 
        \log(X_{i + 1} - X_i).
    \end{equation*}
    Therefore,
    \begin{equation*}
        \Prob_n \log \frac{f}{f^*} \le \log(2(1 + V)) 
        - \frac{1}{n - 1} \sum_{i = 1}^{n - 1} \log(X_{i + 1} - X_i)
        - \frac{1}{n} \sum_{i = 1}^{n} \log f^*(X_i).
    \end{equation*}

    Write
    \begin{equation*}
        M^* = \max_{x \in [0, 1]} f^*(x),
    \end{equation*}
    and define
    \begin{equation*}
        H_i = \log\frac{M^*}{f^*(X_i)},
        \quad i = 1, \dots, n.
    \end{equation*}
    Recall that $F^*$ denotes the cumulative distribution function of 
    $f^*$ and that $U_i = F^*(X_i)$, $i = 1, \dots, n$. Since 
    $f^*(x) \le M^*$ for every $x \in [0, 1]$, 
    \begin{equation*}
        |U_{i + 1} - U_{i}| \le M^* |X_{i + 1} - X_{i}|,
        \quad i = 1, \dots, n - 1.
    \end{equation*}
    Substituting these bounds into the preceding inequality gives
    \begin{equation*}
        \Prob_n \log \frac{f}{f^*} \le \log(2(1 + V)) 
        - \frac{1}{n - 1} \sum_{i = 1}^{n - 1} \log(U_{i + 1} - U_i)
        + \frac{1}{n} \sum_{i = 1}^{n} H_i.
    \end{equation*}
    Define $Y_n$ as the right-hand side. Since 
    $U_{i + 1} - U_i \le 1$ and $H_i \ge 0$, we have $Y_n \ge 0$.

    Since $U_1, \dots, U_n$ are the order statistics of $n$ i.i.d. 
    $\unif(0, 1)$ random variables,
    \begin{equation*}
        U_{i + 1} - U_i \sim \betadist(1, n),
        \quad i = 1, \dots, n - 1.
    \end{equation*}
    Let $B \sim \betadist(1, n)$. Then, for every $u \ge 0$,
    \begin{equation*}
        \Prob(-\log B > u) = 1 - (1 - e^{-u})^n 
        \le \min(1, n e^{-u}).
    \end{equation*}
    Therefore, 
    \begin{equation*}
        \E[\log^2 B] = \int_{0}^{\infty} 2u \Prob(-\log B > u) \, du
        \le \int_{0}^{\log(en)} 2u \, du 
        + \int_{\log(en)}^{\infty} 2u ne^{-u} \, du
        \lesssim \log^2(en),
    \end{equation*}
    which gives
    \begin{equation*}
        \|\log(U_{i + 1} - U_i)\|_2 \lesssim \log(en),
        \quad i = 1, \dots, n - 1.
    \end{equation*}

    To bound the final term in $Y_n$, let 
    $\widetilde{X}_1, \dots, \widetilde{X}_n$ denote the original 
    unordered i.i.d. samples from $f^*$, and define
    \begin{equation*}
        \widetilde{H}_i = \log\frac{M^*}{f^*(\widetilde{X}_i)}.
    \end{equation*}
    Since $X_1, \dots, X_n$ are obtained by sorting 
    $\widetilde{X}_1, \dots, \widetilde{X}_n$,
    \begin{equation*}
        \frac{1}{n} \sum_{i = 1}^{n} \widetilde{H}_i 
        = \frac{1}{n} \sum_{i = 1}^{n} H_i.
    \end{equation*}
    By Lemma~\ref{lem:high-prob-event-key-ingred}, for every 
    $u \ge 0$, 
    \begin{equation*}
        \Prob(\widetilde{H}_i > u) \le e^{-u} + \sqrt{V} e^{-u/2}.
    \end{equation*}
    Hence,
    \begin{equation*}
        \E[\widetilde{H}_i^2] 
        = \int_0^{\infty} 2u \Prob(\widetilde{H}_i > u) \, du
        \le \int_0^{2\log(e + V)} 2u \, du
        + \int_{2\log(e + V)}^{\infty} 2u e^{-u} \, du
        + \int_{2\log(e + V)}^{\infty} 2\sqrt{V} u e^{-u/2}\, du.
    \end{equation*}
    The first integral is 
    \begin{equation*}
        4\log^2(e + V),
    \end{equation*}
    while the second integral is bounded by a universal constant. 
    Moreover, for $u \ge 2\log(e + V)$, we have
    \begin{equation*}
        \sqrt{V} e^{-u/4} \le \frac{\sqrt{V}}{\sqrt{e + V}} \le 1.
    \end{equation*}
    Therefore,
    \begin{equation*}
        2\sqrt{V} u e^{-u/2} \le 2u e^{-u/4},
    \end{equation*}
    and thus, the third integral is also bounded by a universal 
    constant. It follows that
    \begin{equation*}
        \E[\widetilde{H}_i^2] \lesssim \log^2 (e + V).
    \end{equation*}
    Finally, by Minkowski's inequality,
    \begin{equation*}
        \|Y_n\|_2 \le \log(2(1 + V)) 
        + \frac{1}{n - 1} \sum_{i = 1}^{n - 1} 
        \|\log(U_{i + 1} - U_i)\|_2
        + \frac{1}{n} \sum_{i = 1}^{n} \|\widetilde{H}_i\|_2
        \lesssim \log(e + V) + \log(en).
    \end{equation*}
    This proves the desired bound.
\end{proof}

\subsection{Proofs of Results in Appendix~\ref{pf:bracketing-entropy-bound}}
\label{pf:bracketing-entropy-bound-auxiliary}
\subsubsection{Proof of Lemma~\ref{lem:bracketing-entropy-truncated-class}}
The main building block in the proof of 
Lemma~\ref{lem:bracketing-entropy-truncated-class} is the following 
result, which provides a bracketing entropy bound for the class of 
bounded convex or concave functions on a compact interval. Its proof is 
deferred until after that of 
Lemma~\ref{lem:bracketing-entropy-truncated-class}.

\begin{lemma}\label{lem:bracketing-entropy-bounded-class}
    Let $J$ be a compact interval of length $L$. For $a_0 \in \R$ and 
    $A > 0$, let $\calC(J; a_0, A)$ denote either the class of convex 
    functions from $J$ to $[a_0, a_0 + A]$ or the class of concave 
    functions from $J$ to $[a_0, a_0 + A]$. Then, for every 
    $1 \le r < \infty$ and $0 < \delta < AL^{1/r}$, 
    \begin{equation*}
        \log N_{[ \ ]}\big(\delta, \calC(J; a_0, A), L_r\big)
        \le C r \Big(\frac{A L^{1/r}}{\delta}\Big)^{1/2},
    \end{equation*}
    where $C > 0$ is a universal constant. For $\delta \ge AL^{1/r}$, 
    one bracket suffices to cover $\calC(J; a_0, A)$.
\end{lemma}

\begin{proof}[Proof of Lemma~\ref{lem:bracketing-entropy-truncated-class}]
    For the case $\delta \ge \Gamma L^{1/r}$, the constant bracket 
    $[\alpha, \beta]$ suffices, because it contains every element of 
    $\calH(J; \alpha, \beta, V)$ and has $L_r$-width $\Gamma L^{1/r}$. 
    We henceforth assume that $0 < \delta < \Gamma L^{1/r}$.

    \textbf{Step 1: Normalize the convex part and identify an active 
    interval.}

    The essential variation constraint on the derivative of the convex 
    part controls how much its slope can vary, but does not control its 
    affine component. We therefore first remove this arbitrary affine 
    component by subtracting the chord from the convex part. The 
    resulting normalized convex function has a range that can be 
    uniformly controlled in terms of $V$ and $L$. We then exploit the 
    truncation to localize the problem to an interval on which the 
    remaining concave part can also be uniformly bounded.
    
    Let $s < t$, and let $q_0$ be continuous and convex on $[s, t]$ 
    with $\essV(q'_0; (s, t)) \le V$. As in the proof of 
    Lemma~\ref{lem:high-prob-event-key-ingred-2}, define the chord of 
    $q_0$ by 
    \begin{equation*}
        \ch(q_0)(x) = q_0(s) + \frac{q_0(t) - q_0(s)}{t - s} (x - s),
        \quad x \in [s, t].
    \end{equation*}
    For $s < x < t$, convexity of $q_0$ and the bound on the essential 
    variation of $q'_0$ give
    \begin{equation*}
        \ch(q_0)(x) - q_0(x) 
        = \frac{(x - s)(t - x)}{t - s} 
        \Big(\frac{q_0(t) - q_0(x)}{t - x} 
        - \frac{q_0(x) - q_0(s)}{x - s}\Big)  
        \le V \frac{(x - s)(t - x)}{t - s} 
        \le \frac{V(t - s)}{4}.
    \end{equation*}
    The same bound holds at $s$ and $t$, where the chord and $q_0$ agree. 
    Since a convex function lies below its chord, the normalized convex 
    function
    \begin{equation*}
        q := q_0 - \ch(q_0)
    \end{equation*}
    satisfies
    \begin{equation*}
        -\frac{V(t - s)}{4} \le q \le 0.
    \end{equation*}
    Moreover, since $q_0$ is convex and continuous on $[s, t]$, the 
    slope of its chord lies between the essential infimum and supremum 
    of $q'_0$ on $(s, t)$. Since $\essV(q'_0; (s, t)) \le V$, the 
    difference between these two extreme slopes is at most $V$. Hence,
    \begin{equation*}
        |q'(x)| = \Big|q_0'(x) - \frac{q_0(t) - q_0(s)}{t - s}\Big| \le V
    \end{equation*}
    for almost every $x \in (s, t)$. Thus, $q$ is $V$-Lipschitz. Although 
    this Lipschitz property is not needed in the present proof, it will 
    be used, together with the range bound above, in the proof of 
    Lemma~\ref{lem:conversion-from-lebesgue}.

    Now, fix an element of $\calH(J; \alpha, \beta, V)$, and suppose that 
    it admits a representation as in \eqref{eq:truncated-function-class}. 
    If $K = \emptyset$, then it is identically equal to $\alpha$ and is 
    therefore covered by the exact bracket $[\alpha, \alpha]$. We 
    henceforth assume that $K \neq \emptyset$. If $K$ is nondegenerate, 
    subtract $\alpha$ from $\phi$, subtract the chord of the convex part 
    from that convex part, and transfer the same affine function to the 
    concave part. If $K$ is a singleton, take the normalized convex part 
    to be identically zero. By the normalization argument above, in 
    either case, after relabelling the resulting functions as $p$ and 
    $q$, we can write
    \begin{equation*}
        \phi - \alpha = p + q 
        \quad \text{on} \ K,
    \end{equation*} 
    where $p$ is continuous (in the extended-real sense) and concave, 
    while $q$ is continuous and convex and satisfies
    \begin{equation*}
        -W \le q \le 0, 
        \quad \text{where } W = \frac{V L}{4}.
    \end{equation*}

    Define 
    \begin{equation*}
        A = \{x \in K : p(x) \ge 0\}.
    \end{equation*}
    Since $p$ is concave and continuous, $A$ is a compact interval, 
    possibly empty or a singleton. Notice in particular that any 
    endpoint of $K$ at which $p = - \infty$ is automatically excluded 
    from $A$, so $p$ is finite on $A$. Outside $A$, the shifted truncated 
    function 
    \begin{equation*}
        \psi := \min(\max(\phi - \alpha, 0), \Gamma)
    \end{equation*}
    is identically zero. Indeed, outside $K$, we have $\phi = -\infty$, 
    while on $K \setminus A$, 
    \begin{equation*}
        \phi - \alpha = p + q < 0,
    \end{equation*}
    since $p < 0$ and $q \le 0$. On $A$, define
    \begin{equation*} 
        \bar{p} = \min(p, \Gamma + W).
    \end{equation*}
    Then, $\bar{p}$ is continuous, concave, and 
    \begin{equation*}
        0 \le \bar{p} \le \Gamma + W.
    \end{equation*}
    Moreover, 
    \begin{equation*}
        \psi = \ind(\cdot \in A) \min(\max(\bar{p} + q, 0), \Gamma),
    \end{equation*}
    where the right-hand side is zero outside $A$. To verify this 
    identity, first note that if $p > \Gamma + W$, then, since 
    $q \ge -W$, 
    \begin{equation*}
        p + q > \Gamma 
        \quad \text{and} \quad
        (\Gamma + W) + q \ge \Gamma.
    \end{equation*}
    On the other hand, if $0 \le p \le \Gamma + W$, then $\bar{p} = p$. 
    Thus, the identity holds in both cases.

    \textbf{Step 2: Localize the active interval.}

    If the interval $A$ were known, the problem would be much simpler. On 
    $A$, the shifted truncated function $\psi$ is obtained by truncating 
    the sum of bounded concave and bounded convex functions, so 
    Lemma~\ref{lem:bracketing-entropy-bounded-class} can be applied 
    to each part separately. The remaining difficulty is that $A$ is 
    unknown. We therefore first localize its two endpoints on a fine 
    grid, incurring only a small $L_r$-error on the resulting boundary 
    region, and then bracket the bounded concave and convex parts on an 
    inner interval contained in $A$.

    If $A = \emptyset$, then the shifted truncated function $\psi$ is 
    identically zero and is therefore covered by the exact bracket 
    $[0, 0]$, which corresponds to $[\alpha, \alpha]$ for the original 
    truncated function. We henceforth assume that $A$ is nonempty. Write 
    $J = [a, b]$, and set
    \begin{equation*}
        R_0 = \frac{\Gamma L^{1/r}}{\delta} > 1, \ \ 
        m = \lceil 4 R_0^r \rceil, 
        \ \text{ and } \ 
        h = \frac{L}{m}.
    \end{equation*}
    Let 
    \begin{equation*}
        t_i = a + i h, 
        \quad i = 0, \dots, m.
    \end{equation*}
    To avoid ambiguity at grid points, partition $J$ into the cells 
    \begin{equation*}
        [t_i, t_{i + 1}), \quad i = 0, \dots, m - 2,
    \end{equation*}
    together with the last cell $[t_{m - 1}, t_m]$. Suppose that the 
    cells containing the left and right endpoints of $A$ have indices 
    $i$ and $j$, respectively. Then, $i \le j$. Define 
    \begin{equation*}
        A_{\text{out}} = [t_i, t_{j + 1}]
    \end{equation*}
    and 
    \begin{equation*}
        A_{\text{in}} = 
        \begin{cases}
            (t_{i + 1}, t_j), & \text{if } j \ge i + 2, \\
            \emptyset, & \text{if } j \le i + 1.
        \end{cases}
    \end{equation*}
    By construction, 
    \begin{equation*}
        A_{\text{in}} \subseteq A \subseteq A_{\text{out}}
        \quad \text{and} \quad
        |A_{\text{out}} \setminus A_{\text{in}}| \le 2h.
    \end{equation*}

    On $A_{\text{in}}$, where membership in $A$ is guaranteed, we will 
    bracket the bounded concave and convex parts separately. On the 
    boundary region $A_{\text{out}} \setminus A_{\text{in}}$, we 
    instead use the full bracket $[0, \Gamma]$. Since
    \begin{equation*}
        m \ge 4 R_0^r = \frac{4 \Gamma^r L}{\delta^r},
    \end{equation*}
    we have
    \begin{equation*}
        \Gamma^r |A_{\text{out}} \setminus A_{\text{in}}| 
        \le 2 \Gamma^r h \le \frac{\delta^r}{2}.
    \end{equation*}
    Thus, the uncertainty in the location of $A$ contributes at most 
    $\delta^r/2$ to the $r^{\text{th}}$ power of the $L_r$-width.

    \textbf{Step 3: Construct brackets on the inner interval.} 

    Suppose first that $A_{\text{in}}$ is nonempty, and set
    \begin{equation*}
        d = \delta 2^{-1/r},
    \end{equation*}
    so that $d^r = \delta^r/2$. Recall that, on $A$,
    \begin{equation*}
        0 \le \bar{p} \le \Gamma + W
        \quad \text{and} \quad
        -W \le q \le 0.
    \end{equation*}
    Moreover, since
    \begin{equation*}
        \bar{A}_{\text{in}} \subseteq A,
    \end{equation*}
    both $\bar{p}$ and $q$ are finite and continuous on the compact 
    interval $\bar{A}_{\text{in}}$.

    When $W > 0$, set 
    \begin{equation*}
        \delta_1 
        = \frac{(\Gamma + W)^{1/3}}{(\Gamma + W)^{1/3} + W^{1/3}} 
        \cdot d
        \quad \text{and} \quad
        \delta_2 
        = \frac{W^{1/3}}{(\Gamma + W)^{1/3} + W^{1/3}} \cdot d.
    \end{equation*}
    Then, $\delta_1 + \delta_2 = d$. We apply 
    Lemma~\ref{lem:bracketing-entropy-bounded-class} to $\bar{p}$ on 
    $\bar{A}_{\text{in}}$ with $L_r$-width $\delta_1$, and to $q$ on 
    the same interval with $L_r$-width $\delta_2$. When $W = 0$, we have 
    $q \equiv 0$, so we use the exact bracket $[0, 0]$ for $q$ and set 
    $\delta_1 = d$ and $\delta_2 = 0$.

    Let $[p_L, p_U]$ and $[q_L, q_U]$ denote the resulting brackets for 
    $\bar{p}$ and $q$, respectively. Adding the lower endpoints and the 
    upper endpoints gives the bracket
    \begin{equation*}
        [p_L + q_L, p_U + q_U]
    \end{equation*}
    for $\bar{p} + q$ on $\bar{A}_{\text{in}}$. We then apply the 
    truncation map
    \begin{equation*}
        T(z) = \min(\max(z, 0), \Gamma)
    \end{equation*}
    to both endpoints. Since $T$ is nondecreasing and $1$-Lipschitz, the 
    resulting bracket contains 
    \begin{equation*}
        T(\bar{p} + q) = \min(\max(\bar{p} + q, 0), \Gamma) = \psi
    \end{equation*}
    and has $L_r$-width at most
    \begin{equation*}
        \delta_1 + \delta_2 = d
    \end{equation*}
    on $A_{\text{in}}$.

    On $A_{\text{out}} \setminus A_{\text{in}}$, we use the 
    full bracket $[0, \Gamma]$, and outside $A_{\text{out}}$, we use the 
    exact bracket $[0, 0]$. Since $A_{\text{in}}$ and 
    $A_{\text{out}} \setminus A_{\text{in}}$ are disjoint, the 
    $r^{\text{th}}$-power of the $L_r$-width of the assembled bracket is 
    at most 
    \begin{equation*}
        d^r + \Gamma^r |A_{\text{out}} \setminus A_{\text{in}}| 
        \le \frac{\delta^r}{2} + \frac{\delta^r}{2} = \delta^r.
    \end{equation*}
    Thus, the assembled bracket has $L_r$-width at most $\delta$.

    If $A_{\text{in}} = \emptyset$, no brackets are needed for 
    $A_{\text{in}}$. We simply use the full bracket $[0, \Gamma]$ 
    on $A_{\text{out}}$ and $[0, 0]$ outside $A_{\text{out}}$. Since, 
    in this case,
    \begin{equation*}
        |A_{\text{out}}| 
        = |A_{\text{out}} \setminus A_{\text{in}}| \le 2h,
    \end{equation*}
    the same bound on the $L_r$-width holds.

    \textbf{Step 4: Bound the number of brackets.}

    It remains to bound the number of brackets constructed above. For 
    each fixed pair of grid cells containing the two endpoints of $A$, 
    the bracketing families for the bounded concave and convex parts are
    combined by taking their product. The resulting families are then 
    combined over all possible locations of the endpoints of $A$ by 
    taking their union.

    Set
    \begin{equation*}
        R = \frac{(\Gamma + W)L^{1/r}}{\delta}.
    \end{equation*}
    By definition, $R \ge R_0 > 1$. 
    
    First, fix a pair of grid cells determining $A_{\text{in}}$ and 
    $A_{\text{out}}$, and suppose that $A_{\text{in}}$ is nonempty. By 
    Lemma~\ref{lem:bracketing-entropy-bounded-class}, when $W > 0$, the 
    log-cardinality of the product bracketing family for $\bar p$ and 
    $q$ is at most
    \begin{equation*}
        C r |\bar A_{\text{in}}|^{1/(2r)}
        \Big(\sqrt{\frac{\Gamma + W}{\delta_1}}
        + \sqrt{\frac{W}{\delta_2}}\Big).
    \end{equation*}
    Since $|\bar A_{\text{in}}| \le L$, this is bounded by
    \begin{equation*}
        C r L^{1/(2r)} \Big(\sqrt{\frac{\Gamma + W}{\delta_1}}
        + \sqrt{\frac{W}{\delta_2}}\Big)
        = C r 2^{1/(2r)}
        \frac{L^{1/(2r)}}{\sqrt{\delta}} 
        \big((\Gamma + W)^{1/3} + W^{1/3}\big)^{3/2} 
        \lesssim r \Big(\frac{(\Gamma + W)L^{1/r}}{\delta}\Big)^{1/2}
        = r \sqrt{R},
    \end{equation*}
    where the inequality uses $W \le \Gamma + W$ and 
    $2^{1/(2r)} \lesssim 1$. The particular choice of $\delta_1$ 
    and $\delta_2$ in Step~3 minimizes
    \begin{equation*}
        \sqrt{\frac{\Gamma + W}{\delta_1}}
        + \sqrt{\frac{W}{\delta_2}}
        \quad \text{subject to } \
        \delta_1 + \delta_2 = d.
    \end{equation*}
    The same bound holds when $W = 0$, after omitting the contribution 
    from $q$. If $A_{\text{in}} = \emptyset$, only one bracket is used 
    for the corresponding pair of grid cells, so the same bound holds 
    trivially. 
    
    We now combine these families over all possible locations of $A$. 
    There are $m$ grid cells, and hence at most
    \begin{equation*}
        \frac{m(m + 1)}{2}
    \end{equation*}
    possible pairs of endpoint cells for a nonempty $A$. Let $N_{i, j}$ 
    denote the number of brackets in the family corresponding to the 
    endpoint-cell pair $(i, j)$. By the preceding argument,
    \begin{equation*}
        \log N_{i, j} \le C r \sqrt{R}
    \end{equation*}
    for some universal constant $C > 0$, uniformly over all 
    $0 \le i \le j \le m - 1$. Since the global bracketing family is the 
    union of these families, together with the exact bracket for the 
    function identically equal to $\alpha$ (zero before shifting), its 
    cardinality is at most
    \begin{equation*}
        1 + \sum_{0 \le i \le j \le m - 1} N_{i, j}
        \le 1 + \frac{m(m + 1)}{2} \exp(C r \sqrt{R})
        \le \Big(1 + \frac{m(m + 1)}{2}\Big) \exp(C r \sqrt{R}).
    \end{equation*}
    Therefore, its log-cardinality is at most
    \begin{equation*}
        C r \sqrt{R} + \log\!\Big(1 + \frac{m(m + 1)}{2}\Big).
    \end{equation*}

    Since
    \begin{equation*}
        m \le 4R_0^r + 1 
        \quad \text{and} \quad
        R_0 \ge 1,
    \end{equation*}
    we have
    \begin{equation*}
        1 + \frac{m(m + 1)}{2}
        \le 16 R_0^{2r}.
    \end{equation*}
    Hence,
    \begin{equation*}
        \log\!\Big(1 + \frac{m(m + 1)}{2}\Big)
        \le 4\log 2 + 2r \log R_0
        \lesssim r \sqrt{R_0}
        \le r \sqrt{R},
    \end{equation*}
    where we used $\log x \le (2/e)\sqrt{x}$ for $x \ge 1$. It follows 
    that the total log-cardinality of the bracketing family for the 
    shifted class is bounded by 
    \begin{equation*}
        C r \sqrt{R}
        = C r \Big(\frac{(\Gamma + W)L^{1/r}}{\delta}\Big)^{1/2},
    \end{equation*}
    for a universal constant $C > 0$. Translating each bracket 
    endpoint by $\alpha$ gives brackets for the original class without 
    changing their widths and cardinality. Recalling that $W = VL/4$, 
    we therefore obtain
    \begin{equation*}
        \log N_{[ \ ]}\big(\delta, \calH(J; \alpha, \beta, V), L_r\big)
        \le C r \Big(\frac{(\Gamma + VL/4)L^{1/r}}{\delta}\Big)^{1/2}.
    \end{equation*}
    This completes the proof. 
\end{proof}

\begin{proof}[Proof of Lemma~\ref{lem:bracketing-entropy-bounded-class}]
    The conclusion for concave functions follows from that for convex 
    functions by negation. We therefore assume that $\calC$ is the class 
    of convex functions. The case $\delta \ge AL^{1/r}$ is immediate, 
    since the constant bracket $[a_0, a_0 + A]$ has $L_r$-width 
    $AL^{1/r}$. We henceforth assume that $0 < \delta < AL^{1/r}$. It 
    also suffices, by translation and rescaling, to consider the case 
    \begin{equation*}
        J = [0, 1], \ \
        a_0 = 0, 
        \ \text{ and } \ 
        A = 1.
    \end{equation*}
    Indeed, if $J = [b, b + L]$, then the transformation 
    \begin{equation*}
        f \mapsto \widetilde{f}, \quad
        \widetilde{f}(x) = \frac{f(b + L x) - a_0}{A}, 
        \quad x \in [0, 1],
    \end{equation*}
    maps $\calC(J; a_0, A)$ onto $\calC([0, 1]; 0, 1)$, and 
    \begin{equation*}
        \|f_1 - f_2\|_{L_r(J)} 
        = AL^{1/r} \|\widetilde{f}_1 - \widetilde{f}_2\|_{L_r([0, 1])}.
    \end{equation*}
    Thus, setting 
    \begin{equation*}
        \epsilon = \frac{\delta}{AL^{1/r}} \in (0, 1),
    \end{equation*}
    it remains to prove that, for every $1 \le r < \infty$ and 
    $0 < \epsilon < 1$,
    \begin{equation*}
        \log N_{[ \ ]}\big(\epsilon, \calC([0, 1]; 0, 1), L_r\big)
        \le C r \epsilon^{-1/2}.
    \end{equation*}

    We first record a standard entropy bound for a class of convex 
    functions with uniformly bounded slopes. This bound will be 
    applied below after restricting a general bounded convex 
    function to suitable subintervals of $[0, 1]$ and rescaling 
    each subinterval to $[0, 1]$.
    
    Let $\calK$ denote the 
    class of convex functions from $[0, 1]$ to $[0, 1]$ that are 
    $2$-Lipschitz. It is known that 
    \begin{equation*}
        \log N(\zeta, \calK, L_{\infty}) 
        \le C \zeta^{-1/2} 
    \end{equation*}
    for all sufficiently small $\zeta > 0$, where $C > 0$ is a 
    universal constant (see, e.g., 
    \citet[Theorem 3.2]{guntuboyina2013covering} and
    \citet[Theorem 6]{bronshtein1976epsilon}). Since every function 
    in $\calK$ takes values in $[0, 1]$, the $L_{\infty}$-diameter of 
    $\calK$ is at most $1$. Hence, by monotonicity of the covering 
    number and by enlarging $C$ if necessary, the bound extends to all 
    $\zeta > 0$:
    \begin{equation*}
        \log N(\zeta, \calK, L_{\infty}) 
        \le C \zeta^{-1/2},
        \quad \zeta > 0.
    \end{equation*}
    We will use this result in bracketing form. If $\{g_1, \dots, g_M\}$ 
    is an $L_{\infty}$-cover of $\calK$ with radius $\epsilon/2$, then
    \begin{equation*}
        [g_k - \epsilon/2, g_k + \epsilon/2], 
        \quad k = 1, \dots, M,
    \end{equation*}
    form $L_{\infty}$-brackets of width $\epsilon$ covering $\calK$. 
    Therefore,
    \begin{equation*}
        N_{[ \ ]}(\epsilon, \calK, L_{\infty})
        \le N(\epsilon/2, \calK, L_{\infty}),
    \end{equation*}
    and hence, after adjustment of the universal constant $C$,
    \begin{equation}\label{eq:bronshtein-entropy-bound}
        \log N_{[ \ ]}(\epsilon, \calK, L_{\infty})
        \le C \epsilon^{-1/2},
        \quad \epsilon > 0.
    \end{equation}

    The entropy bound \eqref{eq:bronshtein-entropy-bound} applies to 
    convex functions with a uniform Lipschitz bound. A general convex
    function $h: [0, 1] \to [0, 1]$, however, may have arbitrarily 
    steep slopes near $0$ or $1$. We therefore partition $[0, 1]$ into 
    a central interval and a sequence of dyadic subintervals 
    approaching the two endpoints. On each subinterval, convexity 
    provides a Lipschitz bound that becomes uniform after rescaling 
    the interval to $[0, 1]$.

    Indeed, for $0 < x < y < 1$, convexity of $h$ and the fact that 
    $0 \le h \le 1$ imply
    \begin{equation*}
        -\frac{1}{x} \le \frac{h(x) - h(0)}{x} 
        \le \frac{h(y) - h(x)}{y - x}
        \le \frac{h(1) - h(y)}{1 - y} \le \frac{1}{1 - y}.
    \end{equation*}
    In particular, if $x, y \in [1/4, 3/4]$, every secant slope 
    between $x$ and $y$ has absolute value at most $4$. Hence, $h$ is 
    $4$-Lipschitz on $[1/4, 3/4]$. Since this interval has length 
    $1/2$, rescaling it linearly to $[0, 1]$ produces a convex 
    function from $[0, 1]$ to $[0, 1]$ with Lipschitz constant at 
    most $2$, and hence a function belonging to $\calK$.

    Next, for $j \ge 2$, consider the dyadic interval
    \begin{equation*}
        I_j := [2^{-(j + 1)}, 2^{-j}].
    \end{equation*}
    The same secant-slope inequalities show that $h$ is 
    $2^{j + 1}$-Lipschitz on $I_j$. Since $I_j$ has length 
    $2^{-(j + 1)}$, rescaling $I_j$ linearly to $[0, 1]$ gives a 
    convex function with Lipschitz constant at most $1$, and hence 
    again an element of $\calK$. By a similar argument, the same 
    conclusion holds for the reflected interval 
    \begin{equation*}
        1 - I_j := [1 - 2^{-j}, 1 - 2^{-(j + 1)}].
    \end{equation*}
    Thus, after rescaling, the bracketing bound 
    \eqref{eq:bronshtein-entropy-bound} can be applied separately on 
    the central interval $[1/4, 3/4]$, on each dyadic interval $I_j$, 
    and on each reflected interval $1 - I_j$.

    We next choose the bracketing widths on the different intervals. 
    Since the dyadic intervals become shorter as they approach the 
    endpoints $0$ and $1$, we can afford to use progressively wider 
    brackets there without losing control of the global $L_r$-width. We 
    choose the widths so that the contribution to the $r^{\text{th}}$
    power of the global $L_r$-width from intervals at increasing 
    depths still decays geometrically.

    Set 
    \begin{equation*}
        v_0 = \epsilon 3^{-1/r}, \quad
        v_j = v_0 2^{j/(2r)}, 
        \quad j \ge 2,
    \end{equation*}
    and let 
    \begin{equation*}
        N = \max(j \ge 2: v_j \le 1).
    \end{equation*}
    Since $v_2 = \epsilon (2/3)^{1/r} < 1$, this integer is well 
    defined. On the central interval $[1/4, 3/4]$, we use brackets of 
    pointwise width $v_0$. On each pair of dyadic intervals at depth 
    $j$ ($I_j$ and $1 - I_j$), for $j = 2, \dots, N$, we use brackets 
    of pointwise width $v_j$. These brackets are obtained by applying 
    \eqref{eq:bronshtein-entropy-bound} after the rescaling 
    described above and then transforming them back to the 
    original intervals. We do not further subdivide the two remaining 
    intervals adjacent to $0$ and $1$, namely
    \begin{equation*}
        [0, 2^{-(N + 1)}] 
        \quad \text{and} 
        \quad [1 - 2^{-(N + 1)}, 1].
    \end{equation*}
    On these intervals, we simply use the bracket $[0, 1]$. Their total 
    length is $2^{-N}$. By the maximality of $N$,
    \begin{equation*}
        v_{N + 1} = v_0 \cdot 2^{(N + 1)/(2r)} > 1,
    \end{equation*}
    and hence, 
    \begin{equation*}
        2^{-N} < 2v_0^{2r} = \frac{2 \epsilon^{2r}}{9}.
    \end{equation*}
    Combining the local brackets gives pointwise brackets on all of 
    $[0, 1]$. At each shared endpoint, we assign the endpoint to either 
    one of the two adjacent intervals. This choice does not affect the 
    $L_r$-width.

    Let $x \mapsto d(x)$, $x \in [0, 1]$ denote the pointwise width of 
    an assembled bracket. The central interval has length $1/2$, each 
    dyadic interval at depth $j$ has length $2^{-(j + 1)}$, and the 
    two endpoint intervals together have length $2^{-N}$. Therefore, 
    \begin{equation*}
        \int_{0}^{1} d^r(x) \, dx 
        \le \frac{1}{2} v_0^{r} 
        + 2 \sum_{j = 2}^{N} 2^{-(j + 1)} v_j^r + 2^{-N} 
        \le \epsilon^{r} \Big[\frac{1}{3}\Big(\frac{1}{2} 
        + \sum_{j = 2}^{\infty} 2^{-j/2}\Big) + \frac{2}{9}\Big]
        = \frac{13 + 3\sqrt{2}}{18} \epsilon^{r}
        < \epsilon^{r},
    \end{equation*}
    where the second inequality uses $\epsilon^{2r} \le \epsilon^{r}$, 
    since $0 < \epsilon < 1$. Thus, every assembled bracket has 
    $L_r$-width at most $\epsilon$.

    It remains to bound the number of assembled brackets. Since the 
    local brackets can be chosen independently on the different 
    intervals, the total number of assembled brackets is the product 
    of the local bracketing numbers. The two endpoint intervals 
    contribute no additional factor, since a single bracket is used 
    on each of them.

    By \eqref{eq:bronshtein-entropy-bound}, the central interval 
    contributes at most $C v_0^{-1/2}$ to the log-cardinality, while
    each of the two intervals at depth $j$ contributes at most 
    $C v_j^{-1/2}$. Consequently, the log-cardinality of the assembled 
    bracket family is bounded by 
    \begin{equation*}
        Cv_0^{-1/2} \Big(1 + 2 \sum_{j = 2}^{N} 2^{-j/(4r)}\Big) 
        = C \epsilon^{-1/2} 3^{1/(2r)} 
        \Big(1 + 2 \sum_{j = 2}^{N} 2^{-j/(4r)}\Big).
    \end{equation*}
    Since $3^{1/(2r)} \le \sqrt{3}$ and 
    \begin{equation*}
        \sum_{j = 2}^{N} 2^{-j/(4r)} 
        \le \int_{1}^{\infty} 2^{-x/(4r)} \, dx 
        = \frac{4r}{\log 2} 2^{-1/(4r)} 
        \le \frac{4r}{\log 2},
    \end{equation*}
    the log-cardinality is bounded by $C r \epsilon^{-1/2}$, after 
    adjustment of the universal constant $C$. Therefore, 
    \begin{equation*}
        \log N_{[ \ ]}\big(\epsilon, \calC([0, 1]; 0, 1), L_r\big)
        \le C r \epsilon^{-1/2}.
    \end{equation*}
    This completes the proof.
\end{proof}

\subsubsection{Proof of Lemma~\ref{lem:conversion-from-lebesgue}}
\begin{proof}[Proof of Lemma~\ref{lem:conversion-from-lebesgue}]
    Since $f^* \in \Fnlc(V; 0, 1)$, as in the proof of 
    Lemma~\ref{lem:bracketing-entropy-truncated-class}, we can 
    write 
    \begin{equation*}
        \log f^* = p + q
        \quad \text{on } \ [0, 1],
    \end{equation*}
    where $p$ is continuous (in the extended-real sense) and concave, 
    is finite on $(0, 1)$, and may take the value $-\infty$ at either 
    $0$ or $1$, while $q$ is continuous, convex, and $V$-Lipschitz, and 
    satisfies
    \begin{equation*}
        -\frac{V}{4} \le q \le 0.
    \end{equation*}
    Since $p$ is finite on $(0, 1)$ and continuous on $[0, 1]$, it 
    attains a finite maximum. Write
    \begin{equation*}
        p_{\max} = \max_{x \in [0, 1]} p(x)
        \quad \text{and} \quad
        B = \frac{V}{4} + 5 \log 2.
    \end{equation*}
    For each integer $k \ge 0$, define
    \begin{equation*}
        B_k = \big\{x \in [0, 1]: p_{\max} - (k + 1) B < p(x) 
        \le p_{\max} - k B\big\}.
    \end{equation*}
    By construction, the sets $B_k$, $k \ge 0$, are pairwise disjoint, 
    and their union is precisely the set on which $p$ is finite; in 
    particular, their union contains $(0, 1)$. Since $p$ is concave, 
    each of its superlevel sets is an interval, possibly empty or a 
    singleton. Hence, each $B_k$, being the difference of two nested 
    superlevel sets, has at most two interval components.

    Take the interiors of all positive-length interval components of 
    the sets $B_k$, and label them as 
    \begin{equation*}
        \{J_j: j \in \calJ\},
    \end{equation*}
    where $\calJ \subseteq \N$ is at most countable. Since each $B_k$ 
    has at most two interval components and the sets $B_k$, $k \ge 0$, 
    cover $(0, 1)$, the complement
    \begin{equation*}
        [0, 1] \setminus \bigcup_{j \in \calJ} J_j
    \end{equation*} 
    consists only of endpoints of these interval components, singleton 
    components, and possibly the endpoints $0$ and $1$. Hence, it is 
    at most countable. For each $j \in \calJ$, define
    \begin{equation*}
        \pi_j = \Prob(J_j).
    \end{equation*}
    Since $f^*$ is strictly positive on $(0, 1)$, $\pi_j > 0$. Moreover, 
    since $\Prob$ is absolutely continuous with respect to the Lebesgue 
    measure, the at most countable complement above has $\Prob$-measure 
    zero. Therefore, 
    \begin{equation*}
        \sum_{j \in \calJ} \pi_j = 1.
    \end{equation*}

    To prove \eqref{eq:condition-on-pi-j}, we first bound the masses of 
    the sets $B_k$. Define
    \begin{equation*}
        f_0(x) = \frac{1}{Z} \exp(p(x)) \ind(x \in [0, 1]),
        \quad x \in \R,
    \end{equation*}
    where 
    \begin{equation*}
        Z = \int_{0}^{1} \exp(p(x)) \, dx.
    \end{equation*}
    Then, $f_0 \in \Fnlc(0; 0, 1)$. Since $-V/4 \le q \le 0$ and $f^*$ 
    integrates to $1$, we have
    \begin{equation*}
        1 \le Z \le e^{V/4}.
    \end{equation*}
    Moreover,
    \begin{equation*}
        f^*(x) = Z \exp(q(x)) f_0(x) \le e^{V/4} f_0(x),
        \quad x \in [0, 1].
    \end{equation*}
    By construction, for every $k \ge 1$, 
    \begin{equation*}
        B_k \subseteq \Big\{x \in [0, 1]: 
        f_0(x) \le e^{-kB} \max_{t \in [0, 1]} f_0(t)\Big\}.
    \end{equation*}
    Applying Lemma~\ref{lem:high-prob-event-key-ingred} to $f_0$ with 
    $V = 0$, $u = kB - \xi$, where $0 < \xi < kB$, gives 
    \begin{equation*}
        \int_{B_k} f_0(x) \, dx \le e^{-kB + \xi}.
    \end{equation*}
    Letting $\xi \downarrow 0$, we obtain
    \begin{equation*}
        \int_{B_k} f_0(x) \, dx \le e^{-kB}.
    \end{equation*}
    Therefore, 
    \begin{equation*}
        \Prob(B_k) = \int_{B_k} f^*(x) \, dx 
        \le e^{V/4} \int_{B_k} f_0(x) \, dx 
        \le e^{V/4 - kB}, 
        \quad k \ge 1.
    \end{equation*}

    By the choice of $B$, 
    \begin{equation*}
        \sum_{k \ge 1} \Prob(B_k)^{1/5}
        \le \sum_{k \ge 1} e^{-(k - 1)V/20} \cdot 2^{-k}
        \le \sum_{k \ge 1} 2^{-k} = 1.
    \end{equation*}
    Recall that each $B_k$ has at most two interval components. If 
    such components have masses $a$ and $b$, then
    \begin{equation*}
        a^{1/5} + b^{1/5} \le 2^{4/5} (a + b)^{1/5}.
    \end{equation*}
    Since removing the endpoints of an interval component does not 
    change its $\Prob$-mass, the same bound applies to the 
    corresponding $J_j$'s. Moreover, $B_0$ has at most one 
    positive-length interval component. Therefore,
    \begin{equation*}
        \sum_{j \in \calJ} \pi_j^{1/5} 
        \le \Prob(B_0)^{1/5}  
        + 2^{4/5} \sum_{k \ge 1} \Prob(B_k)^{1/5}
        \le 1 + 2^{4/5}.
    \end{equation*}
    Together with $\sum_{j \in \calJ} \pi_j = 1$, this proves 
    \eqref{eq:condition-on-pi-j}.

    Now, fix $j \in \calJ$, and write $\bar{J}_j := [a, b]$. Recall 
    that $J_j$ is the interior of a positive-length interval component 
    of some $B_k$. Hence, by the continuity of $p$, 
    \begin{equation*}
        \max_{x \in [a, b]} p(x) - \min_{x \in [a, b]} p(x) 
        \le B.
    \end{equation*}
    Choose $x_0 \in [a, b]$ at which $f^*$ attains its maximum on 
    $[a, b]$, and write $M_j := f^*(x_0)$. Consider either endpoint 
    $y \in \{a, b\}$ with $d = |y - x_0| > 0$, and define
    \begin{equation*}
        x(s) = x_0 + \frac{s}{d} (y - x_0),
        \quad 0 \le s \le d.
    \end{equation*}
    By concavity of $p$, 
    \begin{equation*}
        p(x(s)) \ge \Big(1 - \frac{s}{d}\Big) p(x_0) + \frac{s}{d} p(y) 
        = p(x_0) + \frac{s}{d} (p(y) - p(x_0))
        \ge p(x_0) - \frac{Bs}{d}.
    \end{equation*}
    Since $q$ is $V$-Lipschitz,
    \begin{equation*}
        q(x(s)) \ge q(x_0) - Vs.
    \end{equation*}
    Therefore,
    \begin{equation*}
        f^*(x(s)) = \exp\!\big(p(x(s)) + q(x(s))\big) 
        \ge M_j \exp \!\Big(\! -\frac{Bs}{d} - Vs\Big).
    \end{equation*}
    Integrating along the line segment between $x_0$ and $y$ gives
    \begin{equation*}
        \int_{[x_0, y] \text{or } [y, x_0]} f^*(x) \, dx 
        \ge M_j d \int_{0}^{1} \exp \! \big(\! -(B + Vd)t\big) \, dt
        \ge M_j d \int_{0}^{1} \exp \! \big(\! -(B + VL_j)t\big) \, dt,
    \end{equation*}
    where the last inequality uses $d \le L_j$. Applying this 
    inequality to both sides of $x_0$, with zero contribution from a 
    side of length zero, we obtain
    \begin{equation*}
        \pi_j \ge M_j L_j 
        \int_{0}^{1} \exp \! \big(\! -(B + VL_j)t\big) \, dt 
        = M_j L_j \frac{1 - \exp(-(B + VL_j))}{B + VL_j}.
    \end{equation*}
    Since $f^*$ is continuous and $J_j$ is dense in 
    $\bar{J}_j = [a, b]$, 
    \begin{equation*}
        M_j = \sup_{x \in J_j} f^*(x).
    \end{equation*}
    Rearranging the preceding inequality therefore gives
    \begin{equation*}
        \frac{L_j \sup_{x \in J_j} f^*(x)}{\pi_j} 
        \le \frac{B + VL_j}{1 - \exp(-(B + VL_j))}
        =: \kappa_j.
    \end{equation*}
    Lastly, since $e^{-t} \le (1 + t)^{-1}$ for $t \ge 0$, we have,
    for $t \ge 0$,
    \begin{equation*}
        \frac{t}{1 - e^{-t}} \le 1 + t.
    \end{equation*}
    Taking $t = B + VL_j > 0$ and using $L_j \le 1$, we obtain
    \begin{equation*}
        \kappa_j \le 1 + B + VL_j 
        \lesssim 1 + V.
    \end{equation*}
    This proves \eqref{eq:bound-on-f-star-on-interval}.
\end{proof}

\end{document}